\documentclass[11pt, a4paper]{article}
\usepackage{float,amsmath, amsthm, amscd, amsfonts, amssymb, graphicx, xcolor,mathabx,dsfont}
\usepackage[bookmarksnumbered, colorlinks, plainpages]{hyperref}
\usepackage{pgf,tikz}
\usepackage{tikz-cd,circuitikz}
\usetikzlibrary{arrows}
\usetikzlibrary{shapes.geometric}
\usetikzlibrary{arrows.meta,arrows}
\hypersetup{colorlinks=true, linkcolor=black, urlcolor=blue, urlbordercolor={0 1 1}}
\usepackage{enumitem}
\newcommand{\N}{\mathbb{N}}
\newcommand{\Q}{\mathbb{Q}}
\newcommand{\Z}{\mathbb{Z}}
\newcommand{\R}{\mathbb{R}}
\newcommand{\C}{\mathbb{C}}
\newcommand{\T}{\mathbb{T}}

\newcommand{\Rr}{\mathcal{R}}

\newcommand{\p}{\partial}

\newcommand{\Lr}{\mathcal{L}}

\newcommand{\M}{\mathcal{M}}
\newcommand{\A}{\mathcal{A}}
\newcommand{\B}{\mathcal{B}}

\newcommand{\ecx}{\widecheck{e}}

\newcommand{\ecv}{\widehat{e}}
\newcommand{\pathcx}{\widecheck{Path}}
\newcommand{\pathcv}{\widehat{Path}}
\newcommand{\hcx}{\widecheck{h}}
\newcommand{\hcv}{\widehat{h}}
\newcommand{\ucx}{\widecheck{u}}
\newcommand{\ucv}{\widehat{u}}
\newcommand{\vcx}{\widecheck{v}}
\newcommand{\vcv}{\widehat{v}}
\newcommand{\wcx}{\widecheck{w}}
\newcommand{\wcv}{\widehat{w}}
\newcommand{\ncv}{\widehat{n}}
\newcommand{\ncx}{\widecheck{n}}

\newcommand{\gammacx}{\widecheck{\gamma}}

\newcommand{\rhocx}{\widecheck{\rho}}
\newcommand{\rhocv}{\widehat{\rho}}

\usepackage[margin=2.5cm]{geometry}
\newtheorem{theorem}{Theorem}[section]
\newtheorem{lemma}[theorem]{Lemma}

\newtheorem{proposition}[theorem]{Proposition}
\newtheorem{corollary}[theorem]{Corollary}
\theoremstyle{definition}
\newtheorem{definition}[theorem]{Definition}
\newtheorem{example}[theorem]{Example}

\theoremstyle{remark}
\newtheorem{remark}[theorem]{Remark}
\numberwithin{equation}{section}
\newtheorem{hypothesis}{Hypothesis}
\usepackage[backend=bibtex,sorting=nty,maxnames=10]{biblatex}
\begin{document}
\setcounter{page}{1}


\title{Combinatorial ECH of toric domains}
\author{R. Saunier}
\date{}

\maketitle

\setcounter{tocdepth}{2}

\begin{abstract}
Embedded contact homology (ECH) provides powerful obstructions to four-dimensional symplectic embeddings, notably via ECH capacities, particularly for toric domains. We present a combinatorial description of the ECH associated with star-shaped toric domains in dimension four, together with a combinatorial min-max formula for their ECH capacities. Along the way, we also obtain a combinatorial description of the ECH of standard contact manifolds diffeomorphic to $\T^3$ or $(0,1)\times \T^2$.

\end{abstract}

\section{Introduction}
\subsection{Toric domains and ECH}

If $\Omega$ is a domain in the first quadrant $\R_{\geq 0}^2$ define the \textit{toric domain} \[X_\Omega=\lbrace z \in \C^2 \; | \; \pi|z_1|^2,\pi|z_2|^2 \in \Omega \rbrace, \]
endowed with $\omega$ the restriction of the standard symplectic form on $\C^2$ $$\omega_{st}=\sum_{i=1}^2 dx_i \wedge dy_i.$$ 
The factor $\pi$ in the definition of $X_\Omega$ ensures $Vol(X_\Omega,\omega)=Area(\Omega)$. The boundary satisfies $\p X_\Omega \simeq S^3$, and $X_\Omega$ is star-shaped if and only if $\Omega$ is. For example, the ellipsoid $$E(a,b)=\Big\lbrace z\in \C^2 \;|\; \frac{\pi|z_1|^2}{a} + \frac{\pi|z_2|^2}{b} \leq 1 \Big\rbrace$$
is the toric domain associated with the triangle $\Omega$ with vertices $(0,0)$,$(a,0)$,$(0,b)$.

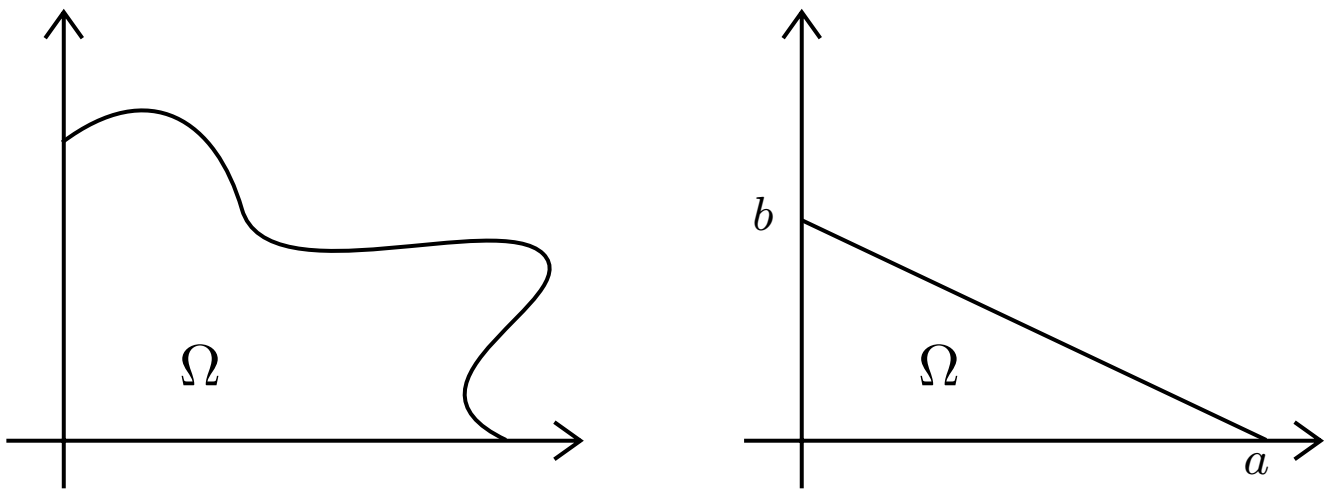
\begin{figure}[H]
\centering

\tikzset{every picture/.style={line width=0.75pt}} 

\begin{tikzpicture}[x=0.70pt,y=0.70pt,yscale=-1,xscale=1]

\draw  (224.33,160.2) -- (379.33,160.2)(239.83,45) -- (239.83,173) (372.33,155.2) -- (379.33,160.2) -- (372.33,165.2) (234.83,52) -- (239.83,45) -- (244.83,52)  ;
\draw    (240.01,101) -- (364.7,160) ;
\draw  (26,160.2) -- (180.33,160.2)(41.43,45) -- (41.43,173) (173.33,155.2) -- (180.33,160.2) -- (173.33,165.2) (36.43,52) -- (41.43,45) -- (46.43,52)  ;
\draw    (41,80) .. controls (64.77,62.18) and (82.33,74) .. (89.33,98) .. controls (96.33,122) and (158.33,98) .. (170.33,110) .. controls (182.33,122) and (126.33,144) .. (160.33,160) ;

\draw (269.46,133) node [anchor=north west][inner sep=0.75pt]   [align=left] {$\Omega$};
\draw (70.81,133) node [anchor=north west][inner sep=0.75pt]   [align=left] {$\Omega$};
\draw (225,93) node [anchor=north west][inner sep=0.75pt]  [font=\footnotesize] [align=left] {$b$};
\draw (357,162) node [anchor=north west][inner sep=0.75pt]  [font=\footnotesize] [align=left] {$a$};

\end{tikzpicture}

\caption{A star-shaped toric domain and the ellipsoid $E(a,b)$.}
\label{fig1 toric domain}
\end{figure}

As with any symplectic $4$-manifold, one can associate with $X_\Omega$ a sequence of real numbers $$0=c_0(X_\Omega)\leq c_1(X_\Omega)\leq ... \leq +\infty$$
called \textit{ECH capacities}, introduced in \cite{echquantitative}. ECH capacities are symplectic invariants and respect the \textit{monotonicity property}: if there is a symplectic embedding \[X_{\Omega_1}\hookrightarrow X_{\Omega_2}\] then for all $k\geq 0$, \[c_k(X_{\Omega_1})\leq c_k(X_{\Omega_2}).\]
It obstructs symplectic embeddings, and in some cases this obstruction is \textit{sharp}: the capacity inequalities are sufficient for an embedding to exist, as in \cite{cristofarogardinersymplembedd}.

\paragraph{Standard ECH of $X_\Omega$.}
ECH capacities are associated with a filtered contact homology called \textit{embedded contact homology (ECH)}. Briefly, to a given three-dimensional contact manifold $(Y,\lambda)$ with $\lambda$ nondegenerate, and a suitable almost complex structure $J$ on its symplectization $\R\times Y$, is associated a filtered chain complex $\big(ECC^L(Y,\lambda,\Gamma,J),\p\big)$. The ECH generators are finite sets of closed Reeb orbits (with multiplicities) in $(Y,\lambda)$ whose total homology classes are $\Gamma\in H_1(Y)$, the differential $\p$ counts embedded $J$-holomorphic curves in the symplectization between these orbit sets, and the filtration is defined by the actions of orbit sets. The ECH capacities $c_k(Y,\lambda)$ are the spectral invariants associated with a map of degree $-2$ defined on the filtered homology, called the \textit{$U$-map}. 

A smooth star-shaped toric domain $X_\Omega$ naturally carries the structure of a Liouville domain with contact-type boundary $(\p X_\Omega,\lambda)$, where $\lambda$ is the restriction of the standard radial Liouville form; the induced contact structure is the standard one on $S^3$. The ECH capacities of $X_\Omega$ are defined by 
$c_k(X_\Omega):=c_k(\p X_\Omega,\lambda)$.
\begin{definition}
If $\Omega$ is star-shaped and $J$ denotes the standard almost complex structure on $\R\times \p X_\Omega$, since $H_1(\p X_\Omega)=0$, let $\big(ECC(\p X_\Omega,\lambda,J),\p\big)$ denote the chain complex associated with the \textit{standard ECH} of $X_\Omega$. 
\end{definition} 
The contact form $\lambda$ is in general degenerate, the standard ECH of $X_\Omega$ is not well defined. In this paper, we show that if $\Omega$ satisfies some irrational tangency at the inflection points of its boundary curve (the inflected Hypothesis~\ref{inflected Hyp}), then the standard ECH chain complex can nevertheless be defined as a direct limit of chain complexes for suitable perturbations, moreover, we show that it is isomorphic to a combinatorial filtered chain complex $\big(ECC(\Omega),\delta\big)$, called the \textit{combinatorial ECH} of $X_\Omega$, via an isomorphism that preserves the action (Theorem~\ref{theorem isomorphism chain complex toric domain}); we deduce a combinatorial description of the ECH capacities from it (Corollary~\ref{corollary ECH capacities toric domain}).
\begin{remark}
The interest of combinatorial ECH goes beyond the computation of ECH capacities. In \cite{BeyondECHCapacity}, the author extracted new invariants from the ECH chain complex that sometimes give stronger obstructions than the ECH capacities. 
\end{remark}
\paragraph{The contact manifold $(Y_a,\lambda)$.}
The pair $(\p X_\Omega,\lambda)$ is one example of a larger class of standard $3$-manifolds with a $\T^2$-symmetry. Consider the map \[ \begin{array}{cccc}
\mu : &\C^2 &\rightarrow &\R^2_{\geq 0} \\
&z & \rightarrow &(\pi|z_1|^2,\pi|z_2|^2)
\end{array}\]
and let $a$ denote a piecewise smooth simple curve in the first quadrant. We identify the curve $a$ with its image, and denote by $\mathring{a}$ the curve without its endpoints. 
\begin{definition}
\label{definition Ya}
The curve $a$ is associated with a 3-manifold $Y_a$ defined as follows.
\begin{itemize}
\item $Y_a=\mu^{-1}\big(\mathring{a})$ if $a$ avoids the axes and is not closed, we write $Y_a=a\times \T^2$ and it satisfies $Y_a \simeq (0,1)\times \T^2$.

\item $Y_a=\mu^{-1}(a)$ if $a$ avoids the axes and is closed, we write $Y_a=a\times \T^2$ and it satisfies $Y_a \simeq \T^3$.

\item $Y_a=\mu^{-1}(a)$ if $a$ runs from $(0,y)$ to $(x,0)$ without intersecting the axes, with $x, y>0$; then $Y_a=\p X_\Omega$ with $\Omega$ the region bounded by $a$ and the axes, we denote by $\p_+\Omega=a$ the boundary curve.
\end{itemize}
\end{definition} 

We show that the \textit{standard ECH} chain complex $\big(ECC(a\times \T^2,\lambda,\Gamma,J),\p\big)$ can also be defined for any smooth star-shaped simple curve $a$ avoiding the axes and satisfying irrational tangencies at its inflection points; and that it is isomorphic to its associated \textit{combinatorial ECH chain complex} $\big(ECC(a,\Gamma),\delta\big)$ via an isomorphism that preserves the action (Theorem~\ref{theorem a x T2}).

\subsubsection*{State of the art}
The first combinatorial description of ECH was obtained by Hutchings and Sullivan for $\T^3$ \cite{ECHofT3}, where ECH generators correspond to convex polygons and the differential $\p$ acts by \emph{rounding corners}. Building on this, Choi gave a combinatorial description of $\p$ for $(0,1) \times \mathbb{T}^2$ with a perturbed contact form in his thesis \cite{KeonECHthesis}, and extended this description to toric domains in the preprint \cite{KeonECH}. Since the latter remains unpublished, we provide independent proofs tailored to our combinatorial chain complex. In \cite{yuanMorseBott}, Yao directly defined ECH for degenerate Morse-Bott contact forms via tree-like cascades of curves; our combinatorial ECH should recover it. Related combinatorial descriptions of ECH generators have also been established for \emph{convex} \cite{BeyondECHCapacity} and \emph{concave} \cite{ConcaveToricdomain} toric domains, and more recently in \cite{trejosconcavesingular}\cite{ECHKlein}.

\subsection{Overview of combinatorial ECH}
Consider a star-shaped piecewise smooth curve $a$ as in Definition~\ref{definition Ya}, with $a$ satisfying the inflected Hypothesis~\ref{inflected Hyp} defined in Section~\ref{Combinatorial ECH}. We briefly introduce the \textit{combinatorial ECH} of $Y_a$.
\paragraph{The generators.} The model relies on \textit{decorated paths}, that are integral paths with vertices in $\Z^2$ and whose edges are decorated with a \textit{convexity type}, a \textit{label} `$e$' or `$h$', and an \textit{index}. The path runs from $(0,y(\Lambda
))$ to $(x(\Lambda),0)$ and has an \textit{homology class} $[\Lambda]=(x(\Lambda),y(\Lambda))$. For $\Gamma\in \Z^2$, a generator of $ECC(a,\Gamma)$ is a decorated path ``admissible'' for the curve $a$ with $[\Lambda]=\Gamma$; here, admissibility means that the edges of $\Lambda$ have compatible tangency positions along $\p_+\Omega$. When $a=\p_+\Omega$, a generator of $ECC(\Omega)$ is a decorated path admissible for $\p_+\Omega$ of arbitrary homology. We define for each path $\Lambda$ its \textit{action} $\A_a(\Lambda)$, and a grading given by its \textit{ECH index} $I(\Lambda)$.
\paragraph{The Nesting condition.}
If $\Lambda^+$ and $\Lambda^-$ are two admissible paths, we define a Nesting condition $\Lambda^-\leq_a\Lambda^+$ requiring the relative displacement between the two paths, which varies edge by edge along the curve, to be positively oriented with respect to the tangent vector $a'(s)$. However it implies that $\Lambda^-$ is ``under" $\Lambda^+$, this condition strongly depends on the curve (see Figure~\ref{fig positivity pour b et pas pour a}). 
\paragraph{The differential.}
Let $H(\Lambda^\pm)=\hcx(\Lambda^\pm)-\hcv(\Lambda^\pm)$ denote the difference between convex and concave $h$-labels of $\Lambda^\pm$, and $\Lr(\Lambda^+,\Lambda^-)$ the number of lattice points in the region bounded by the two paths, with special care taken for vertices on convex edges of $\Lambda^+$ and concave edges of $\Lambda^-$ (Definition~\ref{definition L(lamnda+,lambda-)}).
The \textit{combinatorial differential $\delta$} is defined as follows. If $\Lambda^+$ is a generator, then $\delta \Lambda^+$ is the sum of all generators $\Lambda^-$ such that, up to identifying matching edges, the paths $\Lambda^+$ and $\Lambda^-$ are internally disjoint, and satisfy the following conditions:
\[\begin{array}{llllll}
&(Nesting)& &\Lambda^-&\leq_a &\Lambda^+ \\
&(Geometry)& &\Lr(\Lambda^+,\Lambda^-)&=&1 \\
&(Label)& &H(\Lambda^+)-H(\Lambda^-)&=&1
\end{array}\]
In essence, $\Lambda^-$ is obtained from $\Lambda^+$ by \textit{rounding or co-rounding a corner while losing a label $\hcx$ or winning a label $\hcv$}.
\begin{itemize}
\item If the point counted in $\Lr(\Lambda^+,\Lambda^-)$ is present on $\Lambda^+$, it corresponds to \textit{rounding} a convex corner of $\Lambda^+$.
\item If the point counted in $\Lr(\Lambda^+,\Lambda^-)$ is present on $\Lambda^-$, it corresponds to \textit{co-rounding} a concave corner of $\Lambda^-$.
\end{itemize}
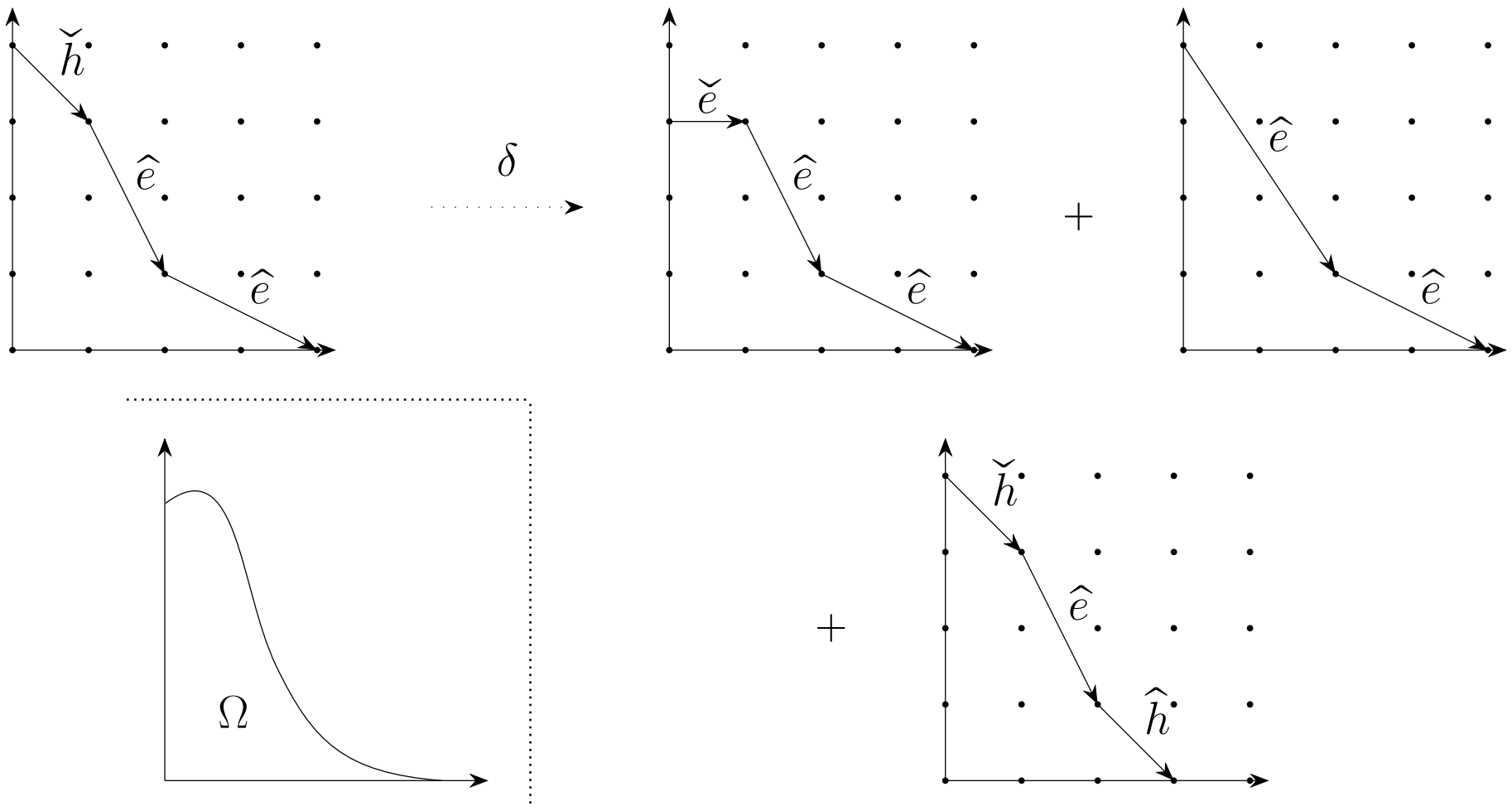
\begin{figure}[h]
  \centering
\resizebox{0.75\linewidth}{!}{%
    \begin{tikzpicture}
      \tikzstyle{every node}=[font=\fontsize{12.24pt}{15.96pt}\selectfont]
      \tikzset{lab/.style={font=\fontsize{17.28pt}{22.44pt}\selectfont,
        inner sep=3pt}}
      \tikzset{edge/.style={-{Stealth[scale=1.5]}}}

      \foreach \ox/\oy in {8/-8.125, 16.625/-8.125, 23.375/-8.125}{
        \draw [-{Stealth[scale=1.5]}] (\ox,\oy) -- (\ox,\oy+4.5);
        \draw [-{Stealth[scale=1.5]}] (\ox,\oy) -- (\ox+4.25,\oy);
        \foreach \i in {0,...,4}{
          \foreach \j in {0,...,4}{
            \fill (\ox+\i,\oy+\j) circle (1.2pt);
          }
        }
      }

      \foreach \ox/\oy in {20.25/-13.775}{
        \draw [-{Stealth[scale=1.5]}] (\ox,\oy) -- (\ox,\oy+4.5);
        \draw [-{Stealth[scale=1.5]}] (\ox,\oy) -- (\ox+4.25,\oy);
        \foreach \i in {0,...,4}{
          \foreach \j in {0,...,4}{
            \fill (\ox+\i,\oy+\j) circle (1.2pt);
          }
        }
      }

      \draw [edge] (8,-4.125) -- (9,-5.125)
        node [midway, above right, lab] {$\hcx$};
      \draw [edge] (9,-5.125) -- (10,-7.125)
        node [midway, above right, lab] {$\ecv$};
      \draw [edge] (10,-7.125) -- (12,-8.125)
        node [midway, above right, lab] {$\ecv$};

      \draw [edge] (16.625,-5.125) -- (17.625,-5.125)
        node [midway, above, lab] {$\ecx$};
      \draw [edge] (17.625,-5.125) -- (18.625,-7.125)
        node [midway, above right, lab] {$\ecv$};
      \draw [edge] (18.625,-7.125) -- (20.625,-8.125)
        node [midway, above right, lab] {$\ecv$};

      \draw [edge] (23.375,-4.125) -- (25.375,-7.125)
        node [midway, above right, lab] {$\ecv$};
      \draw [edge] (25.375,-7.125) -- (27.375,-8.125)
        node [midway, above right, lab] {$\ecv$};

      \draw [edge] (20.25,-9.775) -- (21.25,-10.775)
        node [midway, above right, lab] {$\hcx$};
      \draw [edge] (21.25,-10.775) -- (22.25,-12.775)
        node [midway, above right, lab] {$\ecv$};
      \draw [edge] (22.25,-12.775) -- (23.25,-13.775)
        node [midway, above right, lab] {$\hcv$};

      \draw [-{Stealth[scale=1.5]}, loosely dotted] (13.5,-6.25) -- (15.5,-6.25);
      \node [lab] at (14.5,-5.625) {$\delta$};
      \node [lab] at (22,-6.375)   {$+$};
      \node [lab] at (18.75,-11.775) {$+$};

      \begin{scope}[shift={(10,-13.775)}]
        \draw [-{Stealth[scale=1.5]}] (0,0) -- (0,4.5);
        \draw [-{Stealth[scale=1.5]}] (0,0) -- (4.25,0);
        \draw (0.01,3.64) .. controls (0.97,4.36) and (0.98,2.51) ..
              (1.46,1.51) .. controls (1.94,0.51) and (2.35,0.10) ..
              (3.64,0);
        \node [lab] at (0.9,0.9) {$\Omega$};

        \draw [dotted, thick] (4.8,-0.3) -- (4.8,5.0);
        \draw [dotted, thick] (-0.5,5.0) -- (4.8,5.0);
      \end{scope}
    \end{tikzpicture}%
  }

  \label{figure 2 example of delta}
  \caption{An example of $\delta$, the paths are admissible for the region shown in the bottom left corner; a convex and concave edge $\rho$ is denoted by $\rhocx$ and $\rhocv$ respectively. The two first paths are obtained by rounding, and the last one by co-rounding.}
\end{figure}
\paragraph{Inclusion in $\T^3$.}
Given a star-shaped domain $\Omega$ and the closed boundary $\p \Omega$, we prove in Section~\ref{section inclusion T3} the following inclusion of chain complexes
\[ \big(ECC(\Omega)^2,\delta \big) \hookrightarrow  \underset{\Gamma\in \Z^2}{\bigoplus}\big(ECC(\p \Omega,\Gamma)^2,\delta\big)\]
More precisely, for any pairs of paths $(\Lambda^+,\Lambda^-)\in ECC(\Omega)^2$, we can extend them into a pair of new paths $(\widetilde{\Lambda^+},\widetilde{\Lambda^-})\in ECC\big(\p \Omega,\Gamma(\Lambda^+,\Lambda^-)\big)^2$ such that \[
\langle \delta \Lambda^+,\Lambda^-\rangle = \langle \delta \widetilde{\Lambda^+},\widetilde{\Lambda^-}\rangle 
\;\;\;\text{ and }\;\;\;\A_\Omega(\Lambda^\pm) = A_{\p \Omega}(\widetilde{\Lambda^\pm}).\]
Since $\p \Omega$ is never smooth, we also construct a sequence of nice smooth approximations of $\p \Omega
$ satisfying the same inclusion.  
\paragraph{Finite computation.}
When there is a finite number of generators of index $k$, which is true for large classes of toric domains, then checking the Geometry and Label conditions of $\delta$ amounts to a finite computation. Up to a suitable discretization of the curve $a$, the Nesting condition $\Lambda^-\leq \Lambda^+$ can also be checked by a finite process. The consequence is that combinatorial ECH (and ECH capacities) can be fully computed by suitable algorithms.
\subsection{Main results}
Let $a$ be a smooth star-shaped simple curve in the first quadrant as in Definition~\ref{definition Ya} and $J$ denote the standard almost complex structure on $\R\times Y_a$.
\begin{definition}
\label{theorem existence degenerate chain complex toric domain}If the curve $a$ satisfies the inflected Hypothesis~\ref{inflected Hyp} and $\Gamma\in H_1(Y_a)$, the standard ECH chain complex of $Y_a$ is defined by
$$\big(ECC_*(Y_a,\lambda,\Gamma,J),\p\big)=\lim_{\rightarrow \, L} \big(ECC_*^L(Y_a,\lambda_L,\Gamma,J_L) ,\p\big)$$
where $(\lambda_L,J_L)_{L>0}$ is a sequence of \textit{good $L$-perturbations} of $(\lambda,J)$, with $\lambda_L$ nondegenerate for Reeb orbits up to action $L$.
\end{definition}
The filtrations associated with the perturbations induce a filtration for the standard ECH. The construction of $\lambda_L$ is based on standard arguments from \cite{Morse-BottBourgeois} to perturb the Morse-Bott contact form $\lambda$. For each perturbation $(\lambda_L,J_L)$, every ECH generator $\alpha\in ECC(Y_a,\lambda_L,\Gamma)$ can be associated with a decorated path $\Lambda_\alpha$ admissible for the curve $a$.

\begin{theorem}
\label{theorem isomorphism chain complex toric domain}
Let $X_\Omega$ be a smooth star-shaped toric domain with $\p_+\Omega$ satisfying the inflected Hypothesis~\ref{inflected Hyp}. The correspondence between ECH generators and decorated paths induces and isomorphism of chain complexes $$\big(ECC(\p X_\Omega,\lambda,J),\p\big) \simeq \big( ECC(\Omega),\delta\big) $$ that preserves the corresponding actions.  
\end{theorem}

We deduce the following combinatorial description of the ECH capacities.
\begin{corollary}
\label{corollary ECH capacities toric domain}
Let $X_\Omega$ be a piecewise smooth starshaped toric domain. For all $k\geq 0$,
$$c_k(X_\Omega)=\underset{[\Lambda_1+...+\Lambda_r]\neq 0}{\min}\;\;\;\underset{i\in[1,r]}{\max}\;\; \A_\Omega(\Lambda_i) $$
where the minimum is taken over minimal non-exact cycles of $(ECC_{2k}(\Omega),\delta)$.
\end{corollary}
The computation of the ECH chain complexes and the ECH capacities for toric domains can now be carried out via combinatorial ECH, without perturbing the contact form as was customary in the literature. \\

The proof of Isomorphism~\ref{theorem isomorphism chain complex toric domain} relies on the following result for $a\times \T^2$, which is an adaptation of \cite[Theorem 1.4.1]{KeonECHthesis}\cite[Theorem 4.4]{KeonECH}.

\begin{theorem}
\label{theorem a x T2}
Let $Y_a=a\times \T^2$ be the $3$-manifold associated with a smooth star-shaped curve $a$ avoiding the axes and satisfying the inflected Hypothesis~\ref{inflected Hyp}, and $\Gamma\in \Z^2$, the correspondence between ECH generators and decorated paths induces an isomorphism of chain complexes $$\big(ECC(a\times \T^2,\lambda,\Gamma,J),\p\big) \simeq \big(ECC(a,\Gamma),\delta\big) $$ that preserves the corresponding actions. This isomorphism holds for a closed curve $a^n$ traversed $n$ times, as un Section~\ref{section a^n}. 
\end{theorem}

\begin{remark}
One would like to deduce from it a combinatorial description of the ECH capacities $c_k(a\times \T^2)$, however, here, it is necessary to compute the $U$-map.
\end{remark}

Finally, we deduce the following inclusion of standard ECH chain complexes, which is an adapatation of \cite[Proposition 4.14]{KeonECH}.
\begin{theorem}
\label{theorem inclusion T3 ECC}
Let $X_\Omega$ be a smooth star-shaped toric domain with $\p_+\Omega$ satisfying the inflected Hypothesis~\ref{inflected Hyp}. There is a sequence of smooth closed curves $\tilde{a}_L$ converging to $\p \Omega$ such that for all $L>0$ we have an inclusion of chain complexes \[ \big(ECC^L(\p X_\Omega,\lambda,J)^2,\p \big) \hookrightarrow  \underset{\Gamma\in \Z^2}{\bigoplus}\big(ECC^L(\tilde{a}_L\times \T^2,\lambda,\Gamma,J)^2,\p\big).\]
\end{theorem}

\paragraph{Geometric interpretation.}
If $\alpha$ and $\beta$ are two ECH generators such that $\langle\delta \Lambda_\alpha,\Lambda_\beta\rangle\neq0$, then the region bounded by the two paths corresponds to a pseudoholomorphic curve joining $\alpha$ and $\beta$ in $\R\times Y_a$ (for a perturbation of $\lambda$). For instance, if $\Lambda_\alpha$ is the path in Figure~\ref{figure 2 example of delta}, then the three possible $\Lambda_\beta$ correspond to the three curves in the following picture. The labels `$e$' and `$h$' correspond to elliptic and hyperbolic Reeb orbits, and the convexity type $\lbrace \vee,\wedge \rbrace$ is associated with some sign in the first return map of the orbit. The straight cylinders correspond to trivial cylinders.
\begin{figure}[h]
  \centering
  \resizebox{0.8\linewidth}{!}{%
    \tikzset{every picture/.style={line width=0.75pt}}
    \tikzset{lab/.style={font=\footnotesize, inner sep=1.5pt}}
    \begin{tikzpicture}[x=0.75pt,y=0.75pt,yscale=-1,xscale=1]

      \draw (29,364.84) .. controls (29,361.49) and (38.29,358.77) .. (49.75,358.77) .. controls (61.21,358.77) and (70.51,361.49) .. (70.51,364.84) .. controls (70.51,368.2) and (61.21,370.92) .. (49.75,370.92) .. controls (38.29,370.92) and (29,368.2) .. (29,364.84) -- cycle ;
      \draw (88.29,373.62) .. controls (88.29,370.27) and (97.59,367.55) .. (109.05,367.55) .. controls (120.51,367.55) and (129.8,370.27) .. (129.8,373.62) .. controls (129.8,376.98) and (120.51,379.7) .. (109.05,379.7) .. controls (97.59,379.7) and (88.29,376.98) .. (88.29,373.62) -- cycle ;
      \draw (139.88,380.38) .. controls (139.88,377.02) and (149.17,374.3) .. (160.63,374.3) .. controls (172.1,374.3) and (181.39,377.02) .. (181.39,380.38) .. controls (181.39,383.73) and (172.1,386.46) .. (160.63,386.46) .. controls (149.17,386.46) and (139.88,383.73) .. (139.88,380.38) -- cycle ;
      \draw (37.3,473.57) .. controls (37.3,470.22) and (46.59,467.49) .. (58.05,467.49) .. controls (69.52,467.49) and (78.81,470.22) .. (78.81,473.57) .. controls (78.81,476.93) and (69.52,479.65) .. (58.05,479.65) .. controls (46.59,479.65) and (37.3,476.93) .. (37.3,473.57) -- cycle ;
      \draw (88.29,471.55) .. controls (88.29,468.19) and (97.59,465.47) .. (109.05,465.47) .. controls (120.51,465.47) and (129.8,468.19) .. (129.8,471.55) .. controls (129.8,474.9) and (120.51,477.62) .. (109.05,477.62) .. controls (97.59,477.62) and (88.29,474.9) .. (88.29,471.55) -- cycle ;
      \draw (88.29,373.62) -- (88.29,471.55) ;
      \draw (129.8,373.62) -- (129.8,471.55) ;
      \draw (139.88,380.38) -- (139.88,478.3) ;
      \draw (139.88,478.3) .. controls (139.88,474.94) and (149.17,472.22) .. (160.63,472.22) .. controls (172.1,472.22) and (181.39,474.94) .. (181.39,478.3) .. controls (181.39,481.66) and (172.1,484.38) .. (160.63,484.38) .. controls (149.17,484.38) and (139.88,481.66) .. (139.88,478.3) -- cycle ;
      \draw (181.39,380.38) -- (181.39,478.3) ;
      \draw (29,364.84) .. controls (37.1,381.73) and (55.67,404.77) .. (37.3,473.57) ;
      \draw (70.51,364.84) .. controls (78.61,381.73) and (79.8,437.1) .. (78.81,473.57) ;

      \draw (221.76,372.23) .. controls (221.76,368.88) and (231.05,366.16) .. (242.51,366.16) .. controls (253.97,366.16) and (263.26,368.88) .. (263.26,372.23) .. controls (263.26,375.59) and (253.97,378.31) .. (242.51,378.31) .. controls (231.05,378.31) and (221.76,375.59) .. (221.76,372.23) -- cycle ;
      \draw (281.05,381.01) .. controls (281.05,377.66) and (290.34,374.93) .. (301.8,374.93) .. controls (313.27,374.93) and (322.56,377.66) .. (322.56,381.01) .. controls (322.56,384.37) and (313.27,387.09) .. (301.8,387.09) .. controls (290.34,387.09) and (281.05,384.37) .. (281.05,381.01) -- cycle ;
      \draw (332.64,387.77) .. controls (332.64,384.41) and (341.93,381.69) .. (353.39,381.69) .. controls (364.85,381.69) and (374.14,384.41) .. (374.14,387.77) .. controls (374.14,391.12) and (364.85,393.84) .. (353.39,393.84) .. controls (341.93,393.84) and (332.64,391.12) .. (332.64,387.77) -- cycle ;
      \draw (254.05,492.94) .. controls (254.05,489.58) and (263.34,486.86) .. (274.8,486.86) .. controls (286.27,486.86) and (295.56,489.58) .. (295.56,492.94) .. controls (295.56,496.29) and (286.27,499.01) .. (274.8,499.01) .. controls (263.34,499.01) and (254.05,496.29) .. (254.05,492.94) -- cycle ;
      \draw (332.64,387.77) -- (332.64,485.69) ;
      \draw (332.64,485.69) .. controls (332.64,482.33) and (341.93,479.61) .. (353.39,479.61) .. controls (364.85,479.61) and (374.14,482.33) .. (374.14,485.69) .. controls (374.14,489.05) and (364.85,491.77) .. (353.39,491.77) .. controls (341.93,491.77) and (332.64,489.05) .. (332.64,485.69) -- cycle ;
      \draw (374.14,387.77) -- (374.14,485.69) ;
      \draw (221.76,372.23) .. controls (229.86,389.12) and (215.67,444.77) .. (254.05,492.94) ;
      \draw (263.26,372.23) .. controls (265.82,395.71) and (270.94,392.94) .. (271.79,419.72) ;
      \draw (322.56,381.01) .. controls (323.67,464.77) and (294.71,466.15) .. (295.56,492.94) ;
      \draw (281.05,381.01) .. controls (280.32,401.25) and (276.06,395.71) .. (270.94,408.64) ;

      \draw (463.57,378.24) .. controls (463.57,374.89) and (472.87,372.16) .. (484.33,372.16) .. controls (495.79,372.16) and (505.08,374.89) .. (505.08,378.24) .. controls (505.08,381.6) and (495.79,384.32) .. (484.33,384.32) .. controls (472.87,384.32) and (463.57,381.6) .. (463.57,378.24) -- cycle ;
      \draw (515.16,385) .. controls (515.16,381.64) and (524.45,378.92) .. (535.91,378.92) .. controls (547.38,378.92) and (556.67,381.64) .. (556.67,385) .. controls (556.67,388.35) and (547.38,391.07) .. (535.91,391.07) .. controls (524.45,391.07) and (515.16,388.35) .. (515.16,385) -- cycle ;
      \draw (463.57,476.16) .. controls (463.57,472.81) and (472.87,470.09) .. (484.33,470.09) .. controls (495.79,470.09) and (505.08,472.81) .. (505.08,476.16) .. controls (505.08,479.52) and (495.79,482.24) .. (484.33,482.24) .. controls (472.87,482.24) and (463.57,479.52) .. (463.57,476.16) -- cycle ;
      \draw (463.57,378.24) -- (463.57,476.16) ;
      \draw (505.08,378.24) -- (505.08,476.16) ;
      \draw (515.16,482.92) .. controls (515.16,479.56) and (524.45,476.84) .. (535.91,476.84) .. controls (547.38,476.84) and (556.67,479.56) .. (556.67,482.92) .. controls (556.67,486.27) and (547.38,489) .. (535.91,489) .. controls (524.45,489) and (515.16,486.27) .. (515.16,482.92) -- cycle ;
      \draw (407.64,372.77) .. controls (407.64,369.41) and (416.93,366.69) .. (428.39,366.69) .. controls (439.85,366.69) and (449.14,369.41) .. (449.14,372.77) .. controls (449.14,376.12) and (439.85,378.84) .. (428.39,378.84) .. controls (416.93,378.84) and (407.64,376.12) .. (407.64,372.77) -- cycle ;
      \draw (407.64,476.69) .. controls (407.64,473.33) and (416.93,470.61) .. (428.39,470.61) .. controls (439.85,470.61) and (449.14,473.33) .. (449.14,476.69) .. controls (449.14,480.05) and (439.85,482.77) .. (428.39,482.77) .. controls (416.93,482.77) and (407.64,480.05) .. (407.64,476.69) -- cycle ;
      \draw (449.14,374.77) -- (449.14,476.69) ;
      \draw (407.64,374.77) -- (407.64,476.69) ;
      \draw (556.67,385) .. controls (564.77,401.88) and (563.67,421.77) .. (556.67,482.92) ;
      \draw (515.16,385) .. controls (523.26,401.88) and (537.67,425.77) .. (515.16,482.92) ;

      \node [lab, above] at (49.75,358.77)  {$\hcx$};
      \node [lab, above] at (109.05,367.55) {$\ecv$};
      \node [lab, above] at (160.63,374.30) {$\ecv$};
      \node [lab, below] at (58.05,479.65)  {$\ecx$};
      \node [lab, below] at (109.05,477.62) {$\ecv$};
      \node [lab, below] at (160.63,484.38) {$\ecv$};

      \node [lab, above] at (242.51,366.16) {$\hcx$};
      \node [lab, above] at (301.80,374.93) {$\ecv$};
      \node [lab, above] at (353.39,381.69) {$\ecv$};
      \node [lab, below] at (274.80,499.01) {$\hcv$};
      \node [lab, below] at (353.39,491.77) {$\ecv$};

      \node [lab, above] at (428.39,366.69) {$\hcx$};
      \node [lab, above] at (484.33,372.16) {$\ecv$};
      \node [lab, above] at (535.91,378.92) {$\ecv$};
      \node [lab, below] at (428.39,482.77) {$\hcx$};
      \node [lab, below] at (484.33,482.24) {$\ecv$};
      \node [lab, below] at (535.91,489.00) {$\hcv$};
    \end{tikzpicture}
  }%
\end{figure}
\paragraph{Proof strategy.}
First, we prove the isomorphisms for the good $L$-perturbations $(\lambda_L,J_L)$, up to a small error on the corresponding actions. In Section~\ref{section isomorphism generator}, we describe the correspondence between ECH generators and decorated paths and we construct the perturbation $(\lambda_L,J_L)$. We prove the equality $\p=\delta$ for $(a\times \T^2,\lambda_L,J_L)$ in Section~\ref{section The proof of p=delta for a times T2}, and we deduce from it the equality $\p=\delta$ for $(\p X_\Omega,\lambda_L,J_L)$ in Section~\ref{section the proof of p=delta of Xomega}. Finally, we prove the main results in Section~\ref{section proof of the main results} by showing that this combinatorial description is preserved under the direct limit, with the filtration's gap disappearing through it.
\paragraph{Acknowledgments}
I gratefully acknowledge Université de Toulouse dans the Réseau Mathématique Franco-brésilien for making possible my research visits to IMPA in Rio, where part of this paper was written. I also thank IMPA and V. Ramos for warmly hosting me during these visits.
\paragraph{AI disclosure} No AI was used to develop or verify the mathematical ideas or proofs in this paper. I occasionally consulted AI for brief English-language or LaTeX questions, but I wrote the entire manuscript by hand, this disclosure paragraph being the only part written by AI.
\tableofcontents
\newpage
\section{Combinatorial ECH}
\label{Combinatorial ECH}
Let $a$ be a piecewise smooth curve in the first quadrant $\R_{\geq 0}^2$ as in Definition~\ref{definition Ya}, which is mainly paramatrized by $s\in[0,1]$.
\begin{definition}
\label{star-shaped hyp}
The curve $a$ is \textit{star-shaped} if there exists $P\in \R_{\geq 0}^2$ such that the region bounded by $a$ and the line segments connecting $P$ to the endpoints of $a$ is strictly star-shaped. The point $P$ corresponds to the \textit{star-shapedness center} of the curve, and we choose $P=(0,0)$ when possible, such as when $a=\p_+\Omega$.
\end{definition}

If $[s_1,s_2]\subset[0,1]$ parametrizes a part of the curve, denote by $C(s_1,s_2)$ the infinite cone with apex $P$ and bounded by the two rays emanating from $P$ and passing through $a(s_1)$ and $a(s_2)$; the curve $a$ devides the cone into two regions, denote by $A(s_1,s_2)$ the bounded one.
\begin{itemize}
\item The part of the curve is \textit{convex} if the region $A(s_1,s_2)$ is convex.
\item The part of the curve is \textit{concave} if the complementary of the region $A(s_1,s_2)$ in the cone $C(s_1,s_2)$ is convex.
\end{itemize}
We always ask $[s_1,s_2]$ to be the biggest interval satisfying such property.
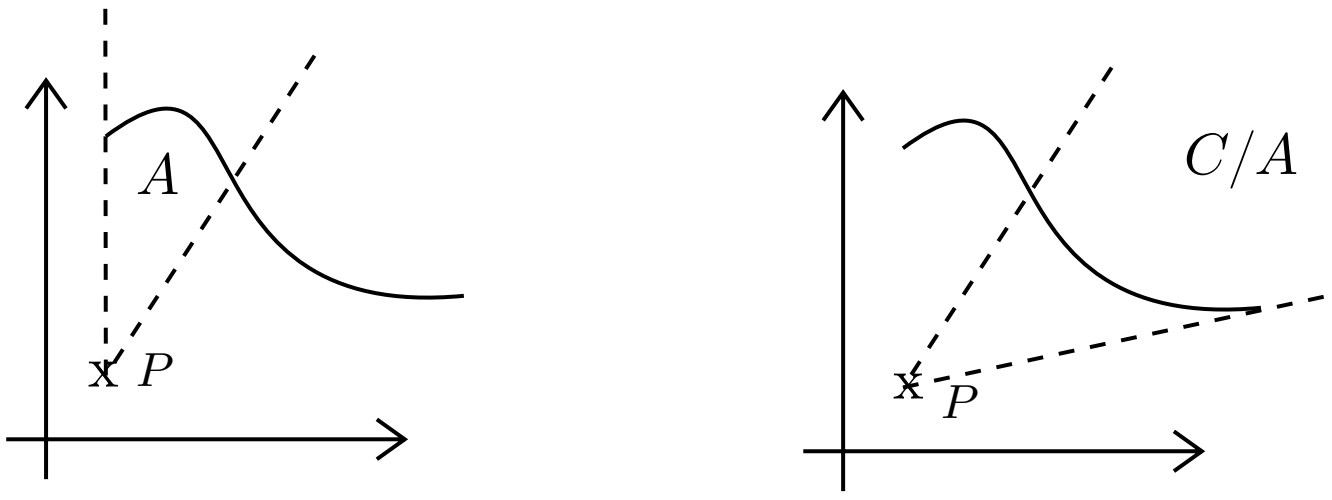
\begin{figure}[h]

\centering
\tikzset{every picture/.style={line width=0.75pt}} 

\tikzset{every picture/.style={line width=0.75pt}} 

\begin{tikzpicture}[x=0.75pt,y=0.75pt,yscale=-1,xscale=1]

\draw  (169,188) -- (269,188)(179,98) -- (179,198) (262,183) -- (269,188) -- (262,193) (174,105) -- (179,98) -- (184,105)  ;
\draw    (194,112) .. controls (234,82) and (209.83,159) .. (283.83,152) ;
\draw [dashed]   (194,172) -- (193.87,79) ;
\draw [dashed]   (246.37,91.75) -- (194,172) ;

\draw (188,167) node [anchor=north west][inner sep=0.75pt]   [align=left] {x};
\draw (200,115) node [anchor=north west][inner sep=0.75pt]   [align=left] {$A$};
\draw (200,165) node [anchor=north west][inner sep=0.75pt]  [font=\footnotesize] [align=left] {$P$};

\draw  (369,191) -- (469,191)(379,101) -- (379,201) (462,186) -- (469,191) -- (462,196) (374,108) -- (379,101) -- (384,108)  ;
\draw    (394,115) .. controls (434,85) and (409.83,162) .. (483.83,155) ;
\draw [dashed]   (394,175) -- (501.87,151.75) ;
\draw [dashed]   (446.37,94.75) -- (394,175) ;

\draw (390,170) node [anchor=north west][inner sep=0.75pt]   [align=left] {x};
\draw (463,109) node [anchor=north west][inner sep=0.75pt]   [align=left] {$C/A$};
\draw (402,173) node [anchor=north west][inner sep=0.75pt]  [font=\footnotesize] [align=left] {$P$};

\end{tikzpicture}

\caption{A star-shaped curve with one convex and one concave part.}
\end{figure}

We assume for simplicity that the curve $a$ has a finite number $\ncx(a)\in \N$ and $\ncv(a)\in \N$ of convex and concave parts, ordered by $s$. For example, the curve $\p_+E(a,b)$ associated with an ellipsoid is the only curve that is both convex and concave. When $a$ is smooth, the star-shapedness is equivalent to $$\forall s\,\in[0,1],\;\;\;\; a'(s)\times (a(s)-P)>0, $$
where $\times$ denotes the \textit{cross product} $(a,b)\times (c,d)=ad-bc$; and a part of the curve $a_{|[s_1,s_2]}$ is convex or concave if
\[\forall\, s\in[s_1,s_2], \;\;\;\;\; a''(s)\times a'(s) \geq 0 \;\;\;\;\;\;or \;\;\;\;\;\; a''(s)\times a'(s) \leq 0.\]
The convexity type is strict when the inequality is, and a point satisfying $a''(s)\times a'(s)= 0$ is an \textit{inflection point}. We consider the following hypothesis.
\begin{hypothesis}[Inflected hypothesis]
\label{inflected Hyp}
The tangent line to $a$ has irrational slope at every inflection point and at the endpoints $a(0)$ and $a(1)$.
\end{hypothesis}

\noindent When $a=\p_+\Omega$, we consider the two angles $\theta_1,\theta_2\in \R\cup \lbrace \pm \infty\rbrace$ defined by
 \[\theta_1=-\frac{a_2'(0)}{a_1'(0)} \,\,\,\,\,\,\,\,\,\,\,\,\,\,\,\,\,\,\,\,\,\,\,\,\,
\theta_2=-\frac{a_1'(1)}{a_2'(1)},\]
These angles are irrational when $\p_+\Omega$ satisfies the inflected Hypothesis~\ref{inflected Hyp}. For example, if $\p_+\Omega(s)=(s,f(s))$ with $f(s)=-\frac{b}{a}s+b$ and $s\in [0,a]$, then $a=\p_+ E(a,b)$ and $\theta_1=\frac{b}{a}$, $\theta_2=\frac{a}{b}$; it satisfies the inflected Hypothesis~\ref{inflected Hyp} when $\frac{a}{b}\notin \Q$, which correspondss to an \textit{irrational ellipsoid}.

\begin{definition}
\label{inflectednice smooth approximation}
A smooth curve $\tilde{a}$ is called a \textit{nice smooth approximation} of the curve $a$ if it star-shaped, $\varepsilon$-close for the $C^0$-topology (with $\varepsilon$ arbitrarily small), satisfies the inflected Hypothesis~\ref{inflected Hyp}, and each convex or concave part of $a$ is approximated by a strict convex or concave part of $\tilde{a}$, respectively.
\end{definition} 
\subsection{Decorated paths}
We define decorated paths and their ECH indices, which do not depend on the curve $a$.
\begin{definition}
\label{definition integral path}
An integral path $\Lambda$ is a polygonal path in the plane whose \textit{vertices} lie in $\Z^2$, running from $(0,y(\Lambda))$ to $(x(\Lambda),0)$. Each edge $\rho$ of $\Lambda$ has an associated \textit{direction} $(p,q)\in \Z^2$, we denote such an edge by $\rho_{p,q}$.
\end{definition}
An integral path is \textit{closed} if its endpoints coincide. Every edge $\rho_{p,q}$ has a \textit{multiplicity} $m_\rho$ defined by $m_\rho=\gcd(p,q)$. We write $\Lambda=\rho_1...\rho_n$ where the initial point of an edge coincides with the terminal point of the next one.
\begin{definition}
If $\Lambda$ is an integral path, define its \textit{homology class} by $$[\Lambda]=(x(\Lambda),y(\Lambda))\in  \Z^2.$$
\end{definition}
For example, $[\rho_{p,-q}]=(p,q)$ and $[\rho_{p,q}\rho_{-p,-q}]=(0,0)$. 
\begin{definition}
\label{definition decorated path}
A \textit{decorated path} is an integral path whose edges $\rho_{p,q}$ are decorated with:
\begin{itemize}
\item a \textit{label} `$e$' or `$h$', denoted by $e_{p,q}$ or $h_{p,q}$.

\item a \textit{convexity type} \textit{convex} or \textit{concave}, denoted by $\rhocx_{p,q}$ or $\rhocv_{p,q}$. 

\item an \textit{index} $i\in \N^* \cup \lbrace I,II\rbrace$, denoted by $\rho_{p,q}^{(i)}$.
\end{itemize}
\end{definition}
All the information regarding the edge of a decorated path is encoded in the notation $\overset{*}{\rho}_{p,q}^{(i)}$, where $\rho\in \lbrace e,h\rbrace$ and $*\in\lbrace \vee,\wedge \rbrace$. We sometimes suppress part of this notation to indicate that all corresponding possibilities are considered. For example, the notation $\ecx$ denotes any convex edge labelled `$e$', with arbitrary direction, slope and index; the notation $h_{p,q}$ denotes any edge with label `$h$' and slope $(p,q)$, with arbitrary convexity and index; the notation $\rhocx^{(i)}$ denotes any convex edge with index $i$, with arbitrary label and slope.

\begin{definition}
An integral or decorated path is \textit{convex} (resp. \textit{concave}) if all pairs of consecutive edges form an angle in $[0,\pi]$ (resp. $[\pi,2\pi]$). We denote by $\pathcx$ (resp. $\pathcv$) a convex (resp. concave) decorated path whose edges all have the convexity type convex (resp. concave) and label `$e$'. They can have an arbitrary number $m\in \N$ of edges. We denote by $Pt$ the point, which is the only path with no edge. 
\end{definition}
The point $Pt$ is an example of $\pathcx$ and $\pathcv$ with no edge. Some examples of decorated paths are presented on the right side of Figure~\ref{fig3 admissible paths}.
\begin{definition}
If $\Lambda$ is a decorated path, consider the quantities: 

\begin{itemize}
\item $\overset{*}{h}(\Lambda)= \#\lbrace\text{edges of $\Lambda$ with label `$h$' and convexity type $\ast$}\rbrace$.
\item $\overset{*}{\rho}(\Lambda)= \#\lbrace\text{edges of $\Lambda$ with convexity type $\ast$, counted with mutliplicity}\rbrace$.
\item $H(\Lambda)= \hcx(\Lambda)-\hcv(\Lambda)$.
\end{itemize}
\end{definition}
For example, $H(\Lambda)=0$ when $\Lambda=\pathcx$ and $\Lambda=\pathcv$. If $\Lambda_1=\rho_1,...,\rho_n$ and $\Lambda=\rho_1'...\rho_n'$ are two decorated paths, we consider their usual \textit{concatenation}, denoted by the formal product $\Lambda_1\Lambda_2=\rho_1,...,\rho_n\rho_1'...\rho_n'$,  with $\Lambda\, Pt=Pt\, \Lambda=\Lambda$. The quantities $H$, $\rhocx$, $\rhocv$ and the homology class are additive under concatenations.\\

A path $\Lambda$ and the axes always bound a region of the plane (with possibly disconnected interior). Denote by $Area(\Lambda) \in \R$ the signed area of this region, see \ref{definition area region} for the precise definition where we have $Area(\Lambda)=Area\big(\Rr(\Lambda,\rho_{0,-y(\Lambda)}\rho_{x(\Lambda),0})\big)$.
 
\begin{definition}
If $\Lambda$ is a decorated path, define its \textit{ECH index} by \[I(\Lambda)=x(\Lambda)+y(\Lambda)+2Area(\Lambda)+\rhocx(\Lambda)-\rhocv(\Lambda)-H(\Lambda).\]
\end{definition}
It is always an integer because $2Area(\Lambda)\in \Z$ by Pick's formula. When $\Lambda=\rho_{p,q}^{(i)}$, its ECH index should not be confused with its index $(i)$.
\begin{example}
We give examples of decorated paths with their index, fix $k\in \N$.
\begin{itemize}
\item $I=-2$: $\ecx_{1,2}$ ; $\ecx_{1,2}\ecx_{-2,-1}$ ; $\ecv_{1,1}$. 

\item $I=-1$: $\hcx_{1,1}$ ; $\hcv_{1,1}$.

\item $I=0$: $Pt$ ; $\ecx_{k,1}$ ; $\ecx_{-1,-k}$ ; $\hcx_{1,1}\hcx_{-1,-1}$.

\item $I=1$: $\hcx_{1,0}$ ; $\hcv_{1,0}$.

\item $I=2$: $\ecx_{1,0}$ ; $\ecx_{0,-1}$ ; $\ecx_{1,1}\ecx_{-1,-1}$ ; $\ecv_{1,-1}$; $\ecx_{k,1}\ecx_{1,0}$.

\item $I=3$: $\hcx_{1,-1}$ ; $\hcx_{1,0}\ecx_{-1,-1}$. 

\item $I=2k$: $\ecx_{k,0}$ ; $\ecx_{0,-k}$ ; $\ecv_{1,-k}$ ; $\ecv_{k,-1}$.
\end{itemize}
\end{example}

\subsection{Admissibility condition and generators}

\label{section admissibility}
We make decorated paths compatible (or not) with the star-shaped piecewise smooth curve $a$. Let first define two specific paths associated with the boundary curve $a=\p_+\Omega$ of a domain.
\begin{definition}
\label{definition highest convex path}
Let $m_1,m_2\in \N$ and $\theta_1,\theta_2$ be the two angles associated with a domain $\Omega$, we define two decorated paths $\Lambda_{\theta_1}^{m_1}$ and $\Lambda_{\theta_2}^{m_2}$ as follows.
\begin{itemize}
\item If $\theta_1\geq 0$ (resp. $\theta_1\leq 0$), consider the highest convex integral path in the quadrant $\R_{\geq0}^2$ (resp. $\R_{\geq 0}\times \R_{\leq 0}$) with vertices below the line through $(m_1,0)$ and with slope $-\theta_1$, where the path runs from the $x$-axis to the $y$-axis. The decorated path $\Lambda_{\theta_1}^{m_1}$ corresponds to this integral path whose edges are decorated with `$\ecx^{(I)}$'.  
\item If $\theta_2\geq 0$ (resp. $\theta_2\leq 0$), consider the highest (resp. lowest) convex integral path in the quadrant $\R_{\geq0}^2$ (resp. $\R_{\leq 0}\times \R_{\geq 0}$) with vertices below (resp. above) the line through $(0,m_2)$ and with slope $-\theta_2$, where the path runs from the $y$-axis to the $x$-axis. The decorated path $\Lambda_{\theta_2}^{m_2}$ corresponds to this integral path whose edges are decorated with `$\ecx^{(II)}$'. 
\end{itemize}
\end{definition}
The paths $\Lambda_{\theta_1}^{m_1}$ and $\Lambda_{\theta_1}^{m_2}$ are examples of $\pathcx$, of homology classes
\begin{align*}
&[\Lambda_{\theta_1}^{m_1}]=(m_1,\lfloor m_1\theta_1\rfloor) &[\Lambda_{\theta_2}^{m_2}]=(\lfloor m_2\theta_2\rfloor,m_2).
\end{align*} For example, when $0<\theta_1,\theta_2<1/N$ and $m_1,m_2\in [1,N]$, we obtain the paths $\Lambda_{\theta_1}^{m_1}=\ecx_{m_1,0}^I$ and $\displaystyle{\Lambda_{\theta_2}^{m_2}=\ecx_{0,-m_2}^{II}}$. When $-1/N<\theta_1,\theta_2<0$, we obtain $\Lambda_{\theta_1}^{m_1}=\ecx_{m_1,1}^I$ and $\displaystyle{\Lambda_{\theta_2}^{m_2}=\ecx_{-1,-m_2}^{II}}$.

\begin{definition}
\label{definition position edge}
If $\rho$ is an edge, we call $s(\rho)\in [0,1]$ a \textit{position} of $\rho$ if it satisfies:: \\

$(i)$ A convex edge $\rho=\rhocx_{p,q}^{\,(i)}$ of index $i\in[1,\ncx(a)]$ is tangent to the $i$-th convex part of the curve. More precisely, the point $a\big(s(\rho)\big)$ lies on the $i$-th convex part, and considering the two half-planes bounded by the line through $a\big(s(\rho)\big)$ with direction $(p,q)$, this convex part lies entirely in the half-plane containing the star-shapedness center of the curve.\\

$(ii)$ A concave edge $\rho=\rhocv_{p,q}^{\,(i)}$ of index $i\in[1,\ncv(a)]$ is tangent to the $i$-th concave part of the curve. More precisely, the point $a\big(s(\rho)\big)$ lies on the $i$-th concave part, and considering the two half-planes bounded by the line through $a\big(s(\rho)\big)$ with direction $(p,q)$, this convex part lies entirely in the half-plane that does not countain the star-shapedness center of the curve.\\

$(iii)$ An edge of index $I$ or $II$ has a position $s(\rho)=0$ or $s(\rho)=1$, respectively.
\end{definition}
\begin{remark}
\label{remark a''xa'neq 0 hypothesis}
\leavevmode
\begin{itemize}[label=$\cdot$]
\item When the curve is smooth and satisfies the inflected Hypothesis~\ref{inflected Hyp}, an admissible edge has a unique position $s$, and it satisfies $a''(s)\times a'(s) \neq 0$.
\item When the curve is not smooth, different edges can have the same position, as in the following figure.
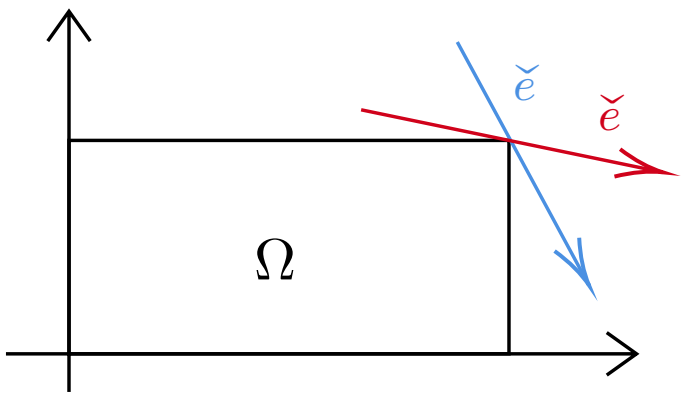
\begin{figure}[H]

\centering
\tikzset{every picture/.style={line width=0.65pt}} 

\begin{tikzpicture}[x=0.8pt,y=0.8pt,yscale=-1,xscale=1]

\draw  (50,151.2) -- (198.33,151.2)(64.83,70.64) -- (64.83,160.16) (191.33,146.2) -- (198.33,151.2) -- (191.33,156.2) (59.83,77.64) -- (64.83,70.64) -- (69.83,77.64)  ;
\draw   (64.83,101) -- (168.33,101) -- (168.33,151.2) -- (64.83,151.2) -- cycle ;
\draw [color={rgb, 255:red, 74; green, 144; blue, 226 }  ,draw opacity=1 ]   (156.17,77.86) -- (168.33,100.28) -- (186.48,133.84) ;
\draw [shift={(187.15,135.07)}, rotate = 241.6] [color={rgb, 255:red, 74; green, 144; blue, 226 }  ,draw opacity=1 ][line width=0.75]    (10.93,-3.29) .. controls (6.95,-1.4) and (3.31,-0.3) .. (0,0) .. controls (3.31,0.3) and (6.95,1.4) .. (10.93,3.29)   ;
\draw [color={rgb, 255:red, 208; green, 2; blue, 27 }  ,draw opacity=1 ]   (133.55,93.8) -- (203.11,108.21) ;
\draw [shift={(204.51,108.5)}, rotate = 191.71] [color={rgb, 255:red, 208; green, 2; blue, 27 }  ,draw opacity=1 ][line width=0.75]    (10.93,-3.29) .. controls (6.95,-1.4) and (3.31,-0.3) .. (0,0) .. controls (3.31,0.3) and (6.95,1.4) .. (10.93,3.29)   ;

\draw (188,89) node [anchor=north west][inner sep=0.75pt]  [font=\footnotesize,color={rgb, 255:red, 208; green, 2; blue, 27 }  ,opacity=1 ] [align=left] {$\ecx$};
\draw (168,82) node [anchor=north west][inner sep=0.75pt]  [font=\footnotesize,color={rgb, 255:red, 74; green, 144; blue, 226 }  ,opacity=1 ] [align=left] {$\ecx$};
\draw (107,123) node [anchor=north west][inner sep=0.75pt]   [align=left] {$\Omega$};

\end{tikzpicture}
\end{figure}
\item When $a''(s)=0$ for $s\in[s_1,s_2]$ and the corresponding segment has rational slope $(p,q)$, the edge $\rho_{p,q}$ has position at every $s\in[s_1,s_2]$.  
\item When $\ncx(a)\leq 1$, $\ncv(a)\leq 1$, and $\rho^{(i)}$ has index $i\in \N^*$, the data of its direction and convexity type is enough to associate with it a position, the index is implicit and we can omit it.
\end{itemize}  
\end{remark}

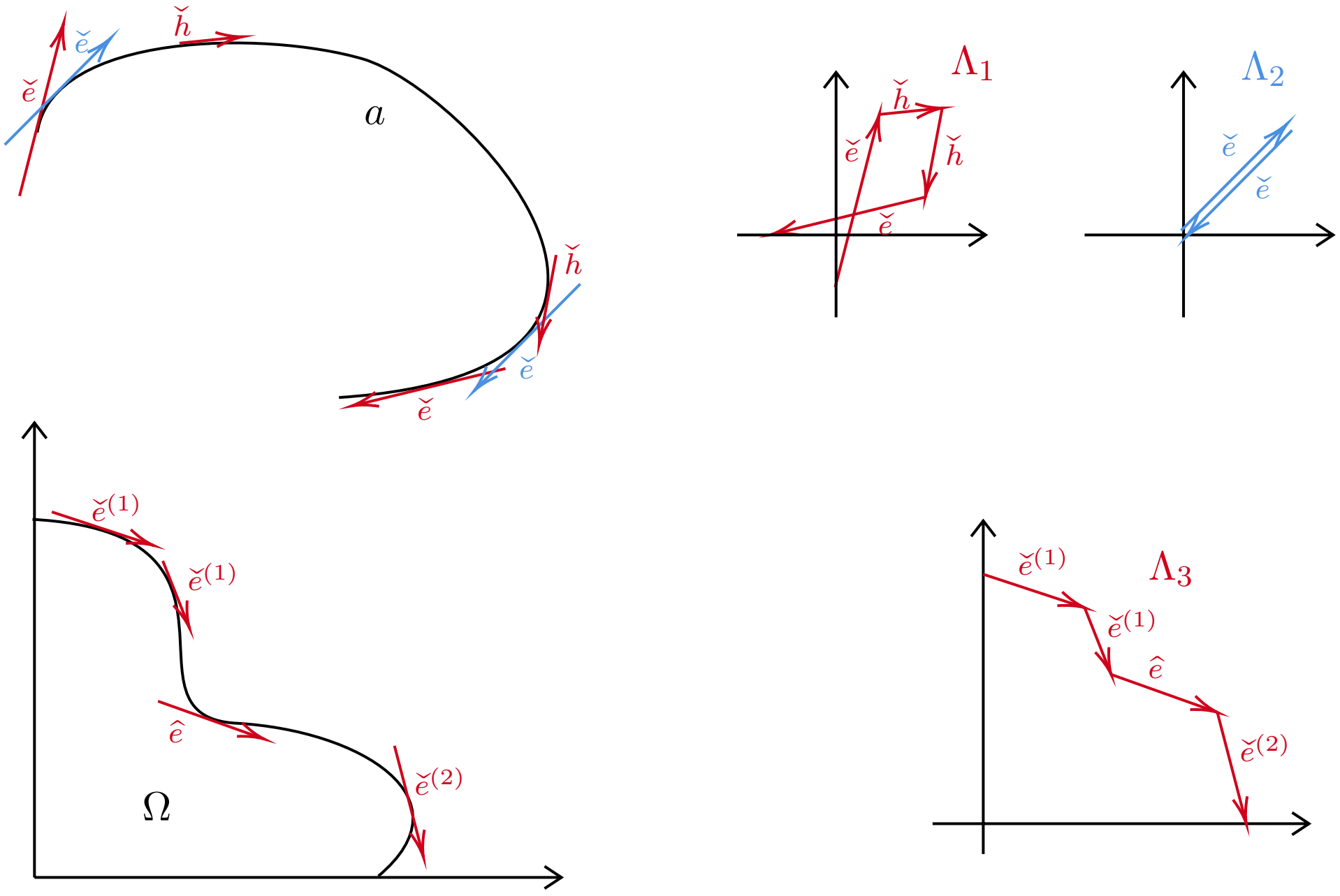
\begin{figure}[h]
\centering
\label{fig3 admissible paths}

\tikzset{every picture/.style={line width=0.75pt}} 

\begin{tikzpicture}[x=0.65pt,y=0.60pt,yscale=-1,xscale=1]

\draw  (42.14,423) -- (260.52,423)(42.14,218.87) -- (42.14,423) -- cycle (253.52,418) -- (260.52,423) -- (253.52,428) (37.14,225.87) -- (42.14,218.87) -- (47.14,225.87)  ;
\draw    (43.33,88.5) .. controls (49.33,43.5) and (137.33,42.5) .. (178.33,55.5) .. controls (219.33,68.5) and (333.33,195.5) .. (168.33,207.5) ;
\draw [color={rgb, 255:red, 208; green, 2; blue, 27 }  ,draw opacity=1 ]   (373.96,158.03) -- (391.76,82.34) ;
\draw [shift={(392.22,80.39)}, rotate = 103.24] [color={rgb, 255:red, 208; green, 2; blue, 27 }  ,draw opacity=1 ][line width=0.75]    (10.93,-3.29) .. controls (6.95,-1.4) and (3.31,-0.3) .. (0,0) .. controls (3.31,0.3) and (6.95,1.4) .. (10.93,3.29)   ;
\draw [color={rgb, 255:red, 208; green, 2; blue, 27 }  ,draw opacity=1 ]   (392.22,80.39) -- (416.35,77.72) ;
\draw [shift={(418.33,77.5)}, rotate = 173.68] [color={rgb, 255:red, 208; green, 2; blue, 27 }  ,draw opacity=1 ][line width=0.75]    (10.93,-3.29) .. controls (6.95,-1.4) and (3.31,-0.3) .. (0,0) .. controls (3.31,0.3) and (6.95,1.4) .. (10.93,3.29)   ;
\draw [color={rgb, 255:red, 208; green, 2; blue, 27 }  ,draw opacity=1 ]   (411.33,117.5) -- (349.56,133.78) ;
\draw [shift={(347.62,134.29)}, rotate = 345.24] [color={rgb, 255:red, 208; green, 2; blue, 27 }  ,draw opacity=1 ][line width=0.75]    (10.93,-3.29) .. controls (6.95,-1.4) and (3.31,-0.3) .. (0,0) .. controls (3.31,0.3) and (6.95,1.4) .. (10.93,3.29)   ;
\draw  (333.33,134.5) -- (436.33,134.5)(374.33,61.5) -- (374.33,171.5) (429.33,129.5) -- (436.33,134.5) -- (429.33,139.5) (369.33,68.5) -- (374.33,61.5) -- (379.33,68.5)  ;
\draw [color={rgb, 255:red, 208; green, 2; blue, 27 }  ,draw opacity=1 ]   (35.96,117.03) -- (53.76,41.34) ;
\draw [shift={(54.22,39.39)}, rotate = 103.24] [color={rgb, 255:red, 208; green, 2; blue, 27 }  ,draw opacity=1 ][line width=0.75]    (10.93,-3.29) .. controls (6.95,-1.4) and (3.31,-0.3) .. (0,0) .. controls (3.31,0.3) and (6.95,1.4) .. (10.93,3.29)   ;
\draw [color={rgb, 255:red, 208; green, 2; blue, 27 }  ,draw opacity=1 ]   (237.33,194.5) -- (175.56,210.78) ;
\draw [shift={(173.62,211.29)}, rotate = 345.24] [color={rgb, 255:red, 208; green, 2; blue, 27 }  ,draw opacity=1 ][line width=0.75]    (10.93,-3.29) .. controls (6.95,-1.4) and (3.31,-0.3) .. (0,0) .. controls (3.31,0.3) and (6.95,1.4) .. (10.93,3.29)   ;
\draw    (41.33,262.22) .. controls (142.5,268.24) and (73.94,350.64) .. (125.64,353.75) .. controls (177.33,356.87) and (223.19,387.47) .. (184.65,422.4) ;
\draw  (477.33,134.5) -- (580.33,134.5)(518.33,61.5) -- (518.33,171.5) (573.33,129.5) -- (580.33,134.5) -- (573.33,139.5) (513.33,68.5) -- (518.33,61.5) -- (523.33,68.5)  ;
\draw [color={rgb, 255:red, 74; green, 144; blue, 226 }  ,draw opacity=1 ]   (517.33,132.5) -- (559.98,85.97) ;
\draw [shift={(561.33,84.5)}, rotate = 132.51] [color={rgb, 255:red, 74; green, 144; blue, 226 }  ,draw opacity=1 ][line width=0.75]    (10.93,-3.29) .. controls (6.95,-1.4) and (3.31,-0.3) .. (0,0) .. controls (3.31,0.3) and (6.95,1.4) .. (10.93,3.29)   ;
\draw [color={rgb, 255:red, 74; green, 144; blue, 226 }  ,draw opacity=1 ]   (563.33,87.5) -- (520.68,134.03) ;
\draw [shift={(519.33,135.5)}, rotate = 312.51] [color={rgb, 255:red, 74; green, 144; blue, 226 }  ,draw opacity=1 ][line width=0.75]    (10.93,-3.29) .. controls (6.95,-1.4) and (3.31,-0.3) .. (0,0) .. controls (3.31,0.3) and (6.95,1.4) .. (10.93,3.29)   ;
\draw [color={rgb, 255:red, 74; green, 144; blue, 226 }  ,draw opacity=1 ]   (268.33,156.5) -- (225.68,203.03) ;
\draw [shift={(224.33,204.5)}, rotate = 312.51] [color={rgb, 255:red, 74; green, 144; blue, 226 }  ,draw opacity=1 ][line width=0.75]    (10.93,-3.29) .. controls (6.95,-1.4) and (3.31,-0.3) .. (0,0) .. controls (3.31,0.3) and (6.95,1.4) .. (10.93,3.29)   ;
\draw [color={rgb, 255:red, 74; green, 144; blue, 226 }  ,draw opacity=1 ]   (29.83,94) -- (72.48,47.47) ;
\draw [shift={(73.83,46)}, rotate = 132.51] [color={rgb, 255:red, 74; green, 144; blue, 226 }  ,draw opacity=1 ][line width=0.75]    (10.93,-3.29) .. controls (6.95,-1.4) and (3.31,-0.3) .. (0,0) .. controls (3.31,0.3) and (6.95,1.4) .. (10.93,3.29)   ;
\draw [color={rgb, 255:red, 208; green, 2; blue, 27 }  ,draw opacity=1 ]   (258.33,143.5) -- (251.68,181.53) ;
\draw [shift={(251.33,183.5)}, rotate = 279.93] [color={rgb, 255:red, 208; green, 2; blue, 27 }  ,draw opacity=1 ][line width=0.75]    (10.93,-3.29) .. controls (6.95,-1.4) and (3.31,-0.3) .. (0,0) .. controls (3.31,0.3) and (6.95,1.4) .. (10.93,3.29)   ;
\draw [color={rgb, 255:red, 208; green, 2; blue, 27 }  ,draw opacity=1 ]   (418.33,77.5) -- (411.68,115.53) ;
\draw [shift={(411.33,117.5)}, rotate = 279.93] [color={rgb, 255:red, 208; green, 2; blue, 27 }  ,draw opacity=1 ][line width=0.75]    (10.93,-3.29) .. controls (6.95,-1.4) and (3.31,-0.3) .. (0,0) .. controls (3.31,0.3) and (6.95,1.4) .. (10.93,3.29)   ;
\draw [color={rgb, 255:red, 208; green, 2; blue, 27 }  ,draw opacity=1 ]   (102.22,48.39) -- (126.35,45.72) ;
\draw [shift={(128.33,45.5)}, rotate = 173.68] [color={rgb, 255:red, 208; green, 2; blue, 27 }  ,draw opacity=1 ][line width=0.75]    (10.93,-3.29) .. controls (6.95,-1.4) and (3.31,-0.3) .. (0,0) .. controls (3.31,0.3) and (6.95,1.4) .. (10.93,3.29)   ;
\draw [color={rgb, 255:red, 208; green, 2; blue, 27 }  ,draw opacity=1 ]   (488.33,331.87) -- (530.47,348.15) ;
\draw [shift={(532.33,348.87)}, rotate = 201.12] [color={rgb, 255:red, 208; green, 2; blue, 27 }  ,draw opacity=1 ][line width=0.75]    (10.93,-3.29) .. controls (6.95,-1.4) and (3.31,-0.3) .. (0,0) .. controls (3.31,0.3) and (6.95,1.4) .. (10.93,3.29)   ;
\draw  (414.33,398.87) -- (570.33,398.87)(435.33,262.87) -- (435.33,412.5) (563.33,393.87) -- (570.33,398.87) -- (563.33,403.87) (430.33,269.87) -- (435.33,262.87) -- (440.33,269.87)  ;
\draw [color={rgb, 255:red, 208; green, 2; blue, 27 }  ,draw opacity=1 ]   (532.33,348.87) -- (543.87,396.92) ;
\draw [shift={(544.33,398.87)}, rotate = 256.5] [color={rgb, 255:red, 208; green, 2; blue, 27 }  ,draw opacity=1 ][line width=0.75]    (10.93,-3.29) .. controls (6.95,-1.4) and (3.31,-0.3) .. (0,0) .. controls (3.31,0.3) and (6.95,1.4) .. (10.93,3.29)   ;
\draw [color={rgb, 255:red, 208; green, 2; blue, 27 }  ,draw opacity=1 ]   (435.33,286.87) -- (475.45,301.19) ;
\draw [shift={(477.33,301.87)}, rotate = 199.65] [color={rgb, 255:red, 208; green, 2; blue, 27 }  ,draw opacity=1 ][line width=0.75]    (10.93,-3.29) .. controls (6.95,-1.4) and (3.31,-0.3) .. (0,0) .. controls (3.31,0.3) and (6.95,1.4) .. (10.93,3.29)   ;
\draw [color={rgb, 255:red, 208; green, 2; blue, 27 }  ,draw opacity=1 ]   (477.33,301.87) -- (487.64,329.99) ;
\draw [shift={(488.33,331.87)}, rotate = 249.86] [color={rgb, 255:red, 208; green, 2; blue, 27 }  ,draw opacity=1 ][line width=0.75]    (10.93,-3.29) .. controls (6.95,-1.4) and (3.31,-0.3) .. (0,0) .. controls (3.31,0.3) and (6.95,1.4) .. (10.93,3.29)   ;
\draw [color={rgb, 255:red, 208; green, 2; blue, 27 }  ,draw opacity=1 ]   (93.33,343.87) -- (135.47,360.15) ;
\draw [shift={(137.33,360.87)}, rotate = 201.12] [color={rgb, 255:red, 208; green, 2; blue, 27 }  ,draw opacity=1 ][line width=0.75]    (10.93,-3.29) .. controls (6.95,-1.4) and (3.31,-0.3) .. (0,0) .. controls (3.31,0.3) and (6.95,1.4) .. (10.93,3.29)   ;
\draw [color={rgb, 255:red, 208; green, 2; blue, 27 }  ,draw opacity=1 ]   (191.33,363.87) -- (202.87,411.92) ;
\draw [shift={(203.33,413.87)}, rotate = 256.5] [color={rgb, 255:red, 208; green, 2; blue, 27 }  ,draw opacity=1 ][line width=0.75]    (10.93,-3.29) .. controls (6.95,-1.4) and (3.31,-0.3) .. (0,0) .. controls (3.31,0.3) and (6.95,1.4) .. (10.93,3.29)   ;
\draw [color={rgb, 255:red, 208; green, 2; blue, 27 }  ,draw opacity=1 ]   (49.33,258.87) -- (89.45,273.19) ;
\draw [shift={(91.33,273.87)}, rotate = 199.65] [color={rgb, 255:red, 208; green, 2; blue, 27 }  ,draw opacity=1 ][line width=0.75]    (10.93,-3.29) .. controls (6.95,-1.4) and (3.31,-0.3) .. (0,0) .. controls (3.31,0.3) and (6.95,1.4) .. (10.93,3.29)   ;
\draw [color={rgb, 255:red, 208; green, 2; blue, 27 }  ,draw opacity=1 ]   (95.33,280.87) -- (105.64,308.99) ;
\draw [shift={(106.33,310.87)}, rotate = 249.86] [color={rgb, 255:red, 208; green, 2; blue, 27 }  ,draw opacity=1 ][line width=0.75]    (10.93,-3.29) .. controls (6.95,-1.4) and (3.31,-0.3) .. (0,0) .. controls (3.31,0.3) and (6.95,1.4) .. (10.93,3.29)   ;

\draw (177,75) node [anchor=north west][inner sep=0.75pt]   [align=left] {$a$};
\draw (35,63) node [anchor=north west][inner sep=0.75pt]  [font=\scriptsize,color={rgb, 255:red, 208; green, 2; blue, 27 }  ,opacity=1 ] [align=left] {$\ecx$};
\draw (98,30) node [anchor=north west][inner sep=0.75pt]  [font=\scriptsize,color={rgb, 255:red, 208; green, 2; blue, 27 }  ,opacity=1 ] [align=left] {$\hcx$};
\draw (260,137) node [anchor=north west][inner sep=0.75pt]  [font=\scriptsize,color={rgb, 255:red, 208; green, 2; blue, 27 }  ,opacity=1 ] [align=left] {$\hcx$};
\draw (199,206) node [anchor=north west][inner sep=0.75pt]  [font=\scriptsize,color={rgb, 255:red, 208; green, 2; blue, 27 }  ,opacity=1 ] [align=left] {$\ecx$};
\draw (390,123) node [anchor=north west][inner sep=0.75pt]  [font=\scriptsize,color={rgb, 255:red, 208; green, 2; blue, 27 }  ,opacity=1 ] [align=left] {$\ecx$};
\draw (420,48) node [anchor=north west][inner sep=0.75pt]  [font=\normalsize,color={rgb, 255:red, 208; green, 2; blue, 27 }  ,opacity=1 ] [align=left] {$\Lambda_1$};
\draw (418,88) node [anchor=north west][inner sep=0.75pt]  [font=\scriptsize,color={rgb, 255:red, 208; green, 2; blue, 27 }  ,opacity=1 ] [align=left] {$\hcx$};
\draw (396,63) node [anchor=north west][inner sep=0.75pt]  [font=\scriptsize,color={rgb, 255:red, 208; green, 2; blue, 27 }  ,opacity=1 ] [align=left] {$\hcx$};
\draw (376,90) node [anchor=north west][inner sep=0.75pt]  [font=\scriptsize,color={rgb, 255:red, 208; green, 2; blue, 27 }  ,opacity=1 ] [align=left] {$\ecx$};
\draw (64,249) node [anchor=north west][inner sep=0.75pt]  [font=\scriptsize,color={rgb, 255:red, 208; green, 2; blue, 27 }  ,opacity=1 ] [align=left] {$\ecx^{(1)}$};
\draw (104,280) node [anchor=north west][inner sep=0.75pt]  [font=\scriptsize,color={rgb, 255:red, 208; green, 2; blue, 27 }  ,opacity=1 ] [align=left] {$\ecx^{(1)}$};
\draw (96,351) node [anchor=north west][inner sep=0.75pt]  [font=\scriptsize,color={rgb, 255:red, 208; green, 2; blue, 27 }  ,opacity=1 ] [align=left] {$\ecv$};
\draw (198,372) node [anchor=north west][inner sep=0.75pt]  [font=\scriptsize,color={rgb, 255:red, 208; green, 2; blue, 27 }  ,opacity=1 ] [align=left] {$\ecx^{(2)}$};
\draw (540,357) node [anchor=north west][inner sep=0.75pt]  [font=\scriptsize,color={rgb, 255:red, 208; green, 2; blue, 27 }  ,opacity=1 ] [align=left] {$\ecx^{(2)}$};
\draw (502,275) node [anchor=north west][inner sep=0.75pt]  [font=\normalsize,color={rgb, 255:red, 208; green, 2; blue, 27 }  ,opacity=1 ] [align=left] {$\Lambda_3$};
\draw (502,322) node [anchor=north west][inner sep=0.75pt]  [font=\scriptsize,color={rgb, 255:red, 208; green, 2; blue, 27 }  ,opacity=1 ] [align=left] {$\ecv$};
\draw (485,301) node [anchor=north west][inner sep=0.75pt]  [font=\scriptsize,color={rgb, 255:red, 208; green, 2; blue, 27 }  ,opacity=1 ] [align=left] {$\ecx^{(1)}$};
\draw (448,273) node [anchor=north west][inner sep=0.75pt]  [font=\scriptsize,color={rgb, 255:red, 208; green, 2; blue, 27 }  ,opacity=1 ] [align=left] {$\ecx^{(1)}$};
\draw (57,41) node [anchor=north west][inner sep=0.75pt]  [font=\scriptsize,color={rgb, 255:red, 74; green, 144; blue, 226 }  ,opacity=1 ] [align=left] {$\ecx$};
\draw (241.33,187.5) node [anchor=north west][inner sep=0.75pt]  [font=\scriptsize,color={rgb, 255:red, 74; green, 144; blue, 226 }  ,opacity=1 ] [align=left] {$\ecx$};
\draw (540.33,50.5) node [anchor=north west][inner sep=0.75pt]  [font=\normalsize,color={rgb, 255:red, 74; green, 144; blue, 226 }  ,opacity=1 ] [align=left] {$\Lambda_2$};
\draw (532.33,87.5) node [anchor=north west][inner sep=0.75pt]  [font=\scriptsize,color={rgb, 255:red, 74; green, 144; blue, 226 }  ,opacity=1 ] [align=left] {$\ecx$};
\draw (546.33,106.5) node [anchor=north west][inner sep=0.75pt]  [font=\scriptsize,color={rgb, 255:red, 74; green, 144; blue, 226 }  ,opacity=1 ] [align=left] {$\ecx$};
\draw (85,383) node [anchor=north west][inner sep=0.75pt]   [align=left] {$\Omega$};

\end{tikzpicture}
\caption{Examples of admissible decorated paths. The path $\Lambda_1$ is convex and $x(\Lambda_1),y(\Lambda_1)<0$. The path $\Lambda_2$ is closed. The path $\Lambda_3$ satisfies $x(\Lambda_3),y(\Lambda_3) > 0$. The paths $\Lambda_1$ and $\Lambda_2$ are admissible for a convex curve, the indices are implicitely $1$. The domain $\Omega$ has two convex parts and one concave part, we must specify the indices of the convex edges of $\Lambda_3$.}
\label{fig3 admissible paths}
\end{figure}
\newpage
\begin{definition}
\label{definition polygonal path admissible}
A decorated path $\Lambda$ is \textit{admissible} for the curve $a$ if it satisfies:
\begin{itemize}
\item If $\Lambda=\rho$ is an edge, it has a position $s(\rho)\in[0,1]$ on the curve. Moreover, if $\rho=h_{p,q}$, writing $(p,q)=m(p',q')$ with $m=\gcd(p,q)$, then $h_{p,q}=e_{(m-1)p',(m-1)q'}h_{p',q'}$, and these three edges have the same position.
\item If $\Lambda=\rho_1...\rho_n$, each edge $\rho_i$ is admissible and $s(\rho_1) \leq ... \leq s(\rho_n)$.
\item When $a$ avoids the axes, all the edges of $\Lambda$ have positions in $(0,1)$.
\item When $a=\p_+ \Omega$, we can write $\Lambda=\Lambda^I\Lambda_0\Lambda^{II}$ where $\Lambda_0$ consists of edges at positions in $(0,1)$, $\Lambda^I$ those at position $0$, and $\Lambda^{II}$ of those at positions $1$, so that $\Lambda^I=\Lambda_{\theta_1}^{m_1}$ and $\Lambda^{II}=\Lambda_{\theta_2}^{m_2}$ as in Definition~\ref{definition highest convex path} with $m_1=x(\Lambda^I)$ and $m_2=y(\Lambda^{II})$.
\end{itemize}
\end{definition}
\begin{remark}
\label{remark admissible position 0 et 1}
By the definition of $\Lambda_{\theta_1}^{m_1}$ and $\Lambda_{\theta_2}^{m_2}$, an edge $\rho=\ecx_{p,q}$ with index $I$ or $II$ is admissible if and only if $\lfloor \theta_1\rfloor \leq \frac{q}{p} \leq \theta_1$ or $ \lfloor \theta_2\rfloor \leq \frac{p}{q} \leq \theta_2$, respectively.
\end{remark}

From now on, we consider concatenations of admissible paths that remain admissible, we say that the paths are \textit{composable}. For instance, $\Lambda_1=\rho_{1,1},...,\rho_{1,n_1}$ and $\Lambda_2=\rho_{2,1},...,\rho_{2,n_2}$ are composable if $s(\rho_{1,n_1})\leq s(\rho_{2,1})$. Two edges $\rho_1$ and $\rho_2$ with the same positions are composable when they do not both have label `$h$'; in this case, the label of their concatenation is `$e$' if  $\rho_1$ and $\rho_2$ both have labels `$e$', and is `$h$' if one edge has label `$e$' and the other has label `$h$'.
\begin{definition}
If $\Lambda=\rho_1,...,\rho_n$ is a decorated path admissible for the curve $a$, define its \textit{action} by \[\A_a(\Lambda)=\sum_{i=1}^n v_i \times (a_i-P) \]
where $v_i$ is the direction of $\rho_i$, $a_i=a(s(\rho_i))$ is the point where $\rho_i$ is tangent, and $P$ is the star-shapedness center. When $Y_a=\p X_\Omega$, we write $\A_\Omega(\Lambda):=\A_{\p_+ \Omega}(\Lambda)$.
\end{definition}
\noindent The action is always nonnegative by star-shapedness assumption. For example, $\A_\Omega(\Lambda_{\theta_1}^{m_1})=m_1$ and $\A_\Omega(\Lambda_{\theta_2}^{m_2})=m_2$.
\begin{proposition}
\label{proposition continuity action}
If $\tilde{a}_n$ is a sequence of nice smooth approximations converging to $a$, as Definition~\ref{inflectednice smooth approximation}, then every path $\Lambda$ admissible for $a$ is also admissible for all the curves $\tilde{a}_n$, and $\A_{\tilde{a}_n}(\Lambda)\underset{n\rightarrow +\infty}{\rightarrow}\A_a(\Lambda)$.
\end{proposition}
\begin{proof}
If an edge has a position on the curve $a$, it also has a position on all the curves $\tilde{a}_n$ since a part of $a$ is approximated by a part of $\tilde{a}_n$ with the same convexity type. The limit is obtained by continuity of $:s\rightarrow a(s)$. 
\end{proof}
We now define the generators of the combinatorial ECH.
\begin{definition}
\label{definition ECC(a) ECC(omega)}
\leavevmode
\begin{itemize}
 \item When $a$ avoid the axes and $\Gamma\in\Z^2$, the complex  $ECC(a,\Gamma)$ is the $\Z_2$-module generated by the decorated paths $\Lambda$ admissible for the curve $a$ and of homology $[\Lambda]=\Gamma$. If $L>0$, denote by $ECC^L(a,\Gamma)$ the filtered complex generated by the decorated paths $\Lambda\in ECC(a,\Gamma)$ of action $A_a(\Lambda)<L$.
\item When $a=\p_+ \Omega$, the complex $ECC(\Omega)$ is the $\Z_2$-module generated by the decorated paths admissible for $\p_+ \Omega$ and of arbitrary homology. If $L>0$, denote by $ECC^L(\Omega)$ the filtered complex generated by the decorated paths $\Lambda\in ECC(\Omega)$ of action $A_\Omega(\Lambda)<L$.
\end{itemize} 
\end{definition}
We observe that $$ECC(\Omega)=\underset{\Gamma\in \Z^2}{\bigoplus}ECC(\p_+\Omega,\Gamma).$$
The ECH index induces a \textit{$\Z$-grading} on $ECC(a,\Gamma)$ and $ECC(\Omega)$, which is an absolute grading for $ECC(\Omega)$ and $ECC(a,0)$. 
\subsection*{Decorated regions}
Fix two decorated paths $\Lambda^+,\Lambda^-$ such that $[\Lambda^+]=[\Lambda^-]$, they have the same endpoints.
\begin{definition}
\label{definiton polygonal region}
Define the \textit{decorated region} $\Rr(\Lambda^+,\Lambda^-)$ to be the finite region bounded by the two paths. The region is \textit{trivial} when $\Lambda^+=\Lambda^-$.
\end{definition}
\begin{itemize}
\item A region $\Rr(\rho,\rho')$, where $\rho$ and $\rho'$ have the same direction, is called a \textit{bigon}, denoted by $\B(\rho,\rho')$. The bigon is \textit{local} if $\rho$ and $\rho'$ have the same position.

\item A region $\Rr(\rho_{p,q}\rho'_{-p,-q},Pt)$ or $\Rr(Pt,\rho_{p,q}\rho'_{-p,-q})$ is called a \textit{round trip}.

\item A region $\Rr(\Lambda^+,\Lambda^-)$ is \textit{convex} or \textit{concave} if the paths $\Lambda^+$ and $\Lambda^-$ both have only convex or concave edges, respectively.
\end{itemize} 
\begin{definition}
Two regions $\Rr_1=\Rr(\Lambda_1^+,\Lambda_1^-)$ and $\Rr_2=\Rr(\Lambda_2^+,\Lambda_2^-)$ are \textit{composable} if both $\Lambda_1^+,\Lambda_1^-$ are composable with both $\Lambda_2^+,\Lambda^-_2$. Under this assumption, define their concatenation by $\Rr_1\Rr_2=\Rr(\Lambda_1^+\Lambda_2^+,\Lambda_1^-\Lambda_2^-)$. A region $\Rr$ is \textit{indecomposable} if it does not admit a decomposition $\Rr=\Rr_1,\Rr_2$ with $\Rr_1,\Rr_2\neq \Rr$.
\end{definition}
\paragraph{Area of a decorated region.}
\label{section area decorated region}
We associate with each decorated region $\Rr$ a signed area $Area(\Rr)\in \R$. We first define a positive or negative area for each connected component of the interior of $\Rr$; we present in the following figure few examples of regions with positive and negative areas $A_i^+$ and $A_i^-$. 
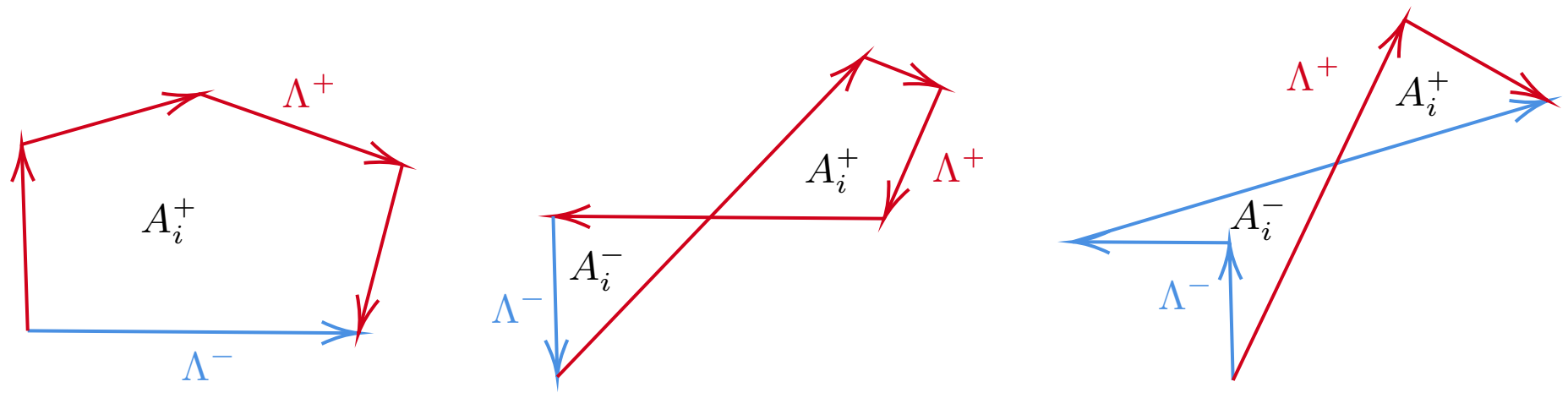
\begin{figure}[h]
\centering

\tikzset{every picture/.style={line width=0.75pt}} 

\begin{tikzpicture}[x=0.75pt,y=0.75pt,yscale=-1,xscale=1]

\draw [color={rgb, 255:red, 208; green, 2; blue, 27 }  ,draw opacity=1 ]   (390.23,144.7) -- (294,144.01) ;
\draw [shift={(292,144)}, rotate = 0.41] [color={rgb, 255:red, 208; green, 2; blue, 27 }  ,draw opacity=1 ][line width=0.75]    (10.93,-3.29) .. controls (6.95,-1.4) and (3.31,-0.3) .. (0,0) .. controls (3.31,0.3) and (6.95,1.4) .. (10.93,3.29)   ;
\draw [color={rgb, 255:red, 208; green, 2; blue, 27 }  ,draw opacity=1 ]   (407.23,105.7) -- (391.03,142.87) ;
\draw [shift={(390.23,144.7)}, rotate = 293.55] [color={rgb, 255:red, 208; green, 2; blue, 27 }  ,draw opacity=1 ][line width=0.75]    (10.93,-3.29) .. controls (6.95,-1.4) and (3.31,-0.3) .. (0,0) .. controls (3.31,0.3) and (6.95,1.4) .. (10.93,3.29)   ;
\draw [color={rgb, 255:red, 74; green, 144; blue, 226 }  ,draw opacity=1 ]   (292,144) -- (293.18,189.7) ;
\draw [shift={(293.23,191.7)}, rotate = 268.52] [color={rgb, 255:red, 74; green, 144; blue, 226 }  ,draw opacity=1 ][line width=0.75]    (10.93,-3.29) .. controls (6.95,-1.4) and (3.31,-0.3) .. (0,0) .. controls (3.31,0.3) and (6.95,1.4) .. (10.93,3.29)   ;
\draw [color={rgb, 255:red, 208; green, 2; blue, 27 }  ,draw opacity=1 ]   (293.23,191.7) -- (382.85,98.14) ;
\draw [shift={(384.23,96.7)}, rotate = 133.77] [color={rgb, 255:red, 208; green, 2; blue, 27 }  ,draw opacity=1 ][line width=0.75]    (10.93,-3.29) .. controls (6.95,-1.4) and (3.31,-0.3) .. (0,0) .. controls (3.31,0.3) and (6.95,1.4) .. (10.93,3.29)   ;
\draw [color={rgb, 255:red, 74; green, 144; blue, 226 }  ,draw opacity=1 ]   (136,178) -- (232.23,178.69) ;
\draw [shift={(234.23,178.7)}, rotate = 180.41] [color={rgb, 255:red, 74; green, 144; blue, 226 }  ,draw opacity=1 ][line width=0.75]    (10.93,-3.29) .. controls (6.95,-1.4) and (3.31,-0.3) .. (0,0) .. controls (3.31,0.3) and (6.95,1.4) .. (10.93,3.29)   ;
\draw [color={rgb, 255:red, 208; green, 2; blue, 27 }  ,draw opacity=1 ]   (187.23,107.7) -- (245.35,128.04) ;
\draw [shift={(247.23,128.7)}, rotate = 199.29] [color={rgb, 255:red, 208; green, 2; blue, 27 }  ,draw opacity=1 ][line width=0.75]    (10.93,-3.29) .. controls (6.95,-1.4) and (3.31,-0.3) .. (0,0) .. controls (3.31,0.3) and (6.95,1.4) .. (10.93,3.29)   ;
\draw [color={rgb, 255:red, 208; green, 2; blue, 27 }  ,draw opacity=1 ]   (247.23,128.7) -- (234.74,176.76) ;
\draw [shift={(234.23,178.7)}, rotate = 284.57] [color={rgb, 255:red, 208; green, 2; blue, 27 }  ,draw opacity=1 ][line width=0.75]    (10.93,-3.29) .. controls (6.95,-1.4) and (3.31,-0.3) .. (0,0) .. controls (3.31,0.3) and (6.95,1.4) .. (10.93,3.29)   ;
\draw [color={rgb, 255:red, 208; green, 2; blue, 27 }  ,draw opacity=1 ]   (136,178) -- (134.3,124.7) ;
\draw [shift={(134.23,122.7)}, rotate = 88.17] [color={rgb, 255:red, 208; green, 2; blue, 27 }  ,draw opacity=1 ][line width=0.75]    (10.93,-3.29) .. controls (6.95,-1.4) and (3.31,-0.3) .. (0,0) .. controls (3.31,0.3) and (6.95,1.4) .. (10.93,3.29)   ;
\draw [color={rgb, 255:red, 208; green, 2; blue, 27 }  ,draw opacity=1 ]   (134.23,122.7) -- (185.31,108.24) ;
\draw [shift={(187.23,107.7)}, rotate = 164.2] [color={rgb, 255:red, 208; green, 2; blue, 27 }  ,draw opacity=1 ][line width=0.75]    (10.93,-3.29) .. controls (6.95,-1.4) and (3.31,-0.3) .. (0,0) .. controls (3.31,0.3) and (6.95,1.4) .. (10.93,3.29)   ;
\draw [color={rgb, 255:red, 74; green, 144; blue, 226 }  ,draw opacity=1 ]   (446.23,151.61) -- (585.32,110.24) ;
\draw [shift={(587.23,109.67)}, rotate = 163.43] [color={rgb, 255:red, 74; green, 144; blue, 226 }  ,draw opacity=1 ][line width=0.75]    (10.93,-3.29) .. controls (6.95,-1.4) and (3.31,-0.3) .. (0,0) .. controls (3.31,0.3) and (6.95,1.4) .. (10.93,3.29)   ;
\draw [color={rgb, 255:red, 208; green, 2; blue, 27 }  ,draw opacity=1 ]   (544.76,85.7) -- (585.49,108.69) ;
\draw [shift={(587.23,109.67)}, rotate = 209.44] [color={rgb, 255:red, 208; green, 2; blue, 27 }  ,draw opacity=1 ][line width=0.75]    (10.93,-3.29) .. controls (6.95,-1.4) and (3.31,-0.3) .. (0,0) .. controls (3.31,0.3) and (6.95,1.4) .. (10.93,3.29)   ;
\draw [color={rgb, 255:red, 74; green, 144; blue, 226 }  ,draw opacity=1 ]   (493.8,192.7) -- (492.8,153.87) ;
\draw [shift={(492.75,151.87)}, rotate = 88.53] [color={rgb, 255:red, 74; green, 144; blue, 226 }  ,draw opacity=1 ][line width=0.75]    (10.93,-3.29) .. controls (6.95,-1.4) and (3.31,-0.3) .. (0,0) .. controls (3.31,0.3) and (6.95,1.4) .. (10.93,3.29)   ;
\draw [color={rgb, 255:red, 208; green, 2; blue, 27 }  ,draw opacity=1 ]   (493.8,192.7) -- (543.9,87.51) ;
\draw [shift={(544.76,85.7)}, rotate = 115.47] [color={rgb, 255:red, 208; green, 2; blue, 27 }  ,draw opacity=1 ][line width=0.75]    (10.93,-3.29) .. controls (6.95,-1.4) and (3.31,-0.3) .. (0,0) .. controls (3.31,0.3) and (6.95,1.4) .. (10.93,3.29)   ;
\draw [color={rgb, 255:red, 74; green, 144; blue, 226 }  ,draw opacity=1 ]   (492.75,151.87) -- (448.23,151.62) ;
\draw [shift={(446.23,151.61)}, rotate = 0.32] [color={rgb, 255:red, 74; green, 144; blue, 226 }  ,draw opacity=1 ][line width=0.75]    (10.93,-3.29) .. controls (6.95,-1.4) and (3.31,-0.3) .. (0,0) .. controls (3.31,0.3) and (6.95,1.4) .. (10.93,3.29)   ;
\draw [color={rgb, 255:red, 208; green, 2; blue, 27 }  ,draw opacity=1 ]   (384.23,96.7) -- (405.37,104.97) ;
\draw [shift={(407.23,105.7)}, rotate = 201.37] [color={rgb, 255:red, 208; green, 2; blue, 27 }  ,draw opacity=1 ][line width=0.75]    (10.93,-3.29) .. controls (6.95,-1.4) and (3.31,-0.3) .. (0,0) .. controls (3.31,0.3) and (6.95,1.4) .. (10.93,3.29)   ;

\draw (168,137) node [anchor=north west][inner sep=0.75pt]  [font=\footnotesize] [align=left] {$A_i^+$};
\draw (365,122) node [anchor=north west][inner sep=0.75pt]  [font=\footnotesize] [align=left] {$A_i^+$};
\draw (540.21,99.21) node [anchor=north west][inner sep=0.75pt]  [font=\footnotesize] [align=left] {$A_i^+$};
\draw (491.17,136.02) node [anchor=north west][inner sep=0.75pt]  [font=\footnotesize] [align=left] {$A_i^-$};
\draw (295,151) node [anchor=north west][inner sep=0.75pt]  [font=\footnotesize] [align=left] {$A_i^-$};

\draw (210,100) node [anchor=north west][inner sep=0.75pt]  [font=\footnotesize,color={rgb, 255:red, 208; green, 2; blue, 27 }  ,opacity=1 ] [align=left] {$\Lambda^+$};
\draw (180,181) node [anchor=north west][inner sep=0.75pt]  [font=\footnotesize,color={rgb, 255:red, 74; green, 144; blue, 226 }  ,opacity=1 ] [align=left] {$\Lambda^-$};

\draw (403,122) node [anchor=north west][inner sep=0.75pt]  [font=\footnotesize,color={rgb, 255:red, 208; green, 2; blue, 27 }  ,opacity=1 ] [align=left] {$\Lambda^+$};
\draw (272,164) node [anchor=north west][inner sep=0.75pt]  [font=\footnotesize,color={rgb, 255:red, 74; green, 144; blue, 226 }  ,opacity=1 ] [align=left] {$\Lambda^-$};

\draw (508,95) node [anchor=north west][inner sep=0.75pt]  [font=\footnotesize,color={rgb, 255:red, 208; green, 2; blue, 27 }  ,opacity=1 ] [align=left] {$\Lambda^+$};
\draw (470,160) node [anchor=north west][inner sep=0.75pt]  [font=\footnotesize,color={rgb, 255:red, 74; green, 144; blue, 226 }  ,opacity=1 ] [align=left] {$\Lambda^-$};

\end{tikzpicture}

\end{figure}

\begin{definition}
\label{definition area region}
If $\Rr$ is a decorated region, denote by $\zeta_1,...,\zeta_{n+1}\in[0,1]$ the positions of the edges realizing the intersections -- two consecutive intersections $\zeta_i,\zeta_{i+1}$ defining an area $A_i$ with a connected interior. Consider the usual area $Area(A_i)\in\R^+$ on $\R^2$, and $w_1,...,w_N$ the edges with positions $s(w_i)\in [\zeta_i,\zeta_{i+1}]$ between two intersections. $A_i$ has a \textit{positive sign} if the map :
$$\Upsilon:(\delta,k)\in [0,1]\times[1,N] \rightarrow \Upsilon(\delta,k),$$ 
which is a continuous piecewise linear map defined for $k\in[1,N-1]$ by:\\
$\bullet$ $\Upsilon_{|[0,1]\times [k,k+1]}$ is linear. \\
$\bullet$ If $w_k\in \Lambda^+$ then $\Upsilon(1,k+1)=\Upsilon(1,k)+w_k$  and $\Upsilon(0,k+1)=\Upsilon(0,k)$. \\
$\bullet$ If $w_k\in \Lambda^-$ then $\Upsilon(1,k+1)=\Upsilon(1,k)$  and $\Upsilon(0,k+1)=\Upsilon(0,k)+w_k$,.\\
is either degenerate or preserves the orientation. We associated with $A_i$ a negative sign if not. If $A_1,...,A_n$ are the different components of $\Rr$ with connected interiors, denote by $A_i^+$ and $A_i^-$ the regions with positive and negative signs, the signed area of $\Rr$ is defined by $$Area(\Rr)=\sum_i Area(A_i^+) - \sum_i Area(A_i^-).$$
\end{definition}
\paragraph{Index of a decorated region}
We can associate to every decorated region an ECH index, which is compatible with the ECH index of a path. 
\begin{definition}
\label{definition combinatorial index}
If $\Rr=\Rr(\Lambda^+,\Lambda^-)$ is a decorated region, define
its \textit{ECH index} by \[I(\Rr)=2Area(\Rr)+\rhocx(\Lambda^+)-\rhocv(\Lambda^-)+\rhocv(\Lambda^-)-\rhocx(\Lambda^-)-H(\Lambda^+)+H(\Lambda^-).\]
\end{definition}
It satisfies $I(\Lambda)=I\big(\Rr(\Lambda,\ecx_{0,-y(\Lambda)}\ecx_{x(\Lambda),0})\big)$.
\begin{example}
\label{example indice combi bigons}
We give examples of bigons and triangles with their index.
\begin{itemize}
\item $I=-1$:  The bigons; $\B(\hcx,\ecx)$ ; $\B(\ecv,\hcv)$ ; $\B(\ecv,\hcx)$ ; $\B(\hcv,\ecx)$. 
\item $I=0$: The triangles: $\Rr(\hcx_{1,0}\hcx_{0,-1},\ecx_{1,-1})$ ; $\Rr(\ecv_{1,-1},\hcv_{0,-1}\hcv_{1,0})$.
\item $I=1$: The bigons: $\B(\hcx,\ecv)$ ; $\B(\ecx,\hcv)$, $\B(\ecx,\hcx)$ ; $\B(\hcv,\ecv)$. The round trips: $\Rr(\ecx\hcx,Pt)$ ; $\Rr(Pt,\ecv\hcv)$. The triangles: $\Rr(\ecx_{1,0}\hcx_{0,-1},\ecx_{1,-1})$ ; $\Rr(\ecv_{1,-1},\hcv_{0,-1}\ecv_{1,0})$ ; $\Rr(\ecx_{1,0}\ecv_{0,-1},\ecx_{1,-1})$ ; $\Rr(\hcx_{1,0}\hcv_{0,-1},\ecx_{1,-1})$.
\end{itemize}

\end{example}

\subsection{Nesting condition $\Lambda^-\leq \Lambda^+$}
Let $\Lambda^+,\Lambda^-$ be two generators of $ECC(a,\Gamma)$. Denote by $v_1^+,...,v_n^+$ and $v_1^-,...,v_m^-$ the directions of the edges of $\Lambda^+$ and $\Lambda^-$, and by $s_i^\pm$ the positions of $\rho_i^\pm$.
\begin{definition}
Define the \textit{slice class} $\sigma_{\Lambda^+, \Lambda^-} :[0,1] \rightarrow \R^2$ by \[\sigma_{\Lambda^+,\Lambda^-}(s)=\sum_{s_i^+\leq s} v_i^+ - \sum_{s_i^-\leq s} v_i^-/\] 
\end{definition}
It represents the relative displacement between the two paths, which varies edge by edge as a function of $s$. We simply write $\sigma$ when the two paths are implicit. We have $\sigma(s)=0$ if $s<\min(s_1^+,s_1^-)$ and $s>\max(s_n^+,s_m^-)$.
\begin{definition}
\label{definition < pour paths a x T2}
If $\Lambda^+,\Lambda^-$ are two generators of $ECC(a,\Gamma)$, define the \textit{Nesting condition} $\Lambda^-\leq_a\Lambda^+$ by \[ \forall \; s\in [0,1] \;\;\;\;\; a'(s)\times \sigma_{\Lambda^+,\Lambda^-}(s)\geq 0.\]
If the curve is not smooth, this condition is defined via a nice smooth approximation $\tilde{a}$ of $a$ as in Definition~\ref{inflectednice smooth approximation}. We simply write $\Lambda^-\leq\Lambda^+$ when the curve is implicit.
\end{definition}

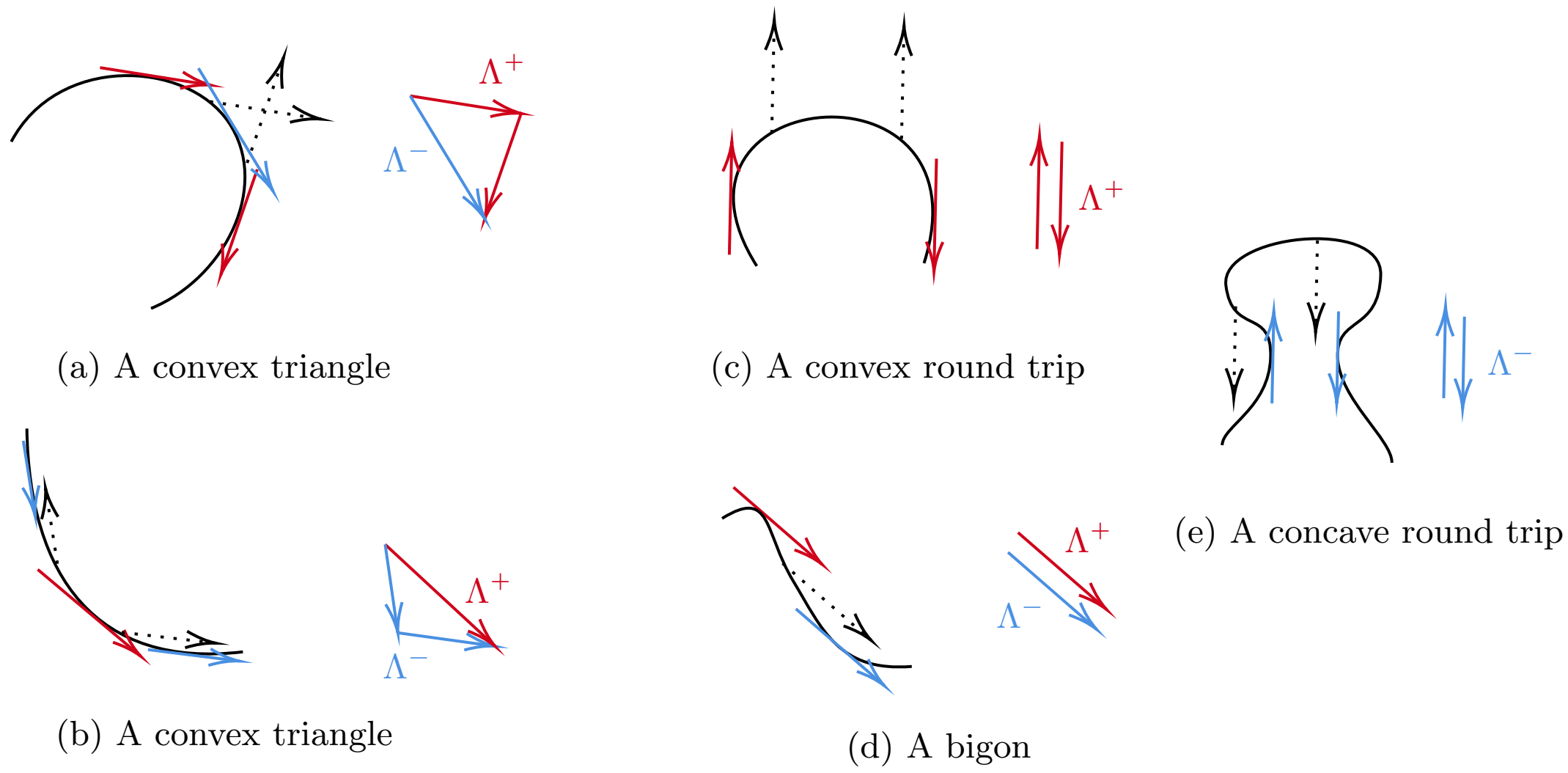
\begin{figure}[h]\centering

\tikzset{every picture/.style={line width=0.75pt}} 

\begin{tikzpicture}[x=0.70pt,y=0.65pt,yscale=-1,xscale=1]

\draw [color={rgb, 255:red, 208; green, 2; blue, 27 }  ,draw opacity=1 ]   (310.21,190.39) -- (341.18,219.38) ;
\draw [shift={(342.64,220.74)}, rotate = 223.11] [color={rgb, 255:red, 208; green, 2; blue, 27 }  ,draw opacity=1 ][line width=0.75]    (10.93,-3.29) .. controls (6.95,-1.4) and (3.31,-0.3) .. (0,0) .. controls (3.31,0.3) and (6.95,1.4) .. (10.93,3.29)   ;
\draw    (306.02,202.68) .. controls (324.38,190.39) and (321.34,208.08) .. (332.06,227.28) .. controls (342.78,246.48) and (348.67,263.34) .. (375.59,261.09) ;
\draw    (45.33,53.97) .. controls (62.18,19.54) and (109.35,21.56) .. (124.96,46.16) .. controls (140.58,70.76) and (124.29,107.5) .. (96.59,119.78) ;
\draw    (318.75,103.04) .. controls (276.65,31.66) and (404.79,18.27) .. (380.08,101.93) ;
\draw    (51.06,167.2) .. controls (51.82,225.76) and (76.73,262.16) .. (130.29,255.32) ;
\draw [color={rgb, 255:red, 208; green, 2; blue, 27 }  ,draw opacity=1 ]   (77.89,24.73) -- (116.59,31.32) ;
\draw [shift={(118.56,31.66)}, rotate = 189.67] [color={rgb, 255:red, 208; green, 2; blue, 27 }  ,draw opacity=1 ][line width=0.75]    (10.93,-3.29) .. controls (6.95,-1.4) and (3.31,-0.3) .. (0,0) .. controls (3.31,0.3) and (6.95,1.4) .. (10.93,3.29)   ;
\draw [color={rgb, 255:red, 208; green, 2; blue, 27 }  ,draw opacity=1 ]   (135.56,64.88) -- (122.83,104.49) ;
\draw [shift={(122.22,106.39)}, rotate = 287.82] [color={rgb, 255:red, 208; green, 2; blue, 27 }  ,draw opacity=1 ][line width=0.75]    (10.93,-3.29) .. controls (6.95,-1.4) and (3.31,-0.3) .. (0,0) .. controls (3.31,0.3) and (6.95,1.4) .. (10.93,3.29)   ;
\draw [color={rgb, 255:red, 208; green, 2; blue, 27 }  ,draw opacity=1 ]   (232.32,42.81) -- (219.59,82.42) ;
\draw [shift={(218.98,84.32)}, rotate = 287.82] [color={rgb, 255:red, 208; green, 2; blue, 27 }  ,draw opacity=1 ][line width=0.75]    (10.93,-3.29) .. controls (6.95,-1.4) and (3.31,-0.3) .. (0,0) .. controls (3.31,0.3) and (6.95,1.4) .. (10.93,3.29)   ;
\draw [color={rgb, 255:red, 208; green, 2; blue, 27 }  ,draw opacity=1 ]   (191.66,35.88) -- (230.35,42.48) ;
\draw [shift={(232.32,42.81)}, rotate = 189.67] [color={rgb, 255:red, 208; green, 2; blue, 27 }  ,draw opacity=1 ][line width=0.75]    (10.93,-3.29) .. controls (6.95,-1.4) and (3.31,-0.3) .. (0,0) .. controls (3.31,0.3) and (6.95,1.4) .. (10.93,3.29)   ;
\draw [color={rgb, 255:red, 208; green, 2; blue, 27 }  ,draw opacity=1 ]   (384.65,60.66) -- (383.78,103.28) ;
\draw [shift={(383.74,105.28)}, rotate = 271.18] [color={rgb, 255:red, 208; green, 2; blue, 27 }  ,draw opacity=1 ][line width=0.75]    (10.93,-3.29) .. controls (6.95,-1.4) and (3.31,-0.3) .. (0,0) .. controls (3.31,0.3) and (6.95,1.4) .. (10.93,3.29)   ;
\draw [color={rgb, 255:red, 208; green, 2; blue, 27 }  ,draw opacity=1 ]   (308.68,98.58) -- (309.56,55.96) ;
\draw [shift={(309.6,53.96)}, rotate = 91.18] [color={rgb, 255:red, 208; green, 2; blue, 27 }  ,draw opacity=1 ][line width=0.75]    (10.93,-3.29) .. controls (6.95,-1.4) and (3.31,-0.3) .. (0,0) .. controls (3.31,0.3) and (6.95,1.4) .. (10.93,3.29)   ;
\draw [color={rgb, 255:red, 74; green, 144; blue, 226 }  ,draw opacity=1 ]   (191.66,35.88) -- (218,82.58) ;
\draw [shift={(218.98,84.32)}, rotate = 240.58] [color={rgb, 255:red, 74; green, 144; blue, 226 }  ,draw opacity=1 ][line width=0.75]    (10.93,-3.29) .. controls (6.95,-1.4) and (3.31,-0.3) .. (0,0) .. controls (3.31,0.3) and (6.95,1.4) .. (10.93,3.29)   ;
\draw [color={rgb, 255:red, 74; green, 144; blue, 226 }  ,draw opacity=1 ]   (187.11,247.81) -- (220.75,252.8) ;
\draw [shift={(222.73,253.09)}, rotate = 188.44] [color={rgb, 255:red, 74; green, 144; blue, 226 }  ,draw opacity=1 ][line width=0.75]    (10.93,-3.29) .. controls (6.95,-1.4) and (3.31,-0.3) .. (0,0) .. controls (3.31,0.3) and (6.95,1.4) .. (10.93,3.29)   ;
\draw [color={rgb, 255:red, 208; green, 2; blue, 27 }  ,draw opacity=1 ]   (182.46,212.94) -- (221.32,251.68) ;
\draw [shift={(222.73,253.09)}, rotate = 224.92] [color={rgb, 255:red, 208; green, 2; blue, 27 }  ,draw opacity=1 ][line width=0.75]    (10.93,-3.29) .. controls (6.95,-1.4) and (3.31,-0.3) .. (0,0) .. controls (3.31,0.3) and (6.95,1.4) .. (10.93,3.29)   ;
\draw [color={rgb, 255:red, 74; green, 144; blue, 226 }  ,draw opacity=1 ]   (113.98,24.96) -- (140.32,71.66) ;
\draw [shift={(141.3,73.41)}, rotate = 240.58] [color={rgb, 255:red, 74; green, 144; blue, 226 }  ,draw opacity=1 ][line width=0.75]    (10.93,-3.29) .. controls (6.95,-1.4) and (3.31,-0.3) .. (0,0) .. controls (3.31,0.3) and (6.95,1.4) .. (10.93,3.29)   ;
\draw [color={rgb, 255:red, 74; green, 144; blue, 226 }  ,draw opacity=1 ]   (182.46,212.94) -- (186.84,245.82) ;
\draw [shift={(187.11,247.81)}, rotate = 262.41] [color={rgb, 255:red, 74; green, 144; blue, 226 }  ,draw opacity=1 ][line width=0.75]    (10.93,-3.29) .. controls (6.95,-1.4) and (3.31,-0.3) .. (0,0) .. controls (3.31,0.3) and (6.95,1.4) .. (10.93,3.29)   ;
\draw  [dash pattern={on 0.84pt off 2.51pt}]  (118.17,38.11) -- (156.86,44.71) ;
\draw [shift={(158.83,45.04)}, rotate = 189.67] [color={rgb, 255:red, 0; green, 0; blue, 0 }  ][line width=0.75]    (10.93,-3.29) .. controls (6.95,-1.4) and (3.31,-0.3) .. (0,0) .. controls (3.31,0.3) and (6.95,1.4) .. (10.93,3.29)   ;
\draw  [dash pattern={on 0.84pt off 2.51pt}]  (131.83,62.33) -- (144.56,22.73) ;
\draw [shift={(145.17,20.82)}, rotate = 107.82] [color={rgb, 255:red, 0; green, 0; blue, 0 }  ][line width=0.75]    (10.93,-3.29) .. controls (6.95,-1.4) and (3.31,-0.3) .. (0,0) .. controls (3.31,0.3) and (6.95,1.4) .. (10.93,3.29)   ;
\draw [color={rgb, 255:red, 208; green, 2; blue, 27 }  ,draw opacity=1 ]   (55.04,222.82) -- (91.3,255.68) ;
\draw [shift={(92.78,257.03)}, rotate = 222.19] [color={rgb, 255:red, 208; green, 2; blue, 27 }  ,draw opacity=1 ][line width=0.75]    (10.93,-3.29) .. controls (6.95,-1.4) and (3.31,-0.3) .. (0,0) .. controls (3.31,0.3) and (6.95,1.4) .. (10.93,3.29)   ;
\draw [color={rgb, 255:red, 74; green, 144; blue, 226 }  ,draw opacity=1 ]   (49.74,172.03) -- (53.81,199.76) ;
\draw [shift={(54.1,201.74)}, rotate = 261.66] [color={rgb, 255:red, 74; green, 144; blue, 226 }  ,draw opacity=1 ][line width=0.75]    (10.93,-3.29) .. controls (6.95,-1.4) and (3.31,-0.3) .. (0,0) .. controls (3.31,0.3) and (6.95,1.4) .. (10.93,3.29)   ;
\draw [color={rgb, 255:red, 74; green, 144; blue, 226 }  ,draw opacity=1 ]   (95.5,254.46) -- (126.91,258.7) ;
\draw [shift={(128.89,258.97)}, rotate = 187.68] [color={rgb, 255:red, 74; green, 144; blue, 226 }  ,draw opacity=1 ][line width=0.75]    (10.93,-3.29) .. controls (6.95,-1.4) and (3.31,-0.3) .. (0,0) .. controls (3.31,0.3) and (6.95,1.4) .. (10.93,3.29)   ;
\draw  [dash pattern={on 0.84pt off 2.51pt}]  (62.26,220.56) -- (58.2,192.83) ;
\draw [shift={(57.91,190.85)}, rotate = 81.66] [color={rgb, 255:red, 0; green, 0; blue, 0 }  ][line width=0.75]    (10.93,-3.29) .. controls (6.95,-1.4) and (3.31,-0.3) .. (0,0) .. controls (3.31,0.3) and (6.95,1.4) .. (10.93,3.29)   ;
\draw  [dash pattern={on 0.84pt off 2.51pt}]  (85.81,247.62) -- (118.32,251.65) ;
\draw [shift={(120.3,251.89)}, rotate = 187.07] [color={rgb, 255:red, 0; green, 0; blue, 0 }  ][line width=0.75]    (10.93,-3.29) .. controls (6.95,-1.4) and (3.31,-0.3) .. (0,0) .. controls (3.31,0.3) and (6.95,1.4) .. (10.93,3.29)   ;
\draw [color={rgb, 255:red, 74; green, 144; blue, 226 }  ,draw opacity=1 ]   (333.09,238.35) -- (364.06,267.34) ;
\draw [shift={(365.52,268.71)}, rotate = 223.11] [color={rgb, 255:red, 74; green, 144; blue, 226 }  ,draw opacity=1 ][line width=0.75]    (10.93,-3.29) .. controls (6.95,-1.4) and (3.31,-0.3) .. (0,0) .. controls (3.31,0.3) and (6.95,1.4) .. (10.93,3.29)   ;
\draw [color={rgb, 255:red, 208; green, 2; blue, 27 }  ,draw opacity=1 ]   (414.56,208.24) -- (445.52,237.22) ;
\draw [shift={(446.98,238.59)}, rotate = 223.11] [color={rgb, 255:red, 208; green, 2; blue, 27 }  ,draw opacity=1 ][line width=0.75]    (10.93,-3.29) .. controls (6.95,-1.4) and (3.31,-0.3) .. (0,0) .. controls (3.31,0.3) and (6.95,1.4) .. (10.93,3.29)   ;
\draw [color={rgb, 255:red, 74; green, 144; blue, 226 }  ,draw opacity=1 ]   (410.9,216.04) -- (441.86,245.03) ;
\draw [shift={(443.32,246.4)}, rotate = 223.11] [color={rgb, 255:red, 74; green, 144; blue, 226 }  ,draw opacity=1 ][line width=0.75]    (10.93,-3.29) .. controls (6.95,-1.4) and (3.31,-0.3) .. (0,0) .. controls (3.31,0.3) and (6.95,1.4) .. (10.93,3.29)   ;
\draw [color={rgb, 255:red, 0; green, 0; blue, 0 }  ,draw opacity=1 ] [dash pattern={on 0.84pt off 2.51pt}]  (324.24,50.62) -- (325.12,8) ;
\draw [shift={(325.16,6)}, rotate = 91.18] [color={rgb, 255:red, 0; green, 0; blue, 0 }  ,draw opacity=1 ][line width=0.75]    (10.93,-3.29) .. controls (6.95,-1.4) and (3.31,-0.3) .. (0,0) .. controls (3.31,0.3) and (6.95,1.4) .. (10.93,3.29)   ;
\draw [color={rgb, 255:red, 0; green, 0; blue, 0 }  ,draw opacity=1 ] [dash pattern={on 0.84pt off 2.51pt}]  (371.84,52.85) -- (372.71,10.23) ;
\draw [shift={(372.76,8.23)}, rotate = 91.18] [color={rgb, 255:red, 0; green, 0; blue, 0 }  ,draw opacity=1 ][line width=0.75]    (10.93,-3.29) .. controls (6.95,-1.4) and (3.31,-0.3) .. (0,0) .. controls (3.31,0.3) and (6.95,1.4) .. (10.93,3.29)   ;
\draw [color={rgb, 255:red, 208; green, 2; blue, 27 }  ,draw opacity=1 ]   (421.52,96.35) -- (422.4,53.73) ;
\draw [shift={(422.44,51.73)}, rotate = 91.18] [color={rgb, 255:red, 208; green, 2; blue, 27 }  ,draw opacity=1 ][line width=0.75]    (10.93,-3.29) .. controls (6.95,-1.4) and (3.31,-0.3) .. (0,0) .. controls (3.31,0.3) and (6.95,1.4) .. (10.93,3.29)   ;
\draw [color={rgb, 255:red, 208; green, 2; blue, 27 }  ,draw opacity=1 ]   (430.68,53.97) -- (429.8,96.58) ;
\draw [shift={(429.76,98.58)}, rotate = 271.18] [color={rgb, 255:red, 208; green, 2; blue, 27 }  ,draw opacity=1 ][line width=0.75]    (10.93,-3.29) .. controls (6.95,-1.4) and (3.31,-0.3) .. (0,0) .. controls (3.31,0.3) and (6.95,1.4) .. (10.93,3.29)   ;
\draw    (489.44,173.76) .. controls (489.46,166.26) and (506.6,159.21) .. (507.19,139.11) .. controls (507.77,119.02) and (493.14,130.8) .. (490.8,110.7) .. controls (488.46,90.61) and (548.15,83.68) .. (547.57,106.54) .. controls (546.98,129.41) and (531.18,122.48) .. (531.77,139.11) .. controls (532.35,155.74) and (551.9,171.59) .. (551.66,180.69) ;
\draw [color={rgb, 255:red, 74; green, 144; blue, 226 }  ,draw opacity=1 ]   (507.69,157.27) -- (508.33,122.95) ;
\draw [shift={(508.37,120.95)}, rotate = 91.08] [color={rgb, 255:red, 74; green, 144; blue, 226 }  ,draw opacity=1 ][line width=0.75]    (10.93,-3.29) .. controls (6.95,-1.4) and (3.31,-0.3) .. (0,0) .. controls (3.31,0.3) and (6.95,1.4) .. (10.93,3.29)   ;
\draw [color={rgb, 255:red, 74; green, 144; blue, 226 }  ,draw opacity=1 ]   (532.11,120.95) -- (531.46,155.27) ;
\draw [shift={(531.43,157.27)}, rotate = 271.08] [color={rgb, 255:red, 74; green, 144; blue, 226 }  ,draw opacity=1 ][line width=0.75]    (10.93,-3.29) .. controls (6.95,-1.4) and (3.31,-0.3) .. (0,0) .. controls (3.31,0.3) and (6.95,1.4) .. (10.93,3.29)   ;
\draw [color={rgb, 255:red, 74; green, 144; blue, 226 }  ,draw opacity=1 ]   (570.67,155.21) -- (571.32,120.9) ;
\draw [shift={(571.35,118.9)}, rotate = 91.08] [color={rgb, 255:red, 74; green, 144; blue, 226 }  ,draw opacity=1 ][line width=0.75]    (10.93,-3.29) .. controls (6.95,-1.4) and (3.31,-0.3) .. (0,0) .. controls (3.31,0.3) and (6.95,1.4) .. (10.93,3.29)   ;
\draw [color={rgb, 255:red, 74; green, 144; blue, 226 }  ,draw opacity=1 ]   (578.3,123.01) -- (577.65,157.33) ;
\draw [shift={(577.61,159.33)}, rotate = 271.08] [color={rgb, 255:red, 74; green, 144; blue, 226 }  ,draw opacity=1 ][line width=0.75]    (10.93,-3.29) .. controls (6.95,-1.4) and (3.31,-0.3) .. (0,0) .. controls (3.31,0.3) and (6.95,1.4) .. (10.93,3.29)   ;
\draw [color={rgb, 255:red, 0; green, 0; blue, 0 }  ,draw opacity=1 ] [dash pattern={on 0.84pt off 2.51pt}]  (328.21,220.39) -- (359.18,249.38) ;
\draw [shift={(360.64,250.74)}, rotate = 223.11] [color={rgb, 255:red, 0; green, 0; blue, 0 }  ,draw opacity=1 ][line width=0.75]    (10.93,-3.29) .. controls (6.95,-1.4) and (3.31,-0.3) .. (0,0) .. controls (3.31,0.3) and (6.95,1.4) .. (10.93,3.29)   ;
\draw [color={rgb, 255:red, 0; green, 0; blue, 0 }  ,draw opacity=1 ] [dash pattern={on 0.84pt off 2.51pt}]  (494.37,118.95) -- (493.72,153.27) ;
\draw [shift={(493.69,155.27)}, rotate = 271.08] [color={rgb, 255:red, 0; green, 0; blue, 0 }  ,draw opacity=1 ][line width=0.75]    (10.93,-3.29) .. controls (6.95,-1.4) and (3.31,-0.3) .. (0,0) .. controls (3.31,0.3) and (6.95,1.4) .. (10.93,3.29)   ;
\draw [color={rgb, 255:red, 0; green, 0; blue, 0 }  ,draw opacity=1 ] [dash pattern={on 0.84pt off 2.51pt}]  (524.37,92.95) -- (523.72,127.27) ;
\draw [shift={(523.69,129.27)}, rotate = 271.08] [color={rgb, 255:red, 0; green, 0; blue, 0 }  ,draw opacity=1 ][line width=0.75]    (10.93,-3.29) .. controls (6.95,-1.4) and (3.31,-0.3) .. (0,0) .. controls (3.31,0.3) and (6.95,1.4) .. (10.93,3.29)   ;

\draw (215,25) node [anchor=west][inner sep=0.75pt]  [font=\footnotesize,color={rgb, 255:red, 208; green, 2; blue, 27 }  ,opacity=1 ] [align=left] {$\Lambda^+$};
\draw (180,60) node [anchor=west][inner sep=0.75pt]  [font=\footnotesize,color={rgb, 255:red, 74; green, 144; blue, 226 }  ,opacity=1 ] [align=left] {$\Lambda^-$};
\draw (210,230) node [anchor=west][inner sep=0.75pt]  [font=\footnotesize,color={rgb, 255:red, 208; green, 2; blue, 27 }  ,opacity=1 ] [align=left] {$\Lambda^+$};
\draw (180,260) node [anchor=west][inner sep=0.75pt]  [font=\footnotesize,color={rgb, 255:red, 74; green, 144; blue, 226 }  ,opacity=1 ] [align=left] {$\Lambda^-$};
\draw (435,75) node [anchor=west][inner sep=0.75pt]  [font=\footnotesize,color={rgb, 255:red, 208; green, 2; blue, 27 }  ,opacity=1 ] [align=left] {$\Lambda^+$};
\draw (430,210) node [anchor=west][inner sep=0.75pt]  [font=\footnotesize,color={rgb, 255:red, 208; green, 2; blue, 27 }  ,opacity=1 ] [align=left] {$\Lambda^+$};
\draw (405,240) node [anchor=west][inner sep=0.75pt]  [font=\footnotesize,color={rgb, 255:red, 74; green, 144; blue, 226 }  ,opacity=1 ] [align=left] {$\Lambda^-$};
\draw (585,140) node [anchor=west][inner sep=0.75pt]  [font=\footnotesize,color={rgb, 255:red, 74; green, 144; blue, 226 }  ,opacity=1 ] [align=left] {$\Lambda^-$};

\draw (60,135) node [anchor=north west][inner sep=0.75pt]  [font=\footnotesize] [align=left] {(a) A convex triangle};
\draw (60,280) node [anchor=north west][inner sep=0.75pt]  [font=\footnotesize] [align=left] {(b) A convex triangle};
\draw (300,135) node [anchor=north west][inner sep=0.75pt]  [font=\footnotesize] [align=left] {(c) A convex round trip};
\draw (350,285) node [anchor=north west][inner sep=0.75pt]  [font=\footnotesize] [align=left] {(d) A bigon};
\draw (470,200) node [anchor=north west][inner sep=0.75pt]  [font=\footnotesize] [align=left] {(e) A concave round trip};

\end{tikzpicture}
\caption{Examples of $\Lambda^-\leq_a \Lambda^+$. The two doted vectors represent the slice class $\sigma$ at two positions $s_1<s_2$. When there is no path $\Lambda^\pm$ indicated, this path is a point $Pt$. Examples $(a),(b),(c)$ and $(d)$ satisfy $\Lambda^-\leq_a \Lambda^+$. Example $(d)$ does not satisfy the order condition because $a'(s_2)\times \sigma(s_2)<0$.  }
\label{fig 5 ex positivity}
\end{figure}
We observe that $\leq_a$ is a partial order. By continuity of $:s\rightarrow a'(s)\times \sigma(s)$ and the definition of $\sigma$, when the curve is not smooth, the Nesting condition does not depend on the choice of the approximation $\tilde{a}$. 
\begin{remark}
If $\Lambda^-\leq \Lambda^+$, then  $Area\big(\Rr(\Lambda^+,\Lambda^-)\big)\geq 0$.
\end{remark}

\begin{remark}
Our slice class is a bit different that the one in \cite{KeonECH}\cite{ECHofT3}: they use the convention of drawing ECH generators via normal vectors, here we use tangent vectors. The partial order $\Lambda^-\leq_a\Lambda^+$ is inspired by the one in \cite{ECHofT3}, and is equivalent to $\Rr(\Lambda^-,\Lambda^+)$ being \textit{$a$-positive} in \cite{KeonECH}.
\end{remark}
\begin{figure}[h]\centering

\tikzset{every picture/.style={line width=0.75pt}} 

\begin{tikzpicture}[x=0.70pt,y=0.65pt,yscale=-1,xscale=1]

\draw [color={rgb, 255:red, 208; green, 2; blue, 27 }  ,draw opacity=1 ]   (47.23,134.7) -- (116.81,203.3) ;
\draw [shift={(118.23,204.7)}, rotate = 224.59] [color={rgb, 255:red, 208; green, 2; blue, 27 }  ,draw opacity=1 ][line width=0.75]    (10.93,-3.29) .. controls (6.95,-1.4) and (3.31,-0.3) .. (0,0) .. controls (3.31,0.3) and (6.95,1.4) .. (10.93,3.29)   ;
\draw [color={rgb, 255:red, 74; green, 144; blue, 226 }  ,draw opacity=1 ]   (47.23,134.7) -- (49.07,202.7) ;
\draw [shift={(49.13,204.7)}, rotate = 268.45] [color={rgb, 255:red, 74; green, 144; blue, 226 }  ,draw opacity=1 ][line width=0.75]    (10.93,-3.29) .. controls (6.95,-1.4) and (3.31,-0.3) .. (0,0) .. controls (3.31,0.3) and (6.95,1.4) .. (10.93,3.29)   ;
\draw [color={rgb, 255:red, 208; green, 2; blue, 27 }  ,draw opacity=1 ]   (118.23,204.7) -- (51.13,204.7) ;
\draw [shift={(49.13,204.7)}, rotate = 360] [color={rgb, 255:red, 208; green, 2; blue, 27 }  ,draw opacity=1 ][line width=0.75]    (10.93,-3.29) .. controls (6.95,-1.4) and (3.31,-0.3) .. (0,0) .. controls (3.31,0.3) and (6.95,1.4) .. (10.93,3.29)   ;
\draw [color={rgb, 255:red, 208; green, 2; blue, 27 }  ,draw opacity=1 ]   (465.55,231.88) -- (439.17,231.24) -- (433.81,231.11) ;
\draw [shift={(431.81,231.06)}, rotate = 1.4] [color={rgb, 255:red, 208; green, 2; blue, 27 }  ,draw opacity=1 ][line width=0.75]    (10.93,-3.29) .. controls (6.95,-1.4) and (3.31,-0.3) .. (0,0) .. controls (3.31,0.3) and (6.95,1.4) .. (10.93,3.29)   ;
\draw [color={rgb, 255:red, 74; green, 144; blue, 226 }  ,draw opacity=1 ]   (478.11,193.5) -- (479.17,225.77) ;
\draw [shift={(479.23,227.77)}, rotate = 268.12] [color={rgb, 255:red, 74; green, 144; blue, 226 }  ,draw opacity=1 ][line width=0.75]    (10.93,-3.29) .. controls (6.95,-1.4) and (3.31,-0.3) .. (0,0) .. controls (3.31,0.3) and (6.95,1.4) .. (10.93,3.29)   ;
\draw    (367.97,91.34) .. controls (407.18,89.7) and (430.9,100.38) .. (436.37,125.04) ;
\draw    (471.03,189.96) .. controls (485.62,211.33) and (478.32,243.38) .. (424.51,225.3) ;
\draw    (436.37,125.04) .. controls (447.31,168.6) and (469.2,184.21) .. (471.03,189.96) ;
\draw [color={rgb, 255:red, 208; green, 2; blue, 27 }  ,draw opacity=1 ]   (208.15,90.52) -- (243.32,120.46) ;
\draw [shift={(244.84,121.75)}, rotate = 220.4] [color={rgb, 255:red, 208; green, 2; blue, 27 }  ,draw opacity=1 ][line width=0.75]    (10.93,-3.29) .. controls (6.95,-1.4) and (3.31,-0.3) .. (0,0) .. controls (3.31,0.3) and (6.95,1.4) .. (10.93,3.29)   ;
\draw [color={rgb, 255:red, 0; green, 0; blue, 0 }  ,draw opacity=1 ] [dash pattern={on 0.84pt off 2.51pt}]  (236.64,171.88) -- (265.18,195.27) ;
\draw [shift={(266.73,196.54)}, rotate = 219.32] [color={rgb, 255:red, 0; green, 0; blue, 0 }  ,draw opacity=1 ][line width=0.75]    (10.93,-3.29) .. controls (6.95,-1.4) and (3.31,-0.3) .. (0,0) .. controls (3.31,0.3) and (6.95,1.4) .. (10.93,3.29)   ;
\draw    (168.23,92.17) .. controls (207.45,90.52) and (231.16,101.21) .. (236.64,125.86) ;
\draw    (271.29,190.79) .. controls (285.88,212.15) and (278.59,244.21) .. (224.78,226.13) ;
\draw    (236.64,125.86) .. controls (240.75,142.25) and (224.69,159.16) .. (230.25,168.6) .. controls (235.82,178.04) and (256.7,164.49) .. (271.29,190.79) ;
\draw [color={rgb, 255:red, 208; green, 2; blue, 27 }  ,draw opacity=1 ]   (407.88,89.7) -- (443.05,119.63) ;
\draw [shift={(444.58,120.93)}, rotate = 220.4] [color={rgb, 255:red, 208; green, 2; blue, 27 }  ,draw opacity=1 ][line width=0.75]    (10.93,-3.29) .. controls (6.95,-1.4) and (3.31,-0.3) .. (0,0) .. controls (3.31,0.3) and (6.95,1.4) .. (10.93,3.29)   ;
\draw [color={rgb, 255:red, 74; green, 144; blue, 226 }  ,draw opacity=1 ]   (278.38,195.14) -- (279.43,227.41) ;
\draw [shift={(279.5,229.41)}, rotate = 268.12] [color={rgb, 255:red, 74; green, 144; blue, 226 }  ,draw opacity=1 ][line width=0.75]    (10.93,-3.29) .. controls (6.95,-1.4) and (3.31,-0.3) .. (0,0) .. controls (3.31,0.3) and (6.95,1.4) .. (10.93,3.29)   ;
\draw [color={rgb, 255:red, 208; green, 2; blue, 27 }  ,draw opacity=1 ]   (264.91,232.7) -- (238.53,232.06) -- (233.16,231.93) ;
\draw [shift={(231.16,231.88)}, rotate = 1.4] [color={rgb, 255:red, 208; green, 2; blue, 27 }  ,draw opacity=1 ][line width=0.75]    (10.93,-3.29) .. controls (6.95,-1.4) and (3.31,-0.3) .. (0,0) .. controls (3.31,0.3) and (6.95,1.4) .. (10.93,3.29)   ;
\draw [color={rgb, 255:red, 0; green, 0; blue, 0 }  ,draw opacity=1 ] [dash pattern={on 0.84pt off 2.51pt}]  (448.22,156.27) -- (476.77,179.66) ;
\draw [shift={(478.32,180.92)}, rotate = 219.32] [color={rgb, 255:red, 0; green, 0; blue, 0 }  ,draw opacity=1 ][line width=0.75]    (10.93,-3.29) .. controls (6.95,-1.4) and (3.31,-0.3) .. (0,0) .. controls (3.31,0.3) and (6.95,1.4) .. (10.93,3.29)   ;

\draw (80,210) node [anchor=north west][inner sep=0.75pt]  [font=\footnotesize,color={rgb, 255:red, 208; green, 2; blue, 27 }  ,opacity=1 ] [align=left] {$\ecx$};
\draw (84,153) node [anchor=north west][inner sep=0.75pt]  [font=\footnotesize,color={rgb, 255:red, 208; green, 2; blue, 27 }  ,opacity=1 ] [align=left] {$\hcx$};
\draw (38,165) node [anchor=north west][inner sep=0.75pt]  [font=\footnotesize,color={rgb, 255:red, 74; green, 144; blue, 226 }  ,opacity=1 ] [align=left] {$\ecx$};
\draw (200,250) node [anchor=north west][inner sep=0.75pt]   [align=left] {The curve $b$};
\draw (50,250) node [anchor=north west][inner sep=0.75pt]   [align=left] {$\Rr(\Lambda^+,\Lambda^-)$};
\draw (400,250) node [anchor=north west][inner sep=0.75pt]   [align=left] {The curve $a$};
\end{tikzpicture}
\caption{Example of $\Lambda^-\leq \Lambda^+$ for one curve $a$ but not for another curve $b$. Here $\Lambda^+=\hcx_{1,-1}^{(1)}\ecx_{-1,0}^{(2)}$ and $\Lambda^-=\ecx_{0,-1}^{(2)}$. They satisfy $\Lambda^-\leq_b \Lambda^+$ but not $\Lambda^-\leq_a\Lambda^+$. We draw one slice class $\sigma(s)$ (the doted vector) with $b'(s)\times \sigma(s)<0$, we have $a'(s)\times \sigma(s)\geq 0$ for all $s$. The order $\Lambda^-\leq \Lambda^+$ holds provided that the tangent line has slope greater than $-1$ on the concave part of the curve.}
\label{fig positivity pour b et pas pour a}
\end{figure}
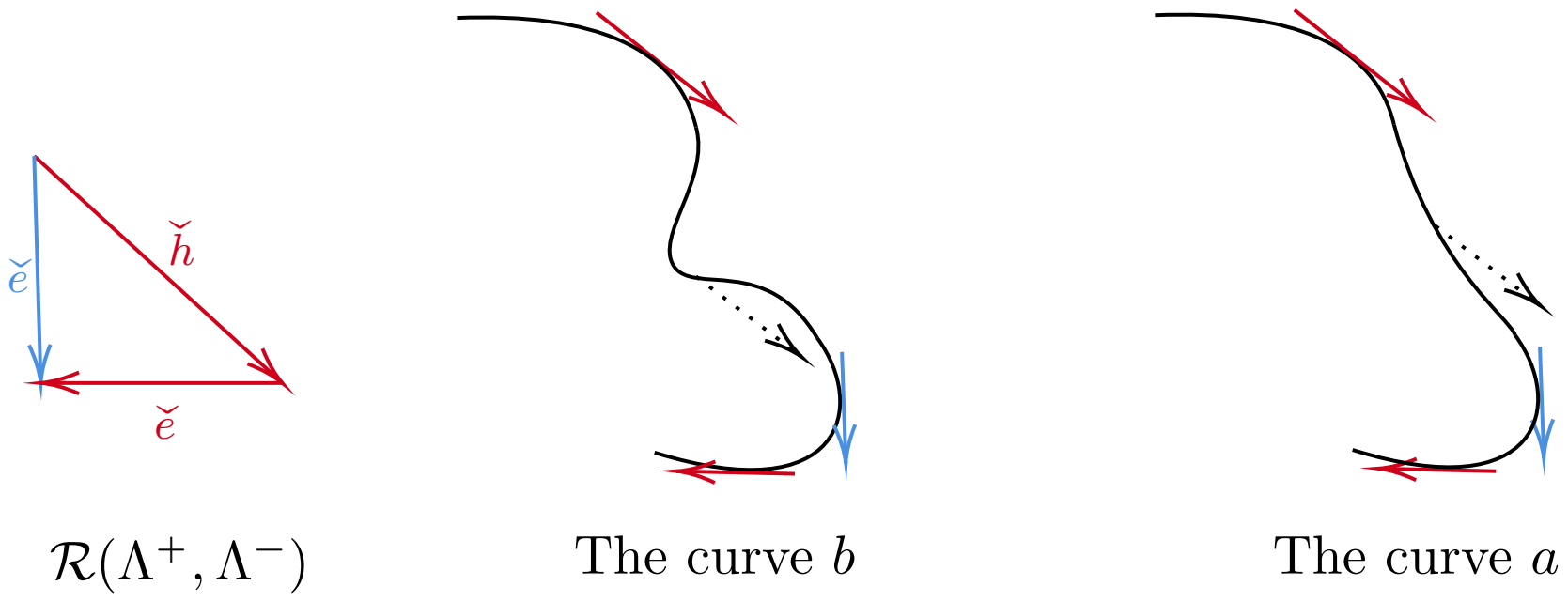 
\paragraph{The Nesting condition for $ECC(\Omega)$.}
If $\Lambda^+,\Lambda^-$ are two generators of $ECC(\Omega)$, they could satisfy $[\Lambda^+]\neq[\Lambda^-]$, we have to adapt the slice class. To do so, consider the two following integers \begin{align*}
&x=x(\Lambda^+,\Lambda^-):=x(\Lambda^+)- x(\Lambda^-) & y=y(\Lambda^+,\Lambda^-):= y(\Lambda^+)- y(\Lambda^-).
\end{align*} 
For $z=x,y$, denote by $z=z^+-z^-$ with $z^+,z^-\geq 0$ and one of $z^+,z^-$ is zero. We define two extended paths $\widetilde{\Lambda^+},\widetilde{\Lambda^-}$ admissible for the total boundary $\p \Omega$ of the domain $\Omega$. 
\begin{definition}
\label{definition extended paths}
For any pair of paths $(\Lambda^+,\Lambda^-)\in ECC(\Omega)^2$, the two \textit{extended paths} $\widetilde{\Lambda^+}$ and $\widetilde{\Lambda^-}$ are defined by
\begin{align*}
&\widetilde{\Lambda^+} = \ecx_{0,y^+}\,\Lambda^+ \, \ecx_{-x^+,0}
&\widetilde{\Lambda^-} = \ecx_{0,y^-}\,\Lambda^- \, \ecx_{-x^-,0}.
\end{align*}
About the indices:
\begin{itemize}

\item $\ecx_{0,y(\Lambda^+)}$ has index $1$ and $\ecx_{-x(\Lambda^+),0}$ has index $\ncx(\p \Omega)$.

\item If $\rhocv$ has index $i\in[1,\ncv(\p_+ \Omega)]$ in $\Lambda^\pm$, its index in $\widetilde{\Lambda^\pm}$ is $i\in[1,\ncv(\p \Omega)]$. 

\item If $\rhocx$ has index $i\in[1,\ncx(\p_+\Omega)]$ in $\Lambda^\pm$, its index in $\displaystyle{\widetilde{\Lambda^\pm}}$ is $i+1\in [2,\ncx(\p \Omega)-1]$. 

\item If $\rhocx$ has index $I$ in $\Lambda^\pm$, its index in $\widetilde{\Lambda^\pm}$ is $1$; if $\rhocx$ has index $II$ in $\Lambda^\pm$, its index in $\widetilde{\Lambda^\pm}$ is $\ncx(\p \Omega)$.
\end{itemize}
The edges $\ecx_{0,y^\pm}$ and $\ecx_{-x^\pm,0}$ are \textit{virtual edges}, and the decorated region associated with $\Lambda^+$ and $\Lambda^-$ is defined by $\Rr(\Lambda^+,\Lambda^-):=\Rr\big(\widetilde{\Lambda^+},\widetilde{\Lambda^-}\big)$.
\end{definition}
The region is well defined because $\widetilde{\Lambda^+}$ and $\widetilde{\Lambda^-}$ both have the homology class \[\Gamma(\Lambda^+,\Lambda^-):=[\widetilde{\Lambda^+}]=[\widetilde{\Lambda^-}]=(x^+,y^+)+[\Lambda^+]=(x^-,y^-)+[\Lambda^-].\]
We prove in Proposition~\ref{extension a tilde proche} that the paths $\widetilde{\Lambda^+}$ and $\widetilde{\Lambda^-}$ are admissible for $\p \Omega$.
\begin{definition}
\label{def < ECC Omega}
If $\Lambda^+,\Lambda^-$ are two generators of $ECC(\Omega)$, the Nesting condition $\Lambda^-\leq_\Omega\Lambda^+$ is defined by $\widetilde{\Lambda^-}\leq_{\Omega}\widetilde{\Lambda^+}$.
\end{definition}
Since the curve $\p \Omega$ is never smooth, we always consider a nice smooth approximation $\tilde{a}$ of $\p \Omega$ as in Definition~\ref{inflectednice smooth approximation}. The paths $\Lambda_{\theta_1}^{m_1}$ and $\Lambda_{\theta_2}^{m_2}$ now have edges with positions on the first and the last convex part of $\tilde{a}$, respectively.
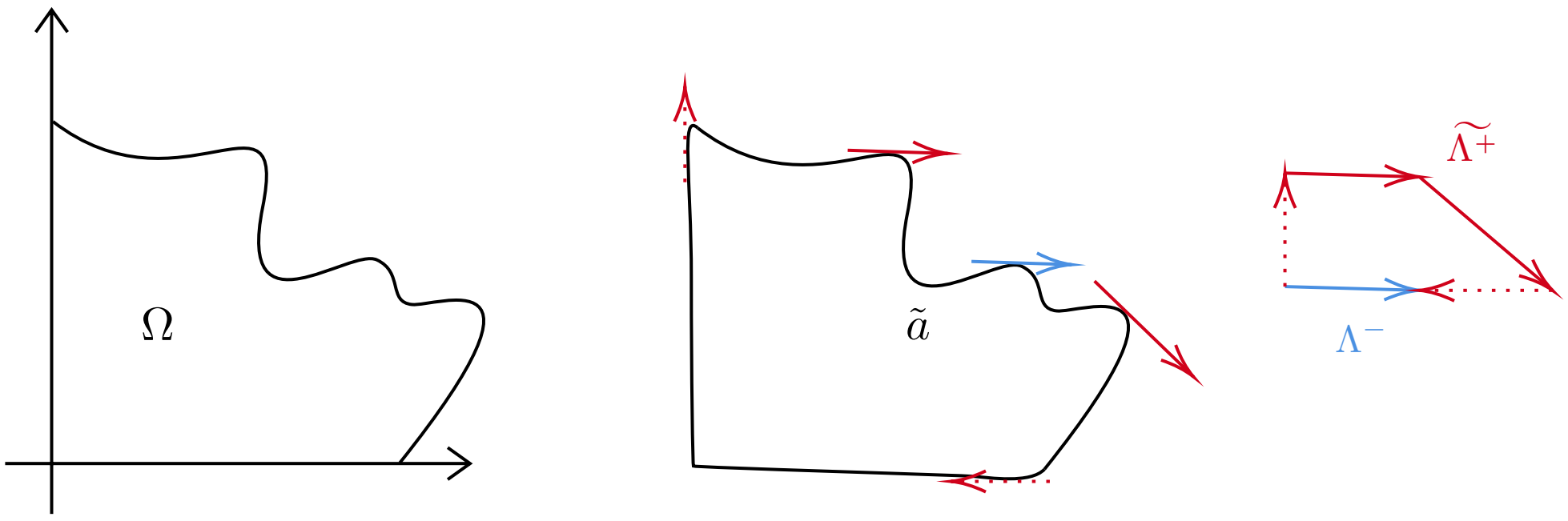
\begin{figure}[H]\centering

\tikzset{every picture/.style={line width=0.75pt}} 

\begin{tikzpicture}[x=0.75pt,y=0.75pt,yscale=-1,xscale=1]

\draw  (50,149.2) -- (195.67,149.2)(64.57,6.97) -- (64.57,165) (188.67,144.2) -- (195.67,149.2) -- (188.67,154.2) (59.57,13.97) -- (64.57,6.97) -- (69.57,13.97)  ;
\draw    (267,44) .. controls (261.5,39) and (265,59) .. (265,91) .. controls (265,123) and (265.43,149.5) .. (265.67,149.97) .. controls (265.9,150.44) and (349.33,152.83) .. (353.73,153.23) .. controls (358.13,153.63) and (371.33,155.63) .. (375.67,150.97) ;
\draw    (267,44) .. controls (306.67,74.7) and (340.88,29.58) .. (332.67,70.97) .. controls (324.45,112.35) and (359.93,83.41) .. (368.45,87.35) .. controls (376.97,91.29) and (371.74,100.54) .. (379.45,101.35) .. controls (387.16,102.16) and (428.13,85.23) .. (375.67,150.97) ;
\draw [color={rgb, 255:red, 208; green, 2; blue, 27 }  ,draw opacity=1 ]   (451,58.16) -- (491.13,59.29) ;
\draw [shift={(493.13,59.34)}, rotate = 181.61] [color={rgb, 255:red, 208; green, 2; blue, 27 }  ,draw opacity=1 ][line width=0.75]    (10.93,-3.29) .. controls (6.95,-1.4) and (3.31,-0.3) .. (0,0) .. controls (3.31,0.3) and (6.95,1.4) .. (10.93,3.29)   ;
\draw [color={rgb, 255:red, 208; green, 2; blue, 27 }  ,draw opacity=1 ]   (493.13,59.34) -- (533.3,93.62) ;
\draw [shift={(534.82,94.91)}, rotate = 220.48] [color={rgb, 255:red, 208; green, 2; blue, 27 }  ,draw opacity=1 ][line width=0.75]    (10.93,-3.29) .. controls (6.95,-1.4) and (3.31,-0.3) .. (0,0) .. controls (3.31,0.3) and (6.95,1.4) .. (10.93,3.29)   ;
\draw [color={rgb, 255:red, 74; green, 144; blue, 226 }  ,draw opacity=1 ]   (451,93.73) -- (491.13,94.86) ;
\draw [shift={(493.13,94.91)}, rotate = 181.61] [color={rgb, 255:red, 74; green, 144; blue, 226 }  ,draw opacity=1 ][line width=0.75]    (10.93,-3.29) .. controls (6.95,-1.4) and (3.31,-0.3) .. (0,0) .. controls (3.31,0.3) and (6.95,1.4) .. (10.93,3.29)   ;
\draw [color={rgb, 255:red, 208; green, 2; blue, 27 }  ,draw opacity=1 ] [dash pattern={on 0.84pt off 2.51pt}]  (451,93.73) -- (451,60.16) ;
\draw [shift={(451,58.16)}, rotate = 90] [color={rgb, 255:red, 208; green, 2; blue, 27 }  ,draw opacity=1 ][line width=0.75]    (10.93,-3.29) .. controls (6.95,-1.4) and (3.31,-0.3) .. (0,0) .. controls (3.31,0.3) and (6.95,1.4) .. (10.93,3.29)   ;
\draw [color={rgb, 255:red, 208; green, 2; blue, 27 }  ,draw opacity=1 ] [dash pattern={on 0.84pt off 2.51pt}]  (534.82,94.91) -- (495.13,94.91) ;
\draw [shift={(493.13,94.91)}, rotate = 360] [color={rgb, 255:red, 208; green, 2; blue, 27 }  ,draw opacity=1 ][line width=0.75]    (10.93,-3.29) .. controls (6.95,-1.4) and (3.31,-0.3) .. (0,0) .. controls (3.31,0.3) and (6.95,1.4) .. (10.93,3.29)   ;
\draw [color={rgb, 255:red, 208; green, 2; blue, 27 }  ,draw opacity=1 ]   (314,51) -- (343.33,51.94) ;
\draw [shift={(345.33,52)}, rotate = 181.83] [color={rgb, 255:red, 208; green, 2; blue, 27 }  ,draw opacity=1 ][line width=0.75]    (10.93,-3.29) .. controls (6.95,-1.4) and (3.31,-0.3) .. (0,0) .. controls (3.31,0.3) and (6.95,1.4) .. (10.93,3.29)   ;
\draw [color={rgb, 255:red, 208; green, 2; blue, 27 }  ,draw opacity=1 ]   (391.33,92) -- (420.9,120.61) ;
\draw [shift={(422.33,122)}, rotate = 224.06] [color={rgb, 255:red, 208; green, 2; blue, 27 }  ,draw opacity=1 ][line width=0.75]    (10.93,-3.29) .. controls (6.95,-1.4) and (3.31,-0.3) .. (0,0) .. controls (3.31,0.3) and (6.95,1.4) .. (10.93,3.29)   ;
\draw [color={rgb, 255:red, 74; green, 144; blue, 226 }  ,draw opacity=1 ]   (352.78,85.85) -- (382.12,86.79) ;
\draw [shift={(384.12,86.85)}, rotate = 181.83] [color={rgb, 255:red, 74; green, 144; blue, 226 }  ,draw opacity=1 ][line width=0.75]    (10.93,-3.29) .. controls (6.95,-1.4) and (3.31,-0.3) .. (0,0) .. controls (3.31,0.3) and (6.95,1.4) .. (10.93,3.29)   ;
\draw [color={rgb, 255:red, 208; green, 2; blue, 27 }  ,draw opacity=1 ] [dash pattern={on 0.84pt off 2.51pt}]  (263,61) -- (263,33) ;
\draw [shift={(263,31)}, rotate = 90] [color={rgb, 255:red, 208; green, 2; blue, 27 }  ,draw opacity=1 ][line width=0.75]    (10.93,-3.29) .. controls (6.95,-1.4) and (3.31,-0.3) .. (0,0) .. controls (3.31,0.3) and (6.95,1.4) .. (10.93,3.29)   ;
\draw [color={rgb, 255:red, 208; green, 2; blue, 27 }  ,draw opacity=1 ] [dash pattern={on 0.84pt off 2.51pt}]  (377.33,154.8) -- (348.33,154.8) ;
\draw [shift={(346.33,154.8)}, rotate = 360] [color={rgb, 255:red, 208; green, 2; blue, 27 }  ,draw opacity=1 ][line width=0.75]    (10.93,-3.29) .. controls (6.95,-1.4) and (3.31,-0.3) .. (0,0) .. controls (3.31,0.3) and (6.95,1.4) .. (10.93,3.29)   ;
\draw    (65,42) .. controls (104.67,72.7) and (138.88,27.58) .. (130.67,68.97) .. controls (122.45,110.35) and (157.93,81.41) .. (166.45,85.35) .. controls (174.97,89.29) and (169.74,98.54) .. (177.45,99.35) .. controls (185.16,100.16) and (226.13,83.23) .. (173.67,148.97) ;

\draw (91,99) node [anchor=north west][inner sep=0.75pt]   [align=left] {$\Omega$};
\draw (330.67,98.97) node [anchor=north west][inner sep=0.75pt]   [align=left] {$\tilde{a}$};
\draw (500.03,40.49) node [anchor=north west][inner sep=0.75pt]  [font=\footnotesize,color={rgb, 255:red, 208; green, 2; blue, 27 }  ,opacity=1 ] [align=left] {$\widetilde{\Lambda^+}$};
\draw (465.2,102.51) node [anchor=north west][inner sep=0.75pt]  [font=\footnotesize,color={rgb, 255:red, 74; green, 144; blue, 226 }  ,opacity=1 ] [align=left] {$\Lambda^-$};

\end{tikzpicture}
\caption{A nice smooth approximation of $\p \Omega$ and two extended paths. Here $\Lambda^+=\rhocx_{1,0}\rhocx_{1,-1}$ and $\Lambda^-=\rhocx_{1,0}$, then $\widetilde{\Lambda^+} = \ecx_{0,1}\Lambda^+ \ecx_{-1,0}$ and $\widetilde{\Lambda^-} =\Lambda^-$. The doted arrows correspond to the virtual edges $\ecx_{0,1}$ and $\ecx_{-1,0}$, with $x^+=y^+=1$.}
\end{figure}

\begin{lemma}
\label{lemma x-=y-=0}
If $\Lambda^-\leq_\Omega\Lambda^+$, then $x^-=y^-=0$.
\end{lemma}
\begin{proof}
Suppose that $y^->0$, then $y^+=0$. Choose a nice approximation $\tilde{a}$ and consider $s(\rhocx_{0,1})$ the position of $\rhocx_{0,1}$, then for $s$ slightly bigger than $s(\rhocx_{0,1})$ we have $\sigma(s)=(0,-y^-)$. The curve $\tilde{a}$ is convex near $s(\rhocx_{0,1})$, we obtain $a'(s)\times \sigma(s)<0$, which contradicts the assumption $\Lambda^-\leq_\Omega\Lambda^+$, and $y^-=0$. It follows from a similar argument near the position $s(\rhocx_{-1,0})$ that $x^-=0$. 
\end{proof}
\subsection{Combinatorial differential $\delta$}
The combinatorial differential targets specific parts of a path; we now clarify what we meant by ``up to identifying matching edges'' in the overwiew.
\begin{definition}
We say that two decorated paths $\Lambda^+$ and $\Lambda^-$ are \textit{internally disjont up to trivial regions} if there exist four decorated paths $\Gamma,\Delta,\Lambda_0^+,\Lambda_0^-$, such that \[\Lambda^+=\Gamma\Lambda_0^+\Delta \;\;\;\;\;\;\;\;\;\;\; \Lambda^-=\Gamma\Lambda_0^-\Delta,\] where $\Lambda_0^+$ and $\Lambda_0^-$ are \textit{internally disjoint}, meaning that they share no vertex except possibly at their endpoints.
\end{definition}
The next quantity describes the geometric aspect of the differential. 
\begin{definition}
\label{definition L(lamnda+,lambda-)}
If $(\Lambda^+,\Lambda^-)$ is a pair of decorated paths, consider the quantity \[\Lr(\Lambda^+,\Lambda^-)=i(\Lambda^+,\Lambda^-)+\rhocx(\Lambda^+)+\rhocv(\Lambda^-)-1+x(\Lambda^+,\Lambda^-)+y(\Lambda^+,\Lambda^-).\]
where $i(\Lambda^+,\Lambda^-)$ counts the lattice points in the interior of $\Rr(\Lambda^+,\Lambda^-)$.
\end{definition}
If $\Lambda^+,\Lambda^-$ are internally disjoint and $\Lambda^-\leq \Lambda^+$, they delimite a unique region $\Rr(\Lambda^+,\Lambda^-)$ with connected interior, and $\Lr(\Lambda^+,\Lambda^-)$ counts the lattice points in this region, including the points on the axes and on $\Lambda^+,\Lambda^-$ that are:
\begin{itemize}[label=$\cdot$]
\item in the interior or at the end of a convex edge of $\Lambda^+$, without being at the end of a convex edge of $\Lambda^-$.
\item in the interior or at the end of a concave edge of $\Lambda^-$, without being at the end of a concave edge of $\Lambda^+$.
\item on one axis without being on both paths $\Lambda^+,\Lambda^-$ simultaneously. 
\end{itemize}
\begin{remark}
If $\Lambda^+$ and $\Lambda^-$ are internally disjoint and $\Lambda^-\leq \Lambda^+$, then it follows from the Pick's formula that \[I\big( \Rr(\Lambda^+,\Lambda^-)\big)=2\Lr(\Lambda^+,\Lambda^-)-\big(H(\Lambda^+)-H(\Lambda^-)\big).\]
\end{remark}

\begin{definition}
\label{combinatorial differential}
If $X_\Omega$ is a piecewise smooth star-shaped toric domain, and $\Lambda^+\in ECC(\Omega)$ is a generator, then $\delta \Lambda^+$ is the sum of all generators $\Lambda^-\in ECC(\Omega)$ such that, up to trivial regions the paths $\Lambda^+$ and $\Lambda^-$ are internally disjoint, and satisfy the following conditions:
\[\begin{array}{llllll}
&(Nesting)& &\Lambda^-&\leq_\Omega &\Lambda^+ \\
&(Geometry)& &\Lr(\Lambda^+,\Lambda^-)&=&1 \\
&(Label)& &H(\Lambda^+)-H(\Lambda^-)&=&1
\end{array}\]
\end{definition}

\begin{remark}
The domain $\Omega$ only appears in the Nesting condition, which envolves the positions of the edges. The Geometry and Label conditions are purely combinatorial and do not depend on the curve.
\end{remark}

We show in Section~\ref{section positive decorated regions} that if $\langle \delta \Lambda^+,\Lambda^-\rangle \neq 0$ and $\Rr(\Lambda^+,\Lambda^-)$ is not a local bigon, then $\rhocx(\Lambda^+)+\rhocx(\Lambda^-)\geq 2$  and $x(\Lambda^+,\Lambda^-),y(\Lambda^+,\Lambda^-)\geq 0$; we deduce that $\langle \delta \Lambda^+,\Lambda^-\rangle \neq 0$ implies $i(\Lambda^+,\Lambda^-)=0$ and $x(\Lambda^+,\Lambda^-)+y(\Lambda^+,\Lambda^-)\leq 1$.
\begin{example}
\label{example computation delta hcxecvecv}
If $\Lambda^+=\hcx_{1,-1}\ecv_{1,-2}\ecv_{2,-1}$ as in Figure~\ref{figure 2 example of delta} (we do not specify the indices since the curve has only one convex and concave part), then\[\delta(\Lambda^+)=\ecx_{1,0}\ecv_{1,-2}\ecv_{2,-1} + \ecv_{2,-3}\ecv_{2,-1} + \hcx_{1,-1}\ecv_{1,-2}\hcv_{1,-1}.\]
For example, up to a trivial region for $\ecv_{2,-1}$, \[\langle \delta(\Lambda^+),\ecv_{2,-3}\ecv_{2,-1}\rangle=\langle \delta(\hcx_{1,-1}\ecv_{1,-2}),\ecv_{2,-3}\rangle \neq 0.\] Indeed, we have $\ecv_{2,-3}\leq \hcx_{1,-1}\ecv_{1,-2}$, and
\begin{itemize}
\item $\Lr(\hcx_{1,-1}\ecv_{1,-2};\ecv_{2,-3})=1$: it corresponds to rounding the end of $\hcx_{1,-2}$.
\item $H(\hcx_{1,-1}\ecv_{1,-2})=1$ ; $H(\ecv_{2,-3})=0$.
\end{itemize}
\end{example}

The definition of $\delta$ for $ECC(a,\Gamma)$ is similar to the one for $ECC(\Omega)$ with paths of the same homology class.

\begin{definition}
\label{combinatorial differential}
If $\Lambda^+\in ECC(a,\Gamma)$ is a generator, then $\delta \Lambda^+$ is the sum of all generators $\Lambda^-\in ECC(a,\Gamma)$ such that, up to trivial regions the paths $\Lambda^+$ and $\Lambda^-$ are internally disjoint, and satisfy the following conditions:
\[\begin{array}{llllll}
&(Nesting)& &\Lambda^-&\leq_a &\Lambda^+. \\
&(Geometry)& &\Lr(\Lambda^+,\Lambda^-)&=&1. \\
&(Label)& &H(\Lambda^+)-H(\Lambda^-)&=&1.
\end{array}\]
\end{definition}
Here, $\Lr(\Lambda^+,\Lambda^-)=i(\Lambda^+,\Lambda^-)+\rhocx(\Lambda^+)+\rhocv(\Lambda^-)-1$.\\

The inclusion in $\T^3$ in Section~\ref{section inclusion T3} is based on the following correspondence.
\begin{proposition}
For any pairs of generators $(\Lambda^+,\Lambda^-)\in ECC(\Omega)^2$, we have \[\langle \delta \Lambda^+,\Lambda^-\rangle =\langle \delta \widetilde{\Lambda^+},\widetilde{\Lambda^-}\rangle \] where the right-hand side is computed in $ECC\big(\p \Omega,\Gamma(\Lambda^+,\Lambda^-)\big)$.
\end{proposition}
\begin{proof}
Since the virtual edges $\ecx_{0,y^\pm}$, $\ecx_{-x^\pm,0}$ have label `$e$', it gives $H(\Lambda^\pm)=H\big(\widetilde{\Lambda^\pm}\big)$. The Nesting condition $\widetilde{\Lambda^-}\leq \widetilde{\Lambda^+}$ implies $x^-=y^-=0$ by Lemma~\ref{lemma x-=y-=0}, we obtain $\Lr(\Lambda^+,\Lambda^-)=\Lr(\widetilde{\Lambda^+},\widetilde{\Lambda^-})$ from the equality \[x(\Lambda^+,\Lambda^-)+y(\Lambda^+,\Lambda^-)=\rhocx(\ecx_{0,y^+})+\rhocx(\ecx_{-x^+,0}).\]
\end{proof}

\begin{proposition}
The differential $\delta$ makes $\big(ECC(\Omega),\delta\big)$ and $\big(ECC(a,\Gamma),\delta)\big)$ two filtered chain complexes.
\end{proposition}
\begin{proof}
Let $\Lambda^+,\Lambda^-$ be two decorated paths in $ECC(\Omega)$ or $ECC(a,\Gamma)$ such that $\langle \delta \Lambda^+,\Lambda^- \rangle \neq 0$. Up to trivial regions we can suppose that these two paths are internally disjoint. It follows from $\Lambda^-\leq \Lambda^+$ that  \[I(\Lambda^+)-I(\Lambda^-)=I\big(\Rr(\Lambda^+,\Lambda^-)\big)=2\Lr(\Lambda^+,\Lambda^-)-\big(H(\Lambda^+)-H(\Lambda^-)\big)=1.\]
The differential $\delta$ preserves the filtration, the condition $\Lambda^-\leq \Lambda^+$ ensures $\A_a(\Lambda^+)\geq \A_a(\Lambda^-)$. Finally, $\delta^2=0$ follows from the correspondence $\delta=\p$ Theorem~\ref{theorem a x T2},Theorem~\ref{theorem isomorphism chain complex toric domain} and from $\p^2=0$. The proof of $\delta^2=0$ could be done by hand similarly to \cite{ECHofT3}, we give such an example in Example~\ref{example delta^2=0}.
\end{proof}

\begin{example}
\label{example delta^2=0}
We prove $\delta^2(\Lambda^+)=0$ for $\Lambda^+=\hcx_{1-,1}\ecv_{1,2}\ecv_{2,-1}$ as in Figure~\ref{figure 2 example of delta}. Similarly to Example~\ref{example computation delta hcxecvecv}, we have \[\delta(\Lambda^+)=\ecx_{1,0}\ecv_{1,-2}\ecv_{2,-1} + \ecv_{2,-3}\ecv_{2,-1} + \hcx_{1,-1}\ecv_{1,-2}\hcv_{1,-1}, \]
then $\delta^2(\Lambda^+)=0$ follows from the following computations
\begin{align*}
\delta(\ecx_{1,0}\ecv_{1,-2}\ecv_{2,-1})&=\ecx_{1,-1}\hcv_{1,-1}\ecv_{2,-1}+\ecx_{1,0}\ecv_{1,-2}\hcv_{1,-1}. \\
\delta(\ecv_{2,-3}\ecv_{2,-1})&=\ecx_{1,-1}\hcv_{1,-1}\ecv_{2,-1}+\ecv_{2,-3}\hcv_{1,-1}.\\
\delta(\hcx_{1,-1}\ecv_{1,-2}\hcv_{1,-1})&=\ecx_{1,-0}\ecv_{1,-2}\hcv_{1,-1}+\ecv_{2,-3}\hcv_{1,-1}.
\end{align*}

\end{example}
\subsubsection*{A usefull description of $\delta$.} 
We present another description of the combinatorial differential $\delta$, which is closer to the approach in \cite{KeonECHthesis}. In this paper, we prefer to emphasize the decorated paths to define combinatorial ECH, similarly to \cite{ECHofT3}, rather than the decorated regions.
\begin{definition}
The edge of a decorated region $\Rr(\Lambda^+,\Lambda^-)$ is \textit{extreme} if its position corresponds to the minimum or the maximum over all positions of edges in $\Lambda^+,\Lambda^-$. An extreme edge is often denoted by $\rho^*$, the \textit{first} and the \textit{last} extreme edge correspond to the minimal and the maximal position, respectively.
\end{definition}
A decorated region $\Rr(\Lambda^+,\Lambda^-)$ that is not a local bigon has at least two different extreme edges.
\begin{proposition}
\label{proposition (a)bcdy}
If $\Lambda^+,\Lambda^-\in ECC(a,\Gamma)$ are two internally disjoint decorated paths satisfying $\Lambda^-\leq_a \Lambda^+$, then $\langle \delta \Lambda^+,\Lambda^-\rangle \neq 0$ if and only if the decorated region $\Rr(\Lambda^+,\Lambda^-)$ has no interior point, exactly two extreme edges without multiplicity, and $\Lambda^+,\Lambda^-$ are obtained from one of the four cases:\\

\begin{tabular}{cccc}

(a) & $\,\,\,\,\,\,\,\,\,\,\,\,\,\,\,\Lambda^+ =\hcx^*\,\pathcv\,\hcx^*$ &\,\,\,\,\,\,\,\,\,\,\,\,\,(b) & \,\,\,\,\,\,\,$\Lambda^+ =\hcx^*\,\pathcv$ \\
  & \,$\Lambda^- =\pathcx$ & \,\,\,\,\,\,\,\,\,\,\,\,\, & \,\,\,\,\,\,\,\,$\Lambda^- =\pathcx \,\hcv^*$ \\\\
  (c) & $\,\,\,\,\,\,\,\,\,\Lambda^+ =\pathcv\,\hcx^*$ &\,\,\,\,\,\,\,\,\,\,\,\,\,(d) & \,$\Lambda^+ =\pathcv$ \\
  &\,\,\,\,\,\, $\Lambda^- =\hcv^*\pathcx$ & \,\,\,\, &\,\,\,\,\,\,\,\,\,\,\,\,\,\, $\Lambda^- =\hcv^*\,\pathcx \,\hcv^*$ \\
\end{tabular}\\\\
after switching one label $h\leftrightarrow e$ (preserving the convexity). 
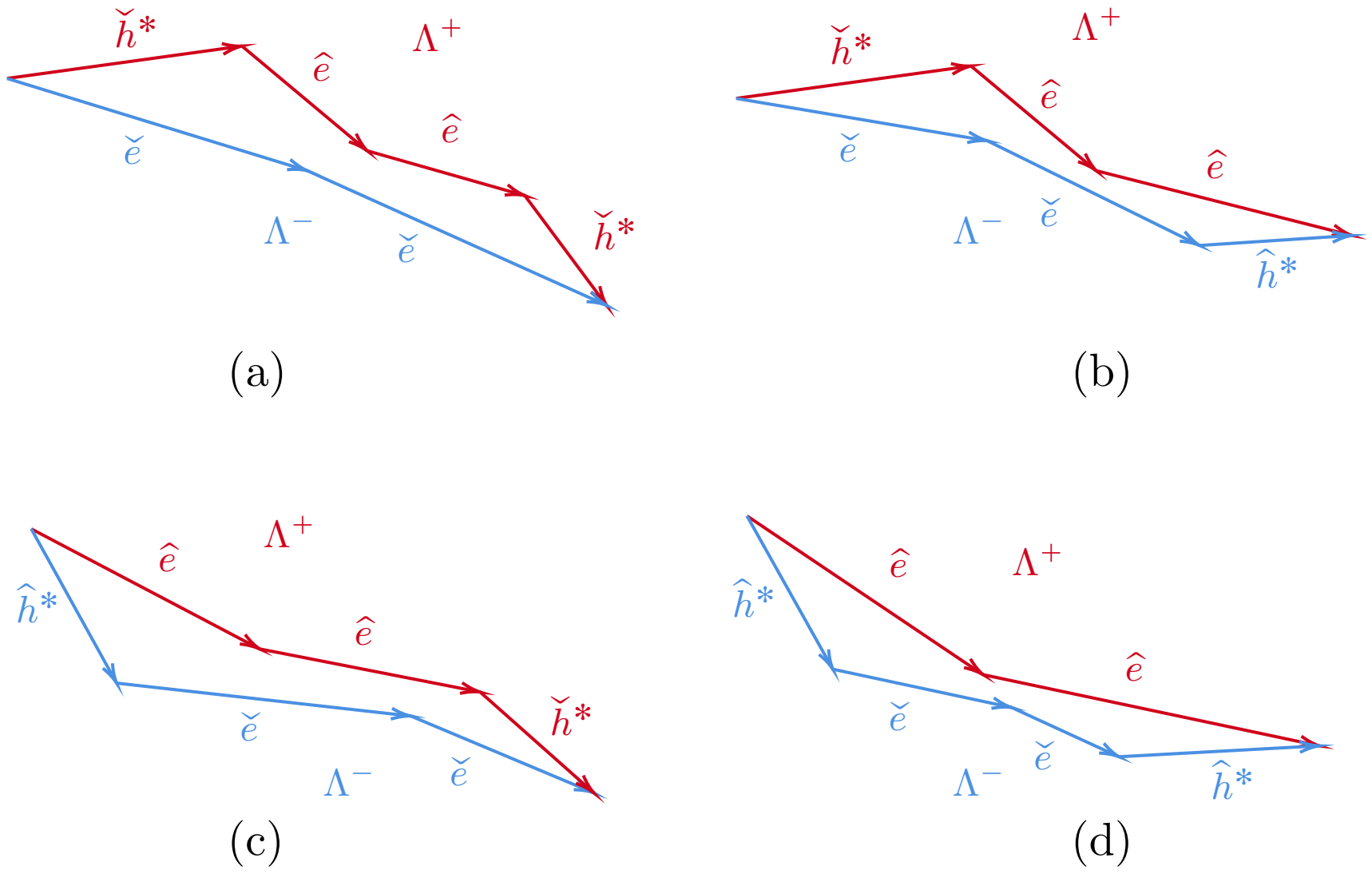
\begin{figure}[h]\centering

\tikzset{every picture/.style={line width=0.75pt}} 

\begin{tikzpicture}[x=0.70pt,y=0.65pt,yscale=-1,xscale=1]

\draw [color={rgb, 255:red, 208; green, 2; blue, 27 }  ,draw opacity=1 ]   (33.44,27.98) -- (110.53,16.54) ;
\draw [shift={(112.51,16.24)}, rotate = 171.55] [color={rgb, 255:red, 208; green, 2; blue, 27 }  ,draw opacity=1 ][line width=0.75]    (6.56,-1.97) .. controls (4.17,-0.84) and (1.99,-0.18) .. (0,0) .. controls (1.99,0.18) and (4.17,0.84) .. (6.56,1.97)   ;
\draw [color={rgb, 255:red, 208; green, 2; blue, 27 }  ,draw opacity=1 ]   (154.64,54.18) -- (205.84,69.85) ;
\draw [shift={(207.75,70.43)}, rotate = 197.02] [color={rgb, 255:red, 208; green, 2; blue, 27 }  ,draw opacity=1 ][line width=0.75]    (6.56,-1.97) .. controls (4.17,-0.84) and (1.99,-0.18) .. (0,0) .. controls (1.99,0.18) and (4.17,0.84) .. (6.56,1.97)   ;
\draw [color={rgb, 255:red, 208; green, 2; blue, 27 }  ,draw opacity=1 ]   (112.51,16.24) -- (153.15,52.84) ;
\draw [shift={(154.64,54.18)}, rotate = 222] [color={rgb, 255:red, 208; green, 2; blue, 27 }  ,draw opacity=1 ][line width=0.75]    (6.56,-1.97) .. controls (4.17,-0.84) and (1.99,-0.18) .. (0,0) .. controls (1.99,0.18) and (4.17,0.84) .. (6.56,1.97)   ;
\draw [color={rgb, 255:red, 208; green, 2; blue, 27 }  ,draw opacity=1 ]   (207.75,70.43) -- (234.09,108.53) ;
\draw [shift={(235.23,110.17)}, rotate = 235.34] [color={rgb, 255:red, 208; green, 2; blue, 27 }  ,draw opacity=1 ][line width=0.75]    (6.56,-1.97) .. controls (4.17,-0.84) and (1.99,-0.18) .. (0,0) .. controls (1.99,0.18) and (4.17,0.84) .. (6.56,1.97)   ;
\draw [color={rgb, 255:red, 74; green, 144; blue, 226 }  ,draw opacity=1 ]   (134.49,61.4) -- (233.43,109.3) ;
\draw [shift={(235.23,110.17)}, rotate = 205.83] [color={rgb, 255:red, 74; green, 144; blue, 226 }  ,draw opacity=1 ][line width=0.75]    (6.56,-1.97) .. controls (4.17,-0.84) and (1.99,-0.18) .. (0,0) .. controls (1.99,0.18) and (4.17,0.84) .. (6.56,1.97)   ;
\draw [color={rgb, 255:red, 74; green, 144; blue, 226 }  ,draw opacity=1 ]   (33.44,27.98) -- (132.59,60.77) ;
\draw [shift={(134.49,61.4)}, rotate = 198.3] [color={rgb, 255:red, 74; green, 144; blue, 226 }  ,draw opacity=1 ][line width=0.75]    (6.56,-1.97) .. controls (4.17,-0.84) and (1.99,-0.18) .. (0,0) .. controls (1.99,0.18) and (4.17,0.84) .. (6.56,1.97)   ;
\draw [color={rgb, 255:red, 208; green, 2; blue, 27 }  ,draw opacity=1 ]   (278.88,35.21) -- (322.84,28.68) -- (355.97,23.76) ;
\draw [shift={(357.95,23.47)}, rotate = 171.55] [color={rgb, 255:red, 208; green, 2; blue, 27 }  ,draw opacity=1 ][line width=0.75]    (6.56,-1.97) .. controls (4.17,-0.84) and (1.99,-0.18) .. (0,0) .. controls (1.99,0.18) and (4.17,0.84) .. (6.56,1.97)   ;
\draw [color={rgb, 255:red, 208; green, 2; blue, 27 }  ,draw opacity=1 ]   (400.08,61.4) -- (484.24,84.36) ;
\draw [shift={(486.17,84.88)}, rotate = 195.26] [color={rgb, 255:red, 208; green, 2; blue, 27 }  ,draw opacity=1 ][line width=0.75]    (6.56,-1.97) .. controls (4.17,-0.84) and (1.99,-0.18) .. (0,0) .. controls (1.99,0.18) and (4.17,0.84) .. (6.56,1.97)   ;
\draw [color={rgb, 255:red, 208; green, 2; blue, 27 }  ,draw opacity=1 ]   (357.95,23.47) -- (398.59,60.06) ;
\draw [shift={(400.08,61.4)}, rotate = 222] [color={rgb, 255:red, 208; green, 2; blue, 27 }  ,draw opacity=1 ][line width=0.75]    (6.56,-1.97) .. controls (4.17,-0.84) and (1.99,-0.18) .. (0,0) .. controls (1.99,0.18) and (4.17,0.84) .. (6.56,1.97)   ;
\draw [color={rgb, 255:red, 74; green, 144; blue, 226 }  ,draw opacity=1 ]   (434.88,88.5) -- (484.17,85.02) ;
\draw [shift={(486.17,84.88)}, rotate = 175.97] [color={rgb, 255:red, 74; green, 144; blue, 226 }  ,draw opacity=1 ][line width=0.75]    (6.56,-1.97) .. controls (4.17,-0.84) and (1.99,-0.18) .. (0,0) .. controls (1.99,0.18) and (4.17,0.84) .. (6.56,1.97)   ;
\draw [color={rgb, 255:red, 74; green, 144; blue, 226 }  ,draw opacity=1 ]   (363.45,50.56) -- (433.11,87.56) ;
\draw [shift={(434.88,88.5)}, rotate = 207.97] [color={rgb, 255:red, 74; green, 144; blue, 226 }  ,draw opacity=1 ][line width=0.75]    (6.56,-1.97) .. controls (4.17,-0.84) and (1.99,-0.18) .. (0,0) .. controls (1.99,0.18) and (4.17,0.84) .. (6.56,1.97)   ;
\draw [color={rgb, 255:red, 74; green, 144; blue, 226 }  ,draw opacity=1 ]   (278.88,35.21) -- (361.48,50.21) ;
\draw [shift={(363.45,50.56)}, rotate = 190.29] [color={rgb, 255:red, 74; green, 144; blue, 226 }  ,draw opacity=1 ][line width=0.75]    (6.56,-1.97) .. controls (4.17,-0.84) and (1.99,-0.18) .. (0,0) .. controls (1.99,0.18) and (4.17,0.84) .. (6.56,1.97)   ;
\draw [color={rgb, 255:red, 208; green, 2; blue, 27 }  ,draw opacity=1 ]   (362,244.02) -- (473.22,269.36) ;
\draw [shift={(475.17,269.8)}, rotate = 192.84] [color={rgb, 255:red, 208; green, 2; blue, 27 }  ,draw opacity=1 ][line width=0.75]    (6.56,-1.97) .. controls (4.17,-0.84) and (1.99,-0.18) .. (0,0) .. controls (1.99,0.18) and (4.17,0.84) .. (6.56,1.97)   ;
\draw [color={rgb, 255:red, 208; green, 2; blue, 27 }  ,draw opacity=1 ]   (282.54,186.5) -- (360.38,242.85) ;
\draw [shift={(362,244.02)}, rotate = 215.9] [color={rgb, 255:red, 208; green, 2; blue, 27 }  ,draw opacity=1 ][line width=0.75]    (6.56,-1.97) .. controls (4.17,-0.84) and (1.99,-0.18) .. (0,0) .. controls (1.99,0.18) and (4.17,0.84) .. (6.56,1.97)   ;
\draw [color={rgb, 255:red, 74; green, 144; blue, 226 }  ,draw opacity=1 ]   (407.75,273.77) -- (473.17,269.92) ;
\draw [shift={(475.17,269.8)}, rotate = 176.63] [color={rgb, 255:red, 74; green, 144; blue, 226 }  ,draw opacity=1 ][line width=0.75]    (6.56,-1.97) .. controls (4.17,-0.84) and (1.99,-0.18) .. (0,0) .. controls (1.99,0.18) and (4.17,0.84) .. (6.56,1.97)   ;
\draw [color={rgb, 255:red, 74; green, 144; blue, 226 }  ,draw opacity=1 ]   (311.43,242.04) -- (369.68,255.47) ;
\draw [shift={(371.63,255.92)}, rotate = 192.99] [color={rgb, 255:red, 74; green, 144; blue, 226 }  ,draw opacity=1 ][line width=0.75]    (6.56,-1.97) .. controls (4.17,-0.84) and (1.99,-0.18) .. (0,0) .. controls (1.99,0.18) and (4.17,0.84) .. (6.56,1.97)   ;
\draw [color={rgb, 255:red, 74; green, 144; blue, 226 }  ,draw opacity=1 ]   (282.54,186.5) -- (310.51,240.26) ;
\draw [shift={(311.43,242.04)}, rotate = 242.51] [color={rgb, 255:red, 74; green, 144; blue, 226 }  ,draw opacity=1 ][line width=0.75]    (6.56,-1.97) .. controls (4.17,-0.84) and (1.99,-0.18) .. (0,0) .. controls (1.99,0.18) and (4.17,0.84) .. (6.56,1.97)   ;
\draw [color={rgb, 255:red, 74; green, 144; blue, 226 }  ,draw opacity=1 ]   (371.63,255.92) -- (405.95,272.89) ;
\draw [shift={(407.75,273.77)}, rotate = 206.3] [color={rgb, 255:red, 74; green, 144; blue, 226 }  ,draw opacity=1 ][line width=0.75]    (6.56,-1.97) .. controls (4.17,-0.84) and (1.99,-0.18) .. (0,0) .. controls (1.99,0.18) and (4.17,0.84) .. (6.56,1.97)   ;
\draw [color={rgb, 255:red, 208; green, 2; blue, 27 }  ,draw opacity=1 ]   (118.4,234.67) -- (190.76,249.91) ;
\draw [shift={(192.72,250.32)}, rotate = 191.89] [color={rgb, 255:red, 208; green, 2; blue, 27 }  ,draw opacity=1 ][line width=0.75]    (6.56,-1.97) .. controls (4.17,-0.84) and (1.99,-0.18) .. (0,0) .. controls (1.99,0.18) and (4.17,0.84) .. (6.56,1.97)   ;
\draw [color={rgb, 255:red, 208; green, 2; blue, 27 }  ,draw opacity=1 ]   (41.6,191.2) -- (116.66,233.68) ;
\draw [shift={(118.4,234.67)}, rotate = 209.51] [color={rgb, 255:red, 208; green, 2; blue, 27 }  ,draw opacity=1 ][line width=0.75]    (6.56,-1.97) .. controls (4.17,-0.84) and (1.99,-0.18) .. (0,0) .. controls (1.99,0.18) and (4.17,0.84) .. (6.56,1.97)   ;
\draw [color={rgb, 255:red, 74; green, 144; blue, 226 }  ,draw opacity=1 ]   (70.32,247.08) -- (167.38,258.77) ;
\draw [shift={(169.36,259.01)}, rotate = 186.87] [color={rgb, 255:red, 74; green, 144; blue, 226 }  ,draw opacity=1 ][line width=0.75]    (6.56,-1.97) .. controls (4.17,-0.84) and (1.99,-0.18) .. (0,0) .. controls (1.99,0.18) and (4.17,0.84) .. (6.56,1.97)   ;
\draw [color={rgb, 255:red, 74; green, 144; blue, 226 }  ,draw opacity=1 ]   (41.6,191.2) -- (69.41,245.3) ;
\draw [shift={(70.32,247.08)}, rotate = 242.8] [color={rgb, 255:red, 74; green, 144; blue, 226 }  ,draw opacity=1 ][line width=0.75]    (6.56,-1.97) .. controls (4.17,-0.84) and (1.99,-0.18) .. (0,0) .. controls (1.99,0.18) and (4.17,0.84) .. (6.56,1.97)   ;
\draw [color={rgb, 255:red, 74; green, 144; blue, 226 }  ,draw opacity=1 ]   (169.36,259.01) -- (229.12,286.01) ;
\draw [shift={(230.94,286.83)}, rotate = 204.31] [color={rgb, 255:red, 74; green, 144; blue, 226 }  ,draw opacity=1 ][line width=0.75]    (6.56,-1.97) .. controls (4.17,-0.84) and (1.99,-0.18) .. (0,0) .. controls (1.99,0.18) and (4.17,0.84) .. (6.56,1.97)   ;
\draw [color={rgb, 255:red, 208; green, 2; blue, 27 }  ,draw opacity=1 ]   (192.72,250.32) -- (229.5,285.45) ;
\draw [shift={(230.94,286.83)}, rotate = 223.69] [color={rgb, 255:red, 208; green, 2; blue, 27 }  ,draw opacity=1 ][line width=0.75]    (6.56,-1.97) .. controls (4.17,-0.84) and (1.99,-0.18) .. (0,0) .. controls (1.99,0.18) and (4.17,0.84) .. (6.56,1.97)   ;

\draw (68.05,1.11) node [anchor=north west][inner sep=0.75pt]  [font=\footnotesize,color={rgb, 255:red, 208; green, 2; blue, 27 }  ,opacity=1 ] [align=left] {$\hcx^*$};
\draw (229.17,74.37) node [anchor=north west][inner sep=0.75pt]  [font=\footnotesize,color={rgb, 255:red, 208; green, 2; blue, 27 }  ,opacity=1 ] [align=left] {$\hcx^*$};
\draw (308.93,7.3) node [anchor=north west][inner sep=0.75pt]  [font=\footnotesize,color={rgb, 255:red, 208; green, 2; blue, 27 }  ,opacity=1 ] [align=left] {$\hcx^*$};
\draw (452.19,88.42) node [anchor=north west][inner sep=0.75pt]  [color={rgb, 255:red, 74; green, 144; blue, 226 }  ,opacity=1 ] [align=left] {{\footnotesize $\hcv^*$}};
\draw (276.01,207.73) node [anchor=north west][inner sep=0.75pt]  [color={rgb, 255:red, 74; green, 144; blue, 226 }  ,opacity=1 ] [align=left] {{\footnotesize $\hcv^*$}};
\draw (437.18,273.62) node [anchor=north west][inner sep=0.75pt]  [color={rgb, 255:red, 74; green, 144; blue, 226 }  ,opacity=1 ] [align=left] {{\footnotesize $\hcv^*$}};
\draw (34.92,209.65) node [anchor=north west][inner sep=0.75pt]  [color={rgb, 255:red, 74; green, 144; blue, 226 }  ,opacity=1 ] [align=left] {{\footnotesize $\hcv^*$}};
\draw (214.66,250.4) node [anchor=north west][inner sep=0.75pt]  [font=\footnotesize,color={rgb, 255:red, 208; green, 2; blue, 27 }  ,opacity=1 ] [align=left] {$\hcx^*$};
\draw (70.98,47.06) node [anchor=north west][inner sep=0.75pt]  [color={rgb, 255:red, 74; green, 144; blue, 226 }  ,opacity=1 ] [align=left] {{\footnotesize $\ecx$}};
\draw (163.23,82.8) node [anchor=north west][inner sep=0.75pt]  [color={rgb, 255:red, 74; green, 144; blue, 226 }  ,opacity=1 ] [align=left] {{\footnotesize $\ecx$}};
\draw (311.93,46.22) node [anchor=north west][inner sep=0.75pt]  [color={rgb, 255:red, 74; green, 144; blue, 226 }  ,opacity=1 ] [align=left] {{\footnotesize $\ecx$}};
\draw (379.51,69.84) node [anchor=north west][inner sep=0.75pt]  [color={rgb, 255:red, 74; green, 144; blue, 226 }  ,opacity=1 ] [align=left] {{\footnotesize $\ecx$}};
\draw (110.24,256.25) node [anchor=north west][inner sep=0.75pt]  [color={rgb, 255:red, 74; green, 144; blue, 226 }  ,opacity=1 ] [align=left] {{\footnotesize $\ecx$}};
\draw (180.91,272.51) node [anchor=north west][inner sep=0.75pt]  [color={rgb, 255:red, 74; green, 144; blue, 226 }  ,opacity=1 ] [align=left] {{\footnotesize $\ecx$}};
\draw (328.64,252.46) node [anchor=north west][inner sep=0.75pt]  [color={rgb, 255:red, 74; green, 144; blue, 226 }  ,opacity=1 ] [align=left] {{\footnotesize $\ecx$}};
\draw (377.46,266.71) node [anchor=north west][inner sep=0.75pt]  [color={rgb, 255:red, 74; green, 144; blue, 226 }  ,opacity=1 ] [align=left] {{\footnotesize $\ecx$}};
\draw (134.63,17) node [anchor=north west][inner sep=0.75pt]  [color={rgb, 255:red, 208; green, 2; blue, 27 }  ,opacity=1 ] [align=left] {{\footnotesize $\ecv$}};
\draw (177.88,39.42) node [anchor=north west][inner sep=0.75pt]  [color={rgb, 255:red, 208; green, 2; blue, 27 }  ,opacity=1 ] [align=left] {{\footnotesize $\ecv$}};
\draw (379.54,26.77) node [anchor=north west][inner sep=0.75pt]  [color={rgb, 255:red, 208; green, 2; blue, 27 }  ,opacity=1 ] [align=left] {{\footnotesize $\ecv$}};
\draw (435.49,52.45) node [anchor=north west][inner sep=0.75pt]  [color={rgb, 255:red, 208; green, 2; blue, 27 }  ,opacity=1 ] [align=left] {{\footnotesize $\ecv$}};
\draw (82.75,194.7) node [anchor=north west][inner sep=0.75pt]  [color={rgb, 255:red, 208; green, 2; blue, 27 }  ,opacity=1 ] [align=left] {{\footnotesize $\ecv$}};
\draw (148.83,221.52) node [anchor=north west][inner sep=0.75pt]  [color={rgb, 255:red, 208; green, 2; blue, 27 }  ,opacity=1 ] [align=left] {{\footnotesize $\ecv$}};
\draw (328.87,196.91) node [anchor=north west][inner sep=0.75pt]  [color={rgb, 255:red, 208; green, 2; blue, 27 }  ,opacity=1 ] [align=left] {{\footnotesize $\ecv$}};
\draw (408.18,234.43) node [anchor=north west][inner sep=0.75pt]  [color={rgb, 255:red, 208; green, 2; blue, 27 }  ,opacity=1 ] [align=left] {{\footnotesize $\ecv$}};
\draw (370.18,194.43) node [anchor=north west][inner sep=0.75pt]  [color={rgb, 255:red, 208; green, 2; blue, 27 }  ,opacity=1 ] [align=left] {{\footnotesize $\Lambda^+$}};
\draw (350.18,274.43) node [anchor=north west][inner sep=0.75pt]  [color={rgb, 255:red, 74; green, 144; blue, 226 }  ,opacity=1 ] [align=left] {{\footnotesize $\Lambda^-$}};
\draw (390.18,0.43) node [anchor=north west][inner sep=0.75pt]  [color={rgb, 255:red, 208; green, 2; blue, 27 }  ,opacity=1 ] [align=left] {{\footnotesize $\Lambda^+$}};
\draw (350.18,74.43) node [anchor=north west][inner sep=0.75pt]  [color={rgb, 255:red, 74; green, 144; blue, 226 }  ,opacity=1 ] [align=left] {{\footnotesize $\Lambda^-$}};
\draw (168.18,4.43) node [anchor=north west][inner sep=0.75pt]  [color={rgb, 255:red, 208; green, 2; blue, 27 }  ,opacity=1 ] [align=left] {{\footnotesize $\Lambda^+$}};
\draw (118.18,74.43) node [anchor=north west][inner sep=0.75pt]  [color={rgb, 255:red, 74; green, 144; blue, 226 }  ,opacity=1 ] [align=left] {{\footnotesize $\Lambda^-$}};
\draw (118.18,184.43) node [anchor=north west][inner sep=0.75pt]  [color={rgb, 255:red, 208; green, 2; blue, 27 }  ,opacity=1 ] [align=left] {{\footnotesize $\Lambda^+$}};
\draw (138.18,274.43) node [anchor=north west][inner sep=0.75pt]  [color={rgb, 255:red, 74; green, 144; blue, 226 }  ,opacity=1 ] [align=left] {{\footnotesize $\Lambda^-$}};

\draw (106,125) node [anchor=north west][inner sep=0.75pt]   [align=left] {(a)};
\draw (390,295) node [anchor=north west][inner sep=0.75pt]   [align=left] {(d)};
\draw (390,125) node [anchor=north west][inner sep=0.75pt]   [align=left] {(b)};
\draw (106,295) node [anchor=north west][inner sep=0.75pt]   [align=left] {(c)};

\end{tikzpicture}
\label{Figure the possibilities a b c d}
\caption{The four cases in Proposition~\ref{proposition (a)bcdy} before the label switch. Cases $(a)$ and $(b)$ correspond to rounding a corner of $\Lambda^+$, cases $(c)$ and $(d)$ correspond to co-rounding a corner of $\Lambda^-$.}
\end{figure}
\end{proposition}
\begin{proof}
Since $\Lambda^-\leq_a\Lambda^+$, the extreme edges of $\Rr(\Lambda^+,\Lambda^-)$ are either convex edges of $\Lambda^+$ or concave edges of $\Lambda^-$ by Proposition~\ref{caracterization of extreme edges}. Now, the Geometry condition $\Lr(\Lambda^+,\Lambda^-)=1$ is equivalent to $\Rr(\Lambda^+,\Lambda^-)$ corresponding to $(a)$, $(b)$, $(c)$ or $(d)$, with no interior point, and two extreme edges without multiplicity. The Label condition $H(\Lambda^+)-H(\Lambda^-)=1$ is equivalent to a label switch $h\leftrightarrow e$ while preserving the convexity.  
\end{proof}
Since $\pathcx$ and $\pathcv$ could have no edge: case $(a)$ could give $\Lambda^+=\hcx^*\ecx^*$ and $\Lambda^-=\ecx$, or $\Lambda^+=\ecx^*\hcx^*$ and $\Lambda^-=Pt$. \\

\begin{figure}[h]
\centering
\tikzset{every picture/.style={line width=0.75pt}} 

\begin{tikzpicture}[x=0.65pt,y=0.50pt,yscale=-1,xscale=1]

\draw [color={rgb, 255:red, 208; green, 2; blue, 27 }  ,draw opacity=1 ]   (71,177.5) -- (145.78,138.43) ;
\draw [shift={(147.55,137.5)}, rotate = 152.41] [color={rgb, 255:red, 208; green, 2; blue, 27 }  ,draw opacity=1 ][line width=0.75]    (10.93,-3.29) .. controls (6.95,-1.4) and (3.31,-0.3) .. (0,0) .. controls (3.31,0.3) and (6.95,1.4) .. (10.93,3.29)   ;
\draw [color={rgb, 255:red, 208; green, 2; blue, 27 }  ,draw opacity=1 ]   (147.55,137.5) -- (227.64,151.16) ;
\draw [shift={(229.61,151.5)}, rotate = 189.68] [color={rgb, 255:red, 208; green, 2; blue, 27 }  ,draw opacity=1 ][line width=0.75]    (10.93,-3.29) .. controls (6.95,-1.4) and (3.31,-0.3) .. (0,0) .. controls (3.31,0.3) and (6.95,1.4) .. (10.93,3.29)   ;
\draw [color={rgb, 255:red, 74; green, 144; blue, 226 }  ,draw opacity=1 ]   (71,177.5) -- (227.64,151.82) ;
\draw [shift={(229.61,151.5)}, rotate = 170.69] [color={rgb, 255:red, 74; green, 144; blue, 226 }  ,draw opacity=1 ][line width=0.75]    (10.93,-3.29) .. controls (6.95,-1.4) and (3.31,-0.3) .. (0,0) .. controls (3.31,0.3) and (6.95,1.4) .. (10.93,3.29)   ;
\draw [color={rgb, 255:red, 208; green, 2; blue, 27 }  ,draw opacity=1 ]   (81.26,247.5) -- (152.67,205.51) ;
\draw [shift={(154.39,204.5)}, rotate = 149.55] [color={rgb, 255:red, 208; green, 2; blue, 27 }  ,draw opacity=1 ][line width=0.75]    (10.93,-3.29) .. controls (6.95,-1.4) and (3.31,-0.3) .. (0,0) .. controls (3.31,0.3) and (6.95,1.4) .. (10.93,3.29)   ;
\draw [color={rgb, 255:red, 208; green, 2; blue, 27 }  ,draw opacity=1 ]   (154.39,204.5) -- (219.64,205.47) ;
\draw [shift={(221.64,205.5)}, rotate = 180.85] [color={rgb, 255:red, 208; green, 2; blue, 27 }  ,draw opacity=1 ][line width=0.75]    (10.93,-3.29) .. controls (6.95,-1.4) and (3.31,-0.3) .. (0,0) .. controls (3.31,0.3) and (6.95,1.4) .. (10.93,3.29)   ;
\draw [color={rgb, 255:red, 74; green, 144; blue, 226 }  ,draw opacity=1 ]   (81.26,247.5) -- (219.72,206.07) ;
\draw [shift={(221.64,205.5)}, rotate = 163.34] [color={rgb, 255:red, 74; green, 144; blue, 226 }  ,draw opacity=1 ][line width=0.75]    (10.93,-3.29) .. controls (6.95,-1.4) and (3.31,-0.3) .. (0,0) .. controls (3.31,0.3) and (6.95,1.4) .. (10.93,3.29)   ;
\draw [color={rgb, 255:red, 74; green, 144; blue, 226 }  ,draw opacity=1 ]   (381.2,149.5) -- (488.08,151.87) ;
\draw [shift={(490.08,151.91)}, rotate = 181.27] [color={rgb, 255:red, 74; green, 144; blue, 226 }  ,draw opacity=1 ][line width=0.75]    (10.93,-3.29) .. controls (6.95,-1.4) and (3.31,-0.3) .. (0,0) .. controls (3.31,0.3) and (6.95,1.4) .. (10.93,3.29)   ;
\draw [color={rgb, 255:red, 74; green, 144; blue, 226 }  ,draw opacity=1 ]   (332.57,121.18) -- (379.47,148.49) ;
\draw [shift={(381.2,149.5)}, rotate = 210.21] [color={rgb, 255:red, 74; green, 144; blue, 226 }  ,draw opacity=1 ][line width=0.75]    (10.93,-3.29) .. controls (6.95,-1.4) and (3.31,-0.3) .. (0,0) .. controls (3.31,0.3) and (6.95,1.4) .. (10.93,3.29)   ;
\draw [color={rgb, 255:red, 74; green, 144; blue, 226 }  ,draw opacity=1 ]   (417.67,242.5) -- (498.34,239) ;
\draw [shift={(500.33,238.91)}, rotate = 177.52] [color={rgb, 255:red, 74; green, 144; blue, 226 }  ,draw opacity=1 ][line width=0.75]    (10.93,-3.29) .. controls (6.95,-1.4) and (3.31,-0.3) .. (0,0) .. controls (3.31,0.3) and (6.95,1.4) .. (10.93,3.29)   ;
\draw [color={rgb, 255:red, 74; green, 144; blue, 226 }  ,draw opacity=1 ]   (342.82,208.18) -- (415.85,241.67) ;
\draw [shift={(417.67,242.5)}, rotate = 204.63] [color={rgb, 255:red, 74; green, 144; blue, 226 }  ,draw opacity=1 ][line width=0.75]    (10.93,-3.29) .. controls (6.95,-1.4) and (3.31,-0.3) .. (0,0) .. controls (3.31,0.3) and (6.95,1.4) .. (10.93,3.29)   ;
\draw [color={rgb, 255:red, 208; green, 2; blue, 27 }  ,draw opacity=1 ]   (342.82,208.18) -- (498.37,238.53) ;
\draw [shift={(500.33,238.91)}, rotate = 191.04] [color={rgb, 255:red, 208; green, 2; blue, 27 }  ,draw opacity=1 ][line width=0.75]    (10.93,-3.29) .. controls (6.95,-1.4) and (3.31,-0.3) .. (0,0) .. controls (3.31,0.3) and (6.95,1.4) .. (10.93,3.29)   ;
\draw [color={rgb, 255:red, 208; green, 2; blue, 27 }  ,draw opacity=1 ]   (70,50.63) -- (141.42,51.48) ;
\draw [shift={(143.42,51.5)}, rotate = 180.68] [color={rgb, 255:red, 208; green, 2; blue, 27 }  ,draw opacity=1 ][line width=0.75]    (10.93,-3.29) .. controls (6.95,-1.4) and (3.31,-0.3) .. (0,0) .. controls (3.31,0.3) and (6.95,1.4) .. (10.93,3.29)   ;
\draw [color={rgb, 255:red, 208; green, 2; blue, 27 }  ,draw opacity=1 ]   (143.42,63.72) -- (72,62.87) ;
\draw [shift={(70,62.84)}, rotate = 0.68] [color={rgb, 255:red, 208; green, 2; blue, 27 }  ,draw opacity=1 ][line width=0.75]    (10.93,-3.29) .. controls (6.95,-1.4) and (3.31,-0.3) .. (0,0) .. controls (3.31,0.3) and (6.95,1.4) .. (10.93,3.29)   ;
\draw [color={rgb, 255:red, 208; green, 2; blue, 27 }  ,draw opacity=1 ]   (243.26,50.39) -- (314.68,51.24) ;
\draw [shift={(316.68,51.26)}, rotate = 180.68] [color={rgb, 255:red, 208; green, 2; blue, 27 }  ,draw opacity=1 ][line width=0.75]    (10.93,-3.29) .. controls (6.95,-1.4) and (3.31,-0.3) .. (0,0) .. controls (3.31,0.3) and (6.95,1.4) .. (10.93,3.29)   ;
\draw [color={rgb, 255:red, 74; green, 144; blue, 226 }  ,draw opacity=1 ]   (243.26,64.35) -- (314.68,65.2) ;
\draw [shift={(316.68,65.23)}, rotate = 180.68] [color={rgb, 255:red, 74; green, 144; blue, 226 }  ,draw opacity=1 ][line width=0.75]    (10.93,-3.29) .. controls (6.95,-1.4) and (3.31,-0.3) .. (0,0) .. controls (3.31,0.3) and (6.95,1.4) .. (10.93,3.29)   ;
\draw [color={rgb, 255:red, 208; green, 2; blue, 27 }  ,draw opacity=1 ]   (415.91,52.14) -- (487.33,52.99) ;
\draw [shift={(489.33,53.01)}, rotate = 180.68] [color={rgb, 255:red, 208; green, 2; blue, 27 }  ,draw opacity=1 ][line width=0.75]    (10.93,-3.29) .. controls (6.95,-1.4) and (3.31,-0.3) .. (0,0) .. controls (3.31,0.3) and (6.95,1.4) .. (10.93,3.29)   ;
\draw [color={rgb, 255:red, 74; green, 144; blue, 226 }  ,draw opacity=1 ]   (415.91,66.1) -- (487.33,66.95) ;
\draw [shift={(489.33,66.97)}, rotate = 180.68] [color={rgb, 255:red, 74; green, 144; blue, 226 }  ,draw opacity=1 ][line width=0.75]    (10.93,-3.29) .. controls (6.95,-1.4) and (3.31,-0.3) .. (0,0) .. controls (3.31,0.3) and (6.95,1.4) .. (10.93,3.29)   ;
\draw [color={rgb, 255:red, 208; green, 2; blue, 27 }  ,draw opacity=1 ]   (78.7,322.26) -- (187.97,303.22) ;
\draw [shift={(189.94,302.87)}, rotate = 170.11] [color={rgb, 255:red, 208; green, 2; blue, 27 }  ,draw opacity=1 ][line width=0.75]    (10.93,-3.29) .. controls (6.95,-1.4) and (3.31,-0.3) .. (0,0) .. controls (3.31,0.3) and (6.95,1.4) .. (10.93,3.29)   ;
\draw [color={rgb, 255:red, 208; green, 2; blue, 27 }  ,draw opacity=1 ]   (189.94,302.87) -- (250.43,331.69) ;
\draw [shift={(252.23,332.55)}, rotate = 205.47] [color={rgb, 255:red, 208; green, 2; blue, 27 }  ,draw opacity=1 ][line width=0.75]    (10.93,-3.29) .. controls (6.95,-1.4) and (3.31,-0.3) .. (0,0) .. controls (3.31,0.3) and (6.95,1.4) .. (10.93,3.29)   ;
\draw [color={rgb, 255:red, 74; green, 144; blue, 226 }  ,draw opacity=1 ]   (78.7,322.26) -- (250.24,332.43) ;
\draw [shift={(252.23,332.55)}, rotate = 183.39] [color={rgb, 255:red, 74; green, 144; blue, 226 }  ,draw opacity=1 ][line width=0.75]    (10.93,-3.29) .. controls (6.95,-1.4) and (3.31,-0.3) .. (0,0) .. controls (3.31,0.3) and (6.95,1.4) .. (10.93,3.29)   ;
\draw [color={rgb, 255:red, 208; green, 2; blue, 27 }  ,draw opacity=1 ]   (80.83,413.38) -- (167.37,406.77) ;
\draw [shift={(169.36,406.62)}, rotate = 175.63] [color={rgb, 255:red, 208; green, 2; blue, 27 }  ,draw opacity=1 ][line width=0.75]    (10.93,-3.29) .. controls (6.95,-1.4) and (3.31,-0.3) .. (0,0) .. controls (3.31,0.3) and (6.95,1.4) .. (10.93,3.29)   ;
\draw [color={rgb, 255:red, 208; green, 2; blue, 27 }  ,draw opacity=1 ]   (169.36,406.62) -- (255.14,445.79) ;
\draw [shift={(256.96,446.63)}, rotate = 204.55] [color={rgb, 255:red, 208; green, 2; blue, 27 }  ,draw opacity=1 ][line width=0.75]    (10.93,-3.29) .. controls (6.95,-1.4) and (3.31,-0.3) .. (0,0) .. controls (3.31,0.3) and (6.95,1.4) .. (10.93,3.29)   ;
\draw [color={rgb, 255:red, 74; green, 144; blue, 226 }  ,draw opacity=1 ]   (80.83,413.38) -- (254.99,446.25) ;
\draw [shift={(256.96,446.63)}, rotate = 190.69] [color={rgb, 255:red, 74; green, 144; blue, 226 }  ,draw opacity=1 ][line width=0.75]    (10.93,-3.29) .. controls (6.95,-1.4) and (3.31,-0.3) .. (0,0) .. controls (3.31,0.3) and (6.95,1.4) .. (10.93,3.29)   ;
\draw [color={rgb, 255:red, 208; green, 2; blue, 27 }  ,draw opacity=1 ]   (332.57,121.18) -- (488.11,151.53) ;
\draw [shift={(490.08,151.91)}, rotate = 191.04] [color={rgb, 255:red, 208; green, 2; blue, 27 }  ,draw opacity=1 ][line width=0.75]    (10.93,-3.29) .. controls (6.95,-1.4) and (3.31,-0.3) .. (0,0) .. controls (3.31,0.3) and (6.95,1.4) .. (10.93,3.29)   ;
\draw [color={rgb, 255:red, 208; green, 2; blue, 27 }  ,draw opacity=1 ]   (87.2,501.4) -- (173.74,494.79) ;
\draw [shift={(175.73,494.64)}, rotate = 175.63] [color={rgb, 255:red, 208; green, 2; blue, 27 }  ,draw opacity=1 ][line width=0.75]    (10.93,-3.29) .. controls (6.95,-1.4) and (3.31,-0.3) .. (0,0) .. controls (3.31,0.3) and (6.95,1.4) .. (10.93,3.29)   ;
\draw [color={rgb, 255:red, 208; green, 2; blue, 27 }  ,draw opacity=1 ]   (175.73,494.64) -- (261.51,533.82) ;
\draw [shift={(263.33,534.65)}, rotate = 204.55] [color={rgb, 255:red, 208; green, 2; blue, 27 }  ,draw opacity=1 ][line width=0.75]    (10.93,-3.29) .. controls (6.95,-1.4) and (3.31,-0.3) .. (0,0) .. controls (3.31,0.3) and (6.95,1.4) .. (10.93,3.29)   ;
\draw [color={rgb, 255:red, 74; green, 144; blue, 226 }  ,draw opacity=1 ]   (87.2,501.4) -- (261.37,534.28) ;
\draw [shift={(263.33,534.65)}, rotate = 190.69] [color={rgb, 255:red, 74; green, 144; blue, 226 }  ,draw opacity=1 ][line width=0.75]    (10.93,-3.29) .. controls (6.95,-1.4) and (3.31,-0.3) .. (0,0) .. controls (3.31,0.3) and (6.95,1.4) .. (10.93,3.29)   ;
\draw [color={rgb, 255:red, 74; green, 144; blue, 226 }  ,draw opacity=1 ]   (406.11,329.9) -- (510.93,350.92) ;
\draw [shift={(512.89,351.31)}, rotate = 191.34] [color={rgb, 255:red, 74; green, 144; blue, 226 }  ,draw opacity=1 ][line width=0.75]    (10.93,-3.29) .. controls (6.95,-1.4) and (3.31,-0.3) .. (0,0) .. controls (3.31,0.3) and (6.95,1.4) .. (10.93,3.29)   ;
\draw [color={rgb, 255:red, 74; green, 144; blue, 226 }  ,draw opacity=1 ]   (363.18,293.51) -- (404.58,328.6) ;
\draw [shift={(406.11,329.9)}, rotate = 220.28] [color={rgb, 255:red, 74; green, 144; blue, 226 }  ,draw opacity=1 ][line width=0.75]    (10.93,-3.29) .. controls (6.95,-1.4) and (3.31,-0.3) .. (0,0) .. controls (3.31,0.3) and (6.95,1.4) .. (10.93,3.29)   ;
\draw [color={rgb, 255:red, 74; green, 144; blue, 226 }  ,draw opacity=1 ]   (425.76,427.84) -- (505.79,438.5) ;
\draw [shift={(507.78,438.77)}, rotate = 187.59] [color={rgb, 255:red, 74; green, 144; blue, 226 }  ,draw opacity=1 ][line width=0.75]    (10.93,-3.29) .. controls (6.95,-1.4) and (3.31,-0.3) .. (0,0) .. controls (3.31,0.3) and (6.95,1.4) .. (10.93,3.29)   ;
\draw [color={rgb, 255:red, 74; green, 144; blue, 226 }  ,draw opacity=1 ]   (358.07,380.96) -- (424.11,426.7) ;
\draw [shift={(425.76,427.84)}, rotate = 214.7] [color={rgb, 255:red, 74; green, 144; blue, 226 }  ,draw opacity=1 ][line width=0.75]    (10.93,-3.29) .. controls (6.95,-1.4) and (3.31,-0.3) .. (0,0) .. controls (3.31,0.3) and (6.95,1.4) .. (10.93,3.29)   ;
\draw [color={rgb, 255:red, 208; green, 2; blue, 27 }  ,draw opacity=1 ]   (358.07,380.96) -- (505.91,438.05) ;
\draw [shift={(507.78,438.77)}, rotate = 201.11] [color={rgb, 255:red, 208; green, 2; blue, 27 }  ,draw opacity=1 ][line width=0.75]    (10.93,-3.29) .. controls (6.95,-1.4) and (3.31,-0.3) .. (0,0) .. controls (3.31,0.3) and (6.95,1.4) .. (10.93,3.29)   ;
\draw [color={rgb, 255:red, 208; green, 2; blue, 27 }  ,draw opacity=1 ]   (363.18,293.51) -- (511.02,350.59) ;
\draw [shift={(512.89,351.31)}, rotate = 201.11] [color={rgb, 255:red, 208; green, 2; blue, 27 }  ,draw opacity=1 ][line width=0.75]    (10.93,-3.29) .. controls (6.95,-1.4) and (3.31,-0.3) .. (0,0) .. controls (3.31,0.3) and (6.95,1.4) .. (10.93,3.29)   ;
\draw [color={rgb, 255:red, 74; green, 144; blue, 226 }  ,draw opacity=1 ]   (418.88,518.03) -- (498.92,528.69) ;
\draw [shift={(500.9,528.95)}, rotate = 187.59] [color={rgb, 255:red, 74; green, 144; blue, 226 }  ,draw opacity=1 ][line width=0.75]    (10.93,-3.29) .. controls (6.95,-1.4) and (3.31,-0.3) .. (0,0) .. controls (3.31,0.3) and (6.95,1.4) .. (10.93,3.29)   ;
\draw [color={rgb, 255:red, 74; green, 144; blue, 226 }  ,draw opacity=1 ]   (351.19,471.15) -- (417.24,516.89) ;
\draw [shift={(418.88,518.03)}, rotate = 214.7] [color={rgb, 255:red, 74; green, 144; blue, 226 }  ,draw opacity=1 ][line width=0.75]    (10.93,-3.29) .. controls (6.95,-1.4) and (3.31,-0.3) .. (0,0) .. controls (3.31,0.3) and (6.95,1.4) .. (10.93,3.29)   ;
\draw [color={rgb, 255:red, 208; green, 2; blue, 27 }  ,draw opacity=1 ]   (351.19,471.15) -- (499.03,528.23) ;
\draw [shift={(500.9,528.95)}, rotate = 201.11] [color={rgb, 255:red, 208; green, 2; blue, 27 }  ,draw opacity=1 ][line width=0.75]    (10.93,-3.29) .. controls (6.95,-1.4) and (3.31,-0.3) .. (0,0) .. controls (3.31,0.3) and (6.95,1.4) .. (10.93,3.29)   ;

\draw (98.51,27.2) node [anchor=north west][inner sep=0.75pt]  [font=\footnotesize,color={rgb, 255:red, 208; green, 2; blue, 27 }  ,opacity=1 ] [align=left] {$\hcx^*$};
\draw (98.39,70.04) node [anchor=north west][inner sep=0.75pt]  [font=\footnotesize,color={rgb, 255:red, 208; green, 2; blue, 27 }  ,opacity=1 ] [align=left] {$\ecx^*$};
\draw (269.74,27.71) node [anchor=north west][inner sep=0.75pt]  [font=\footnotesize,color={rgb, 255:red, 208; green, 2; blue, 27 }  ,opacity=1 ] [align=left] {$\hcx^*$};
\draw (102.26,135) node [anchor=north west][inner sep=0.75pt]  [font=\footnotesize,color={rgb, 255:red, 208; green, 2; blue, 27 }  ,opacity=1 ] [align=left] {$\hcx^*$};
\draw (110.45,202) node [anchor=north west][inner sep=0.75pt]  [font=\footnotesize,color={rgb, 255:red, 208; green, 2; blue, 27 }  ,opacity=1 ] [align=left] {$\hcx^*$};
\draw (176.53,186) node [anchor=north west][inner sep=0.75pt]  [font=\footnotesize,color={rgb, 255:red, 208; green, 2; blue, 27 }  ,opacity=1 ] [align=left] {$\hcx^*$};
\draw (445.12,33.96) node [anchor=north west][inner sep=0.75pt]  [font=\footnotesize,color={rgb, 255:red, 208; green, 2; blue, 27 }  ,opacity=1 ] [align=left] {$\ecx^*$};
\draw (177.11,126) node [anchor=north west][inner sep=0.75pt]  [font=\footnotesize,color={rgb, 255:red, 208; green, 2; blue, 27 }  ,opacity=1 ] [align=left] {$\ecx^*$};
\draw (145.15,164.5) node [anchor=north west][inner sep=0.75pt]  [font=\footnotesize,color={rgb, 255:red, 74; green, 144; blue, 226 }  ,opacity=1 ] [align=left] {$\ecx$};
\draw (156.54,228.5) node [anchor=north west][inner sep=0.75pt]  [font=\footnotesize,color={rgb, 255:red, 74; green, 144; blue, 226 }  ,opacity=1 ] [align=left] {$\hcx$};
\draw (445.82,70.42) node [anchor=north west][inner sep=0.75pt]  [font=\footnotesize,color={rgb, 255:red, 74; green, 144; blue, 226 }  ,opacity=1 ] [align=left] {$\hcv^*$};
\draw (346.04,138.5) node [anchor=north west][inner sep=0.75pt]  [font=\footnotesize,color={rgb, 255:red, 74; green, 144; blue, 226 }  ,opacity=1 ] [align=left] {$\hcv^*$};
\draw (363.16,228.5) node [anchor=north west][inner sep=0.75pt]  [font=\footnotesize,color={rgb, 255:red, 74; green, 144; blue, 226 }  ,opacity=1 ] [align=left] {$\hcv^*$};
\draw (449.2,247.5) node [anchor=north west][inner sep=0.75pt]  [font=\footnotesize,color={rgb, 255:red, 74; green, 144; blue, 226 }  ,opacity=1 ] [align=left] {$\hcv^*$};
\draw (269.35,70.44) node [anchor=north west][inner sep=0.75pt]  [font=\footnotesize,color={rgb, 255:red, 74; green, 144; blue, 226 }  ,opacity=1 ] [align=left] {$\ecv^*$};
\draw (419.82,151.5) node [anchor=north west][inner sep=0.75pt]  [font=\footnotesize,color={rgb, 255:red, 74; green, 144; blue, 226 }  ,opacity=1 ] [align=left] {$\ecv^*$};
\draw (406.14,198.5) node [anchor=north west][inner sep=0.75pt]  [font=\footnotesize,color={rgb, 255:red, 208; green, 2; blue, 27 }  ,opacity=1 ] [align=left] {$\hcv$};
\draw (128.14,290.62) node [anchor=north west][inner sep=0.75pt]  [font=\footnotesize,color={rgb, 255:red, 208; green, 2; blue, 27 }  ,opacity=1 ,rotate=-2.84] [align=left] {$\hcx^*$};
\draw (115.15,391.18) node [anchor=north west][inner sep=0.75pt]  [font=\footnotesize,color={rgb, 255:red, 208; green, 2; blue, 27 }  ,opacity=1 ,rotate=-353.88] [align=left] {$\ecx^*$};
\draw (205.97,404.02) node [anchor=north west][inner sep=0.75pt]  [font=\footnotesize,color={rgb, 255:red, 208; green, 2; blue, 27 }  ,opacity=1 ,rotate=-23.22] [align=left] {$\ecv$};
\draw (223.34,299.7) node [anchor=north west][inner sep=0.75pt]  [font=\footnotesize,color={rgb, 255:red, 208; green, 2; blue, 27 }  ,opacity=1 ,rotate=-23.22] [align=left] {$\ecv$};
\draw (161.7,328.15) node [anchor=north west][inner sep=0.75pt]  [font=\footnotesize,color={rgb, 255:red, 74; green, 144; blue, 226 }  ,opacity=1 ,rotate=-23.22] [align=left] {$\ecv^*$};
\draw (394.75,113.5) node [anchor=north west][inner sep=0.75pt]  [font=\footnotesize,color={rgb, 255:red, 208; green, 2; blue, 27 }  ,opacity=1 ] [align=left] {$\ecv$};
\draw (151.43,431.46) node [anchor=north west][inner sep=0.75pt]  [font=\footnotesize,color={rgb, 255:red, 74; green, 144; blue, 226 }  ,opacity=1 ,rotate=-17.54] [align=left] {$\hcv^*$};
\draw (115.8,478.28) node [anchor=north west][inner sep=0.75pt]  [font=\footnotesize,color={rgb, 255:red, 208; green, 2; blue, 27 }  ,opacity=1 ,rotate=-353.88] [align=left] {$\hcx^*$};
\draw (208.34,488.05) node [anchor=north west][inner sep=0.75pt]  [font=\footnotesize,color={rgb, 255:red, 208; green, 2; blue, 27 }  ,opacity=1 ,rotate=-23.22] [align=left] {$\hcv$};
\draw (156.54,516.35) node [anchor=north west][inner sep=0.75pt]  [font=\footnotesize,color={rgb, 255:red, 74; green, 144; blue, 226 }  ,opacity=1 ,rotate=-10.88] [align=left] {$\hcv^*$};
\draw (375.51,314.87) node [anchor=north west][inner sep=0.75pt]  [font=\footnotesize,color={rgb, 255:red, 74; green, 144; blue, 226 }  ,opacity=1 ,rotate=-10.07] [align=left] {$\ecv$};
\draw (379.7,404.99) node [anchor=north west][inner sep=0.75pt]  [font=\footnotesize,color={rgb, 255:red, 74; green, 144; blue, 226 }  ,opacity=1 ,rotate=-10.07] [align=left] {$\ecx$};
\draw (445.21,437.45) node [anchor=north west][inner sep=0.75pt]  [font=\footnotesize,color={rgb, 255:red, 74; green, 144; blue, 226 }  ,opacity=1 ,rotate=-10.07] [align=left] {$\hcv^*$};
\draw (443.79,340.62) node [anchor=north west][inner sep=0.75pt]  [font=\footnotesize,color={rgb, 255:red, 74; green, 144; blue, 226 }  ,opacity=1 ,rotate=-10.07] [align=left] {$\ecv^*$};
\draw (426.1,388.5) node [anchor=north west][inner sep=0.75pt]  [font=\footnotesize,color={rgb, 255:red, 208; green, 2; blue, 27 }  ,opacity=1 ,rotate=-10.07] [align=left] {$\ecx^*$};
\draw (425.75,296.82) node [anchor=north west][inner sep=0.75pt]  [font=\footnotesize,color={rgb, 255:red, 208; green, 2; blue, 27 }  ,opacity=1 ,rotate=-10.07] [align=left] {$\hcx^*$};
\draw (369.83,496.17) node [anchor=north west][inner sep=0.75pt]  [font=\footnotesize,color={rgb, 255:red, 74; green, 144; blue, 226 }  ,opacity=1 ,rotate=-10.07] [align=left] {$\hcx$};
\draw (438.33,522.64) node [anchor=north west][inner sep=0.75pt]  [font=\footnotesize,color={rgb, 255:red, 74; green, 144; blue, 226 }  ,opacity=1 ,rotate=-10.07] [align=left] {$\hcv^*$};
\draw (417.23,475.69) node [anchor=north west][inner sep=0.75pt]  [font=\footnotesize,color={rgb, 255:red, 208; green, 2; blue, 27 }  ,opacity=1 ,rotate=-10.07] [align=left] {$\hcx^*$};
\end{tikzpicture}
\caption{Examples of paths from $\langle \delta \Lambda^+,\Lambda^-\rangle \neq 0$ where $[\Lambda^+]=[\Lambda^-]$ and $\Lambda^+$ is always above $\Lambda^-$. Up to switching the labels and the convexity types of two edges on the same path, these are all the possibilities envolving at most three edges.}
\label{Figure paths meme homology deltaneq 0}
\end{figure}
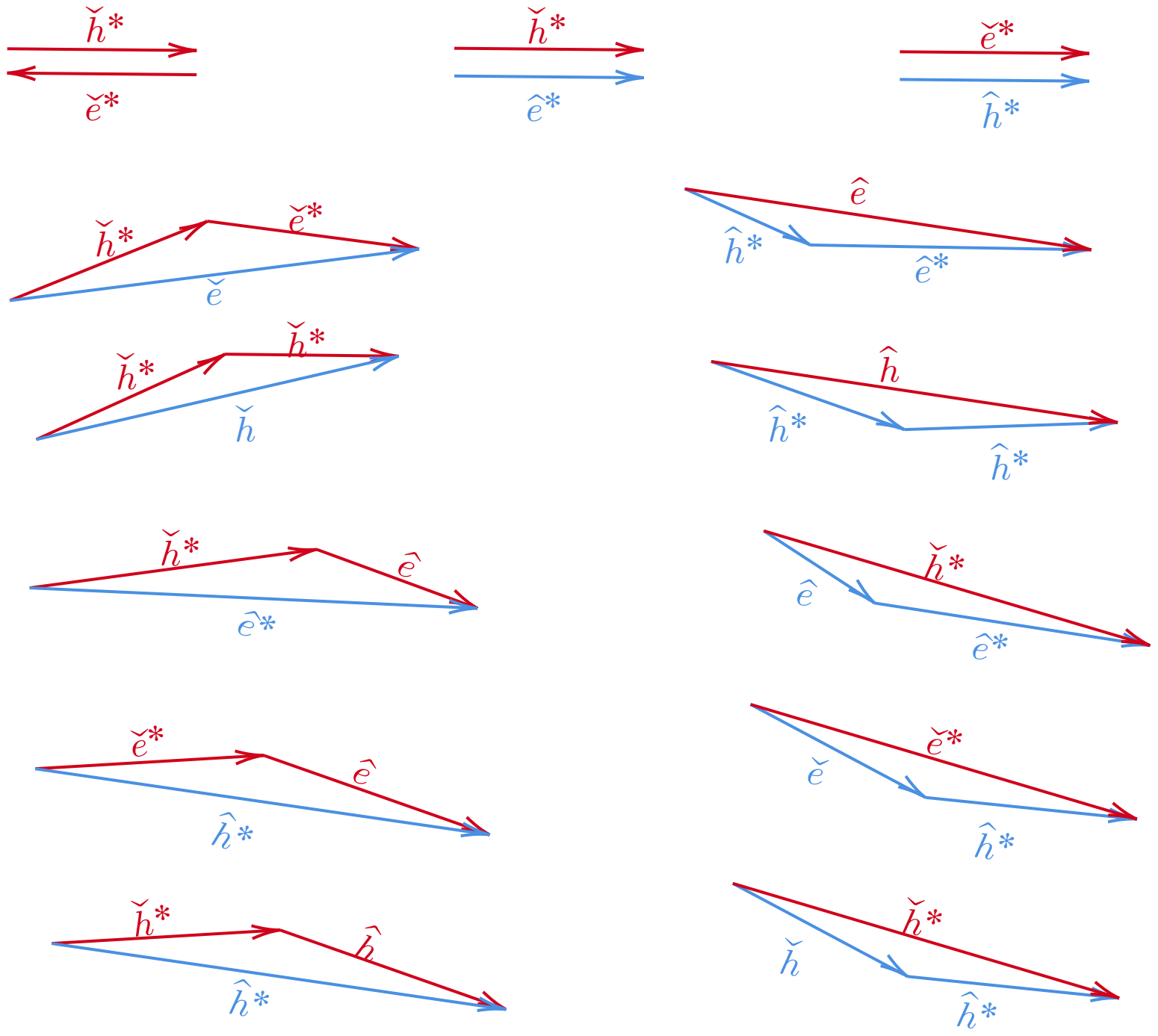
If $\Lambda^+,\Lambda^-$ are two generators of $ECC(\Omega)$ such that $\langle \delta \Lambda^+,\Lambda^-\rangle \neq 0$, it follows from Lemma~\ref{lemma x-=y-=0} that $x^-=y^-=0$, and from $\langle \delta \Lambda^+,\Lambda^-\rangle =\langle \delta \widetilde{\Lambda^+},\widetilde{\Lambda^-}\rangle$ and Proposition~\ref{proposition (a)bcdy} that, up to trivial regions, the paths $\widetilde{\Lambda^+},\widetilde{\Lambda^-}$ satisfy:
\begin{itemize}
\item $x^+=y^+=0$, then $\widetilde{\Lambda^+}=\Lambda^+$ and $\widetilde{\Lambda^-}=\Lambda^-$ come from (a), (b), (c) or (d) in \ref{proposition (a)bcdy}, after switching any label, as for $ECC(a,\Gamma)$. 

\item $x^+=1,y^+=0$, then $\widetilde{\Lambda^+}=\ecx_{0,1}\Lambda^+$ and $\widetilde{\Lambda^-}=\Lambda^-$ come from (a) or (b) in \ref{proposition (a)bcdy}, after a label switch on the first extreme edge $\hcx^*$ to obtain $\ecx_{0,1}$.

\item $x^+=0,y^+=1$, then $\widetilde{\Lambda^+}=\Lambda^+\ecx_{-1,0}$ and $\widetilde{\Lambda^-}=\Lambda^-$ come from (a) or (c) in \ref{proposition (a)bcdy}, after a label switch on the last extreme edge $\hcx^*$ to obtain $\ecx_{-1,0}$.
\end{itemize}

\begin{figure}[H]\centering
\tikzset{every picture/.style={line width=0.75pt}} 

\tikzset{every picture/.style={line width=0.75pt}} 

\begin{tikzpicture}[x=0.65pt,y=0.60pt,yscale=-1,xscale=1]

\draw [color={rgb, 255:red, 208; green, 2; blue, 27 }  ,draw opacity=1 ]   (66.12,446.05) -- (103.02,446.29) -- (152.47,446.07) ;
\draw [shift={(154.47,446.07)}, rotate = 179.75] [color={rgb, 255:red, 208; green, 2; blue, 27 }  ,draw opacity=1 ][line width=0.75]    (10.93,-3.29) .. controls (6.95,-1.4) and (3.31,-0.3) .. (0,0) .. controls (3.31,0.3) and (6.95,1.4) .. (10.93,3.29)   ;
\draw [color={rgb, 255:red, 208; green, 2; blue, 27 }  ,draw opacity=1 ]   (211.78,360.44) -- (298.52,449.71) ;
\draw [shift={(299.91,451.14)}, rotate = 225.82] [color={rgb, 255:red, 208; green, 2; blue, 27 }  ,draw opacity=1 ][line width=0.75]    (10.93,-3.29) .. controls (6.95,-1.4) and (3.31,-0.3) .. (0,0) .. controls (3.31,0.3) and (6.95,1.4) .. (10.93,3.29)   ;
\draw [color={rgb, 255:red, 74; green, 144; blue, 226 }  ,draw opacity=1 ]   (211.78,360.44) -- (254.15,450.78) ;
\draw [shift={(255,452.59)}, rotate = 244.87] [color={rgb, 255:red, 74; green, 144; blue, 226 }  ,draw opacity=1 ][line width=0.75]    (10.93,-3.29) .. controls (6.95,-1.4) and (3.31,-0.3) .. (0,0) .. controls (3.31,0.3) and (6.95,1.4) .. (10.93,3.29)   ;
\draw [color={rgb, 255:red, 208; green, 2; blue, 27 }  ,draw opacity=1 ] [dash pattern={on 0.84pt off 2.51pt}]  (297.46,453.8) -- (255.42,454.42) ;
\draw [shift={(253.42,454.45)}, rotate = 359.16] [color={rgb, 255:red, 208; green, 2; blue, 27 }  ,draw opacity=1 ][line width=0.75]    (10.93,-3.29) .. controls (6.95,-1.4) and (3.31,-0.3) .. (0,0) .. controls (3.31,0.3) and (6.95,1.4) .. (10.93,3.29)   ;
\draw [color={rgb, 255:red, 208; green, 2; blue, 27 }  ,draw opacity=1 ]   (213.45,503.12) -- (297.74,595.34) ;
\draw [shift={(299.09,596.82)}, rotate = 227.57] [color={rgb, 255:red, 208; green, 2; blue, 27 }  ,draw opacity=1 ][line width=0.75]    (10.93,-3.29) .. controls (6.95,-1.4) and (3.31,-0.3) .. (0,0) .. controls (3.31,0.3) and (6.95,1.4) .. (10.93,3.29)   ;
\draw [color={rgb, 255:red, 74; green, 144; blue, 226 }  ,draw opacity=1 ]   (212.54,550.7) -- (297.33,595.88) ;
\draw [shift={(299.09,596.82)}, rotate = 208.05] [color={rgb, 255:red, 74; green, 144; blue, 226 }  ,draw opacity=1 ][line width=0.75]    (10.93,-3.29) .. controls (6.95,-1.4) and (3.31,-0.3) .. (0,0) .. controls (3.31,0.3) and (6.95,1.4) .. (10.93,3.29)   ;
\draw [color={rgb, 255:red, 74; green, 144; blue, 226 }  ,draw opacity=1 ]   (357.23,548.6) -- (387.7,549.29) ;
\draw [shift={(389.7,549.33)}, rotate = 181.28] [color={rgb, 255:red, 74; green, 144; blue, 226 }  ,draw opacity=1 ][line width=0.75]    (10.93,-3.29) .. controls (6.95,-1.4) and (3.31,-0.3) .. (0,0) .. controls (3.31,0.3) and (6.95,1.4) .. (10.93,3.29)   ;
\draw [color={rgb, 255:red, 208; green, 2; blue, 27 }  ,draw opacity=1 ]   (355.5,505.53) -- (454.07,593.74) ;
\draw [shift={(455.57,595.08)}, rotate = 221.82] [color={rgb, 255:red, 208; green, 2; blue, 27 }  ,draw opacity=1 ][line width=0.75]    (10.93,-3.29) .. controls (6.95,-1.4) and (3.31,-0.3) .. (0,0) .. controls (3.31,0.3) and (6.95,1.4) .. (10.93,3.29)   ;
\draw  (55.99,450.38) -- (158.81,450.38)(66.27,347.3) -- (66.27,461.84) (151.81,445.38) -- (158.81,450.38) -- (151.81,455.38) (61.27,354.3) -- (66.27,347.3) -- (71.27,354.3)  ;
\draw [color={rgb, 255:red, 208; green, 2; blue, 27 }  ,draw opacity=1 ] [dash pattern={on 0.84pt off 2.51pt}]  (149.57,454.05) -- (68.12,454.65) ;
\draw [shift={(66.12,454.67)}, rotate = 359.58] [color={rgb, 255:red, 208; green, 2; blue, 27 }  ,draw opacity=1 ][line width=0.75]    (10.93,-3.29) .. controls (6.95,-1.4) and (3.31,-0.3) .. (0,0) .. controls (3.31,0.3) and (6.95,1.4) .. (10.93,3.29)   ;
\draw  (201.44,450.66) -- (304.25,450.66)(211.72,348.03) -- (211.72,462.06) (297.25,445.66) -- (304.25,450.66) -- (297.25,455.66) (206.72,355.03) -- (211.72,348.03) -- (216.72,355.03)  ;
\draw  (202.25,597.59) -- (305.06,597.59)(212.53,494.51) -- (212.53,609.04) (298.06,592.59) -- (305.06,597.59) -- (298.06,602.59) (207.53,501.51) -- (212.53,494.51) -- (217.53,501.51)  ;
\draw [color={rgb, 255:red, 208; green, 2; blue, 27 }  ,draw opacity=1 ] [dash pattern={on 0.84pt off 2.51pt}]  (207.06,550.64) -- (206.84,503.03) ;
\draw [shift={(206.83,501.04)}, rotate = 89.73] [color={rgb, 255:red, 208; green, 2; blue, 27 }  ,draw opacity=1 ][line width=0.75]    (10.93,-3.29) .. controls (6.95,-1.4) and (3.31,-0.3) .. (0,0) .. controls (3.31,0.3) and (6.95,1.4) .. (10.93,3.29)   ;
\draw  (344.25,595.12) -- (462.23,595.12)(356.05,494.04) -- (356.05,606.35) (455.23,590.12) -- (462.23,595.12) -- (455.23,600.12) (351.05,501.04) -- (356.05,494.04) -- (361.05,501.04)  ;
\draw [color={rgb, 255:red, 74; green, 144; blue, 226 }  ,draw opacity=1 ]   (389.7,549.33) -- (453.92,593.93) ;
\draw [shift={(455.57,595.08)}, rotate = 214.78] [color={rgb, 255:red, 74; green, 144; blue, 226 }  ,draw opacity=1 ][line width=0.75]    (10.93,-3.29) .. controls (6.95,-1.4) and (3.31,-0.3) .. (0,0) .. controls (3.31,0.3) and (6.95,1.4) .. (10.93,3.29)   ;
\draw [color={rgb, 255:red, 208; green, 2; blue, 27 }  ,draw opacity=1 ]   (67.23,577.7) -- (118.82,526.11) ;
\draw [shift={(120.23,524.7)}, rotate = 135] [color={rgb, 255:red, 208; green, 2; blue, 27 }  ,draw opacity=1 ][line width=0.75]    (10.93,-3.29) .. controls (6.95,-1.4) and (3.31,-0.3) .. (0,0) .. controls (3.31,0.3) and (6.95,1.4) .. (10.93,3.29)   ;
\draw [color={rgb, 255:red, 74; green, 144; blue, 226 }  ,draw opacity=1 ]   (66.23,611.7) -- (119.18,526.4) ;
\draw [shift={(120.23,524.7)}, rotate = 121.83] [color={rgb, 255:red, 74; green, 144; blue, 226 }  ,draw opacity=1 ][line width=0.75]    (10.93,-3.29) .. controls (6.95,-1.4) and (3.31,-0.3) .. (0,0) .. controls (3.31,0.3) and (6.95,1.4) .. (10.93,3.29)   ;
\draw [color={rgb, 255:red, 208; green, 2; blue, 27 }  ,draw opacity=1 ] [dash pattern={on 0.84pt off 2.51pt}]  (61.23,610.7) -- (61.23,578.7) ;
\draw [shift={(61.23,576.7)}, rotate = 90] [color={rgb, 255:red, 208; green, 2; blue, 27 }  ,draw opacity=1 ][line width=0.75]    (10.93,-3.29) .. controls (6.95,-1.4) and (3.31,-0.3) .. (0,0) .. controls (3.31,0.3) and (6.95,1.4) .. (10.93,3.29)   ;
\draw  (59.44,524.7) -- (162.25,524.7)(66.23,498.03) -- (66.23,612.06) (155.25,519.7) -- (162.25,524.7) -- (155.25,529.7) (61.23,505.03) -- (66.23,498.03) -- (71.23,505.03)  ;
\draw [color={rgb, 255:red, 208; green, 2; blue, 27 }  ,draw opacity=1 ] [dash pattern={on 0.84pt off 2.51pt}]  (349.23,546.7) -- (350.19,506.7) ;
\draw [shift={(350.23,504.7)}, rotate = 91.36] [color={rgb, 255:red, 208; green, 2; blue, 27 }  ,draw opacity=1 ][line width=0.75]    (10.93,-3.29) .. controls (6.95,-1.4) and (3.31,-0.3) .. (0,0) .. controls (3.31,0.3) and (6.95,1.4) .. (10.93,3.29)   ;
\draw [color={rgb, 255:red, 208; green, 2; blue, 27 }  ,draw opacity=1 ] [dash pattern={on 0.84pt off 2.51pt}]  (452.02,452.69) -- (422.87,451.95) ;
\draw [shift={(420.87,451.9)}, rotate = 1.46] [color={rgb, 255:red, 208; green, 2; blue, 27 }  ,draw opacity=1 ][line width=0.75]    (10.93,-3.29) .. controls (6.95,-1.4) and (3.31,-0.3) .. (0,0) .. controls (3.31,0.3) and (6.95,1.4) .. (10.93,3.29)   ;
\draw [color={rgb, 255:red, 208; green, 2; blue, 27 }  ,draw opacity=1 ]   (356.56,355.95) -- (420.05,400.4) ;
\draw [shift={(421.69,401.54)}, rotate = 215] [color={rgb, 255:red, 208; green, 2; blue, 27 }  ,draw opacity=1 ][line width=0.75]    (10.93,-3.29) .. controls (6.95,-1.4) and (3.31,-0.3) .. (0,0) .. controls (3.31,0.3) and (6.95,1.4) .. (10.93,3.29)   ;
\draw  (344.53,448.5) -- (457.62,448.5)(355.84,343.7) -- (355.84,460.14) (450.62,443.5) -- (457.62,448.5) -- (450.62,453.5) (350.84,350.7) -- (355.84,343.7) -- (360.84,350.7)  ;
\draw [color={rgb, 255:red, 74; green, 144; blue, 226 }  ,draw opacity=1 ]   (401.23,403.7) -- (420.12,450.05) ;
\draw [shift={(420.87,451.9)}, rotate = 247.83] [color={rgb, 255:red, 74; green, 144; blue, 226 }  ,draw opacity=1 ][line width=0.75]    (10.93,-3.29) .. controls (6.95,-1.4) and (3.31,-0.3) .. (0,0) .. controls (3.31,0.3) and (6.95,1.4) .. (10.93,3.29)   ;
\draw [color={rgb, 255:red, 208; green, 2; blue, 27 }  ,draw opacity=1 ]   (421.69,401.54) -- (453.23,448.22) ;
\draw [shift={(454.35,449.88)}, rotate = 235.95] [color={rgb, 255:red, 208; green, 2; blue, 27 }  ,draw opacity=1 ][line width=0.75]    (10.93,-3.29) .. controls (6.95,-1.4) and (3.31,-0.3) .. (0,0) .. controls (3.31,0.3) and (6.95,1.4) .. (10.93,3.29)   ;
\draw [color={rgb, 255:red, 74; green, 144; blue, 226 }  ,draw opacity=1 ]   (356.56,355.95) -- (399.87,402.24) ;
\draw [shift={(401.23,403.7)}, rotate = 226.91] [color={rgb, 255:red, 74; green, 144; blue, 226 }  ,draw opacity=1 ][line width=0.75]    (10.93,-3.29) .. controls (6.95,-1.4) and (3.31,-0.3) .. (0,0) .. controls (3.31,0.3) and (6.95,1.4) .. (10.93,3.29)   ;
\draw (102.02,426.19) node [anchor=north west][inner sep=0.75pt]  [font=\footnotesize,color={rgb, 255:red, 208; green, 2; blue, 27 }  ,opacity=1 ] [align=left] {$\hcx*$};
\draw (253.11,387.16) node [anchor=north west][inner sep=0.75pt]  [font=\footnotesize,color={rgb, 255:red, 208; green, 2; blue, 27 }  ,opacity=1 ] [align=left] {$\hcx^*$};
\draw (230.54,568.49) node [anchor=north west][inner sep=0.75pt]  [font=\footnotesize,color={rgb, 255:red, 74; green, 144; blue, 226 }  ,opacity=1 ] [align=left] {$\hcv^*$};
\draw (255.52,530.35) node [anchor=north west][inner sep=0.75pt]  [font=\footnotesize,color={rgb, 255:red, 208; green, 2; blue, 27 }  ,opacity=1 ,rotate=-10.07] [align=left] {$\ecv$};
\draw (243.96,409.79) node [anchor=north west][inner sep=0.75pt]  [font=\footnotesize,color={rgb, 255:red, 74; green, 144; blue, 226 }  ,opacity=1 ,rotate=-10.07] [align=left] {$\ecx$};
\draw (364.15,532.67) node [anchor=north west][inner sep=0.75pt]  [font=\footnotesize,color={rgb, 255:red, 74; green, 144; blue, 226 }  ,opacity=1 ,rotate=-0.48] [align=left] {$\ecx$};
\draw (396.81,528.93) node [anchor=north west][inner sep=0.75pt]  [font=\footnotesize,color={rgb, 255:red, 208; green, 2; blue, 27 }  ,opacity=1 ] [align=left] {$\ecv$};
\draw (399.15,562.39) node [anchor=north west][inner sep=0.75pt]  [font=\footnotesize,color={rgb, 255:red, 74; green, 144; blue, 226 }  ,opacity=1 ,rotate=-10.07] [align=left] {$\hcv^*$};

\draw (45.62,451.93) node [anchor=north west][inner sep=0.75pt]  [font=\footnotesize,color={rgb, 255:red, 74; green, 144; blue, 226 }  ,opacity=1 ] [align=left] {$Pt$};
\draw (78.23,532.7) node [anchor=north west][inner sep=0.75pt]  [font=\footnotesize,color={rgb, 255:red, 208; green, 2; blue, 27 }  ,opacity=1 ] [align=left] {$\hcx^*$};
\draw (93.23,568.2) node [anchor=north west][inner sep=0.75pt]  [font=\footnotesize,color={rgb, 255:red, 74; green, 144; blue, 226 }  ,opacity=1 ,rotate=-359.29] [align=left] {$\ecx$};

\draw (435.29,408.49) node [anchor=north west][inner sep=0.75pt]  [font=\footnotesize,color={rgb, 255:red, 208; green, 2; blue, 27 }  ,opacity=1 ] [align=left] {$\ecv$};
\draw (388.96,361.8) node [anchor=north west][inner sep=0.75pt]  [font=\footnotesize,color={rgb, 255:red, 208; green, 2; blue, 27 }  ,opacity=1 ] [align=left] {$\hcx*$};
\draw (365.57,379.94) node [anchor=north west][inner sep=0.75pt]  [font=\footnotesize,color={rgb, 255:red, 74; green, 144; blue, 226 }  ,opacity=1 ,rotate=-10.07] [align=left] {$\ecx$};
\draw (393.88,411.56) node [anchor=north west][inner sep=0.75pt]  [font=\footnotesize,color={rgb, 255:red, 74; green, 144; blue, 226 }  ,opacity=1 ,rotate=-10.07] [align=left] {$\ecx$};

\end{tikzpicture}

\caption{Examples of paths from $\langle \delta \Lambda^+,\Lambda^-\rangle \neq 0$ where $[\Lambda^+]\neq [\Lambda^-]$ and $\Lambda^+$ is always above $\Lambda^-$. The dashed edges $\ecx_{0,1}$ or $\ecx_{-1,0}$ correspond to the virtual edges added to extend $\Lambda^+$ into $\widetilde{\Lambda^+}$.}
\label{fig ex delta ecc omega}
\end{figure}
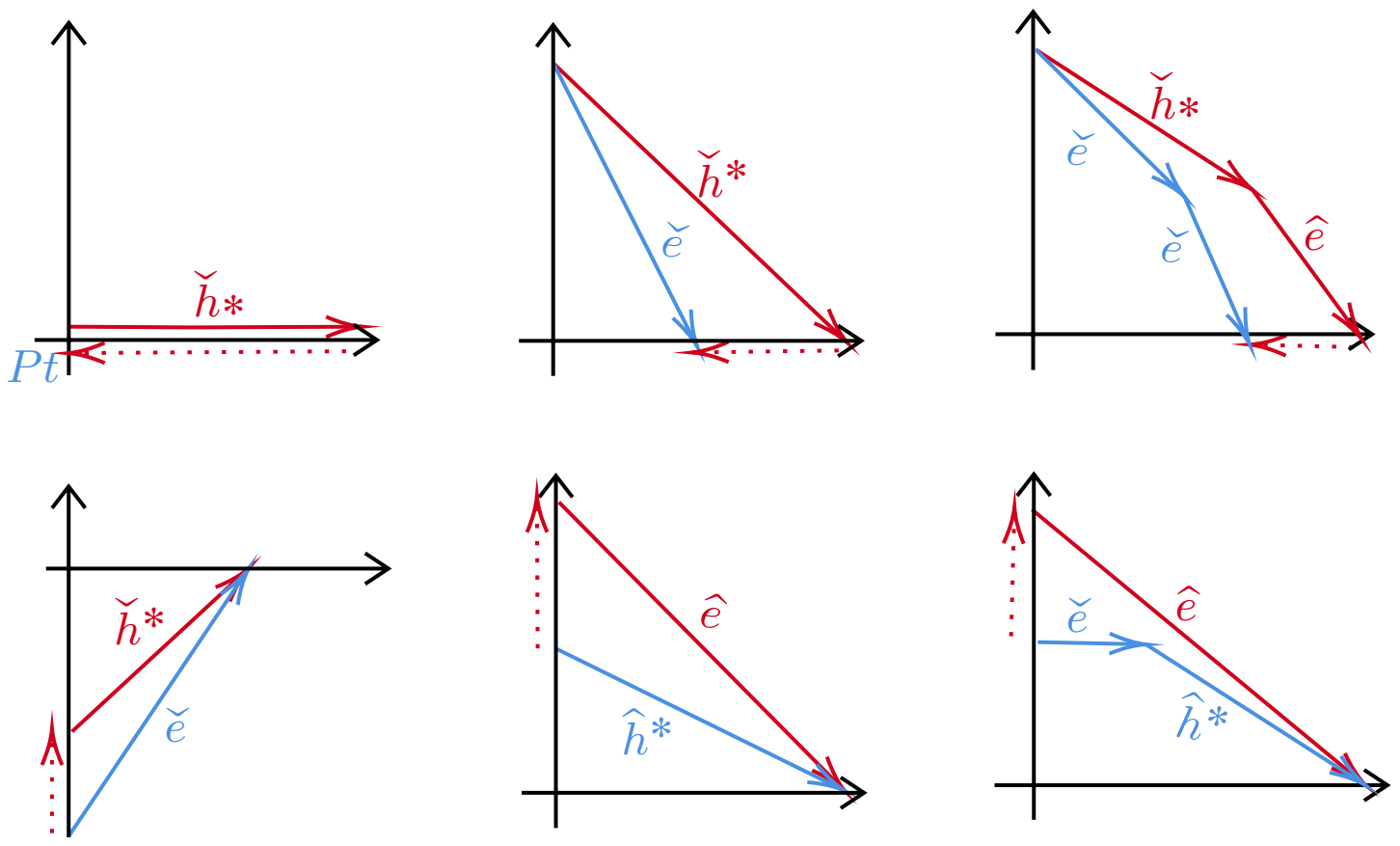

\subsection{Closed curves traversed $n$ times and $\T_n^3$}
\label{section a^n}
Here we suppose that the curve $a:[0,1]\rightarrow \R_{\geq 0}$ is closed and avoids the axes.
\begin{definition}
For any integer $n\geq 1$, we denote by $a^n$ the curve $a$ \textit{traversed $n$ times}: meaning that $a^n$ is parametrized by $[0,n]$ and $a^n(i)=a(0)$ for $i\in[0,n]$.
\end{definition}
If $a$ is smooth, we still define the manifold $Y_{a^n}=a^n\times \T^2$, diffeomorphic to \[\T^3_n=(\R/2\pi n \Z) \times \T^2\]
We can extend to $a^n$ the definitions of admissible decorated paths, ECH index, action $\A_{a^n}$, partial order $\leq_{a^n}$, and we consider the combinatorial ECH chain complex $\big(ECC(a^n,\Gamma),\delta\big)$ for $\Gamma\in \Z^2$. Here, a path $\Lambda\in ECC(a^n,\Gamma)$ can rotate with angle $2\pi n$.

\paragraph{Rounding for $\T_n^3$.}

We show that Theorem~\ref{theorem a x T2} for a convex curve $a$ traversed $n$ times recovers \cite[Theorem 1.2]{ECHofT3} on $\T^3_n$.

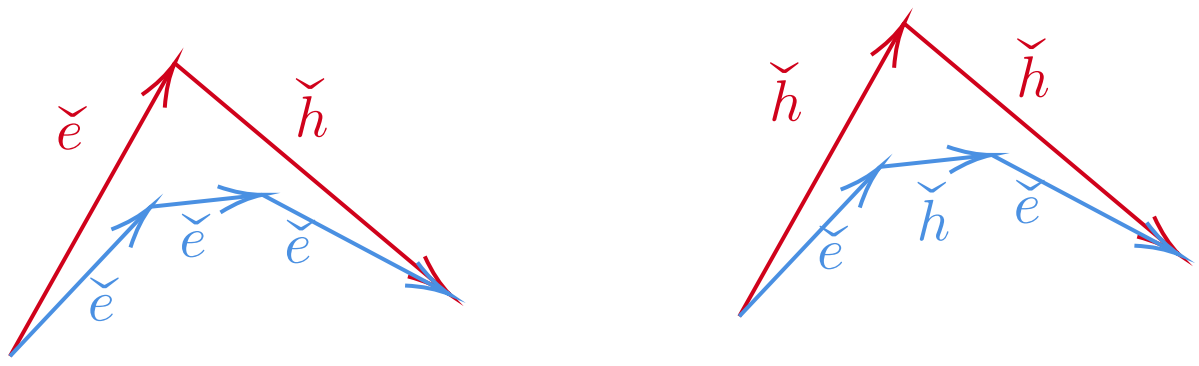
\begin{figure}[h]
\centering
\tikzset{every picture/.style={line width=0.75pt}} 

\begin{tikzpicture}[x=0.75pt,y=0.75pt,yscale=-1,xscale=1]

\draw [color={rgb, 255:red, 208; green, 2; blue, 27 }  ,draw opacity=1 ]   (79,130) -- (119.35,58.24) ;
\draw [shift={(120.33,56.5)}, rotate = 119.35] [color={rgb, 255:red, 208; green, 2; blue, 27 }  ,draw opacity=1 ][line width=0.75]    (10.93,-3.29) .. controls (6.95,-1.4) and (3.31,-0.3) .. (0,0) .. controls (3.31,0.3) and (6.95,1.4) .. (10.93,3.29)   ;
\draw [color={rgb, 255:red, 208; green, 2; blue, 27 }  ,draw opacity=1 ]   (120.33,56.5) -- (187.8,113.21) ;
\draw [shift={(189.33,114.5)}, rotate = 220.05] [color={rgb, 255:red, 208; green, 2; blue, 27 }  ,draw opacity=1 ][line width=0.75]    (10.93,-3.29) .. controls (6.95,-1.4) and (3.31,-0.3) .. (0,0) .. controls (3.31,0.3) and (6.95,1.4) .. (10.93,3.29)   ;
\draw [color={rgb, 255:red, 74; green, 144; blue, 226 }  ,draw opacity=1 ]   (79,130) -- (112.96,93.96) ;
\draw [shift={(114.33,92.5)}, rotate = 133.3] [color={rgb, 255:red, 74; green, 144; blue, 226 }  ,draw opacity=1 ][line width=0.75]    (10.93,-3.29) .. controls (6.95,-1.4) and (3.31,-0.3) .. (0,0) .. controls (3.31,0.3) and (6.95,1.4) .. (10.93,3.29)   ;
\draw [color={rgb, 255:red, 74; green, 144; blue, 226 }  ,draw opacity=1 ]   (142.33,89.5) -- (187.57,113.56) ;
\draw [shift={(189.33,114.5)}, rotate = 208.01] [color={rgb, 255:red, 74; green, 144; blue, 226 }  ,draw opacity=1 ][line width=0.75]    (10.93,-3.29) .. controls (6.95,-1.4) and (3.31,-0.3) .. (0,0) .. controls (3.31,0.3) and (6.95,1.4) .. (10.93,3.29)   ;
\draw [color={rgb, 255:red, 74; green, 144; blue, 226 }  ,draw opacity=1 ]   (114.33,92.5) -- (140.34,89.71) ;
\draw [shift={(142.33,89.5)}, rotate = 173.88] [color={rgb, 255:red, 74; green, 144; blue, 226 }  ,draw opacity=1 ][line width=0.75]    (10.93,-3.29) .. controls (6.95,-1.4) and (3.31,-0.3) .. (0,0) .. controls (3.31,0.3) and (6.95,1.4) .. (10.93,3.29)   ;
\draw [color={rgb, 255:red, 208; green, 2; blue, 27 }  ,draw opacity=1 ]   (262,120) -- (302.35,48.24) ;
\draw [shift={(303.33,46.5)}, rotate = 119.35] [color={rgb, 255:red, 208; green, 2; blue, 27 }  ,draw opacity=1 ][line width=0.75]    (10.93,-3.29) .. controls (6.95,-1.4) and (3.31,-0.3) .. (0,0) .. controls (3.31,0.3) and (6.95,1.4) .. (10.93,3.29)   ;
\draw [color={rgb, 255:red, 208; green, 2; blue, 27 }  ,draw opacity=1 ]   (303.33,46.5) -- (370.8,103.21) ;
\draw [shift={(372.33,104.5)}, rotate = 220.05] [color={rgb, 255:red, 208; green, 2; blue, 27 }  ,draw opacity=1 ][line width=0.75]    (10.93,-3.29) .. controls (6.95,-1.4) and (3.31,-0.3) .. (0,0) .. controls (3.31,0.3) and (6.95,1.4) .. (10.93,3.29)   ;
\draw [color={rgb, 255:red, 74; green, 144; blue, 226 }  ,draw opacity=1 ]   (262,120) -- (295.96,83.96) ;
\draw [shift={(297.33,82.5)}, rotate = 133.3] [color={rgb, 255:red, 74; green, 144; blue, 226 }  ,draw opacity=1 ][line width=0.75]    (10.93,-3.29) .. controls (6.95,-1.4) and (3.31,-0.3) .. (0,0) .. controls (3.31,0.3) and (6.95,1.4) .. (10.93,3.29)   ;
\draw [color={rgb, 255:red, 74; green, 144; blue, 226 }  ,draw opacity=1 ]   (325.33,79.5) -- (370.57,103.56) ;
\draw [shift={(372.33,104.5)}, rotate = 208.01] [color={rgb, 255:red, 74; green, 144; blue, 226 }  ,draw opacity=1 ][line width=0.75]    (10.93,-3.29) .. controls (6.95,-1.4) and (3.31,-0.3) .. (0,0) .. controls (3.31,0.3) and (6.95,1.4) .. (10.93,3.29)   ;
\draw [color={rgb, 255:red, 74; green, 144; blue, 226 }  ,draw opacity=1 ]   (297.33,82.5) -- (323.34,79.71) ;
\draw [shift={(325.33,79.5)}, rotate = 173.88] [color={rgb, 255:red, 74; green, 144; blue, 226 }  ,draw opacity=1 ][line width=0.75]    (10.93,-3.29) .. controls (6.95,-1.4) and (3.31,-0.3) .. (0,0) .. controls (3.31,0.3) and (6.95,1.4) .. (10.93,3.29)   ;

\draw (89,66) node [anchor=north west][inner sep=0.75pt]  [color={rgb, 255:red, 208; green, 2; blue, 27 }  ,opacity=1 ] [align=left] {$\ecx$};
\draw (149,59) node [anchor=north west][inner sep=0.75pt]  [color={rgb, 255:red, 208; green, 2; blue, 27 }  ,opacity=1 ] [align=left] {$\hcx$};
\draw (97,109) node [anchor=north west][inner sep=0.75pt]  [color={rgb, 255:red, 74; green, 144; blue, 226 }  ,opacity=1 ] [align=left] {$\ecx$};
\draw (120,93) node [anchor=north west][inner sep=0.75pt]  [color={rgb, 255:red, 74; green, 144; blue, 226 }  ,opacity=1 ] [align=left] {$\ecx$};
\draw (146.33,94.5) node [anchor=north west][inner sep=0.75pt]  [color={rgb, 255:red, 74; green, 144; blue, 226 }  ,opacity=1 ] [align=left] {$\ecx$};
\draw (330,49) node [anchor=north west][inner sep=0.75pt]  [color={rgb, 255:red, 208; green, 2; blue, 27 }  ,opacity=1 ] [align=left] {$\hcx$};
\draw (280,96) node [anchor=north west][inner sep=0.75pt]  [color={rgb, 255:red, 74; green, 144; blue, 226 }  ,opacity=1 ] [align=left] {$\ecx$};
\draw (305,85) node [anchor=north west][inner sep=0.75pt]  [color={rgb, 255:red, 74; green, 144; blue, 226 }  ,opacity=1 ] [align=left] {$\hcx$};
\draw (329.33,84.5) node [anchor=north west][inner sep=0.75pt]  [color={rgb, 255:red, 74; green, 144; blue, 226 }  ,opacity=1 ] [align=left] {$\ecx$};
\draw (268,55) node [anchor=north west][inner sep=0.75pt]  [color={rgb, 255:red, 208; green, 2; blue, 27 }  ,opacity=1 ] [align=left] {$\hcx$};

\end{tikzpicture}

\caption{The two cases for $\T_n^3$, up to switching two labels on the same path.}
\label{figThe two cases for Tn3}
\end{figure}

\begin{proposition}
If the closed curve $a$ is convex and $\Lambda^+,\Lambda^-\in ECC(a^n,0)$ are two generators, then $\langle \delta \Lambda^+,\Lambda^-\rangle \neq 0$ if and only if $\Lambda^-$ comes from $\Lambda^+$ after rounding a corner and loosing one `$\hcx$' as described in \cite{ECHofT3}.
\end{proposition}
\begin{proof}
Suppose that $\langle \delta \Lambda^+,\Lambda^-\rangle \neq 0$, the converse is immediate. Since the edges all are convex, we have $H=\hcx$. Assuming that $\Lambda^+$ and $\Lambda^-$ are internally disjoint, it follows from \[1=\Lr(\Lambda^+,\Lambda^-)=\rhocx(\Lambda^+)-1\] that $\Lambda^+$ has two edges, and $\Lambda^-$ is obtained from $\Lambda^+$ by rounding the convex corner shared by the two edges of $\Lambda^+$, as in Figure~\ref{figThe two cases for Tn3}.
\end{proof}

\subsection{Inclusion into $\T^3$}
Fix a domain $\Omega$ with a piecewise smooth boundary curve $\p_+ \Omega:[0,1]\rightarrow (\R_+)^2$. We first construct suitable nice smooth approximations $(\tilde{a}_L)_{L> 0}$ of $\p \Omega$.
\label{section inclusion T3}

\begin{proposition}
\label{prop a_epsilon}
For each $\varepsilon>0$, there exists a closed star-shaped smooth curve\\ $a_\varepsilon:[\delta_0,\delta_1]\rightarrow \R^2$, with $\delta_0<0$ and $\delta_1>1$, and satisfying:
\begin{itemize}
\item $a_\varepsilon$ coincides with $\p_+ \Omega$ on $[0,1]$.
\item $a_\varepsilon$ is a nice smooth approximation of $\p\Omega$ as in Definition~\ref{inflectednice smooth approximation}.
\item $\rhocx_{-1,0}$ and $\rhocx_{0,1}$ are admissible for $a_\varepsilon$ of actions $\displaystyle{\A_{a_\varepsilon}}(\rhocx_{0,1})=\A_{a_\varepsilon}(\rhocx_{-1,0})\leq \varepsilon$.
\end{itemize}
\end{proposition}
\begin{proof}
We start by extending $\p_+ \Omega$ in a strictly convex way on both extremities and remaining $\varepsilon$-close to the axes, up to the two positions $\delta_0',\delta_1'$ that satisfy $a_\varepsilon'(\delta_i')\times a_\varepsilon(\delta_i')=0$. We close the curve by joining the two points $a_\varepsilon(\delta_0')$, and $a_\varepsilon(\delta_1')$ to the origin at $s=\delta_0,\delta_1$ satisfying $\delta_0'=\delta_0/2$ and $\delta_1'=(1+\delta_1)/2$, hence the edges $\rhocx_{-1,0}$ and $\rhocx_{0,1}$ are admissible. We smooth the curve near the origin lying in a $\varepsilon$-neighborhood of $\p \Omega$, and up to a small perturbation, we assume that it satisfies the inflected Hypothesis.
\end{proof}

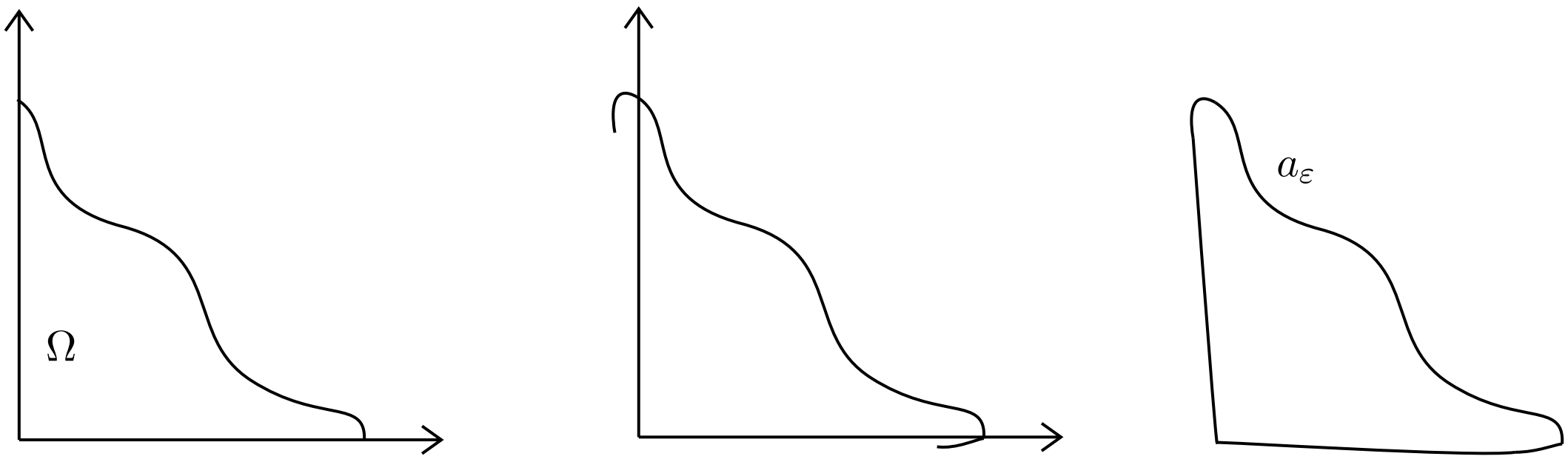
\begin{figure}[H]\centering
\tikzset{every picture/.style={line width=0.75pt}} 

\begin{tikzpicture}[x=0.70pt,y=0.70pt,yscale=-1,xscale=1]

\draw  (54,182) -- (207.33,182)(54,26.5) -- (54,182) -- cycle (200.33,177) -- (207.33,182) -- (200.33,187) (49,33.5) -- (54,26.5) -- (59,33.5)  ;
\draw    (53.33,58.5) .. controls (69.33,68.5) and (53.33,94.5) .. (91.33,104.5) .. controls (129.33,114.5) and (113.33,144.5) .. (138.33,160.5) .. controls (163.33,176.5) and (180.33,166.5) .. (179.33,182.5) ;
\draw  (279,181) -- (432.33,181)(279,25.5) -- (279,181) -- cycle (425.33,176) -- (432.33,181) -- (425.33,186) (274,32.5) -- (279,25.5) -- (284,32.5)  ;
\draw    (278.33,57.5) .. controls (294.33,67.5) and (278.33,93.5) .. (316.33,103.5) .. controls (354.33,113.5) and (338.33,143.5) .. (363.33,159.5) .. controls (388.33,175.5) and (405.33,165.5) .. (404.33,181.5) ;
\draw    (270.33,70.5) .. controls (268.33,58.5) and (271.33,53.5) .. (278.33,57.5) ;
\draw    (387.33,184.5) .. controls (394.33,185.5) and (402.33,181.5) .. (404.33,181.5) ;
\draw    (488.33,59.5) .. controls (504.33,69.5) and (488.33,95.5) .. (526.33,105.5) .. controls (564.33,115.5) and (548.33,145.5) .. (573.33,161.5) .. controls (598.33,177.5) and (615.33,167.5) .. (614.33,183.5) ;
\draw    (480.33,72.5) .. controls (478.33,60.5) and (481.33,55.5) .. (488.33,59.5) ;
\draw    (597.33,186.5) .. controls (605.33,186.5) and (612.33,183.5) .. (614.33,183.5) ;
\draw    (480.33,72.5) .. controls (484.33,127.5) and (488.67,183.5) .. (489,183) .. controls (489.33,182.5) and (583.33,188.5) .. (597.33,186.5) ;

\draw (62,141) node [anchor=north west][inner sep=0.75pt]   [align=left] {$\Omega$};
\draw (509,78) node [anchor=north west][inner sep=0.75pt]   [align=left] {$a_\varepsilon$};
\end{tikzpicture}

\caption{Construction of the curve $a_\varepsilon$.}
\label{fig construction a_epsilon}

\end{figure}
We would like to define the $3$-manifold $Y_{\tilde{a_\varepsilon}}=a_\varepsilon\times \T^2$, but the curve $a_\varepsilon$ does not belong to the first positive quadrant; it can be solved by translating it, such translation does not modify the actions of $\widetilde{\Lambda^+},\widetilde{\Lambda^-}$ since they are closed paths. Therefore, we can consider the contact manifold $(a_\varepsilon\times \T^2,\lambda)$.
\begin{proposition}
\label{extension a tilde proche}
For each $L>0$ and every $\varepsilon(L)<1/L$, there exists an extension $a_{\varepsilon(L)}$ satisfying the following inclusion of complexes \[ECC^L(\Omega)^2 \hookrightarrow  \underset{\Gamma\in \Z^2}{\bigoplus}\big(ECC^L(a_{\varepsilon(L)},\Gamma)\big)^2,\] and for all pairs of generators $(\Lambda^+,\Lambda^-)\in ECC(\Omega)^2$ we have \[
|\A_{{a_{\varepsilon(L)}}}(\widetilde{\Lambda^\pm})-\A_\Omega(\Lambda^\pm)|\leq \varepsilon(L). \]
Such extension is called an $L$-perturbation of $\p\Omega$.
\end{proposition}
\begin{proof} 
For a fix $L>0$, consider a first curve $a_\varepsilon$ from Proposition~\ref{prop a_epsilon} with $\varepsilon<1/L$. By definition, we have $x^\pm,y^\pm\geq 0$ and the edges $\ecx_{0,y(\alpha)}$, $\ecx_{-x(\alpha),0}$ are admissible for $a_\varepsilon$. By construction of $\widetilde{\Lambda^\pm}$, its edges at positions in $(0,1)$ are edges of $\Lambda^\pm$ admissible for $\p_+\Omega$ at positions in $(0,1)$, hence admissible for $a_\varepsilon$. The edges of $\Lambda^\pm$ at positions $0$ are edges of $\Lambda_{\theta_1}^{m_1}$, which is a convex paths admissible for $a_\varepsilon$, whose edges have positions in $(s(\ecx_{0,1}),0)$, see Remark~\ref{remark admissible position 0 et 1}. Similarly, the path $\Lambda_{\theta_2}^{m_2}$ is admissible for $a_\varepsilon$ with positions in $(1,s(\ecx_{-1,0}))$. About the actions, for a fixed pair $(\Lambda^+,\Lambda^-)$, we have $$\A_{a_\varepsilon}(\widetilde{\Lambda^\pm})\leq x^\pm \varepsilon+\A_a(\Lambda^\pm)+ y^\pm\varepsilon,$$
and up to choosing a small $\varepsilon$, we can find an extension $a_{\varepsilon'}$ with $\varepsilon'=<1/L$ such that
$(\widetilde{\Lambda^+},\widetilde{\Lambda^-})$ belongs to $^\big(ECC^L(a_{\varepsilon'},\Gamma(\Lambda^+,\Lambda^-)\big)^2$ and $|\A_{a_{\varepsilon'}}(\widetilde{\Lambda^\pm})-\A_a(\Lambda^\pm)|\leq \varepsilon'$. The quantity $\varepsilon'$ depends on the pair $(\Lambda^+,\Lambda^-)$, but since there is a finite number of generators in $ECC^L(\Omega)$, we can find an extension $a_{\varepsilon(L)}$ satisfying these two conditions for every pair of generators of $ECC^L(\Omega)^2$. 
\end{proof}

\begin{definition}
\label{definition a_L}
We define a sequence of smooth closed curves $(\tilde{a}_L)_{L> 0}$ by:
\begin{itemize}

\item Each $\tilde{a}_L=a_{\varepsilon(L)}$ is a nice $L$-approximation of $\p\Omega$, as in Definition~\ref{inflectednice smooth approximation}.

\item If $L'>L$, then $\varepsilon(L')<\varepsilon(L)$.

\item $\displaystyle{\lim_{L\rightarrow +\infty}\varepsilon(L)=0}$.
\end{itemize} 
\end{definition}

The sequence of extensions $(\tilde{a}_L)$ gives a sequence of inclusions $$ECC^L(\Omega)^2 \hookrightarrow  \underset{\Gamma\in \Z^2}{\bigoplus}\big(ECC^L(\tilde{a}_L,\Gamma)\big)^2 $$
and every generator $\Lambda$ of $ECC^L(\Omega)$ satisfies $|\A_{\tilde{a}_L}(\widetilde{\Lambda})-\A_\Omega(\Lambda)|\leq \varepsilon(L)$.
\begin{proposition}
\label{proposition inclusion T3 combi}
We deduce the following inclusion of chain complexes 
\[ \big(ECC(\Omega)^2,\delta \big) \hookrightarrow  \underset{\Gamma\in \Z^2}{\bigoplus}\big(ECC(\p \Omega,\Gamma)^2,\delta\big).\]
\end{proposition}
\begin{proof}
By construction, $\displaystyle{\lim_{L\rightarrow +\infty}\tilde{a}_L}=\p \Omega$, and $ECC(\p \Omega,\Gamma)=\displaystyle{\lim_{L\rightarrow +\infty} ECC^L(\tilde{a}_L,\Gamma)}$.
Indeed, every decorated path $\Lambda$ admissible for $\tilde{a}_L$ and satisfying Proposition~\ref{extension a tilde proche} is also admissible and satisfies Proposition~\ref{extension a tilde proche} for every curve $\tilde{a}_{L'}$ with $L'>L$. The correspondence $\langle \delta \Lambda^+,\Lambda^-\rangle=\langle \delta \widetilde{\Lambda^+},\widetilde{\Lambda^-}\rangle$ ensures that the sequence of inclusions can be extended to the chain complexes.
\end{proof}

\subsection{Nested regions}
\label{section positive decorated regions}
Suppose here that the curve $a$ is smooth, that it avoids the axes and satisfies the inflected Hypothesis~\ref{inflected Hyp}. Fix a decorated region $\Rr(\Lambda^+,\Lambda^-)$ satisfying $[\Lambda^+]=[\Lambda^-]$ and the Nesting condition $\Lambda^- \leq \Lambda^+$, we call such a region a \textit{Nested region}. For a small $\varepsilon>0$, let $(s_0^-,s_0^+)=(s_0-\varepsilon,s_0+\varepsilon)$ denote a small neighborhood of the position $s_0$ of an edge $\rho_0$, we have $\sigma(s_0^\pm)=k^\pm v_0$ where $v_0$ is the direction of $\rho_0$ and $k^\pm\in \Z$, moreover
\begin{align*}
k^+-k^- >0 \;&\Rightarrow\; \rho_0 \text{ is an edge of } \Lambda^+. \\
k^+-k^- <0 \; &\Rightarrow \; \rho_0 \text{ is an edge of } \Lambda^-.
\end{align*}

\begin{lemma}
\label{lemma extreme edge en general}
If $s_0\in[0,1]$ satisfies $ a'(s_0)\times \sigma(s_0)=0$ and $\sigma(s)$ is not zero near $s_0$, then $\rho_0$ is either a convex edge of $\Lambda^+$ or a concave edge of $\Lambda^-$. 
\end{lemma}

\begin{proof}
By assumption, $\sigma(s_0^+)$ or $\sigma(s_0^-)$ is not zero for $\varepsilon$ sufficiently small, suppose that $\sigma(s_0^+)\neq 0$, the other case is similar. The equality ensures that $s_0$ is the position of an edge $\rho_0$ of $\Rr(\Lambda^+,\Lambda^-)$.  Writting $\sigma(s_0^\pm)=k^\pm v_0$ as before, then $k^+\neq 0$. Define the function $A$ on $[s_0^-,s_0^+]$ by $$A(s)=a'(s)\times v_0.$$
If follows from $\Lambda^-\leq_a \Lambda^+$ that \begin{align*}0\leq a'(s_0^-)\times \sigma(s_0^-)&=k^-A(s_0^-)\\
0<a'(s_0^+)\times \sigma(s_0^+)&=k^+A(s_0^+).
\end{align*}
The sign of $A$ depends on the convexity type of the curve near $s_0$:
\begin{itemize}
\item If $\rho_0$ is convex, \[
A(s_0^-)\leq 0 \,\,\,\,\,\,\,\text{and}\,\,\,\,\,\,\, A(s_0^+)>0,  \] then $k^- \leq 0$, $k^+> 0$, and $k^+-k^->0$, hence $\rho_0$ is an edge of $\Lambda^+$.
\item If $\rho_0$ is concave, \[
A(s_0^-)\geq 0 \,\,\,\,\,\,\,\text{and}\,\,\,\,\,\,\, A(s_0^+)<0,  \] then $k^-\geq  0$, $k^+< 0$, and $k^+-k^-<0$, hence $\rho_0$ is an edge of $\Lambda^-$.
\end{itemize}
\end{proof}
\begin{proposition}
\label{caracterization of extreme edges}
If the nested region $\Rr(\Lambda^+,\Lambda^-)$ is not a local bigon, its extreme edges are either convex edges of $\Lambda^+$ or concave edges of $\Lambda^-$. 
\end{proposition}
\begin{proof}
If the region is not a local bigon, its extreme edges have positions $s_0$ satisfying $\sigma(s_0)=0$ and $\sigma$ is not zero near $s_0$, and we conclude by Lemma~\ref{lemma extreme edge en general}. 
\end{proof}
Recall that the index of $\Rr=\Rr(\Lambda^+,\Lambda^-)$ is defined by 
\[I(\Rr)=2Area(\Rr)+\rhocx(\Lambda^+)-\rhocv(\Lambda^+)+\rhocv(\Lambda^-)-\rhocx(\Lambda^-)-H(\Lambda^+)+H(\Lambda^-).\]

\begin{definition}
\label{definition cz(rho)}
If $\rho$ is an edge with multiplicity $m_\rho$, define its index $cz(\rho)$ by:
\begin{itemize}
\item $cz(\rho)=2m_\rho$ if $\rho=\ecx$ of $\Lambda^+$ or $\rho=\ecv$ of $\Lambda^-$.
\item $cz(\rho)=2m_\rho-1$ if $\rho=\hcx$ of $\Lambda^+$ or $\rho=\hcv$ of $\Lambda^-$.
\item $cz(\rho)=1$ if $\rho=\hcv$ of $\Lambda^+$ or $\rho=\hcx$ of $\Lambda^-$.
\item $cz(\rho)=0$ if $\rho=\ecv$ of $\Lambda^+$ or $\rho=\ecx$ of $\Lambda^-$.
\end{itemize}
\end{definition}
\noindent We observe that
\begin{itemize}
\item $cz(\rho)\geq 0$ for every edge $\rho$.

\item If $\rho$ is an extreme edge, then  $cz(\rho)\geq 1$ with equality when $\rho=\hcx$ of $\Lambda^+$ or $\rho=\hcv$ of $\Lambda^-$, with no multiplicity.
\end{itemize}
\begin{lemma}
\label{lemma index avec czrho}
If the paths $\Lambda^+$ and $\Lambda^-$ are internally disjoint, then \[I\big(\Rr(\Lambda^+,\Lambda^-)\big)=2i(\Lambda^+,\Lambda^-)-2+\sum_{\rho}cz(\rho)\]
where the sum runs over all edges in $\Lambda^+,\Lambda^-$.
\end{lemma}
\begin{proof}
It follows from $\Lambda^-\leq \Lambda^+$ that the region $\Rr(\Lambda^+,\Lambda^-)$ has a nonnegative area, and by Pick's formula we obtain \[2Area\big(\Rr(\Lambda^+,\Lambda^-)\big)=2i(\Lambda^+,\Lambda^-) - 2 + \sum_{\rho} m_\rho.\]
Since the quantities $\rhocx,\rhocv,\hcx,\hcv$ are additive under concatenations, we conclude from the following observations:
\begin{itemize}
\item If $\rho$ is an edge of $\Lambda^+$, then $m_\rho=\rhocx(\rho)$ and $2\rhocx(\rho)-\rhocv(\rho)-H(\rho)=cz(\rho)$.
\item If $\rho$ is an edge of $\Lambda^-$, then $m_\rho=\rhocv(\rho)$ and $2\rhocv(\rho)-\rhocx(\rho)+H(\rho)=cz(\rho)$ 
\end{itemize}

\end{proof}

\begin{lemma}
\label{region I=0}
If $\Lambda^+$ and $\Lambda^-$ are internally disjoint and $\Rr=\Rr(\Lambda^+,\Lambda^-)$ is not a local bigon, then $I(\Rr)\geq 0$ with equality if and only if $\Lambda^+$ and $\Lambda^-$ satisfy $(a)$, $(b)$, $(c)$ or $(d)$ in Proposition~\ref{proposition (a)bcdy} (before the label switch).
\end{lemma}
\begin{proof}
A region satisfying $(a)$, $(b)$, $(c)$ or $(d)$ in Proposition~\ref{proposition (a)bcdy} immediately satisfies the lemma. Conversaly, since $\Rr$ is not a local bigon, it follows from Proposition~\ref{caracterization of extreme edges} that it has (at least) two extreme edges, hence $\sum_{\rho}cz(\rho) \geq 2$ and $I(\Rr)\geq 0$ by Lemma~\ref{lemma index avec czrho}. The equality $I(\Rr)=0$ ensures that $i(\Lambda^+,\Lambda^-)=0$ and $cz(\rho)=0$ for all other edges. It follows that there are only two extreme edges $\rho^\pm$; since $cz(\rho^\pm)=1$, they have no multiplicity and are convex edges of $\Lambda^+$ or concave edges of $\Lambda^-$. It corresponds to the description in Proposition~\ref{proposition (a)bcdy} before the label switch.
\end{proof}
We make the distinction between two types of nested regions.
\begin{definition}
We say that $\Rr(\Lambda^+,\Lambda^-)$ is:
\begin{itemize}
\item a \textit{nice region} if the only convex edges of $\Lambda^+$ and the only concave edges of $\Lambda^-$ are the extreme edges.
\item a \textit{bad region} if not, meaning that there is at least one non-extreme edge that is either a convex
edge of $\Lambda^+$ or a concave edge of $\Lambda^-$.
\end{itemize}
\end{definition}
Local bigons are the only nested regions that do not fit into this dichotomy. A region is nice if and only if the description of its extreme edges in Proposition~\ref{caracterization of extreme edges} is a necessary condition, a region satisfying $I(\Rr)=0$ in Lemma~\ref{region I=0} is a nice region and satisfies $\Lr(\Lambda^+,\Lambda^-)=1$.
\newpage
\begin{proposition}
\label{proposition region I=1}
Suppose that $\Lambda^+$ and $\Lambda^-$ are internally disjoint and that $\Rr=\Rr(\Lambda^+,\Lambda^-)$ is not a local bigon.\\

$(i)$ If $I(\Rr)=1$, then $\Rr$ is either:
\begin{itemize}[label=$\cdot$]
\item a nice region satisfying Proposition~\ref{proposition (a)bcdy}, and $\langle \delta \Lambda^+,\Lambda^-\rangle \neq 0$.
\item a bad region with two extreme edges labelled `$h$' with no multiplicity, one non-extreme edge that is either an edge $\hcx$ of $\Lambda^+$ or an edge $\hcv$ of $\Lambda^-$, and all the other possible non-extreme edges are edges $\ecv$ of $\Lambda^+$ or edges $\ecv$ of $\Lambda^-$.
\end{itemize}

$(ii)$ If $I(\Rr)=2$, then $\Rr$ is either:
\begin{itemize}[label=$\cdot$]
\item a nice region obtained from $(a)$, $(b)$, $(c)$, or $(d)$ in Proposition~\ref{proposition (a)bcdy} after switching two distinct labels `$e$'$\leftrightarrow$ `$h$'. It satisfies $H(\Lambda^+)=H(\Lambda^-)$.
\item a bad region satisfying $H(\Lambda^+)\neq H(\Lambda^-)$.
\end{itemize}
\end{proposition}

\begin{proof}
$(i)$ Since $\Rr$ is not a local bigon, then $\sum_\rho cz(\rho)\geq 2$ and it follows from Lemma~\ref{lemma index avec czrho} that $i(\Lambda^+,\Lambda^-)=0$. To obtain $I(\Rr)=1$, we must start with an index-$0$ region -- a nice satisfying Proposition~\ref{proposition (a)bcdy} before switching a label by Lemma~\ref{region I=0}) -- and we must switch one edge $\rho$ into a new edge $\rho'$ satisfying $cz(\rho')=cz(\rho)+1$. There are two possibilities:
\begin{itemize}
\item A label switch on any edge while preserving the convexity type, it gives a nice region satifying Proposition~\ref{proposition (a)bcdy}, and $\langle \delta \Lambda^+,\Lambda^-\rangle \neq 0$.
\item A switch $\ecv$ into $\hcx$ on $\Lambda^+$ or $\ecx$ into $\hcv$ on $\Lambda^-$, it gives a bad region.
\end{itemize}
$(ii)$ As before, we start with an index-$0$ region, and, using Lemma~\ref{lemma index avec czrho}, we can obtain an index-$2$ region $\Rr$ via three possibilities:
\begin{itemize}
\item $i(\Lambda^+,\Lambda^-)=1$: $\Rr$ corresponds to the region described in Proposition~\ref{proposition (a)bcdy} before switching a label with one interior point instead of zero. It is a bad region with $H(\Lambda^+)-H(\Lambda^-)=2$.
\item $i(\Lambda^+,\Lambda^-)=0$, we start with a nice index $0$ region as described in Proposition~\ref{proposition (a)bcdy} before switching a label, and we switch two different labels while preserving the convexity, the region stays nice.
\item $i(\Lambda^+,\Lambda^-)=0$, we start with a nice index-$0$ region as described in Proposition~\ref{proposition (a)bcdy} before switching a label, and we do any modification that gives an index $2$ region, without being the modification described in the previous point. It can be switching two labels while switching one or two convexity types, or switching one label $\ecv$ into $\ecx$ on $\Lambda^+$, or switching one label $\ecx$ into $\ecv$ on $\Lambda^-$. All these possibilities give $H(\Lambda^+)\neq H(\Lambda^-)$.
\end{itemize}
\end{proof}
\begin{remark}
\label{remark combi Umap}
We prove in this paper that the ECH differential is described by nice index-$1$ nested regions $\Rr(\Lambda^+,\Lambda^-)$, meaning that $\Lambda^-$ is obtained from $\Lambda^+$ by rounding or co-rounding a corner while loosing a label `$H$'. Similarly, our conjecture is that the U-map must be described by nice index-$2$ nested regions $\Rr(\Lambda^+,\Lambda^-)$, meaning that $\Lambda^-$ is obtained from $\Lambda^+$ by rounding or co-rounding a corner while loosing no label `$H$', as in Proposition~\ref{proposition region I=1}. This would recover the combinatorial U-map in \cite{ECHofT3}: rounding a convex corner while loosing no label `$\hcx=H$'.
\end{remark}

\section{Embedded contact homology (ECH)}
\label{Review of ECH}

Consider a contact $3$-manifold $(Y,\lambda)$. If $\gamma$ is a closed simple Reeb orbit, since the Reeb flow preserves $\xi$, its linearization induces a symplectic linear map $P(\gamma)$ on $(\xi_{\gamma},d\lambda)$, called the \textit{return map} of $\gamma$. The orbit $\gamma$ is \textit{nondegenerate} if $1$ is not an eigenvalue of $P(\gamma)$. A nondegenerate orbit $\gamma$ is elliptic if the eigenvalues of $P(\gamma)$ belong to the unit circles, and (positive, resp. negative) hyperbolic is the eigenvalues are (positive, resp. negative) real numbers. We suppose that the contact form $\lambda$ is \textit{nondegenerate} -- all the Reeb orbits are nondegenerate. Considering the symplectization $(\R_t\times Y,d(e^t\lambda))$, an almost complex structure $J$ on this symplectization is \textit{admissible} if it is $\R$-invariant, $J(\p_t)=R$ where $R$ denotes the Reeb vector field, and $J$ sends the contact structure $\xi=ker(\lambda)$ to itself in a positive way, in other words $d\lambda(\cdot,J\cdot)>0$ on $\xi$. We now give a short review on the ECH of $(Y,\lambda)$, see \cite{echlecture}\cite{echquantitative}\cite{echindex} for further details.
\paragraph{Orbit sets and pseudoholomorphic curves.}
An \textit{orbit set} $\alpha=\lbrace (\alpha_i,m_i) \rbrace$ is a finite set of pairs $(\alpha_i,m_i)$, where $\alpha_i$ is a simple closed embedded Reeb orbit of $(Y,\lambda)$, and $m_i\in \N$ its multiplicity. An orbit $\gamma$ with multiplicity $m$ is often denoted by $\gamma^m$. The \textit{action} and the \textit{homology class} of an orbit set are defined by \begin{align*}
&\A(\alpha)=\sum_i m_i\A(\alpha_i), &[\alpha]=\sum_i m_i[\alpha_i] \, \in H_1(Y).\end{align*} Given two orbit sets $\alpha=\lbrace (\alpha_i,m_i) \rbrace$ and $\beta=\lbrace (\beta_j,n_j) \rbrace$ with $[\alpha]=[\beta]\in H_1(Y)$, let $H_2(Y,\alpha,\beta)$ be the set of
2-chains $S$ in $Y$ such that \[\p S = \sum_i m_i\alpha_i - \sum_j n_j\beta_j.\] If $J$ is an admissible almost complex structure on $\R\times Y$, we can consider \textit{$J$-holomorphic curves} $C$ in $(\R_t\times Y,d(e^t\lambda),J)$, also called \textit{$J$-curves}, or simply curves when $J$ is implicit. From \cite{pseudocurvesymplectization}, these curves must have \textit{positive ends} at some orbit set $\alpha$ and \textit{negative ends} at some orbit set $\beta$, implying that the homology class $[C]:=[\pi_Y(C)]$ satisfies $[C]\in H_2(Y,\alpha,\beta)$, with $\pi_Y$ the usual projection on $Y$. We denote by $\M^J(\alpha,\beta)$, or simply $\M(\alpha,\beta)$, the moduli space of such curves, always considered up to biholomorphisms.  The ends of $C$ are determined by \textit{partition conditions} on $\alpha$ and $\beta$. For example, if $\alpha=\lbrace\alpha_0^2 \rbrace$, the curve $C$ could have one end with multiplicity $2$ or two ends with multiplicity $1$ at $\alpha_0$.
A curve $C\in \M(\alpha,\beta)$ with a connected domain is called \textit{irreducible}, and an irreducible curve is either \textit{simple} or \textit{multiply covered}. A simple curve is embedded except on a countable set of points, and we also consider (fully) \textit{embedded} curves on which the ECH theory is based. 

\paragraph{The Fredholm index.}
It is always possible to choose a \textit{generic} $J$ such that all the irreducible simple curves in $\M^J(\alpha,\beta)$ are \textit{transverse}, this makes the space $\M^J(\alpha,\beta)$ a manifold with dimension equal to the \textit{Fredholm index} of any such curve in $\M^J(\alpha,\beta)$. The Fredholm index ind($C$) of an irreducible simple curve $C$ is given by \[\mathrm{ind(C)}=-\chi(C)+2c_\tau(C)+\sum CZ_\tau(\gamma_i^\pm)-\sum CZ_\tau(\gamma_i^\pm)\]
where the terms on the right hand side are defined as follows. First, $\chi$ is the usual Euler characteristic. Second, $\tau$ is a trivialization of the contact structure $\xi=\ker(\lambda)$ over the positive ends $\gamma_i^+$ and the negative ends $\gamma_i^-$ of $C$. Third, \[c_\tau(C)=c_1(\xi_C,\tau)\] is the \textit{relative first Chern class} of the complex line bundle $\xi_{|C}$ with respect to the trivialization $\tau$. Finally,  $CZ_\tau(\gamma_i^\pm)$ is the \textit{relative Conley-Zehnder index} of the Reeb orbit $\gamma_i^\pm$. More details about these two quantities are given in the next paragraphs. The Fredholm index ind($C$) does not depend on the choice of the trivialization $\tau$. 
\paragraph{The relative Conley-Zehnder index.}
If $\Psi_t$ denotes the Reeb flow of $\lambda$, and $\gamma$ is a Reeb orbit with period $T$, the maps $D\Psi_t(\gamma):\xi(\gamma(0))\rightarrow \xi(\gamma(t))$ for $t\in [0,T]$ can be regarded, using our trivialization $\tau$, as a path of symplectic $2\times2$ matrices $A(t)= D\Psi_t(\gamma)_{|\tau}$. The linearized return map corresponds to $P(\gamma)=A(T)$. To such path $(A(t))_{t\in[0,T]}$ can be associated the Conley-Zehnder index $CZ_\tau(\gamma)$, see for example \cite{czindexgutt}, this index is given explicitely by:
\begin{itemize}
\item If $\gamma$ is elliptic with rotation angle $\theta\in \R/\Z$ and multiplicity $k$,  $$CZ_\tau(\gamma^k)=2\lfloor k\theta \rfloor +1. $$
\item If $\gamma$ is hyperbolic with multiplicity $k$, there exists $n\in \Z$ such that $$CZ_\tau(\gamma^k)=kn $$
where $n$ is even (resp. odd) if $\gamma$ is \textit{positive} (resp. \textit{negative}) hyperbolic. 
\end{itemize}
\paragraph{The relative first chern class.}

This quantity is topological, it is in fact defined for any $Z\in H_2(Y,\alpha,\beta)$, and $c_\tau(C)=c_\tau([C])$ for $C\in\M(\alpha,\beta)$. Let $S$ be a compact connected surface in $[-1,1]\times Y$ representing $Z$, i.e. $[\pi_Y(S)]=Z$. The trivialization $\tau$ ensures the existence of a nowhere-vanishing section $\varsigma$ along $\p S$. Obstructing the extension of $\varsigma$ over the entire surface $S$ produces zeros and defines its relative first Chern class $$c_\tau(Z)=c_1(\xi_{|S},\tau)=\# \varsigma_{|S}^{-1}(\lbrace 0 \rbrace)$$
where $\#$ denotes a signed count. The relative first chern class does not depend on the choice of the section $\varsigma$.
\paragraph{The ECH index.} 
Given two orbit sets $\alpha,\beta$ with $[\alpha]=[\beta]$, and $Z\in H_2(Y,\alpha,\beta)$, the ECH index of $Z$ is defined by $$I(Z)=c_\tau(Z)+Q_\tau(Z)+CZ^I_\tau(\alpha)-CZ_\tau^I(\beta)$$
where $Q_\tau(Z)$ is a relative intersection pairing defined in the next paragraph. If $\alpha=\lbrace (\alpha_i,m_i)$, the relative Conley-Zehnder index of $\alpha$ is defined by \[CZ_\tau(\alpha)=\sum_i \sum_{k=1}^{m_i}CZ_\tau(\alpha_i^k).\] The ECH index of any $C\in \M(\alpha,\beta)$ is defined by $I(C)=I([C])$.
\paragraph{The relative intersection pairing $Q_\tau$.}
It adapts to $Z\in H_2(Y,\alpha,\beta)$ the usual intersection of embedding closed surfaces. If $S$ is a surface representing $Z$, we would like to perturb $S$ into another embedded surface $S'$ and compute their intersection number, however, we may create or loose intersections on their boundaries; we need $S'$ to also represent $Z$. We can resolve this issue by considering the trivialization $\tau$. Fix a first embedded (except on its boundary) surface $S$ in $[-1,1]\times Y$ representing $Z$. For a some small $\varepsilon>0$:
\begin{itemize}
\item Perturb $S$ on $[-1+\varepsilon,1-\varepsilon]\times Y$ into a new embedded surface $S_\varepsilon$ such that the intersections between $S$ and $S_\varepsilon$ are transverse and only occuring on $(-1+\varepsilon,1-\varepsilon)\times Y$.
\item Perturb $S_\varepsilon$ on $([-1,-1+\varepsilon] \times Y)\cup([1-\varepsilon,1]\times Y)$ into another surface $S_{\varepsilon,\tau}$ by pushing the boundary $\p S_\varepsilon$ in the $\tau$-direction, coherently with the orientations of $\alpha$ and $\beta$; it ensures that $S_{\varepsilon,\tau}$ also represents $Z$. We can choose this perturbation such that the intersections between $S_\varepsilon$ and $S_{\varepsilon,\tau}$ are transverse and do not occur on $(\lbrace -1\rbrace \times Y)\cup(\lbrace1 \rbrace\times Y)$.

\end{itemize}
The relative intersection pairing $Q_\tau(Z)$ is defined as the signed intersection number between $S$ and $S_{\varepsilon,\tau}$. This quantity depends on $\tau$, but does not depend on the choices of $S$, $\varepsilon$, $S_\varepsilon$, $S_{\varepsilon,\tau}$.
\paragraph{Properties of the ECH index.} 
\label{properties ECH index}
\begin{itemize}
\item The ECH index $I(Z)$ does not depend on the choice of the trivialization $\tau$.
\item If $Y$ is diffeomorphic to $T^3$, $(0,1)\times \T^2$, or $S^3$, the index ECH $I(Z)$ does not depend on the choice of $Z\in H_2(Y,\alpha,\beta)$.
\item If $C\in\M(\alpha,\beta)$ is irreducible and simple, then $ \mathrm{ind(C)}\leq I(C)$ with equality when $C$ is embedded.
\item A curve $C\in\M(\alpha,\beta)$ has ECH index $I(C)=0$ if and only if it is a union of trivial cylinders (with possible multiplicities).
\item A curve $C\in\M(\alpha,\beta)$ has ECH index $I(C)=1$ if and only if $C=C_0\sqcup C_1$, where $C_0$ is a union of trivial cylinders, and $C_1$ is an irreducible embedded curve with $I(C_1)=1$.
\item If $C\in\M(\alpha,\beta)$ is irreducible and simple, then $\mathrm{ind(C)}\leq I(C)$ with equality when $C$ is embedded.
\end{itemize}

\paragraph{The partition conditions.}
\label{partition condition}The behaviour of the ends of $C\in \M(\alpha,\beta)$ is determined by the following \textit{partition conditions}. If $(\gamma,m)$ is a Reeb orbit in $\alpha$ or $\beta$, denote by $p^+(\gamma^{m})$ and $p^-(\gamma^{m})$ the partition associated with a positive and negative end of $C$ at $(\gamma,m)$. If $p^+(\gamma^{m})=(p_1,...,p_n)$, the curve $C$ has $n$ ends at $\gamma$, each end has multiplicity $p_i$, and $\sum_{i=1}^n p_i=m$. The integers $p_1,...,p_n$ are determined as follows.
\begin{itemize}
\item If $\gamma=h$ is positive hyperbolic, then $p^\pm(h)=(1,...,1)$.
\item If $\gamma=e^m$ is elliptic with rotation angle $\theta$,
\begin{itemize}[label=$\cdot$]
\item For $p^+(e^m)$: consider $\Lambda_\theta^m$ the highest convex path below the line through $(m,0)$ and with slope $-\theta$ (i.e. $\Lambda_{\theta}^m=\Lambda_{\theta_1}^{m_1}$ in Definition~\ref{definition highest convex path}). The partition $p^+(e^m)=(p_1,...,p_n)$ is given by the horizontal displacement of $\Lambda_\theta^m=\rho_{p_1,q_1}...\rho_{p_n,q_n}$. 
\item For $p^-(e^m)$: consider $\Lambda_{-\theta}^m$ the highest or lowest convex path below the line through $(0,m)$ and with slope $\theta$ (i.e. $\Lambda_{\theta}^m=\Lambda_{-\theta_2}^{m_2}$ in Definition~\ref{definition highest convex path}). In this case, the partition $p^-(e^m)=(q_1,...,q_n)$ is given by the vertical displacement of $\Lambda_\theta^m=\rho_{p_1,-q_1}...\rho_{p_n,-q_n}$.
\end{itemize}
\end{itemize}
For example, if $0<\theta<<1$, then $p^+(e^m)=(1,...,1)$ and $p^-(e^m)=(1)$.

\paragraph{Topological complexity.}
\label{Topological complexity of curves}
The topology of a curve $C\in\M(\alpha,\beta)$, and in particular its genus, can be controlled as follows. If $\alpha=\lbrace (\alpha_i,m_i) \rbrace$ and $\beta=\lbrace (\beta_j,n_j) \rbrace$, for any $Z\in H_2(Y,\alpha,\beta)$, define the index \[J_0(Z)=-c_\tau(Z)+Q_\tau(Z)+ \sum_i \sum_{k=1}^{m_i-1}CZ_\tau(\alpha_i^k)-\sum_j \sum_{k=1}^{n_j-1}CZ_\tau(\beta_j^k).\]
If we denote by $d_i^+$ and $d_j^-$ the number of ends of $C$ at $\alpha_i$ and $\beta_j$, then \[-\chi(C)+\sum_i (d_i^+-1) + \sum_j (d_j^--1) \leq J_0(C).\]

\paragraph{ECH generators and grading.}

An \textit{ECH generator} is an orbit set $\alpha=\lbrace(\alpha_i,m_i)\rbrace$ where hyperbolic Reeb orbits $\alpha_i$ have multiplicity $m_i=1$. If $\Gamma\in H_1(Y)$, the complex $ECC(Y,\lambda,\Gamma)$ is the $\Z_2$-module generated by ECH generators $\alpha$ of homology class $[\alpha]=\Gamma$. For $L>0$, denote by $ECC^L(Y,\lambda,\Gamma)$ the filtered complex generated by ECH generators $\alpha$ of action $A(\alpha)<L$.\\
The complex $ECC(Y,\lambda,\Gamma)$ admits a grading given by the ECH index, which is relative in general. Fix a generator $\eta\in ECC(Y,\lambda,\Gamma)$, whose grading is fixed to be zero. For every $\alpha\in ECC(Y,\lambda,\Gamma)$, its ECH index is defined by \[I(\alpha)=I(\alpha,\eta)=I(Z)\] with $Z\in H_2(Y,\alpha,\eta)$. If $Y$ is diffeomorphic to $T^3,(0,1)\times \T^2$ or $S^3$, this index ensures a $\Z$-grading on $ECC(Y,\lambda,\Gamma)$ and $I(\alpha)$ does not depend on the choice of $Z$. When $\Gamma=0$, we choose $\eta=\emptyset$.
\paragraph{The ECH differential.}
If $J$ is a generic admissible almost complex structure on $\R \times Y$, denote by $\M_1^J(\alpha,\beta)$ the space of curves $C\in\M^J(\alpha,\beta)$ with ECH index $I(C)=1$. The ECH differential $\p$ is  defined as follows. For every ECH generator $\alpha\in ECC(Y,\lambda,J)$, \[ \p \alpha = \sum_{\beta} \#_2 \big( \M_1^J(\alpha,\beta)/\R \big ) \beta \] 
where $\#_2$ corresponds to the mod $2$ count. The differential $\p$ is compatible with the filtration, in the sens that $\langle \p\alpha,\beta\rangle\neq 0$ implies $\A(\beta)\leq \A(\alpha)$, which follows from the energy positivity of $J$-curves. The ECH differential makes $\big(ECC(Y,\lambda,\Gamma,J),\p\big)$ a filtered chain complex. The associated homology groups satisfy the following topological invariance.
\begin{theorem}[Topological invariance\cite{echlecture}]
\label{topological invariance}
Up to homotopy classes of oriented $2$-plane fields, one can define an absolute grading that makes the homology group $ECH(Y,\lambda,J,\Gamma)$ only depending on $Y$ and the structure $\xi$, denoted by $ECH(Y,\xi,\Gamma)$.
\end{theorem}
\paragraph{ECH capacities.}
It can be defined on $\big(ECC^L_*(Y,\lambda,0,J),\p\big)$ a $-2$ degree map $U_z$, that counts ECH index $2$ curves in $\M^J(\alpha,\beta)$ passing through a fixed point $z\in Y$. The map $U_z$ induces a map $$U:ECH^L_*(Y,\xi,0) \rightarrow ECH_{*-2}^L(Y,\xi,0)$$ that does noes depend anymore on $z$, it is called the \textit{$U$-map}. The homology group $ECH_0(Y,\lambda,J,0)$ contains the \textit{ECH contact invariant} $c(\xi)=[\emptyset]\in ECH(Y,\xi,0)$. If the $U$-map is an isomorphism and the contact invariant $c(\xi)$ is not zero (for example when $Y$ is diffeomorphic to $(0,1)\times \T^2$, $\T^3$, $S^3$, or $Y$ is the boundary of a Liouville domain), the ECH capacities are defined for all $k\geq 0$ by $$c^{ECH}_k(Y,\lambda)=inf \lbrace L\geq 0 \, | \, \exists \alpha \in ECC_{2k}^L(\p X,\lambda,0,J) \,, \, U^k(\alpha)=c(\xi) \rbrace. $$
If the contact form $\lambda$ is degenerate, we choose a sequence $(\lambda_n)$ of nondegenerate contact forms converging to $\lambda$, and the ECH capacities are defined by $$c^{ECH}_k(Y,\lambda)=\lim_n c_k(Y,\lambda_n),$$ it does not depend on the choice of the approximations $\lambda_n$. If $(X,\omega)$ is a Liouville domain with contact type boundary $(\p X,\lambda)$, its \textit{ECH capacities} are $$c^{ECH}_k(X,\omega)=c^{ECH}_k(\p X,\lambda). $$
The definition does not depend on the choice of the contact form $\lambda$ satisfying $d\lambda=\omega_{|\p X}$. The definition of ECH capacities can be extended to any symplectic 4-manifold $(X,\omega)$ by $$c_k(X,\omega)=\underset{(X',\omega')}{\sup}\lbrace{c_k(X',\omega')\rbrace}$$ where $(X',\omega')$ is any Liouville domains symplectically embedded into $(X,\omega)$.

\begin{proposition}[\cite{echlecture}]
\label{continuity c_k}
If $\mathcal{X}$ denotes the set of symplectic 4-manifolds, for all $k\geq 0$, the function $:X\in \mathcal{X}\rightarrow c_k(X)$ is continuous with respect to the Haussdorf metric.
\end{proposition}
\paragraph{ECH of $Y\simeq S^3$.}
Suppose that $(Y,\lambda)$ is a contact manifold with $Y$ diffeomorphic to $S^3$, and $\lambda$ a nondegenerate contact whose contact structure $\ker(\lambda)=\xi_{st}$ is the standard one on $S^3$. The boundary of a smooth star-shaped toric domain is an exemple of such manifold. Since $H_1(Y)=0$, we omit the homology class and write $ECH(Y, \xi_{st})$.
\begin{proposition}
\label{ECH groups toric domains}
The ECH homology groups are $$ECH_*(Y,\xi_{st})=\left\{\begin{array}{ll} \Z/2\Z &\mbox{if }  * \in 2\N. \\
0 &\mbox{if not.} \end{array}\right. $$

\end{proposition}
This result follows from the topological invariance $Y \simeq S^3 \simeq E(a,b)$, all equiped with $\xi_{st}$, and the fact that an irrational ellipsoid satisfies such property, see \cite{echlecture}. We deduce from it a spectral \textit{min-max formula} for the ECH capacities.

\begin{proposition}
\label{formula ECH capacities toric}
If $k\geq 0$, the ECH capacities of $Y$ are given by $$c_k(Y,\lambda)=\underset{[\alpha_1+...+\alpha_r]\neq 0}{\min}\;\;\;\underset{i\in[1,r]}{\max}\;\;\; \A(\alpha_i) $$
where the non-exact cycles $\alpha_1+...+\alpha_r\in ECC_{2k}(Y,\lambda)$ are minimal in the sens that they do not not stricly contain other cycles.
\end{proposition}

\begin{proof}
Denote by $\zeta_k$ the unique non-zero element in $ECH_{2k}(Y,\xi_{st})$, with $\zeta_0=[\emptyset]$. Since the U-map is an isomorphism, we have $U(\zeta_k)=\zeta_{k-1}$ for $k\geq 1$. It follows
 \begin{align*}
 c_k(Y,\lambda)&=\inf \lbrace L\geq 0 \; | \; \exists \alpha \in ECC_{2k}^L(Y,\lambda) \; \; [\alpha] = \zeta_k \rbrace \\
 &=\inf\lbrace L \geq 0 \;|\; \exists \alpha_1,...,\alpha_r \in ECC_{2k}^L(Y,\lambda), \; [\alpha_1+...+\alpha_r] \neq 0 \rbrace.  \end{align*}
where $\alpha_1+...+\alpha_n$ denotes a representation of $\zeta_k$. We start with the inequality ``$c_k\leq \min$-$\max$''. Fix a minimal non-exact cycle $[\alpha_1+...+\alpha_r]\neq 0$ minimizing the min-max quantity, and consider $L=max \big\lbrace\A(\alpha_i), \, i\in\left[1,r\right] \big \rbrace$. For all $\varepsilon>0$, $[\alpha_1+...+\alpha_r]\neq 0 \in ECH_{2k}^{L+\varepsilon}(Y,\xi_{st})$ and $$c_k(Y,\lambda)\leq L =\underset{[\alpha_1+...+\alpha_r]\neq 0}{\min}\;\;\;\underset{i\in[1,r]}{\max}\;\;\; \A(\alpha_i)$$  
For the reverse inequality, let $L$ be any nonnegative number such that $\zeta_k$ belongs to $ECH_{2k}^L(Y,\xi_{st})$, consider $\alpha_1,...,\alpha_r \in ECC_{2k}^L(Y,\lambda)$ such that
$$[\alpha_1+...+\alpha_r]=\zeta_k,$$ and suppose that it is minimal. We obtain $$\underset{[\alpha_1+...+\alpha_r]\neq 0}{\min}\;\;\;\underset{i\in[1,r]}{\max}\;\;\; \A(\alpha_i) \leq L.$$ The left-hand side does not depend on $L$, we conclude by passing to the infimum over $L$.
\end{proof}

\section{ECH generators and decorated paths}
\label{section ECH generators and decorated paths and good perturbation}
Let $(Y_a,\lambda)$ be the smooth contact manifold as in Definition~\ref{definition Ya} associated with a star-shaped smooth simple curve $a$ satisfying the inflected Hypothesis~\ref{inflected Hyp}. In this section, we prove the correspondence between ECH generators and (admissible) decorated paths. For simplicity, we suppose that the star-shapedness center of the curve is always $P=(0,0)$ (which is already true for star-shaped toric domains), the general proof is similar up to translations. The case $a\times \T^2\simeq (0,1)\times \T^2$ for an open curve can be deduced from the two other cases by considering $s\in (0,1)$ instead of $[0,1]$; hence, we suppose that $a$ is parametrized by $[0,1]$. We denote by $n=(n_1,n_2)=(-a_2',a_1')$ the outward normal vector.
\subsection{Contact dynamics and Morse-Bott perturbation}
\label{section contact dynamic}
Denote by $(z_1,z_2)$ the usual coordinates on $\C^2$, with $z_k=x_k+iy_k$, and consider the polar coordinates defined by $z_k=\sqrt{\frac{\mu_k}{\pi}}e^{i\theta_k}$ for $(\mu_1,\mu_2)$ in $\R_{\geq 0}^2$ and $(\theta_2,\theta_2)\in \T^2$, which are well defined when $z_1,z_2\neq 0$. The standard symplectic form $\omega_{st}$ on $\C^2$ is given in polar coordinates by
$$\omega_{st}=\frac{1}{2\pi}(d\mu_1\wedge d\theta_1 + d\mu_2 \wedge d\theta_2).$$
It follows \[ Y_a=\Big\lbrace \big(\sqrt{\frac{a_1(s)}{\pi}}e^{i\theta_1},\sqrt{\frac{a_2(s)}{\pi}}e^{i\theta_2}\big),\,\, s\in[0,1],\, \theta_1,\theta_2\in[0,2\pi] \Big\rbrace.\]
From now on, we consider the coordinates $(s,\theta_1,\theta_2)\in  [0,1]\times \T^2$ on $Y_a$. The contact form $\lambda$ and its corresponding Reeb vector field are given by
\begin{align*}
\lambda(s)&=\frac{1}{2\pi}( a_1(s)d\theta_1 + a_2(s) d\theta_2) \\
R(s)&=\frac{2\pi}{(a.n)(s)}\big(n_1(s)\p_{\theta_1}+n_2(s)\p_{\theta_2}\big)
\end{align*}here, we fix $d\theta_2=\p_{\theta_2}=0$ at $s=0$, and $d\theta_1=\p_{\theta_1}=0$ at $s=1$ by convention. The condition $(a.n)(s)=(a'\times a)(s)>0$ follows from the star-hapedness assumption, and we observe that $R(s)$ does not depend on the orientation of the curve.\\

The closed Reeb orbits are described as follows.
\begin{itemize}
\item If $s\in(0,1)$ and $a'(s)=d(p,q)$ with a positive integer $d$ and relatively prime $p,q\in \Z$, then there is a $S^1$-family $S_{p,q}$ of degenerate Reeb orbits $\gamma$, all laying on the same torus, of actions $$\A(S_{p,q}):=\A(\gamma)= (p,q) \times a(s)$$ and homology classes $[\gamma]=(-q,p)\in \Z^2$, positively colinear with $n(s)$.

\item When $Y_a=\p X_\Omega$, and $\theta_1,\theta_2$ are the two associated irrational angles,
\begin{itemize}[label=$\cdot$]

\item For $s=0$, there is a nondegenerate elliptic Reeb orbit $\gamma_1$ with rotation angle $\theta_1$. The orbit lives in the plane $\lbrace z_1=0 \rbrace$, of action $\A(\gamma_1)=a_2(0)$, and homology class $[\gamma_1]=(0,1)\in \Z^2$. 

\item For $s=1$ there is a nondegenerate elliptic Reeb orbit $\gamma_2$ with rotation angle $\theta_2$. The orbit lives in the plane $\lbrace z_2=0 \rbrace$, of action $\A(\gamma_2)=a_1(1)$, and homology class $[\gamma_2]=(1,0)\in \Z^2$.
\end{itemize}
\end{itemize}
For example, if $a,b>0$, and $a(s)=(s,f(s))$ with $f(s)=-\frac{b}{a}s + b$ for $s\in [0,a]$, the Reeb vector field associated with $(\p E(a,b),\lambda)$ is \begin{align*}
R(s)=\frac{2\pi}{a}\p_{\theta_1} + \frac{2\pi}{b}\p_{\theta_2}.
\end{align*} We recover the usual Reeb vector field on the boundaries of ellipsoids $E(a,b)$ (\cite[Example 1.8]{echlecture}). Since $a/b\notin \Q$ by the inflected hypothesis, there are two nondegenerate eliptic Reeb orbits $\gamma_1$ and $\gamma_2$ of actions $\A(\gamma_1)=b$ and $\A(\gamma_2)=a$.\\

If $(Y_a,\lambda)$ is not an irrational ellipsoid, the contact form $\lambda$ is always degenerate. The associated contact structure, which is the $\xi_{st}$ the standard one on $S^3$, admits the following trivialization $\tau$. If $s\in (0,1)$, consider \[\tau(s,\theta_1,\theta_2)=\big(\p_s,\eta(s) \big)\]
with $\p_s=a_1'(s)\p_{\mu_1}+a_2'(s)\p_{\mu_2}$ and $\eta(s)=a_2(s)\p_{\theta_1}-a_1(s)\p_{\theta_2}$.
\begin{itemize}
\item If $Y_a=a\times \T^2$, it can be extended into a global trivialization for $s\in[0,1]$. 

\item If $Y_a=\p X_\Omega$, define $\tau(0)=\big( \p_{x_1},\p_{y_1} \big)$ and $\tau(1)=\big( \p_{x_2},\p_{y_2}\big)$.
\end{itemize}
The vectors $\p_s$ and $\eta(s)$ satisfy $\omega_{st}(\p_s,\eta(s))=a'(s)\times a(s)>0$. We mention that $(\p_t,R(s),\p_s,\eta(s))$ is a base of the tangent space $T_p(\R\times a\times \T^2)$ at every point $p$, but since $R(s)\times \eta(s)<0$, the oriented basis is $(\p_t,R(s),-\p_s,-\eta(s))$. This is due to the correspondence between $\p_s$ and $a'(s)$ and our choice of orientation for the curve, which differs from \cite{ECHofT3}\cite{KeonECHthesis}.
\paragraph{The Morse-Bott perturbation.}
Since $\lambda$ is degenerate and Morse-Bott, we remove the $S^1$-families of Reeb orbits by perturbing $\lambda$ as in \cite{Morse-BottBourgeois} to make it nondegenerate up to a certain action. Each $S^1$-family $S_{p,q}$ turns into two nondegenerate Reeb orbits whose nature depends on the convexity type of $S_{p,q}$.

\begin{definition}
\label{definition convexity S1family}
A $S^1$-family of Reeb orbits  is \textit{convex} or \textit{concave} if its position $s\in (0,1)$ belongs to a convex or a concave part of the curve, respectively.
\end{definition}
By the inflected hypothesis, a $S^1$-family belongs to a unique strictly convex or concave part.
\begin{proposition}
\label{morse bott perturbation}
For each $L>0$ and every $\varepsilon<1/L$, we can perturb the contact form $\lambda$ into a contact form $\lambda_\varepsilon$ satisfying:
\begin{itemize}
\item $\lambda_\varepsilon=f_\varepsilon \lambda$ with $f_\varepsilon:Y_a\rightarrow \R$ a smooth function satisfying $\|f_\varepsilon-1\|_{C^0}\leq \varepsilon$.

\item Every $S^1$-family $S_{p,q}$ of Reeb orbits of action $\A(S_{p,q})< L$ are perturbed into a pair of two non degenerate Reeb orbits $(e_{p,q},h_{p,q})$. Their actions satisfy $$|\A(\gamma_{p,q})-A(S_{p,q})|\leq \varepsilon$$ and their homology classes are $[e_{p,q}]=[h_{p,q}]=(-q,p)\in \Z^2$.
\begin{itemize}[label=$\cdot$]
\item $h_{p,q}$ is hyperbolic with a relative Conley-Zehnder index $CZ_\tau^I(h_{p,q})=0$. 
\item $e_{p,q}$ is elliptic with a relative Conley-Zehnder index satisfying: for all $k\in \N$ with $\A(e_{p,q}^k)<L$, then $CZ_\tau^I(e_{p,q}^k)=1$ if $S_{p,q}$ is convex and $CZ_\tau^I(e_{p,q}^k)=-1$ if $S_{p,q}$ is concave. 
\end{itemize}
\item No other Reeb orbit of action less than $L$ is created, and the orbits $\gamma_1,\gamma_2$ are untouched when $Y_a=\p X_\Omega$.  
\item If we denote by $s_i$ the positions of the $S^1$-families of action less than $L$, the contact forms $\lambda_\varepsilon$ and $\lambda$ agree outside the intervals $(s_i-\varepsilon,s_i+\varepsilon)$, which do not contain inflection points.
\end{itemize}
The contact form $\lambda_\varepsilon$ is called a \textit{$L$-perturbation of $\lambda$}.
\end{proposition}

\begin{proof}
As in \cite{Morse-BottBourgeois}, $\lambda$ can be perturbed using Morse fonctions on the different circles $S_{p,q}$ of action less than $L$. For each $S_{p,q}$, the Morse function has two critical points $\varphi_0$ and $\varphi_1$ with Morse index $0$ and $1$. Such perturbation turns $S_{p,q}$ into two nondegenerate Reeb orbits $\widetilde{\gamma}_0$ and $\widetilde{\gamma}_1$ and their relative Conley-Zehnder index can be computed by \cite[Lemma 2.4]{Morse-BottBourgeois}:
\[CZ_\tau^I(\widetilde{\gamma_i})=CZ_\tau^{RS}(S_{p,q})-\frac{1}{2}+Ind_{Morse}(\varphi_i)\]
where $CZ_\tau^{RS}(S_{p,q})$ is the \textit{Robbin-Salamon Index} of any degenerate Reeb orbits $\gamma$ in $S_{p,q}$. Denote by $s\in(0,1)$ the position of $S_{p,q}$ on the curve. We look at the path of matrices $A(t)$ corresponding to the linearized Reeb flow $D\Psi_t(\gamma)$ in the trivialization $\tau(s)=(\p_s,\eta(s))$ , we obtain the matrix \[A(t)=\begin{pmatrix}
1 & 0 \\
2\pi\frac{a''(s)\times a'(s)}{(a'\times a)^2(s)}t  & 1
\end{pmatrix}\]
which is similar to the symplectic shear
\[\begin{pmatrix}
1 & -2\pi\frac{a''(s)\times a'(s)}{(a'\times a)^2} \\
0  & 1
\end{pmatrix}.\]
Using Lemma 56 from \cite{czindexgutt}, we compute $CZ_\tau^{RS}(S_{p,q})=\frac{1}{2} Sign\big(a''(s)\times a'(s)\big)$. 
\begin{itemize}
\item If $S_{p,q}$ is convex, define $h_{p,q}=\widetilde{\gamma}_0$ and $e_{p,q}=\widetilde{\gamma_1}$ the two orbits. Since $a''(s)\times a'(s)>0$, then $CZ_\tau^{RS}(S_{p,q})=\frac{1}{2}$ and $$CZ^I_\tau(h_{p,q})=0 \,\,\,\,\,\,\,\,\,\,\,\,\,\,\,\,\,\, CZ^I_\tau(e_{p,q})=1 $$

\item If $S_{p,q}$ is concave, define $h_{p,q}=\widetilde{\gamma_1}$ and $e_{p,q}=\widetilde{\gamma_0}$ the two orbits. Since $a''(s)\times a'(s)<0$, then $CZ_\tau^{RS}(S_{p,q})=-\frac{1}{2}$ and $$CZ^I_\tau(e_{p,q})=-1 \,\,\,\,\,\,\,\,\,\,\,\,\,\,\,\,\,\, CZ^I_\tau(h_{p,q})=0 $$

\end{itemize}
The orbit $e_{p,q}$ (resp. $h_{p,q}$) is always elliptic (resp. hyperbolic) since it has an even (resp. odd) index. The rotation angles $\theta$ of the elliptic orbits satisfy $|\theta|<\varepsilon$.
\end{proof}
\begin{remark}
\label{good perturbation monotonicité}
If $\lambda_\varepsilon$ is a $L$-perturbation of $\lambda$, then for every $\varepsilon'<\varepsilon$, the contact form $\lambda_{\varepsilon'}$ is also a $L$-perturbation of $\lambda$ and satisfies $$|A(S_{p,q})-\A(\gamma'_{p,q})|<|A(S_{p,q})-\A(\gamma_{p,q})|$$ where $\gamma_{p,q}$ (resp. $\gamma'_{p,q}$) is any Reeb orbit obtained from the perturbation of $S_{p,q}$ for $\lambda_L$ (resp. $\lambda_{L'}$). We have the $C^0$-convergence $\displaystyle{\lambda_\varepsilon \underset{\varepsilon\rightarrow 0}{\rightarrow} \lambda}$.
\end{remark}

\subsection{Isomorphisms for the generators}
\label{section isomorphism generator}
We now prove the correspondence between ECH generators and admissible decorated paths for the perturbed contact form. We first consider the case $Y_a=\p X_\Omega$, the case $Y_a=a\times \T^2$ will be deduced from it.
\subsubsection{The correspondence for $Y_a=\p X_\Omega$} 
For $L>0$, if $\lambda_\varepsilon$ is a $L$-perturbation of $\lambda$ from Proposition~\ref{morse bott perturbation}, it is nondegenerate up to action $L$ and we can consider the ECH generators $\alpha\in ECC^L(\p X_\Omega,\lambda_L)$. We first associate to $\alpha$ a decorated path $\Lambda_\alpha \in ECC(\Omega)$.

\paragraph{From $\alpha$ to $\Lambda_\alpha$.}
By Proposition~\ref{morse bott perturbation}, we can write $$\alpha= \gamma_1^{m_1}\big(\,\underset{p,q}{\Pi}e_{p,q}^{m_{p,q}}h_{p,q}\,\big)\gamma_2^{m_2}$$ where $m_1,m_2,m_{p,q}\in \N$, and the product is over a finite number of coprime $(p,q)$ corresponding to the slopes of tangent lines to $\p_+ \Omega$. For a fix pair $(p,q)$, the term $h_{p,q}$ could be associated with a Reeb orbit that is not present in $\alpha$, in this case we fix $h_{p,q}=1$ in the formal product.
\begin{remark}
We have to be careful with the notation $h_{p,q}$. A Reeb orbit denoted by $h_{p,q}$ has no multiplicity in ECH generators, while an adge $h_{p,q}$ can have multiplicity.
\end{remark}

We associate an edge $\rho_{p',q'}^{(i)}$ to each term $(e_{p,q}^{m_{p,q}}h_{p,q})$.
\begin{itemize}

\item Its label and directions are `$h$' and $(p',q')=m_{p,q}+1$ if $h_{p,q}\neq 1$ (the corresponding Reeb orbit is present in $\alpha$), or `$e$' and $(p',q')=m_{p,q}$ if not. 
\item Its convexity type and index are determined by the position of the $S^1$-family $S_{p,q}$ on the curve, this position is unique and belongs to a unique convex or concave part by the inflected Hypothesis~\ref{inflected Hyp}.
\end{itemize}

Define the decorated path $\Lambda_\alpha$ by \[\Lambda_\alpha=\Lambda_{\theta_1}^{m_1}\rho_{p'_1,q'_1}...\rho_{p'_N,q'_N} \Lambda_{\theta_2}^{m_2}\]
where $\Lambda_{\theta_1}^{m_1},\Lambda_{\theta_2}^{m_2}$ are the two highest or lowest convex paths as in Definition~\ref{definition highest convex path}, and the edges $\rho_{p'_1,q'_1}...\rho_{p'_N,q'_N}$ are ordered by the positions of the associated $S^1$-families.

\begin{proposition}
\label{associer decorated paths toECH generators}
For each $L>0$ and every $\varepsilon(L)<1/L$, there exists a $L$-perturbation $\lambda_{\varepsilon(L)}$ of $\lambda$ such that the map
\[ \begin{array}{cccc}
 &ECC_*^L(\p X_\Omega,\lambda_{\varepsilon(L)}) &\rightarrow &ECC^L_*(\Omega) \\
&\alpha & \rightarrow &\Lambda_\alpha
\end{array}\] 
is an isomorphism. Moreover \[|\A(\alpha)-\A_\Omega(\Lambda_\alpha)|\leq \varepsilon(L) \;\;\;\;\;\;\text{ and } \;\;\;\;\;\;
 I(\alpha)=I(\Lambda_\alpha)\]
\end{proposition}
\begin{proof}
Consider a first $L$-perturbation $\lambda_\varepsilon$ of $\lambda$ from Proposition~\ref{morse bott perturbation}. Every path $\Lambda_\alpha$ is admissible for $\p_+ \Omega$ by construction: an edge satisfies the admissibility condition in Definition~\ref{definition polygonal path admissible} since the hyperbolic orbits have no multiplicity in ECH generators, hence the map is well defined. It is an isomorphism, a generator $\Lambda$ in $ECC(\Omega)$ can be written as $\Lambda=\Lambda_{\theta_1}^{m_1}\rho_{p_1,q_1}..\rho_{p_n,q_n}\Lambda_{\theta_2}^{m_2}$ and corresponds to a unique ECH generator $\gamma_1^{m_1}\alpha_1..\alpha_n\gamma_2^{m_2}$ defined as follows. By the inflected Hypothesis~\ref{inflected Hyp}, the edge $\rho_{p_i,q_i}$ has a unique position on the curve and corresponds to a unique $S^1$-family $S_{p_i,q_i}$ of Reeb orbits. We obtain a unique product of Reeb orbits $e_{p_i',q_i'}^{m_i} h_{p_i',q_i'}$, with $m_i$ uniquely determined by the admissibility condition in Definition~\ref{definition polygonal path admissible}. About the actions, $\A(\gamma_i^{m_i})=\A_\Omega(\Lambda_{\theta_i}^{m_i})$ and by Proposition~\ref{morse bott perturbation} we get $$|\A(S_{p,q})-\A(\gamma_{p,q})|\leq \varepsilon$$ where $\gamma_{p,q}=e_{p,q},h_{p,q}$ are the two Reeb orbits coming from $S_{p,q}$. If $\rho_{p,q}$ is the edge associated with $\gamma_{p,q}$, we observe that $$\A_\Omega(\rho_{p,q})=\A(S_{p,q})$$
and we deduce that there exists a $L$-perturbation $\lambda_{\varepsilon(\alpha)}$ of $\lambda$ satisfying  \[|\A(\alpha)-\A_\Omega(\Lambda_\alpha)|\leq \varepsilon(\alpha),\]
and $\A(\Lambda_\alpha)<L$ if $\varepsilon(\alpha)<(L-A(\alpha))$. The contact form $\lambda_{\varepsilon(\alpha)}$ is still a $L$-perturbation (see Remark~\ref{good perturbation monotonicité}). Since there is a finite number of ECH generators $\alpha$ of action $\A(\alpha)<L$, we can find one $L$-perturbation $\lambda_{\varepsilon(L)}$ satisfying the property for every $\alpha\in ECC^L(\p X_\Omega,\lambda_{\varepsilon(L)})$ and every $\varepsilon(L)<1/L$. The equality of indices $I(\alpha)=I(\Lambda_\alpha)$ will be proved in Corollary~\ref{coro I alpha = I lambda alpha Omega}.
\end{proof}
\subsubsection{The correspondence for $a\times \T^2$}
When $Y_a=a\times \T^2$, the construction of $\Lambda_\alpha$ is the same than for $ECC(\Omega)$ by considering ECH generators that do not contain the Reeb orbits $\gamma_1$ and $\gamma_2$.
\begin{proposition}
\label{associer decorated paths toECH generators axT2}
For all $\Gamma\in \Z^2$, $L>0$, and every $\varepsilon(L)<1/L$, there exists a $L$-perturbation $\lambda_{\varepsilon(L)}$ of $\lambda$ such that the map\\
\[ \begin{array}{cccc}
 &ECC_*^L(a\times \T^2,\lambda_{\varepsilon(L)},\Gamma) &\rightarrow &ECC^L_*(a,\Gamma) \\
&\alpha & \rightarrow &\Lambda_\alpha
\end{array}\] 
is an isomorphism. This results holds for a closed curve $a^n$ traversed $n$ times, see Section~\ref{section a^n}. Moreover \[|\A(\alpha)-\A_a(\Lambda_\alpha)|\leq \varepsilon(L) \;\;\;\;\;\;\text{ and } \;\;\;\;\;\;
 I(\alpha)=I(\Lambda_\alpha)\]
\end{proposition}

\begin{proof}
The proof is the same than Proposition~\ref{associer decorated paths toECH generators} by considering Reeb orbits with positions in $(0,1)$. We deduce the equality of homology classes from the following observation: if $\alpha=\gamma_{p,q}$ comes from the perturbation of $S_{p,q}$, then \[[\alpha]=(-q,p)=[x(\Lambda_\alpha),y(\Lambda_\alpha).\] The equality of indices $I(\alpha)=I(\Lambda_\alpha)$ is will be proved in Corollary~\ref{coro I alpha = I lambda alpha}.
\end{proof}

\subsection{Good perturbations $(\lambda_L,J_L)$}
Here $(Y_a,\lambda)$ is any contact manifold as in Definition~\ref{definition Ya}.
\label{section good perturbation}
\begin{definition}
\label{definition lambdaL}
We consider \textit{good} $L$-perturbations $(\lambda_L)_{L> 0}$ of $\lambda$ if they satisfy:
\begin{itemize}
\item For each $L$, we have $\lambda_L=\lambda_{\varepsilon(L)}$ a $L$-perturbation of $\lambda$ from Proposition~\ref{associer decorated paths toECH generators} or Proposition~\ref{associer decorated paths toECH generators axT2}. 

\item If $L'>L$, then $\varepsilon(L')<\varepsilon(L)$, with $\displaystyle{\lim_{L\rightarrow +\infty}\varepsilon(L)=0}$.

\item The numbers $\varepsilon(L)$ are sufficiently small to satisfy that if $s_1,...,s_n$ are the positions of all the $S^1$-families of $(Y_a,\lambda)$ of actions less than $L$, then for all generators $\alpha,\beta$ of $ECC^L(Y_a,\lambda_L,\Gamma)$, if the normal vector $n(s)$ is a multiple of $[\alpha]-[\beta]\in \Z^2$ for some $s\in (s_i-\varepsilon(L),s_i+\varepsilon(L))$, then $s=s_i$.
\end{itemize}
\end{definition}
For example, this last condition means that the neigborhoods $(s_i-\varepsilon(L),s_i+\varepsilon(L))$ are sufficiently small to prevent half spins of the tangent vector $a'(s)$ inside them. 

\begin{proposition}
\label{inclusion L dans L'}
If $L'>L$, we have the following inclusion of complexes \[ECC^L_*(Y_a,\lambda_L,\Gamma) \overset{\iota}{\hookrightarrow} ECC^{L'}_*(Y_a,\lambda_{L'},\Gamma)\]
and every generator $\alpha\in ECC^L_*(Y_a,\lambda_L,\Gamma)$ satisfies $\Lambda_\alpha=\Lambda_{\iota(\alpha)}$.
\end{proposition}

\begin{proof}
It is a direct consequence of Proposition~\ref{morse bott perturbation} and Remark~\ref{good perturbation monotonicité}. Write $$\alpha= \gamma_1^{m_1}\big(\,\underset{p,q}{\Pi}e_{p,q}^{m_{p,q}}h_{p,q}\,\big)\gamma_2^{m_2}$$
where $m_1=m_2=0$ when $Y_a=a\times \T^2$, then \[\iota(\alpha)= \gamma_1^{m_1}\big(\,\underset{p,q}{\Pi}{(e'_{p,q})}^{m_{p,q}}h'_{p,q}\,\big)\gamma_2^{m_2}\] because the orbits $\gamma_1,\gamma_2$ are untouched for both perturbations. The orbits $e'_{p,q},h'_{p,q}$ come from the same $S^1$-family $S_{p,q}$ than $e_{p,q},h_{p,q}$: they have the same directions, convexity types and indices, but slightly different actions; we deduce that the edges $\rho_{p,q}$ and $\rho_{p',q'}$ are the same. The preservation of the ECH index follows from  \[I(\alpha)=I(\Lambda_\alpha)=I(\Lambda_{\iota(\alpha)})=I(\iota(\alpha)
)\]
\end{proof}

Considering the inclusion in Proposition~\ref{inclusion L dans L'}, if $\alpha$ is a generator of $ECC^{L}_*(Y_a,\lambda_{L},\Gamma)$, then $\alpha \in ECC^{L'}_*(Y_a,\lambda_{L'},\Gamma)$ for all $L'\geq L$ but the corresponding actions change, we define these actions by \[\A_{{L'}}(\alpha):=\int_\alpha \lambda_{L'}.\]
\paragraph{The good perturbations $(\lambda_L,J_L)$.}
\label{definition J standard}
Denote by $J$ the \textit{standard almost complex structure} on $\R \times Y_a$, which is defined by \[J(\p_t)= R(s) \;\;\;\text{ and }\;\;\; J(\p_s)=\eta(s)\]
with $\eta(s)=a_2(s)\p_{\theta_1}-a_1(s)\p_{\theta_2}\in \tau(s)$ and $R(s)$ the Reeb vector field. The standard structure $J$ is admissible and invariant under the $\R\times \T^2$ action. We recall that in the coordinates $(\p\theta_1,\p\theta_2)$ we have $$ R(s) \times J(\p_s) = -2\pi < 0. $$
\begin{definition}
\label{niceperturb JLambda}
A pair $(\lambda_L,J_L)$ is a \textit{good} $L$-perturbation of $(\lambda,J)$ if $\lambda_L$ is a good $L$-perturbation of $\lambda$ as in Definition~\ref{definition lambdaL}, and $J_L$ is a generic admissible almost complex structure on the symplectization $(\R_t\times Y,d(e^t\lambda_L))$, chosen $\varepsilon(L)$-close to $J$ for the $C^0$-topology.
\end{definition}
The existence of $J_L$ is provided by generecity of admissible almost complex structures. By Remark~\ref{good perturbation monotonicité}, if $(\lambda_{L},J_{L})$ is a good $L$-perturbation of $(\lambda,J)$, then $(\lambda_{L'},J_{L'})$ is also good $L$-perturbation of $(\lambda,J)$ for all $L'>L$. The sequence of good $L$-perturbations $(\lambda_L,J_L)_L$ converges to $(\lambda,J)$ as $L$ tends to infinity.

\section{Equality $\p=\delta$ for $(a\times \T^2,\lambda_L,J_L)$}
\label{section The proof of p=delta for a times T2}

Consider a smooth star-shaped simple curve $a$ in the first quadrant avoiding the axes and satisfying the inflected Hypothesis~\ref{inflected Hyp}. For $L>0$, $\Gamma\in\Z^2$, considering two ECH generators $\alpha,\beta$ of $ECC^L(a\times \T^2,\lambda_L,\Gamma,J_L)$, where $(\lambda_L,J_L)$ is a good $L$-perturbation of $(\lambda,J)$ from Section~\ref{section good perturbation}, we denote by $\Lambda_\alpha,\Lambda_\beta\in ECC^L(a,\Gamma)$ the two associated decorated paths from Proposition~\ref{associer decorated paths toECH generators axT2}, which define the decorated region $\Rr(\Lambda_\alpha,\Lambda_\beta)$. We prove our version of \cite[Theorem 1.4.1]{KeonECHthesis} adapted to our combinatorial ECH chain complex, and using results from \cite{yuanMorseBott} to deal with the behaviour of $J_L$-holomorphic curves when $(\lambda_L,J_L)$ converges to $(\lambda,J)$.

\begin{proposition}
\label{regionECH [0,1]xT2}
For each $L>0$, there exists a good $L$-perturbation $(\lambda_L,J_L)$ of $(\lambda,J)$ such that every $\alpha,\beta \in ECC^L(a\times \T^2,\lambda_L,\Gamma,J_L)$ satisfy $$\langle \p\alpha,\beta\rangle=\langle\delta \Lambda_\alpha,\Lambda_\beta \rangle. $$
Moreover, the equality still holds when $\alpha,\beta\in ECC^L(a\times \T^2,\lambda_{L'},\Gamma,J_{L'})$ for every other good $L$-perturbation $(\lambda_{L'},J_{L'})$ with $L'\geq L$. 
\end{proposition}
The main idea is that the decorated region $\Rr(\Lambda_\alpha,\Lambda_\alpha)$ provides a combinatorial description of the moduli space $\M(\alpha,\beta)$. The properties of $C\in \M_1(\alpha,\beta)$ contributing to the ECH differential impose strong constraints on $\Rr(\Lambda^+,\Lambda^-)$. We consider an open curve parametrized by $(0,1)$, the case of a closed curve is exactly the same (there is no Reeb orbit at $s=0,1$ by the inflected hypothesis), and the proof for a closed curve $a^n$ traversed $n$ times is also similar.

\subsection{Proof of $\p\Longrightarrow \delta$}
\label{Proof (i)->(ii) 01 T2}
Fix $L>0$, we show that $\langle \p \alpha,\beta \rangle \neq 0$ implies $\langle \delta \Lambda_\alpha,\Lambda_\beta\rangle \neq 0$ if $(\lambda_L,J_L)$ is sufficiently close to $(\lambda,J)$ and $\alpha,\beta\in ECC^L(a\times \T^2,\lambda_L, \Gamma,J_L)$.

\paragraph{The Nesting condition $\Lambda_\beta \leq _a \Lambda_\alpha$.}
\label{Positivity and extreme edges}
The intersection positivity for curves $C\in \M(\alpha,\beta)$ implies $\Lambda_\beta\leq_a \Lambda_\alpha$. Given two ECH generators $\alpha$ and $\beta$, let $\sigma_{\alpha,\beta}=\sigma_{\Lambda_\alpha,\Lambda_\beta}$ denote the slice class, and $(s_i^-,s_i^+)=(s_i- \varepsilon(L),s_i+\varepsilon(L))$ the neighborhoods where $\lambda$ is perturbed into $\lambda_L$, which corresponds to the neighborhoods of the positions of the edges of $\Rr(\Lambda_\alpha,\Lambda_\beta)$. 

\begin{lemma}
\label{lemma positivity}
If the perturbation $(\lambda_L,J_L)$ is sufficiently close to $(\lambda,J)$, then for all generators $\alpha,\beta\in ECC^L(a\times \T^2,\lambda,_L,\Gamma,J_L)$ whose moduli space $\M^{J_L}(\alpha,\beta)$ is not empty, and for every $s\in(0,1)$ that does not lie in any $(s_i^-,s_i^+)$, we have $$a'(s)\times \sigma_{\alpha,\beta}(s)\geq  0,$$
with equality near $s$ if and only if $\sigma$ is zero near $s$.
\end{lemma}
\begin{proof} If $(\lambda_L,J_L)$ is a good $L$-perturbation  of $(\lambda,J)$, and $C$ a nontrivial curve in $\M^{J_L}(\alpha,\beta)$. For $s\in (0,1)$, consider the \textit{slice} $$C(s)=C\cap \big (\R \times \lbrace s \rbrace \times \T^2\big).$$ If $C(s)\neq \emptyset$, by genericity of $J_L$, the curve $C$ is transverse to $\lbrace s \rbrace \times \T^2$, and each component $C(s)_0$ of $C(s)$ is a simple compact curve laying on the corresponding torus, it defines an homology class $[C(s)]\in\Z^2$. Since  $C(s)_0\subset \lbrace s \rbrace \times \T^2$, we parametrize it by $\nu$, and \[\p_{\nu}= x\,R(s)+y\, \eta(s)\] with $x,y\in \R$. The orientation of $C(s)_0$ is fixed by the frame $(\p_s, \p_{\nu})$, with $\p_s$ the outward-pointing normal relatively to the boundary of $a([0,s])\times \T^2$. Since $C(s)_0 \subset C$, the pair  $(J_L^{-1}(\p_{\nu}),\p_{\nu})$ is an oriented basis of the tangent space $T_{s} C$. If $J_L$ is sufficiently close to $J$, then $J^{-1}(\p_{\nu})$ has a positive $\p_s$ component, hence, $b>0$, and \[R(s)\times \p_{\nu}=b(R(s)\times \eta(s))<0.\]
In the coordinates $(\p_{\theta_1},\p_{\theta_2})$, the vector $R(s)\in \Z^2$ is colinear to $n(s)$, and is constant on the torus. Since the two angles between $n(s)$ and $[C(s)_0]$ is contained between the two extremal angles between $R(s)$ and $\p_{\nu}$, we obtain \[n(s)\times [C(s)_0]<0, \;\;\;\text{ and }\;\;\; n(s)\times [C(s)]<0\] by summing on each component of $C(s)$. We claim that
\[-[C(s)]=\sum_{s_i\leq s}[\alpha_i] - \sum_{s_j\leq s} [\beta_j]=\sum_{s_i\leq s}[\rho_i^+] - \sum_{s_j\leq s} [\rho_j^-]\] where $\alpha_i$ and $\beta_j$ are the orbit sets  associated with the edges $\rho_i$ and $\rho_j$. The negative sign in the first equality follows from $R(s)\times \eta(s) <0$: the canonical orientation for $H_2(a\times \T^2,\alpha,\beta)$ is given by $(R(s),-\p_s, -\eta(s))$; the first equality follows from the small rotation angles of all the Reeb orbits by Proposition~\ref{morse bott perturbation}; and the last equality follows from the correspondence of homology classes in Proposition~\ref{associer decorated paths toECH generators axT2}. We deduce \[ a'(s) \times \sigma(s)>0\] because the 90° rotation sending $n(s)$ to $a'(s)$ also sends $-[C(s)]$ to $\sigma_{\alpha,\beta}(s)$. We have equality near $s$ when $C(s)=\emptyset$, i.e. $\sigma(s)=0$ near $s$.
\end{proof}

\begin{proposition}
\label{positivity Rr}
If the perturbation $(\lambda_L,J_L)$ is sufficiently close to $(\lambda,J)$ and $\alpha,\beta$ are two generators of $ECC^L(a\times \T^2,\lambda_L,\Gamma,J_L)$, then $\langle \p\alpha,\beta\rangle\neq0$ implies $\Lambda_\beta \leq_a \Lambda_\alpha$. 
\end{proposition}
\begin{proof}
Let $(\lambda_L,J_L)$ be a good $L$-perturbation sufficiently close to $(\lambda,J)$ to satisfy Lemma~\ref{lemma positivity}. By assumption, $\M^{J_L}(\alpha,\beta)\neq \emptyset$, it follows that $a'(s)\times \sigma_{\alpha,\beta}(s)>0$ if $s$ does not lie in any $(s_i^-,s_i^+)$ and $\sigma_{\alpha,\beta}(s)$ is not zero near $s$; we obtain in particular $
a'(s_i^\pm)\times \sigma_{\alpha,\beta}(s_i^\pm)> 0$. If $s\in (s_i^-,s_i^+)$, it follows from the definition of a good $L$-perturbation $\lambda_L$ that the unique solution of $a'(s)\times \sigma_{\alpha,\beta}(s)=0$ is $s=s_i$. Hence, the function $s\rightarrow a'(s)\times \sigma_{\alpha,\beta}(s)$ has a constant sign on $(s_i^-,s_i]$ and $[s_i,s_i^+)$. Since $a'(s_i^\pm)\times \sigma_{\alpha,\beta}(s_i^\pm)> 0$, these two signs are the same, and $a'(s)\times \sigma_{\alpha,\beta}(s)\geq 0$ on $(s_i^-,s_i^+)$ with equality when $s=s_i$. We obtain $a'(s)\times \sigma_{\alpha,\beta}(s)\geq 0$ for all $s\in(0,1)$, and we observe that given a good $L$-perturbation $(\lambda_L,J_L)$ satisfying this result, it holds for every other $L$-perturbation $(\lambda_{L'},J_{L'})$ with $L'\geq L$.

\end{proof}

\paragraph{Combinatorial indices.}
\label{Combinatorial index $I$ and labels}
Fix a good $L$-perturbation $(\lambda_L,J_L)$ sufficiently close to $(\lambda,J)$ to satisfy Proposition~\ref{positivity Rr}. We also fix two generators $\alpha$ and $\beta$ of $ECC^L(a\times \T^2,\lambda_L,\Gamma,J_L)$, and denote the associated moduli space by $\M(\alpha,\beta)$. Since the ECH index $I(C)$ does not depend on the choice of $C$, we write $I(\alpha,\beta)=I(C)$. We compute in a combinatorial way the ECH index $I(\alpha,\beta)$ and the Fredholm index ind($C$) when $C\in \M(\alpha,\beta)$ is irreducible and simple.

\begin{proposition}
\label{I=Ind(C) T2 01}
We have $I(\alpha,\beta)=I\big(\Rr(\Lambda_\alpha,\Lambda_\beta)\big)$.
\end{proposition}
\begin{proof}
By definition, we compute it for $Z\in H_2(a\times \T^2,\alpha,\beta)$, and \[
I(Z)=c_\tau(Z)+Q_\tau(Z)+CZ_\tau^I(\alpha)-CZ_\tau^I(\beta).\]
Denote by $\rho_1^+,...,\rho_{n^+}^+$ and $\rho_1^-,...,\rho_{n^-}^-$ the edges of $\Lambda_\alpha$ and $\Lambda_\beta$, ordered by $s$, respectively. The trivialization $\tau$ defined by $\p_s$ and $\eta(s)$ is global, it gives $c_\tau(Z)=0$. Following the exact same proof than \cite[Lemma 3.7]{PFHdehn}, with our trivialization $\tau$ in the same homotopy class as theirs (the opposite trivialization), we obtain
\[ Q_\tau(C)=2Area(\Rr(\Lambda_\alpha,\Lambda_\beta)).\]
Denoting by $\gamma_{\ecx}$, $\gamma_{\hcx}$, $\gamma_{\ecv}$, $\gamma_{\hcv}$ the Reeb orbits with the corresponding nature and convexity type, the index $CZ^I_\tau(\alpha)$ is equal to \begin{align*}
\sum_{\gamma_{\ecx}\text{ in } \alpha} \sum_{k=1}^{m_{\gamma_{\ecx}}} CZ_\tau(\gamma_{\ecx}^k)+\sum_{\gamma_{\hcx}\text{ in } \alpha} CZ_\tau(\gamma_{\hcx})+\sum_{\gamma_{\ecv}\text{ in } \alpha} \sum_{k=1}^{m_{\gamma_{\hcv}}} CZ_\tau(\gamma_{\ecv}^k)+\sum_{\gamma_{\hcv}\text{ in } \alpha}  CZ_\tau(\gamma_{\hcv}),
\end{align*} it follows from Proposition~\ref{morse bott perturbation} that
\begin{align*}
CZ^I_\tau(\alpha)=\sum_{\gamma_{\ecx}\text{ in } \alpha} m_{\gamma_{\ecx}} - \sum_{\gamma_{\ecv}\text{ in } \alpha} m_{\gamma_{\ecv}}=\rhocx(\Lambda_\alpha)- \rhocv(\Lambda_\alpha)-H(\Lambda_\alpha),
\end{align*}
and we conclude by a similar computation for $\beta$.
\end{proof}
We complete the proof of Proposition~\ref{associer decorated paths toECH generators axT2}.
\begin{corollary}
\label{coro I alpha = I lambda alpha}
If $\alpha\in ECC(a\times \T^2,\lambda_L,\Gamma)$, then $I(\alpha)=I(\Lambda_\alpha)$.
\end{corollary}
\begin{proof}
By the definition of the ECH indices of $\alpha$ and $I(\alpha)$, \[I(\alpha)=I(\alpha,\emptyset)=I\big(\Rr(\Lambda_\alpha,\Lambda_\emptyset)\big)=I\big(\Rr(\Lambda_\alpha,Pt)\big)=I(\Lambda_\alpha).\]
There is no circularity in the proof because the proof of Proposition~\ref{I=Ind(C) T2 01} and \cite[Lemma 3.7]{PFHdehn} only require Proposition~\ref{morse bott perturbation}. 
\end{proof}
To compute the Fredholm index, we have to consider the behaviour of the ends of $C\in\M(\alpha,\beta)$.
\begin{definition}
If $C\in \M(\alpha,\beta)$ and $\rho$ is an edge of $\Rr(\alpha,\beta)$, we say that \textit{$C$ has an end at $\rho$} if $C$ has an end to the orbit set corresponding to $\rho$.
\end{definition}
When $\rho$ has multiplicity, the curve $C\in\M(\alpha,\beta)$ could have different ends at $\rho$: if $\rho$ is a concatenation $\rho=\rho_1\rho_2$, the curve $C$ could have one end at $\rho_1$ and one end at $\rho_2$; however, this behaviour must respect the partition conditions.
\begin{lemma}
\label{lemma czind et nombre end}
If $C\in \M(\alpha,\beta)$ and $\rho$ is an edge of $\Rr(\alpha,\beta)$, then
\[ \#\lbrace \text{ends of $C$ at $\rho$} \rbrace + \sum_\text{$\gamma$ an end of $C$ at $\rho$} CZ_\tau(\gamma) = cz(\rho)\]
where $\#$ is counted with multiplicity and $cz(\rho)$ as in Definition~\ref{definition cz(rho)}.
\end{lemma}
\begin{proof}
Denote by $\gamma_{\hcx},\gamma_{\hcv}$, $\gamma_{\ecx},\gamma_{\ecv}$ the ends of $C$ with the corresponding natures and convexity types of their corresponding $S^1$-families. Since hyperbolic ends have no multiplicity in ECH generators, and elliptic orbits could have multiplicity $m\in \N$, the partition conditions for the curve $C$ are given by
\begin{align*}
p^\pm(\gamma_{\hcx})=p^\pm(\gamma_{\hcv})&=(1). \\
p^+(\gamma_{\ecx^m})=p^-(\gamma_{\ecv^m})&=(1,...,1).\\
p^-(\gamma_{\ecx^m})=p^+(\gamma_{\ecv^m})&=(m).
\end{align*}
This follows from Proposition~\ref{morse bott perturbation} for the very small rotation angles. We study the case where $\rho$ is an edge of $\Lambda_\alpha$, which correspondss to a positive end, the case where $\rho$ belongs to $\Lambda_\beta$ is similar. Recall that $CZ_\tau(\gamma_{\hcx})=CZ_\tau(\gamma_{\hcv})=0$, $CZ_\tau(\gamma_{\ecx^m})=1$, and $CZ_\tau(\gamma_{\ecv^m})=-1$, and denote by $m_\rho$ the multiplicity of $\rho$.
\begin{itemize}
\item If $\rho=\ecx$, the curve $C$ has $m_\rho$ positive ends at $\rho$ that simply cover elliptic orbits $\gamma_{\ecx}$, and \[
\#\lbrace \text{ends of $C$ at $\rho$} \rbrace + \sum_\text{$\gammacx$ an end of $C$ at $\rho$}CZ_\tau(\gamma)=2m_\rho=cz(\rho). \]

\item If $\rho=\hcx$, the curve $C$ has one end at $\rho$ at an hyperbolic orbit $\gamma_{\hcx}$, and $m_\rho-1$ ends that simply cover elliptic orbits $\gamma_{\ecx}$, and \[
\#\lbrace \text{ends of $C$ at $\rho$} \rbrace + \sum_\text{$\gamma$ an end of $C$ at $\rho$}CZ_\tau(\gamma)=2m_\rho-1=cz(\rho). \]

\item If $\rho=\ecv$, the curve $C$ has one end at $\rho$ that simply covers $\gamma_{\ecv}$, whose multiplicity is $m_\rho$, and \[\#\lbrace \text{ends of $C$ at $\rho$} \rbrace + \sum_\text{$\gamma$ an end of $C$ at $\rho$}CZ_\tau(\gamma)=0=cz(\rho).\]

\item If $\rho=\hcv$, the curve $C$ has one end at an hyperbolic orbit $\gamma_{\hcv}$ and possibly one end that simply covers an elliptic orbit $\gamma_{\ecv}$, whose multiplicity is $m_\rho-1$. In both situations, 
\[\#\lbrace \text{ends of $C$ at $\rho$} \rbrace + \sum_\text{$\gamma$ an end of $C$ at $\rho$}CZ_\tau(\gamma)=1=cz(\rho).\]
\end{itemize}
\end{proof}
We now deduce the combinatorial formula of the Fredholm index.
\begin{proposition}
\label{Ind combi T2 01}
The Fredholm index is given by
\begin{align*} \mathrm{ind(C)}= 2g(C)-2 + \sum_{\rho} cz(\rho)
 \end{align*}
where $g(C)$ denotes the genus, and the sum runs over all the edges of $\Rr(\Lambda_\alpha,\Lambda_\beta)$.
\end{proposition}
\begin{proof}
If $C$ is irreducible and simple, its Fredholm index is defined by \[\mathrm{ind(C)}=\chi(C)+2c_\tau([C])+\sum CZ_\tau(\gamma_i^\pm)-\sum CZ_\tau(\gamma_i^\pm)\]
where $\gamma_i^+$ and $\gamma_i^-$ are the positive and negative ends of $C$. We have $c_\tau([C])=0$, $$\chi(C)=2g(C) -2 + \#\lbrace \text{ends of C} \rbrace, $$
and we conclude by Lemma~\ref{lemma czind et nombre end}.
\end{proof}

If $I(\alpha,\beta)=1$, the properties of the ECH index ensures that every curve $C\in \M(\alpha,\beta)$ can be written as $C=C_0\sqcup C_1$, where $C_0$ is a union of trivial cylinders and $C_1$ an irreducible embedded curve with index $I(C_1)=1$. Though, \[\Rr(\Lambda_\alpha,\Lambda_\beta)=\mathcal{T}\Rr(\Lambda_{\alpha'},\Lambda_{\beta'})\mathcal{T}_2\]
where $\mathcal{T}_1,\mathcal{T}_2$ are two trivial regions, and $\alpha',\beta'\in ECC^L(a\times \T,\lambda_L,\Gamma')$ satisfy $I(\alpha',\beta')=1$ and $\Lambda_{\beta'}\leq \Lambda_{\alpha'}$. We mention that a decorated region is trivial if and only if it corresponds to a union of trivial cylinders.
\begin{lemma}
\label{g=0}
If $I(\alpha,\beta)=1$ and $\Rr(\Lambda_\alpha,\Lambda_\beta)$ is not a local bigon, then every curve $C\in \M(\alpha,\beta)$ has no genus.
\end{lemma}
\begin{proof}
Up to trivial cylinders, we can suppose that $C\in \M(\alpha,\beta)$ is embedded; it satisfies $\mathrm{ind(C)}=I(C)=1$, and \[2g(C)+\sum_\rho cz(\rho)=3. \]
The perturbation $(\lambda_L,J_L)$ ensures $\Lambda_\beta\leq \Lambda_\alpha$, and $\Rr(\Lambda_\alpha,\Lambda_\beta)$ is a \textit{nested} region as in Section~\ref{section positive decorated regions}. Since it is not a local bigon, it has at least two distinct extreme edges $\rho^-,\rho^+$ that are, by Proposition~\ref{caracterization of extreme edges}, either convex or concave edges of $\Lambda_\alpha$ or $\Lambda_\beta$, respectively. These edges both satisfy $cz(\rho^+)\geq 1$, which gives $g(C)=0$. 
\end{proof}

\begin{proposition}
\label{indecomposable Rr}
If $I(\alpha,\beta)=1$ and $C\in \M(\alpha,\beta)$ is irreducible, then $\Rr(\alpha,\beta)$ is indecomposable, and the paths $\Lambda^+$ and $\Lambda^-$ are internally disjoint.
\end{proposition}
\begin{proof}
If $\Rr(\Lambda_\alpha,\Lambda_\beta)$ is not indecomposable, we can write it as a concatenation $\Rr_1\Rr_2$ of two decorated regions, which also satisfy the Nesting condition for their respective paths. Since $C$ is irreducible, the last extreme edge $\rho_1^+$ of $\Rr_1$ and the first extreme edge $\rho_2^-$ of $\Rr_1$ have the same position $s_0$, and the slice class $\sigma$ is not zero near $s_0$. The concatenation $\rho_1^+\rho_2^-$ forms one edge of $\Rr(\Lambda_\alpha,\Lambda_\beta)$, and at least one of the two edges $\rho_1^+,\rho_2^-$ has label $`e'$ to satisfy the admissibility condition in Definition~\ref{definition polygonal path admissible}. The indices of $C$ satisfy $\mathrm{ind(C)}\leq I(\alpha,\beta)=1$, and it follows from Proposition~\ref{I=Ind(C) T2 01} and Lemma~\ref{g=0} that \[\sum_\rho cz(\rho) \leq 3,\]
where the sum runs over the edges of $\Rr(\Lambda_\alpha,\Lambda_\beta)$. Without loss of generatilty, suppose that the curve is convex at $s_0$, then $\rho_1^+,\rho_2^-$ are convex edges. Since $\sigma$ is not zero near $s_0$, it follows from Proposition~\ref{lemma extreme edge en general} that $\rho_1^+$ and $\rho_2^-$ belong to $\Lambda_\alpha$. By the partition conditions in Lemma~\ref{lemma czind et nombre end}, the curve $C$ has at least one end at $\rho_1^+$ and $\rho_2^-$. The edges $\rho_1^+$ and $\rho_2^-$ cannot be both $\ecx$, or it would give \[\sum_\rho cz(\rho) \geq cz(\rho_1^+)+cz(\rho_2^-)\geq 4.\] Without loss of generality, we can suppose that $\rho_2^-$ is $\hcx$ and $\rho_1^+$ is $\ecx$.
It follows from the bound $\sum_\rho cz(\rho)\leq 3$ that $cz(\rho_1^+)=2$, $cz(\rho_2^-)=1$, and $cz(\rho)=0$ for all other edges. We deduce that $\rho_1^+$ and $\rho_2^-$ have multiplicity one, and all the possible other edges are edges $\ecv$ of $\Lambda_\alpha$ or edges $\ecx$ of $\Lambda_\beta$, which can't be extreme edges of $\Rr_1$ or $\Rr_2$ by Proposition~\ref{caracterization of extreme edges}. Hence, $\Rr_1$ and $\Rr_2$ both have exactly one extreme edge and are local bigons without multiplicity, with $\Rr_1=\B(\ecx,\ecx)$ and $\Rr_2=B(\hcx,\ecx)$. It follows $\Rr(\Lambda_\alpha,\Lambda_\beta)=B(\ecx\hcx,\ecx\ecx)$, but this region satisfies $I\big(\Rr(\Lambda_\alpha,\Lambda_\beta)\big)=-1$, which contradicts $I(\Lambda_\alpha,\Lambda_\beta)=I(\alpha,\beta)=1$.
\end{proof}
\paragraph{Nice regions or local bigons and bad regions.}
Now, consider a good $L$-perturbation $(\lambda_L,J_L)$ satisfying Proposition~\ref{positivity Rr}. Fix two generators $\alpha,\beta$ of $ECC^L(a\times \T^2,\lambda_L,\Gamma,J_L)$ such that $\langle \p \alpha,\beta\rangle \neq 0$, then $\Lambda_\beta\leq\Lambda_\alpha$. Since $I(\alpha,\beta)=1$, we can suppose that, up to trivial regions, the region $\Rr(\Lambda_\alpha,\Lambda_\beta)$ is associated with an irreducible curve. Assuming that $\Rr(\Lambda_\alpha,\Lambda_\beta)$ is not a local bigon, it follows from Proposition~\ref{indecomposable Rr} that $\Lambda_{\alpha}$ and $\Lambda_{\beta}$ are internally disjoint. We apply Proposition~\ref{proposition region I=1} and deduce that the index-$1$ region $\Rr(\Lambda_\alpha,\Lambda_\beta)$ is either \begin{itemize}
\item a \textit{nice region} satisfying $\langle \delta \Lambda^+,\Lambda^-\rangle \neq 0$.
\item a \textit{bad region} with two extreme edges labelled `$h$', exactly one non-extreme edge that is either an edge $\hcx$ of $\Lambda^+$ or an edge $\hcv$ of $\Lambda^-$, and all the possible other non-extreme edges are edges $\ecv$ of $\Lambda^+$ or edges $\ecx$ of $\Lambda^-$.
\end{itemize} 
We have to exclude local bigons and bad regions to complete the proof. 
\paragraph{Excluding local bigons and bad regions.}
\label{Morse bott (ii) et (i)}
We use the Morse-Bott correspondence from \cite{Morse-BottBourgeois} to exclude local bigons. Consider any good $L$-perturbation $(\lambda_L,J_L)$ of $(\lambda,J)$. 
\begin{proposition}
\label{local bigon}
Let $\alpha,\beta$ be any generators of $ECC^L(a\times \T^2,\lambda_L,\Gamma,J_L)$. If $\Rr(\Lambda_\alpha,\Lambda_\beta)$ is an index-1 local bigon, then $\langle \p \alpha,\beta \rangle = 0$.
\end{proposition}

\begin{proof}
Since the bigon is local, the edges of $\Lambda_\alpha$ and $\Lambda_\beta$ have the same convexity type, and the condition $I\big(\Rr(\Lambda_\alpha,\Lambda_\beta)\big)=1$ ensures that the region is either $\B(\ecx,\hcx)$ or $\B(\hcv,\ecv)$. In both cases, the two nondegenerate Reeb orbits come from the perturbation of the same $S^1$-family $S_{p,q}$. The Morse-Bott theory in \cite{Morse-BottBourgeois} ensures a correspondence between curves in $\M^{J_L}(\alpha,\beta)$ and Morse-trajectories between the two critical points of the Morse function that we used on the circle $S_{p,q}$ to perturb $\lambda$ (see the proof of Proposition~\ref{morse bott perturbation}). We give a Morse-Bott representation of the two bigons in Figure~\ref{fig morse bott repres local bigons} for height functions. Since there are two Morse-trajectories on each circle, we deduce that the cylinders in $\M(\alpha,\beta)$ come in pairs, though $\langle \p \alpha,\beta \rangle = 0$.

\begin{figure}[H]\centering

\tikzset{every picture/.style={line width=0.75pt}} 

\begin{tikzpicture}[x=0.75pt,y=0.75pt,yscale=-1,xscale=1]

\draw [color={rgb, 255:red, 255; green, 0; blue, 0 }  ,draw opacity=1 ]   (69.81,124.19) -- (126.2,123.84) ;
\draw [shift={(128.2,123.83)}, rotate = 179.65] [color={rgb, 255:red, 255; green, 0; blue, 0 }  ,draw opacity=1 ][line width=0.75]    (10.93,-3.29) .. controls (6.95,-1.4) and (3.31,-0.3) .. (0,0) .. controls (3.31,0.3) and (6.95,1.4) .. (10.93,3.29)   ;
\draw [color={rgb, 255:red, 74; green, 144; blue, 226 }  ,draw opacity=1 ]   (69.33,131.01) -- (126.2,131.7) ;
\draw [shift={(128.2,131.72)}, rotate = 180.7] [color={rgb, 255:red, 74; green, 144; blue, 226 }  ,draw opacity=1 ][line width=0.75]    (10.93,-3.29) .. controls (6.95,-1.4) and (3.31,-0.3) .. (0,0) .. controls (3.31,0.3) and (6.95,1.4) .. (10.93,3.29)   ;
\draw   (205.26,129.39) .. controls (205.26,112.04) and (219.32,97.98) .. (236.67,97.98) .. controls (254.01,97.98) and (268.07,112.04) .. (268.07,129.39) .. controls (268.07,146.74) and (254.01,160.8) .. (236.67,160.8) .. controls (219.32,160.8) and (205.26,146.74) .. (205.26,129.39) -- cycle ;
\draw   (272.79,122.64) -- (267.93,130.78) -- (261.98,123.4) ;
\draw   (210.34,123.36) -- (205.47,131.5) -- (199.52,124.12) ;
\draw [color={rgb, 255:red, 255; green, 0; blue, 0 }  ,draw opacity=1 ]   (397.09,122.03) -- (453.48,121.69) ;
\draw [shift={(455.48,121.67)}, rotate = 179.65] [color={rgb, 255:red, 255; green, 0; blue, 0 }  ,draw opacity=1 ][line width=0.75]    (10.93,-3.29) .. controls (6.95,-1.4) and (3.31,-0.3) .. (0,0) .. controls (3.31,0.3) and (6.95,1.4) .. (10.93,3.29)   ;
\draw [color={rgb, 255:red, 74; green, 144; blue, 226 }  ,draw opacity=1 ]   (396.61,128.85) -- (453.48,129.55) ;
\draw [shift={(455.48,129.57)}, rotate = 180.7] [color={rgb, 255:red, 74; green, 144; blue, 226 }  ,draw opacity=1 ][line width=0.75]    (10.93,-3.29) .. controls (6.95,-1.4) and (3.31,-0.3) .. (0,0) .. controls (3.31,0.3) and (6.95,1.4) .. (10.93,3.29)   ;
\draw   (520.54,127.24) .. controls (520.54,109.89) and (534.6,95.83) .. (551.95,95.83) .. controls (569.29,95.83) and (583.35,109.89) .. (583.35,127.24) .. controls (583.35,144.58) and (569.29,158.64) .. (551.95,158.64) .. controls (534.6,158.64) and (520.54,144.58) .. (520.54,127.24) -- cycle ;
\draw   (588.07,120.49) -- (583.21,128.63) -- (577.26,121.25) ;
\draw   (525.61,121.21) -- (520.75,129.34) -- (514.8,121.97) ;

\draw (82.19,135.86) node [anchor=north west][inner sep=0.75pt]   [align=left] {};
\draw (91.94,108.29) node [anchor=north west][inner sep=0.75pt]  [font=\scriptsize,color={rgb, 255:red, 235; green, 0; blue, 0 }  ,opacity=1 ] [align=left] {$\ecx$};
\draw (91.65,133.26) node [anchor=north west][inner sep=0.75pt]  [font=\scriptsize,color={rgb, 255:red, 74; green, 144; blue, 226 }  ,opacity=1 ] [align=left] {$\hcx$};
\draw (232.45,81.01) node [anchor=north west][inner sep=0.75pt]  [font=\scriptsize,color={rgb, 255:red, 235; green, 0; blue, 0 }  ,opacity=1 ] [align=left] {$\ecx$};
\draw (232.45,94) node [anchor=north west][inner sep=0.75pt]  [font=\scriptsize,color={rgb, 255:red, 235; green, 0; blue, 0 }  ,opacity=1 ] [align=left] {$\bullet$};
\draw (232.31,164.97) node [anchor=north west][inner sep=0.75pt]  [font=\scriptsize,color={rgb, 255:red, 74; green, 144; blue, 226 }  ,opacity=1 ] [align=left] {$\hcx$};
\draw (232.31,156.97) node [anchor=north west][inner sep=0.75pt]  [font=\scriptsize,color={rgb, 255:red, 74; green, 144; blue, 226 }  ,opacity=1 ] [align=left] {$\bullet$};
\draw (409.47,131.71) node [anchor=north west][inner sep=0.75pt]   [align=left] {};
\draw (419.22,106.14) node [anchor=north west][inner sep=0.75pt]  [font=\scriptsize,color={rgb, 255:red, 235; green, 0; blue, 0 }  ,opacity=1 ] [align=left] {$\hcv$};
\draw (419.93,130.11) node [anchor=north west][inner sep=0.75pt]  [font=\scriptsize,color={rgb, 255:red, 74; green, 144; blue, 226 }  ,opacity=1 ] [align=left] {$\ecv$};
\draw (549.15,78.86) node [anchor=north west][inner sep=0.75pt]  [font=\scriptsize,color={rgb, 255:red, 235; green, 0; blue, 0 }  ,opacity=1 ] [align=left] {$\hcv$};
\draw (549.15,91.86) node [anchor=north west][inner sep=0.75pt]  [font=\scriptsize,color={rgb, 255:red, 235; green, 0; blue, 0 }  ,opacity=1 ] [align=left] {$\bullet$};
\draw (549.16,161.82) node [anchor=north west][inner sep=0.75pt]  [font=\scriptsize,color={rgb, 255:red, 74; green, 144; blue, 226 }  ,opacity=1 ] [align=left] {$\ecv$};
\draw (549.16,154.82) node [anchor=north west][inner sep=0.75pt]  [font=\scriptsize,color={rgb, 255:red, 74; green, 144; blue, 226 }  ,opacity=1 ] [align=left] {$\bullet$};

\end{tikzpicture}
\caption{The Morse-Bott representations for the local bigons $\B(\ecx,\hcx)$ and $\B(\hcv,\ecv)$}
\label{fig morse bott repres local bigons}
\end{figure}
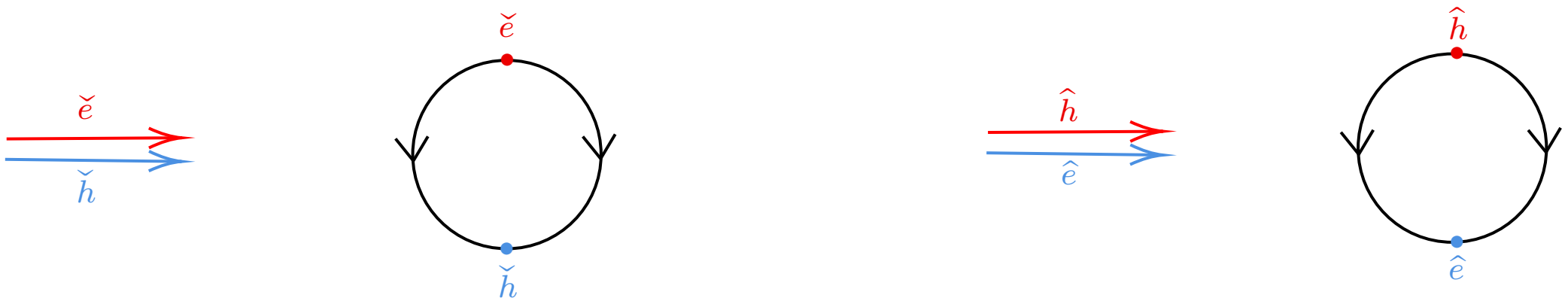
\end{proof}
Finally, using results from Appendix~\ref{appendix}, we show that no bad region occurs when $(\lambda_L,J_L)$ is sufficiently close to $(\lambda,J)$. Briefly, we present in Appendix~\ref{appendix} a combinatorial description of the $J_L$-curves as the perturbation $(\lambda_L,J_L)$ converges to $(\lambda,J)$, this behavior was studied in \cite{yuanMorseBott} via \textit{cascades of curves}. 
\begin{proposition}
\label{proposition no bad region}
If $(\lambda_L,J_L)$ is sufficiently close to $(\lambda,J)$ and $\alpha,\beta$ are two ECH generators of $ECC^L(a\times \T^2,\lambda_L,\Gamma,J_L)$ associated with a bad region $\Rr(\alpha,\beta)$, then the moduli space $\M^{J_L}(\alpha,\beta)$ is empty, and $\langle \p \alpha,\beta \rangle=0$.

\end{proposition}

\begin{proof} 
If proposition \ref{proposition no bad region} were not true, we could construct a sequence of $J_L$-curves associated with bad region as $(\lambda_L,J_L)$ converges to $(\lambda,J)$. By \cite{yuanMorseBott}, these curves converge to a \textit{good tree-like cascade}, which is a certain type of broken pseudoholomorphic curves. In the appendix, we associate a \textit{degenerate decorated regions} to any cascade of curves, and we show that it must satisfy a \textit{zero area constraint} (Proposition~\ref{zero area constraint}). We finally deduce in Proposition~\ref{proposition annexe convergence bad regions} that a degeneration of bad regions can't satisfy such constraint, which is a contradiction.
\end{proof}

As before, if $(\lambda_L,J_L)$ is a good $L$-perturbation satisfying Proposition~\ref{proposition no bad region}, this result holds for any other good $L$-perturbation $(\lambda_{L'},J_{L'})$ with $L'\geq L$.
\subsection{Proof of $\delta \Longrightarrow \p $}
\label{Proof of delta implies p for T3}
We show in this section that $\langle \delta \Lambda_\alpha,\Lambda_\beta \rangle \neq 0$ implies $\langle \p \alpha,\beta\rangle \neq 0$. We first prove a result that will give us some flexibility on the curves we are considering while studying a fixed region $\Rr(\Lambda_\alpha,\Lambda_\beta)$.
\paragraph{Invariance of the moduli count.}
Let $a_1$ and $a_2$ be two curves corresponding to two standard contact forms $\lambda_1$ and $\lambda_2$ on $(0,1)\times \T^2$, denote by $J_1$ and $J_2$ the associated restrictions of the standard almost complex structure, and denote by $(\lambda_{L_1},J_{L_1})$ and $(\lambda_{L_2},J_{L_2})$ two  associated good $L$-perturbations. Consider two pairs of ECH generators $\alpha_1,\beta_2\in ECC(a_1\times \T^2,\lambda_{L_1},\Gamma,J_{L_1})$ and $\alpha_2,\beta_2\in ECC(a_2\times \T^2,\lambda_{L_2},\Gamma,J_{L_2})$ both satisfying $\langle \delta \Lambda_{\alpha_i},\Lambda_{\beta_i}\rangle \neq 0$.

\begin{proposition}
\label{lemma modifier courbe}
If the two regions $\Rr(\Lambda_{\alpha_1},\Lambda_{\beta_1})$ and $\Rr(\Lambda_{\alpha_2},\Lambda_{\beta_2})$ are the same and satisfy the Nesting conditions $\Lambda_{\alpha_i}\leq_a\Lambda_{\beta_i}$ for both curves $a_1$ and $a_2$, then $$ \#_2\big( \M^{J_{L_1}}(\alpha_1,\beta_1)/\R\big) = \#_2\big( \M^{J_{L_2}}(\alpha_2,\beta_2)/\R\big)$$
Therefore, $\langle \p \alpha_1,\beta_1\rangle = \langle \p \alpha_2,\beta_2\rangle$.
\end{proposition}

\begin{proof}
This proof is an adaptation of \cite[Lemma $3.15$]{PFHdehn}, and is similar to \cite[Lemma 2.3.2, Lemma 2.3.3]{KeonECHthesis}. Write $\Rr(\Lambda^+,\Lambda^-)=\Rr(\Lambda_{\alpha_i},\Lambda_{\beta_i})$. We construct (geometrically) a path of curves $(a_r)_{r\in[1,2]}$ from $a_1$ to $a_2$, such that the paths $\Lambda^+$ and $\Lambda^-$ are admissible for $a_r$ and satisfy $\Lambda^-\leq_{a_r}\Lambda^+$ for all $r\in[1,2]$. It gives a path of contact forms $(\lambda_r)_{r\in[1,2]}$ and a path of orbits sets $(\alpha_r,\beta_r)\in ECC(a\times \T^2,\lambda_r,\Gamma)$ with $\Rr(\Lambda_{\alpha_r},\Lambda_{\beta_r})=\Rr(\Lambda^+,\Lambda^-)$. For each $r$, consider $J_r$ the restriction of the standard almost complex structures, a good $L$-perturbation $({\lambda_r}_L,{J_r}_L)$ of $(\lambda_r,J_r)$, and the moduli space $\M_r=\M^{{J_r}_L}(\alpha_r,\beta_r)$. By Gromov compactness \cite[Lemma 5.11]{echlecture}, the coefficient $\langle \p \alpha_r,\beta_r\rangle$ can change during the deformation only at those $r_0$ where appears a broken curve $\mathcal{C}\in \M_{r_0}$. We show that such broken curves either do not exist or do not modify the count $\langle \p \alpha_r,\beta_r\rangle$.

We associate to each broken curve $\mathcal{C}$ a partition of $\Rr(\Lambda^+,\Lambda^-)$ as in Proposition~\ref{proposition associate region degenerate cascade}, where we replace the angles by the usual labels `$e$' and `$h$'. First, we can remove from the partition the local bigons whose positions belong to a strictly convex or concave part, indeed it would not modify $\langle \p \alpha_{r_0},\beta_{r_0}\rangle$ since the corresponding cylinders in $\M_{r_0}$ would appear in pairs as in Proposition~\ref{local bigon}.

The real problem now comes from broken curves associated with a curve $a_{r_0}$ that does not satisfy the inflected Hypothesis~\ref{inflected Hyp}. Indeed, we can't find a path with all the curves satisfying this hypothesis during the deformation; but we can suppose that $a_{r_0}$ is the only path violating the inflected hypothesis near $r_0$. Such a curve $a_{r_0}$ has a tangent line with rational slope at (at least) one inflection point, which correspondss to a Reeb orbit whose return map is the identity map.  
By adapting the proof of Proposition~\ref{partition bounded condition}, since $\rhocx(\Lambda^+)+\rhocv(\Lambda^-)=2$ from $\langle \delta \Lambda^+,\Lambda^-\rangle \neq 0$, the broken curve $\mathcal{C}\in \M_{r_0}$ is associated with a partition of $\Rr(\Lambda^+,\Lambda^-)$ with two subregions that are not local bigons and separated by a local bigon with two extreme edges, a fortiori a bigon with position at an inflection point with rational tangency, both convex and concave. The constraint $\rhocx(\Lambda^+)+\rhocv(\Lambda^-)=2$ ensures that this is the only possibile partition, we removed the other local bigons. 

Now, let $\Rr_1$ and $\Rr_2$ denote these two subregions and $\B(\rho_0,\rho_0')$ denote the local bigon separating them, where $\rho_0$ is a concave extreme edge of $\Rr_1$ and $\rho_0'$ is a convex extreme edge of $\Rr_2$ by Proposition~\ref{caracterization of extreme edges}. If $(s_0^-,s_0^+)$ is a small neighborhood of the position of this bigon and $v_0$ its direction, it follows from the convexity type of the curve near $s_0$ that every $s\in (s_0^-,s_0^+)$ satisfies \[(a_{r_0})'(s)\times v_0 \geq 0\]
with equality when $s=s_0$. We observe that the slice class $\sigma$ associated with $\Lambda^-$ and $\Lambda^+$ satisfies $\sigma(s)=v_0$ when $s\in (s_0^-,s_0^+)$. Moreover, for $r$ near $r_0$, the other paths $a_r$ satisfy $\Lambda^-\leq_{a_r}\Lambda^+$ and the inflected hypothesis, hence \[a_r'(s)\times v_0 \geq 0\] for all $r$ near $r_0$ and $s\in (s_0^-,s_0^+)$, with equality when $r=r_0$ and $s=s_0$. This inequality can actually be extended to $s\in(s_1,s_2)$ where $s_1$ and $s_2$ are the positions of the edges of $\Rr(\Lambda^+,\Lambda^+)$ preceding and following $s_0$. However, this equality cannot be satisfied for all $r$ near $r_0$ for a generic path of curves $a_r$, for example by increasing the slopes of the tangent lines on the convex or the concave parts around $s_0$, see Figure~\ref{fig bigon inflection point}. We conclude that the broken curve $\mathcal{C}\in \M_{r_0}$ cannot exist, and the coefficients $\langle \p \alpha_r,\beta_r\rangle$ are unchanged for $r\in[1,2]$.
\begin{figure}[h]
\centering

\tikzset{every picture/.style={line width=0.75pt}} 

\begin{tikzpicture}[x=0.65pt,y=0.65pt,yscale=-1,xscale=1]

\draw [color={rgb, 255:red, 74; green, 144; blue, 226 }  ,draw opacity=1 ]   (277.37,81.89) -- (277.14,169.51) ;
\draw [shift={(277.13,171.51)}, rotate = 270.15] [color={rgb, 255:red, 74; green, 144; blue, 226 }  ,draw opacity=1 ][line width=0.75]    (10.93,-3.29) .. controls (6.95,-1.4) and (3.31,-0.3) .. (0,0) .. controls (3.31,0.3) and (6.95,1.4) .. (10.93,3.29)   ;
\draw [color={rgb, 255:red, 208; green, 2; blue, 27 }  ,draw opacity=1 ]   (277.37,81.89) -- (360.54,81.89) ;
\draw [shift={(362.54,81.89)}, rotate = 180] [color={rgb, 255:red, 208; green, 2; blue, 27 }  ,draw opacity=1 ][line width=0.75]    (10.93,-3.29) .. controls (6.95,-1.4) and (3.31,-0.3) .. (0,0) .. controls (3.31,0.3) and (6.95,1.4) .. (10.93,3.29)   ;
\draw [color={rgb, 255:red, 208; green, 2; blue, 27 }  ,draw opacity=1 ]   (362.54,81.89) -- (362.54,170.48) ;
\draw [shift={(362.54,172.48)}, rotate = 270] [color={rgb, 255:red, 208; green, 2; blue, 27 }  ,draw opacity=1 ][line width=0.75]    (10.93,-3.29) .. controls (6.95,-1.4) and (3.31,-0.3) .. (0,0) .. controls (3.31,0.3) and (6.95,1.4) .. (10.93,3.29)   ;
\draw [color={rgb, 255:red, 74; green, 144; blue, 226 }  ,draw opacity=1 ]   (277.13,171.51) -- (360.3,171.51) ;
\draw [shift={(362.3,171.51)}, rotate = 180] [color={rgb, 255:red, 74; green, 144; blue, 226 }  ,draw opacity=1 ][line width=0.75]    (10.93,-3.29) .. controls (6.95,-1.4) and (3.31,-0.3) .. (0,0) .. controls (3.31,0.3) and (6.95,1.4) .. (10.93,3.29)   ;
\draw [color={rgb, 255:red, 208; green, 2; blue, 27 }  ,draw opacity=1 ]   (152.73,104.85) -- (199.75,104.97) ;
\draw [shift={(201.75,104.98)}, rotate = 180.15] [color={rgb, 255:red, 208; green, 2; blue, 27 }  ,draw opacity=1 ][line width=0.75]    (10.93,-3.29) .. controls (6.95,-1.4) and (3.31,-0.3) .. (0,0) .. controls (3.31,0.3) and (6.95,1.4) .. (10.93,3.29)   ;
\draw [color={rgb, 255:red, 208; green, 2; blue, 27 }  ,draw opacity=1 ]   (216.17,116.2) -- (216,171.82) ;
\draw [shift={(216,173.82)}, rotate = 270.17] [color={rgb, 255:red, 208; green, 2; blue, 27 }  ,draw opacity=1 ][line width=0.75]    (10.93,-3.29) .. controls (6.95,-1.4) and (3.31,-0.3) .. (0,0) .. controls (3.31,0.3) and (6.95,1.4) .. (10.93,3.29)   ;
\draw [color={rgb, 255:red, 0; green, 0; blue, 0 }  ,draw opacity=1 ]   (114.63,144.93) -- (148.86,105.94) ;
\draw [shift={(150.18,104.43)}, rotate = 131.27] [color={rgb, 255:red, 0; green, 0; blue, 0 }  ,draw opacity=1 ][line width=0.75]    (10.93,-3.29) .. controls (6.95,-1.4) and (3.31,-0.3) .. (0,0) .. controls (3.31,0.3) and (6.95,1.4) .. (10.93,3.29)   ;
\draw [color={rgb, 255:red, 0; green, 0; blue, 0 }  ,draw opacity=1 ]   (359.82,82.81) -- (359.82,171.41) ;
\draw [shift={(359.82,173.41)}, rotate = 270] [color={rgb, 255:red, 0; green, 0; blue, 0 }  ,draw opacity=1 ][line width=0.75]    (10.93,-3.29) .. controls (6.95,-1.4) and (3.31,-0.3) .. (0,0) .. controls (3.31,0.3) and (6.95,1.4) .. (10.93,3.29)   ;
\draw [color={rgb, 255:red, 0; green, 0; blue, 0 }  ,draw opacity=1 ]   (279.86,170.59) -- (361.18,83.35) ;
\draw [shift={(362.54,81.89)}, rotate = 132.99] [color={rgb, 255:red, 0; green, 0; blue, 0 }  ,draw opacity=1 ][line width=0.75]    (10.93,-3.29) .. controls (6.95,-1.4) and (3.31,-0.3) .. (0,0) .. controls (3.31,0.3) and (6.95,1.4) .. (10.93,3.29)   ;
\draw    (62.31,63.7) .. controls (56.41,74.7) and (58.04,104.27) .. (66.78,122.8) .. controls (75.52,141.32) and (87.5,144.49) .. (97.86,143.54) .. controls (108.22,142.6) and (119.92,136.83) .. (130.68,126.57) .. controls (141.44,116.31) and (155.72,107.71) .. (169.54,105.82) .. controls (183.35,103.93) and (199.76,109.59) .. (208.39,119.02) .. controls (216.86,128.27) and (222,162.87) .. (192.95,174.01) ;
\draw [shift={(191.12,174.67)}, rotate = 341.55] [color={rgb, 255:red, 0; green, 0; blue, 0 }  ][line width=0.75]    (10.93,-3.29) .. controls (6.95,-1.4) and (3.31,-0.3) .. (0,0) .. controls (3.31,0.3) and (6.95,1.4) .. (10.93,3.29)   ;
\draw [color={rgb, 255:red, 74; green, 144; blue, 226 }  ,draw opacity=1 ]   (58.14,58.67) -- (57.98,114.29) ;
\draw [shift={(57.97,116.29)}, rotate = 270.17] [color={rgb, 255:red, 74; green, 144; blue, 226 }  ,draw opacity=1 ][line width=0.75]    (10.93,-3.29) .. controls (6.95,-1.4) and (3.31,-0.3) .. (0,0) .. controls (3.31,0.3) and (6.95,1.4) .. (10.93,3.29)   ;
\draw [color={rgb, 255:red, 74; green, 144; blue, 226 }  ,draw opacity=1 ]   (66.13,143.94) -- (113.49,144.89) ;
\draw [shift={(115.49,144.93)}, rotate = 181.15] [color={rgb, 255:red, 74; green, 144; blue, 226 }  ,draw opacity=1 ][line width=0.75]    (10.93,-3.29) .. controls (6.95,-1.4) and (3.31,-0.3) .. (0,0) .. controls (3.31,0.3) and (6.95,1.4) .. (10.93,3.29)   ;
\draw [color={rgb, 255:red, 208; green, 2; blue, 27 }  ,draw opacity=1 ]   (524.53,116.47) -- (570.94,116.58) ;
\draw [shift={(572.94,116.59)}, rotate = 180.14] [color={rgb, 255:red, 208; green, 2; blue, 27 }  ,draw opacity=1 ][line width=0.75]    (10.93,-3.29) .. controls (6.95,-1.4) and (3.31,-0.3) .. (0,0) .. controls (3.31,0.3) and (6.95,1.4) .. (10.93,3.29)   ;
\draw [color={rgb, 255:red, 208; green, 2; blue, 27 }  ,draw opacity=1 ]   (587.17,126.74) -- (587,176.9) ;
\draw [shift={(587,178.9)}, rotate = 270.18] [color={rgb, 255:red, 208; green, 2; blue, 27 }  ,draw opacity=1 ][line width=0.75]    (10.93,-3.29) .. controls (6.95,-1.4) and (3.31,-0.3) .. (0,0) .. controls (3.31,0.3) and (6.95,1.4) .. (10.93,3.29)   ;
\draw [color={rgb, 255:red, 0; green, 0; blue, 0 }  ,draw opacity=1 ]   (486.91,152.75) -- (520.63,117.54) ;
\draw [shift={(522.01,116.09)}, rotate = 133.75] [color={rgb, 255:red, 0; green, 0; blue, 0 }  ,draw opacity=1 ][line width=0.75]    (10.93,-3.29) .. controls (6.95,-1.4) and (3.31,-0.3) .. (0,0) .. controls (3.31,0.3) and (6.95,1.4) .. (10.93,3.29)   ;
\draw    (435.26,79.22) .. controls (429.43,89.18) and (431.03,115.95) .. (439.66,132.72) .. controls (448.29,149.49) and (460.13,152.35) .. (470.36,151.5) .. controls (480.59,150.64) and (492.14,145.42) .. (502.76,136.13) .. controls (513.38,126.84) and (527.48,119.06) .. (541.13,117.35) .. controls (554.77,115.64) and (570.97,120.76) .. (579.49,129.3) .. controls (587.85,137.67) and (592.93,168.99) .. (564.24,179.08) ;
\draw [shift={(562.44,179.67)}, rotate = 342.99] [color={rgb, 255:red, 0; green, 0; blue, 0 }  ][line width=0.75]    (10.93,-3.29) .. controls (6.95,-1.4) and (3.31,-0.3) .. (0,0) .. controls (3.31,0.3) and (6.95,1.4) .. (10.93,3.29)   ;
\draw [color={rgb, 255:red, 74; green, 144; blue, 226 }  ,draw opacity=1 ]   (431.14,74.67) -- (430.98,124.83) ;
\draw [shift={(430.97,126.83)}, rotate = 270.18] [color={rgb, 255:red, 74; green, 144; blue, 226 }  ,draw opacity=1 ][line width=0.75]    (10.93,-3.29) .. controls (6.95,-1.4) and (3.31,-0.3) .. (0,0) .. controls (3.31,0.3) and (6.95,1.4) .. (10.93,3.29)   ;
\draw [color={rgb, 255:red, 74; green, 144; blue, 226 }  ,draw opacity=1 ]   (439.02,151.85) -- (485.77,152.72) ;
\draw [shift={(487.77,152.75)}, rotate = 181.06] [color={rgb, 255:red, 74; green, 144; blue, 226 }  ,draw opacity=1 ][line width=0.75]    (10.93,-3.29) .. controls (6.95,-1.4) and (3.31,-0.3) .. (0,0) .. controls (3.31,0.3) and (6.95,1.4) .. (10.93,3.29)   ;
\draw  [dash pattern={on 0.84pt off 2.51pt}]  (435.26,79.22) .. controls (429.43,89.18) and (431.03,115.95) .. (439.66,132.72) .. controls (448.29,149.49) and (460.13,152.35) .. (470.36,151.5) .. controls (480.59,150.64) and (492.14,145.42) .. (502.76,136.13) .. controls (513.38,126.84) and (522.37,81.5) .. (550.5,81.5) .. controls (578.64,81.5) and (579.49,106.25) .. (582.9,119.91) .. controls (586.25,133.3) and (592.86,168.82) .. (564.24,179.07) ;
\draw [shift={(562.44,179.67)}, rotate = 342.99] [color={rgb, 255:red, 0; green, 0; blue, 0 }  ][line width=0.75]    (10.93,-3.29) .. controls (6.95,-1.4) and (3.31,-0.3) .. (0,0) .. controls (3.31,0.3) and (6.95,1.4) .. (10.93,3.29)   ;
\draw [color={rgb, 255:red, 208; green, 2; blue, 27 }  ,draw opacity=1 ] [dash pattern={on 0.84pt off 2.51pt}]  (528.86,80.58) -- (575.27,80.7) ;
\draw [shift={(577.27,80.7)}, rotate = 180.14] [color={rgb, 255:red, 208; green, 2; blue, 27 }  ,draw opacity=1 ][line width=0.75]    (10.93,-3.29) .. controls (6.95,-1.4) and (3.31,-0.3) .. (0,0) .. controls (3.31,0.3) and (6.95,1.4) .. (10.93,3.29)   ;

\draw (310.74,52.71) node [anchor=north west][inner sep=0.75pt]  [font=\normalsize,color={rgb, 255:red, 208; green, 2; blue, 27 }  ,opacity=1 ] [align=left] {$\Lambda^+$};
\draw (269.2,180.28) node [anchor=north west][inner sep=0.75pt]  [font=\normalsize,color={rgb, 255:red, 74; green, 144; blue, 226 }  ,opacity=1 ] [align=left] {$\Lambda^-$};
\draw (289.88,97.08) node [anchor=north west][inner sep=0.75pt]  [font=\normalsize,color={rgb, 255:red, 0; green, 0; blue, 0 }  ,opacity=1 ] [align=left] {$\Rr_1$};
\draw (313.46,134.98) node [anchor=north west][inner sep=0.75pt]  [font=\normalsize,color={rgb, 255:red, 0; green, 0; blue, 0 }  ,opacity=1 ] [align=left] {$\Rr_2$};
\draw (505.71,80.05) node [anchor=north west][inner sep=0.75pt]   [align=left] {$a_r$};
\draw (505.71,135.05) node [anchor=north west][inner sep=0.75pt]   [align=left] {$v_0$};
\draw (66.83,94.19) node [anchor=north west][inner sep=0.75pt]   [align=left] {$a_{r_0}$};
\draw (437.8,109.2) node [anchor=north west][inner sep=0.75pt]   [align=left] {$a_{r_0}$};

\end{tikzpicture}
\caption{An example of partition with two subregions for a broken curve glued with a bigon at an inflection point. The dashed curve on the right side represents a curve $a_r$ violating the inequality $a_r'(s)\times v_0 \geq 0$.}
\label{fig bigon inflection point}
\end{figure}
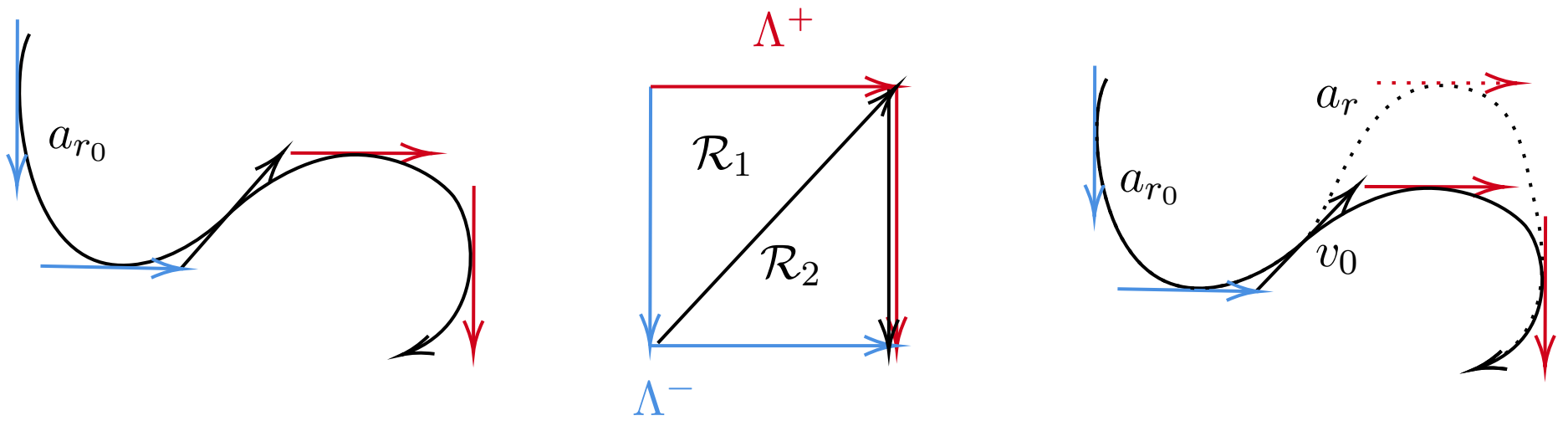
\end{proof}

Fix a good $L$-perturbation $(\lambda_L,J_L)$ of $(\lambda,J)$ and two generators $\alpha,\beta$ in $ECC^L(a\times \T^2,\lambda_L,\Gamma,J_L)$ satisfying $\langle \delta \Lambda_\alpha,\Lambda_\beta \rangle \neq 0$. Un to trivial regions, we can suppose that $\Lambda_\alpha$ and $\Lambda_\beta$ are internally disjoint. We prove $\langle \p \alpha,\beta\rangle \neq$ by induction on the number of edges of $\Rr(\Lambda_\alpha,\Lambda_\beta)$.
\subsubsection*{Base cases of the induction}

\label{basis induction}
\paragraph{Bigons $B(\ecx,\hcv)$ and $B(\hcx,\ecv)$.}
Suppose that $\Rr(\Lambda_\alpha,\Lambda_\beta)$ is a bigon $\B(\rho_1,\rho_2)$. Since the paths are internally disjoint, the edges have no multiplicity. It follows from $\Lr(\Lambda_\alpha,\Lambda_\beta)=1$ and $H(\Lambda_\alpha)=H(\Lambda_\beta)+1$ that the edges must have different convexity types and that the bigon is either $B(\ecx,\hcv)$ or $B(\hcx,\ecv)$.
 \begin{figure}[H]\centering
 \tikzset{every picture/.style={line width=0.75pt}} 

\begin{tikzpicture}[x=0.75pt,y=0.75pt,yscale=-1,xscale=1]

\draw    (75.83,106.41) .. controls (105.83,36.83) and (125.25,154.58) .. (180.83,109.08) ;
\draw [color={rgb, 255:red, 208; green, 2; blue, 27 }  ,draw opacity=1 ]   (79.51,82.25) -- (114.42,82.96) ;
\draw [shift={(116.42,83)}, rotate = 181.15] [color={rgb, 255:red, 208; green, 2; blue, 27 }  ,draw opacity=1 ][line width=0.75]    (10.93,-3.29) .. controls (6.95,-1.4) and (3.31,-0.3) .. (0,0) .. controls (3.31,0.3) and (6.95,1.4) .. (10.93,3.29)   ;
\draw [color={rgb, 255:red, 74; green, 144; blue, 226 }  ,draw opacity=1 ]   (136.86,120.83) -- (171.77,121.53) ;
\draw [shift={(173.77,121.57)}, rotate = 181.15] [color={rgb, 255:red, 74; green, 144; blue, 226 }  ,draw opacity=1 ][line width=0.75]    (10.93,-3.29) .. controls (6.95,-1.4) and (3.31,-0.3) .. (0,0) .. controls (3.31,0.3) and (6.95,1.4) .. (10.93,3.29)   ;
\draw [color={rgb, 255:red, 208; green, 2; blue, 27 }  ,draw opacity=1 ]   (223,93) -- (263.83,93.79) ;
\draw [shift={(265.83,93.83)}, rotate = 181.11] [color={rgb, 255:red, 208; green, 2; blue, 27 }  ,draw opacity=1 ][line width=0.75]    (10.93,-3.29) .. controls (6.95,-1.4) and (3.31,-0.3) .. (0,0) .. controls (3.31,0.3) and (6.95,1.4) .. (10.93,3.29)   ;
\draw [color={rgb, 255:red, 74; green, 144; blue, 226 }  ,draw opacity=1 ]   (223,104) -- (263.83,104.79) ;
\draw [shift={(265.83,104.83)}, rotate = 181.11] [color={rgb, 255:red, 74; green, 144; blue, 226 }  ,draw opacity=1 ][line width=0.75]    (10.93,-3.29) .. controls (6.95,-1.4) and (3.31,-0.3) .. (0,0) .. controls (3.31,0.3) and (6.95,1.4) .. (10.93,3.29)   ;
\draw [color={rgb, 255:red, 208; green, 2; blue, 27 }  ,draw opacity=1 ]   (324,93) -- (364.83,93.79) ;
\draw [shift={(366.83,93.83)}, rotate = 181.11] [color={rgb, 255:red, 208; green, 2; blue, 27 }  ,draw opacity=1 ][line width=0.75]    (10.93,-3.29) .. controls (6.95,-1.4) and (3.31,-0.3) .. (0,0) .. controls (3.31,0.3) and (6.95,1.4) .. (10.93,3.29)   ;
\draw [color={rgb, 255:red, 74; green, 144; blue, 226 }  ,draw opacity=1 ]   (324,104) -- (364.83,104.79) ;
\draw [shift={(366.83,104.83)}, rotate = 181.11] [color={rgb, 255:red, 74; green, 144; blue, 226 }  ,draw opacity=1 ][line width=0.75]    (10.93,-3.29) .. controls (6.95,-1.4) and (3.31,-0.3) .. (0,0) .. controls (3.31,0.3) and (6.95,1.4) .. (10.93,3.29)   ;
\draw   (430.35,63.84) .. controls (436.29,63.49) and (442.24,74.56) .. (443.64,88.57) .. controls (445.05,102.58) and (441.37,114.22) .. (435.43,114.57) .. controls (429.49,114.93) and (423.54,103.86) .. (422.13,89.85) .. controls (420.73,75.84) and (424.41,64.2) .. (430.35,63.84) -- cycle ;
\draw   (530.35,114.57) .. controls (535.91,114.24) and (541.55,125.33) .. (542.96,139.34) .. controls (544.36,153.35) and (540.99,164.97) .. (535.43,165.30) .. controls (529.87,165.63) and (524.22,154.54) .. (522.82,140.54) .. controls (521.42,126.53) and (524.79,114.90) .. (530.35,114.57) -- cycle ;
\draw    (430.35,63.84) .. controls (487.11,71.16) and (475.77,97.39) .. (530.35,114.57) ;
\draw    (435.43,114.57) .. controls (494.67,114.05) and (485.22,157.05) .. (535.43,165.30) ;

\draw (235,72) node [anchor=north west][inner sep=0.75pt]  [font=\footnotesize,color={rgb, 255:red, 208; green, 2; blue, 27 }  ,opacity=1 ] [align=left] {$\ecx$};
\draw (337,73) node [anchor=north west][inner sep=0.75pt]  [font=\footnotesize,color={rgb, 255:red, 208; green, 2; blue, 27 }  ,opacity=1 ] [align=left] {$\hcx$};
\draw (337,106) node [anchor=north west][inner sep=0.75pt]  [font=\footnotesize,color={rgb, 255:red, 74; green, 144; blue, 226 }  ,opacity=1 ] [align=left] {$\ecv$};
\draw (234,107) node [anchor=north west][inner sep=0.75pt]  [font=\footnotesize,color={rgb, 255:red, 74; green, 144; blue, 226 }  ,opacity=1 ] [align=left] {$\hcv$};
\draw (428,44) node [anchor=north west][inner sep=0.75pt]  [font=\footnotesize,color={rgb, 255:red, 208; green, 2; blue, 27 }  ,opacity=1 ] [align=left] {$\ecx$};
\draw (429,118) node [anchor=north west][inner sep=0.75pt]  [font=\footnotesize,color={rgb, 255:red, 208; green, 2; blue, 27 }  ,opacity=1 ] [align=left] {$\hcx$};
\draw (527,95.12) node [anchor=north west][inner sep=0.75pt]  [font=\footnotesize,color={rgb, 255:red, 74; green, 144; blue, 226 }  ,opacity=1 ] [align=left] {$\hcv$};
\draw (531,168.12) node [anchor=north west][inner sep=0.75pt]  [font=\footnotesize,color={rgb, 255:red, 74; green, 144; blue, 226 }  ,opacity=1 ] [align=left] {$\ecv$};
\draw (430.35,63.84) node [anchor=center][inner sep=0.75pt]  [font=\fontsize{1.08em}{1.29em}\selectfont,color={rgb, 255:red, 208; green, 2; blue, 27 }  ,opacity=1 ] {$\bullet $};
\draw (435.43,114.57) node [anchor=center][inner sep=0.75pt]  [font=\fontsize{1.08em}{1.29em}\selectfont,color={rgb, 255:red, 208; green, 2; blue, 27 }  ,opacity=1 ] {$\bullet $};
\draw (530.35,114.57) node [anchor=center][inner sep=0.75pt]  [font=\fontsize{1.08em}{1.29em}\selectfont,color={rgb, 255:red, 74; green, 144; blue, 226 }  ,opacity=1 ] {$\bullet $};
\draw (535.43,165.30) node [anchor=center][inner sep=0.75pt]  [font=\fontsize{1.08em}{1.29em}\selectfont,color={rgb, 255:red, 74; green, 144; blue, 226 }  ,opacity=1 ] {$\bullet $};

\draw (222,140) node [anchor=north west][inner sep=0.75pt]  [font=\footnotesize] [align=left] {$\B(\ecx,\hcv)$};
\draw (320,141) node [anchor=north west][inner sep=0.75pt]  [font=\footnotesize] [align=left] {$\B(\hcx,\ecv)$};

\end{tikzpicture}
\caption{ Morse-Bott representation of the bigons $\B(\ecx,\hcv)$ and $\B(\hcx,\ecv)$, the pair $(T,f)$ corresponds to a height function on the corresponding tube.}
\label{fig bigon basic case}
\end{figure}
Denote by $\ecx$, $\hcx$, $\ecv$ and $\hcv$ the four Reeb orbits coming from the perturbation of the two envolved $S^1$-families. By \cite{Morse-BottBourgeois}, there is a correspondence between:
\begin{itemize}
\item The $J_L$-curves in $\R\times a\times \T^2$ involving the Reeb orbits $\ecx$, $\hcx$, $\ecv$ and $\hcv$.
\item The Morse-trajectories of $(T,f)$ where $T\simeq (0,1)\times S^1$ and $f$ is a Morse function on $T$, with critical points also denoted by $\ecx,\hcx,\hcv,\ecv$.
\end{itemize}
There is a unique trajectory from $\ecx$ to $\hcv$ and from $\hcx$ to $\ecv$ on $T$, therefore a unique curve in $\M(\ecx,\hcv)$ and $\M(\hcx,\ecv)$, which is $\R$-invariant, and $\langle \p \alpha,\beta \rangle \neq 0 $.

\paragraph{Convex round trip.}
Consider a round trip $\Rr(\rho_{p,q}\rho'_{-p,-q},Pt)$. Since a concave round trip cannot satisfy $\Lambda_\beta\leq \Lambda_\alpha$ (see Figure~\ref{fig 5 ex positivity}), the edges $\rho_{p,q}$ and $\rho'_{-p,-q}$ are both convex without multiplicity. It follows from $H(\Lambda_\alpha)=1$ that one edge of $\Lambda_\alpha$ is $\hcx$, the other one is $\ecx$, and $\Lambda_\beta=Pt$. We use results from \cite{TaubesBeasts} on the existence of curves in the symplectization $\big(\R\times (S^1\times S^2))$: denote by $s^-,s^+$ the two positions of the edges in $\Lambda_\alpha$, and consider the inclusion $$\R\times [s^-,s^+]\times \T^2=\R\times([0,1]\times S^1)\times S^1 \subset \R \times S^2\times S^1$$
We can pull the $\T^2$-invariant contact form $\lambda$ into a $S^1\times S^1$-invariant contact form on $S^2\times S^1$, we also pull the almost complexe structure which is still admissible. We apply Theorem A.1 with $I_C=\aleph_C=2$ in \cite{TaubesBeasts}, it ensures that the round trip $\Rr(\Lambda_\alpha,Pt)$ corresponds to a unique $\R\times S^1$ family of cylinders with two positive ends in $\R\times S^2\times S^1$, where $I_C=2$ denotes the dimension of the family and $\aleph_C=2$ the number of ``convex'' positive ends. Since $\R\times \T^2$ acts on this family and $S^1$ fixes it, it follows from \cite{Morse-BottBourgeois} that the space $\M(\alpha,\beta)$ countains a unique curve, which is $\R$-invariant, and $\langle \p \alpha,\beta \rangle \neq 0$.

\paragraph{Convex and concave triangles}

We consider convex and concave triangles which corresponds to pseudoholomorphic spheres with three punctures. Denote by $s^-,s^+$ the positions of the two extreme edges $\rho^-,\rho^+$ of the triangle.

\begin{itemize}

\item \textbf{A convex triangle} satisfying $\langle\p\Lambda_\alpha,\Lambda_\beta\rangle \neq 0$ is either $\Rr(\ecx\hcx,\ecx)$, $\Rr(\hcx\ecx,\ecx)$ or $\Rr(\hcx\hcx,\hcx)$, with $I(\alpha,\beta)=1$. Applying Theorem A.1 [$I_C=1$, $\aleph_C=2$ (b)] and Theorem 2 in \cite{TaubesBeasts} via the inclusion 
$$\R\times [s^-,s^+]\times \T^2=\R\times([0,1]\times S^1)\times S^1 \subset \R \times S^2\times S^1,$$ such a convex triangle corresponds to a unique $\R\times S^1\times S^1$-family of spheres in $\R\times S^2\times S^1$ with two positive ($\aleph_C=2$) and one negative puncture. Since $\R\times \T^2$ acts freely on this family, it follows from \cite{Morse-BottBourgeois} that the space $\M(\alpha,\beta)$ countains a unique curve, which is $\R$-invariant, and $\langle \p \alpha,\beta \rangle \neq 0$.

\item \textbf{A concave triangle} satisfying $\langle\p\Lambda_\alpha,\Lambda_\beta\rangle \neq 0$ is either $\Rr(\ecv,\ecv\hcv)$, $\Rr(\ecv,\hcv\ecv)$ or $\Rr(\hcv,\hcv\hcv)$, with $I(\alpha,\beta)=1$. Applying \cite{TaubesBeasts} as in the convex case but via $$(-\R)\times [s^+,s^-]\times \T^2\subset \R \times S^2\times S^1$$ which interverts positive and negative ends, and interverts convex and concave ends. A concave triangle with $I(\alpha,\beta)=1$ corresponds to a unique $\R\times S^1\times S^1$-family of spheres in $\R\times S^2\times S^1$, and $\langle \p \alpha,\beta \rangle\neq 0$.
\end{itemize}

\subsubsection{Induction step}
Let $\Rr(\Lambda_\alpha,\Lambda_\beta)$ be any decorated region satisfying $\langle\delta\Lambda_\alpha,\Lambda_\beta\rangle\neq 0$, with $\Lambda_\alpha$ and $\Lambda_\beta$ internally disjoint. First, $\Lambda_\alpha$ has at least one edge since pseudoholomorphic curves must have at least one positive end. Second, if the region has two edges, it must be a convex round trip or a bigon from the base cases, and satisfies $\langle \p \alpha,\beta \rangle \neq 0$. Suppose that the region has at least three edges, and that every decorated region $\Rr(\Lambda_{\alpha'},\Lambda_{\beta'})$ with less edges than $\Rr(\Lambda_\alpha,\Lambda_\beta)$ satisfies $\langle \p \alpha',\beta' \rangle \neq 0$. Denote by $\rho_\alpha$ and $\rho_\beta$ the two edges (without multiplicity) with the first positions in $\Lambda_\alpha$ and $\Lambda_\beta$ respectively. Since the region contains no trivial or local bigons, the edges $\rho_\alpha$ and $\rho_\beta$ are not colinear and have distinct positions. One of the two edges must be the first extreme edge, which satisfies Proposition~\ref{caracterization of extreme edges}.
\paragraph{Case $\rhocx_\alpha$ and $\rhocx_\beta$.}
Suppose that both edges are convex.
The main idea is to find a suitable ECH generator $\gamma$ such that $\langle \p \beta, \gamma\rangle \neq 0$, and to prove the existence of a unique ECH generator $\beta'\neq \beta$ satisfying $\langle \p \alpha, \beta'\rangle \neq 0$ and $\langle \p \beta',\gamma \rangle \neq 0$. Since $\p^2=0$, we deduce that $\langle \p \alpha,\beta \rangle \neq0$ from $$0=\langle \p^2\alpha,\gamma\rangle=\langle \p\alpha,\beta\rangle\,\langle \p \beta, \gamma\rangle + \langle \p\alpha,\beta'\rangle \, \langle \p \beta', \gamma\rangle.$$  
First, we could have $\p\beta=0$. We exclude this situation by replacing the two paths $\Lambda_\alpha$ and $\Lambda_\beta$ with $\ucx \Lambda_\alpha$ and $\ucx \Lambda_\beta$, where $\ucx$ is defined as follows. It satisfies $\ucx\times \rhocx_\alpha=-2$, $\ucx\times \rhocx_\beta=-1$, and we fix its label to be $\ucx=\hcx$ if $\rhocx_\beta=\ecx$, or $\ucx=\ecx$ if $\rhocx_\beta=\hcx$. Since $\rhocx_\alpha$ is admissible, we can extend the curve on its extremity while preserving the convexity by Proposition~\ref{lemma modifier courbe}, and suppose that $\ucx$ is also admissible. We consider the two ECH generators $\tilde{\alpha}$ and $\tilde{\beta}$ defined by $\Lambda_{\tilde{\alpha}}=\ucx\Lambda_\alpha$ and $\Lambda_{\tilde{\beta}}=\ucx\Lambda_\beta$. Since the coefficients are preserved via trivial regions, they satisfy $\langle \p \alpha,\beta \rangle =\langle \p \tilde{\alpha},\tilde{\beta} \rangle$. We now prove the existence of an ECH generator $\gamma$ such that $\langle \p \tilde{\beta},\gamma\rangle \neq 0$, and the existence of a unique ECH generator $\beta'$ such that $\langle \p \tilde{\alpha},\beta'\rangle\neq0$ and $\langle \p \beta',\gamma\rangle \neq 0$. We will then conclude from $\p^2\tilde{\alpha}$ that $\langle \p \tilde{\alpha},\tilde{\beta}\rangle \neq 0$.

Denote by $\vcx$ the third edge of the triangle defined by $\ucx$ and $\rhocx_\beta$, oriented from $\ucx$ to $\rhocx_\beta$, it has no multiplicity; and by $\wcx$ the third edge of the triangle defined by $\rhocx_\alpha$ and $\rhocx_\beta$, oriented from $\rhocx_\beta$ to $\rhocx_\alpha$ (see Figure~\ref{fig lambda_alpha lambda_beta convex avant et après}). We fix the convexity types and the labels as: $\vcx=\ecx$, $\wcx=\hcx$ if $\rhocx_\alpha$ and $\ucx$ are both $\hcx$, and $\wcx=\ecx$ if not. The edges $\vcx$ and $\wcx$ are admissible, they have positions between $s(\ucx)$ and $s(\rhocx_\alpha)$.
\begin{figure}[H]
\centering

\begin{tikzpicture}[x=0.4875pt,y=0.4875pt,yscale=-1,xscale=1]


\draw [color={rgb, 255:red, 208; green, 2; blue, 27 }  ,draw opacity=1 ]   (507,190.22) -- (604.92,91.92) ;
\draw [shift={(606.33,90.5)}, rotate = 134.89] [color={rgb, 255:red, 208; green, 2; blue, 27 }  ,draw opacity=1 ][line width=0.75]    (10.93,-3.29) .. controls (6.95,-1.4) and (3.31,-0.3) .. (0,0) .. controls (3.31,0.3) and (6.95,1.4) .. (10.93,3.29)   ;
\draw [color={rgb, 255:red, 74; green, 144; blue, 226 }  ,draw opacity=1 ]   (507,190.22) -- (604.33,191.47) ;
\draw [shift={(606.33,191.5)}, rotate = 180.74] [color={rgb, 255:red, 74; green, 144; blue, 226 }  ,draw opacity=1 ][line width=0.75]    (10.93,-3.29) .. controls (6.95,-1.4) and (3.31,-0.3) .. (0,0) .. controls (3.31,0.3) and (6.95,1.4) .. (10.93,3.29)   ;
\draw [color={rgb, 255:red, 208; green, 2; blue, 27 }  ,draw opacity=1 ]   (606.33,90.5) -- (862.58,234.02) ;
\draw [shift={(864.33,235)}, rotate = 209.25] [color={rgb, 255:red, 208; green, 2; blue, 27 }  ,draw opacity=1 ][line width=0.75]    (10.93,-3.29) .. controls (6.95,-1.4) and (3.31,-0.3) .. (0,0) .. controls (3.31,0.3) and (6.95,1.4) .. (10.93,3.29)   ;
\draw [color={rgb, 255:red, 74; green, 144; blue, 226 }  ,draw opacity=1 ]   (606.33,191.5) -- (862.36,234.67) ;
\draw [shift={(864.33,235)}, rotate = 189.57] [color={rgb, 255:red, 74; green, 144; blue, 226 }  ,draw opacity=1 ][line width=0.75]    (10.93,-3.29) .. controls (6.95,-1.4) and (3.31,-0.3) .. (0,0) .. controls (3.31,0.3) and (6.95,1.4) .. (10.93,3.29)   ;
\draw [color={rgb, 255:red, 0; green, 251; blue, 25  }  ,draw opacity=1 ]   (507,190.22) -- (603.92,287.09) ;
\draw [shift={(507,190.22)}, rotate = 44.98] [color={rgb, 255:red, 0; green, 251; blue, 25 }  ,draw opacity=1 ][line width=0.75]    (10.93,-3.29) .. controls (6.95,-1.4) and (3.31,-0.3) .. (0,0) .. controls (3.31,0.3) and (6.95,1.4) .. (10.93,3.29)    ;
\draw    (605.33,288.5) -- (606.31,193.5) ;
\draw [shift={(606.33,191.5)}, rotate = 90.59] [color={rgb, 255:red, 0; green, 0; blue, 0 }  ][line width=0.75]    (10.93,-3.29) .. controls (6.95,-1.4) and (3.31,-0.3) .. (0,0) .. controls (3.31,0.3) and (6.95,1.4) .. (10.93,3.29)   ;
\draw    (605.33,288.5) -- (606.32,92.5) ;
\draw [shift={(606.33,90.5)}, rotate = 90.29] [color={rgb, 255:red, 0; green, 0; blue, 0 }  ][line width=0.75]    (10.93,-3.29) .. controls (6.95,-1.4) and (3.31,-0.3) .. (0,0) .. controls (3.31,0.3) and (6.95,1.4) .. (10.93,3.29)   ;

\draw (514,116) node [anchor=north west][inner sep=0.75pt]  [scale=1.17,font=\footnotesize,color={rgb, 255:red, 208; green, 2; blue, 27 }  ,opacity=1 ] [align=left] {$\rhocx_\alpha$};
\draw (540,164) node [anchor=north west][inner sep=0.75pt]  [scale=1.17,font=\footnotesize,color={rgb, 255:red, 74; green, 144; blue, 226 }  ,opacity=1 ] [align=left] {$\rhocx_\beta$};
\draw (518,244) node [anchor=north west][inner sep=0.75pt]  [scale=1.17,color={rgb, 255:red, 0; green, 251; blue, 25  }  ,opacity=1 ] [align=left] {$\ucx$};

\draw (610,132) node [anchor=north west][inner sep=0.75pt]   [scale=1.17] [align=left] {$\wcx$};
\draw (614,228) node [anchor=north west][inner sep=0.75pt]   [scale=1.17] [align=left] {$\vcx$};
\draw (695,120) node [anchor=north west][inner sep=0.75pt]  [scale=1.17,color={rgb, 255:red, 208; green, 2; blue, 27 }  ,opacity=1 ] [align=left] {$\Lambda_\alpha/\rhocx_\alpha$};
\draw (705,222) node [anchor=north west][inner sep=0.75pt]  [scale=1.17,color={rgb, 255:red, 74; green, 144; blue, 226 }  ,opacity=1 ] [align=left] {$\Lambda_\beta/\rhocx_\beta$};

\end{tikzpicture}

\caption{The construction when $\rho_\alpha$ and $\rho_\beta$ are both convex}
\label{fig lambda_alpha lambda_beta convex avant et après}
\end{figure}
Define the ECH generators $\gamma$ and $\beta'$ by $\Lambda_\gamma~=\vcx(\Lambda_\beta\setminus\rhocx_\beta)$ and $\Lambda_{\beta'}=~\vcx\wcx(\Lambda_\alpha\setminus\rhocx_\alpha)$, where $\Lambda\setminus\rho$ denotes a path $\Lambda$ from which we removed the edge $\rho$. The path $\Lambda_{\beta'}$ is unique by the condition $\Lambda_\gamma\leq \Lambda_{\beta'}\leq \Lambda_\alpha$ and the absence of interior points in the region.
First, we compute $\langle \p \beta,\gamma\rangle\neq 0$ via $\Rr(\ucx\rhocx_\beta,\vcx)$, which is a convex triangle satifying $\langle \delta(\ucx\rhocx_\beta),\vcx,\rangle\neq 0$ by the definitions of $\ucx$ and $\vcx$, hence it is a triangle from the base cases. Second, we compute $\langle\p\alpha,\beta'\rangle\neq 0$ via $\Rr(\ucx\rhocx_\alpha,\vcx \wcx)$, which is also a convex triangle from the base cases by the definition of $\wcx$. Third, we compute $\langle \p \beta',\gamma\rangle$ via $\Rr\big(\wcx\Lambda_\alpha\setminus\rhocx_\alpha,\Lambda_\beta\setminus\rhocx_\beta)$. Since this region has one edge less than $\Rr(\Lambda_\alpha,\Lambda_\beta)$, we conclude by showing that $\langle \delta\big(\wcx\Lambda_\alpha\setminus\rhocx_\alpha),\Lambda_\beta\setminus\rhocx_\beta\rangle \neq 0$. We have $(\Lambda_\beta\setminus\rhocx_\beta )\leq (\wcx\Lambda_\alpha\setminus\rhocx_\alpha)$ by the construction of $\ucx$, and the equality \[\Lr(\wcx\Lambda_\alpha\setminus\rhocx_\alpha, \Lambda_\beta\setminus\rhocx_\beta)=\Lr(\Lambda_\alpha,\Lambda_\beta)=1\] follows from the absence of interior points in the triangle defined by $\rhocx_\alpha,\rhocx_\beta,\wcx$. Finally, \begin{align*}
H(\wcx\Lambda_\alpha\setminus\rhocx_\alpha, \Lambda_\beta\setminus\rhocx_\beta)&=\hcx(\Lambda_\alpha\setminus \rhocx_\alpha)+\hcx(\wcx)-\hcx(\Lambda_\beta\setminus\rhocx_\beta) \\
&=\hcx(\Lambda_\alpha\setminus \rhocx_\alpha)+\hcx(\rho_\alpha)+\hcx(u)-1-\hcx(\Lambda_\beta\setminus\rhocx_\beta)\\
&=\hcx(\Lambda_\alpha)+\hcx(\ucx)-1+\rhocx(\rhocx_\beta)-\rhocx(\Lambda_\beta)\\
&=H(\Lambda_\alpha)-H(\Lambda_\beta)=1
\end{align*}

\paragraph{Case $\rhocv_\alpha$ and $\rhocv_\beta$.} Suppose that both edges are concave. The proof is quite similar to the previous case. We define new ECH generators $\tilde{\alpha}$ and $\tilde{\beta}$ by $\Lambda_{\tilde{\alpha}}=\ucv \Lambda_\alpha$ and $\Lambda_{\tilde{\beta}}=\ucv \Lambda_\beta$, with $\ucv$ satisfying: $\ucv\times \rhocv_\alpha=1$, $\ucv\times \rho_\beta=2$, and $u=\hcv$. Since $\rho_\beta$ is admissible, we can extend the curve on its extremity by Proposition~\ref{lemma modifier courbe} while preserving the concavity and suppose that $\ucv$ is admissible .
\begin{figure}[h]
\centering

\tikzset{every picture/.style={line width=0.75pt}} 

\begin{tikzpicture}[x=0.70pt,y=0.65pt,yscale=-1,xscale=1]

\draw [color={rgb, 255:red, 208; green, 2; blue, 27 }  ,draw opacity=1 ]   (285.96,154.11) -- (364.39,153.52) ;
\draw [shift={(366.39,153.5)}, rotate = 179.56] [color={rgb, 255:red, 208; green, 2; blue, 27 }  ,draw opacity=1 ][line width=0.75]    (10.93,-3.29) .. controls (6.95,-1.4) and (3.31,-0.3) .. (0,0) .. controls (3.31,0.3) and (6.95,1.4) .. (10.93,3.29)   ;
\draw [color={rgb, 255:red, 74; green, 144; blue, 226 }  ,draw opacity=1 ]   (285.96,154.11) -- (364.6,236.06) ;
\draw [shift={(365.98,237.5)}, rotate = 226.18] [color={rgb, 255:red, 74; green, 144; blue, 226 }  ,draw opacity=1 ][line width=0.75]    (10.93,-3.29) .. controls (6.95,-1.4) and (3.31,-0.3) .. (0,0) .. controls (3.31,0.3) and (6.95,1.4) .. (10.93,3.29)   ;
\draw [color={rgb, 255:red, 208; green, 2; blue, 27 }  ,draw opacity=1 ]   (366.39,153.5) -- (532.37,121.87) ;
\draw [shift={(534.33,121.5)}, rotate = 169.21] [color={rgb, 255:red, 208; green, 2; blue, 27 }  ,draw opacity=1 ][line width=0.75]    (10.93,-3.29) .. controls (6.95,-1.4) and (3.31,-0.3) .. (0,0) .. controls (3.31,0.3) and (6.95,1.4) .. (10.93,3.29)   ;
\draw [color={rgb, 255:red, 74; green, 144; blue, 226 }  ,draw opacity=1 ]   (365.98,237.5) -- (532.69,122.63) ;
\draw [shift={(534.33,121.5)}, rotate = 145.43] [color={rgb, 255:red, 74; green, 144; blue, 226 }  ,draw opacity=1 ][line width=0.75]    (10.93,-3.29) .. controls (6.95,-1.4) and (3.31,-0.3) .. (0,0) .. controls (3.31,0.3) and (6.95,1.4) .. (10.93,3.29)   ;
\draw [color={rgb, 255:red, 0; green, 251; blue, 25 }  ,draw opacity=1 ]   (366.8,69.5) -- (287.34,152.67) ;
\draw [shift={(285.96,154.11)}, rotate = 313.69] [color={rgb, 255:red, 0; green, 251; blue, 25 }  ,draw opacity=1 ][line width=0.75]    (10.93,-3.29) .. controls (6.95,-1.4) and (3.31,-0.3) .. (0,0) .. controls (3.31,0.3) and (6.95,1.4) .. (10.93,3.29)   ;
\draw    (366.8,69.5) -- (366.4,151.5) ;
\draw [shift={(366.39,153.5)}, rotate = 270.28] [color={rgb, 255:red, 0; green, 0; blue, 0 }  ][line width=0.75]    (10.93,-3.29) .. controls (6.95,-1.4) and (3.31,-0.3) .. (0,0) .. controls (3.31,0.3) and (6.95,1.4) .. (10.93,3.29)   ;
\draw    (366.8,69.5) -- (365.99,235.5) ;
\draw [shift={(365.98,237.5)}, rotate = 270.28] [color={rgb, 255:red, 0; green, 0; blue, 0 }  ][line width=0.75]    (10.93,-3.29) .. controls (6.95,-1.4) and (3.31,-0.3) .. (0,0) .. controls (3.31,0.3) and (6.95,1.4) .. (10.93,3.29)   ;

\draw (320.39,133.2) node [anchor=north west][inner sep=0.75pt]  [font=\footnotesize,color={rgb, 255:red, 208; green, 2; blue, 27 }  ,opacity=1 ] [align=left] {$\rhocv_\alpha$};
\draw (299,188.62) node [anchor=north west][inner sep=0.75pt]  [font=\footnotesize,color={rgb, 255:red, 74; green, 144; blue, 226 }  ,opacity=1 ] [align=left] {$\rhocv_\beta$};
\draw (309.07,99.24) node [anchor=north west][inner sep=0.75pt]  [color={rgb, 255:red, 0; green, 251; blue, 25 }  ,opacity=1 ] [align=left] {$\ucv$};
\draw (368.95,103.62) node [anchor=north west][inner sep=0.75pt]   [align=left] {$\vcv$};
\draw (424.97,112.76) node [anchor=north west][inner sep=0.75pt]  [color={rgb, 255:red, 208; green, 2; blue, 27 }  ,opacity=1 ] [align=left] {$\Lambda_\alpha/\rhocv_\alpha$};
\draw (451.59,174.7) node [anchor=north west][inner sep=0.75pt]  [color={rgb, 255:red, 74; green, 144; blue, 226 }  ,opacity=1 ] [align=left] {$\Lambda_\beta/\rhocv_\alpha$};
\draw (369.04,179.92) node [anchor=north west][inner sep=0.75pt]   [align=left] {$\wcv$};

\end{tikzpicture}

\caption{The construction when $\rho_\alpha$ and $\rho_\beta$ are both concave}
\label{fig example of paths induction are both concave}
 \end{figure}
Denote by $\vcv$ the third edge of the triangle defined by $\ucv$ and $\rhocv_\alpha$, oriented from $\ucv$ to $\rhocv_\alpha$; and by $\wcv$ the third edge of the triangle defined by $\rhocv_\alpha$ and $\rhocv_\beta$, oriented from $\rhocv_\alpha$ to $\rhocv_\beta$ (see Figure~\ref{fig example of paths induction are both concave}). We fix the convexity types and the labels as follows: $\vcv=\hcv$ if $\rhocv_\alpha$ and $\ucv$ both are $\hcv$, $\vcv=\ecv$ if not, and $\wcv=\ecv$. The edges $\vcv$ and $\wcv$ are admissible because they have positions between $s(\ucv)$ and $s(\rhocv_\beta)$. Define the ECH generators $\gamma$ and $\alpha'$ by $\Lambda_\gamma=\vcv(\Lambda_\alpha\setminus\rhocv_\alpha)$ and $\Lambda_{\alpha'}=\vcv\wcv(\Lambda_\beta\setminus\rhocv_\beta)$. Similarly to the previous case, they satisfy $\langle \p \gamma,\tilde{\alpha}\rangle \neq 0$, $\langle \p \gamma,\alpha'\rangle\neq0$ and $\langle \p \alpha',\tilde{\beta}\rangle \neq 0$, where $\alpha'$ the unique generator satisfying these properties, hence we conclude from $\p^2\gamma$ that $\langle \p \tilde{\alpha},\tilde{\beta} \rangle\neq 0$.

\paragraph{Case $\rhocx_\alpha$ and $\rhocv_\beta$.} Both edges are extreme edges, there are two possibilities.\\

$\cdot$ \textbf{$\rhocx_\alpha$ is the first extreme edge:} then $\rhocv_\beta$ is the last extreme edge, hence the only edge of $\Lambda_\beta$. By assumption, the region has at least three edges, denote by $\rhocv_\alpha$ the second edge of $\Lambda_\alpha$, which is concave since it is not extreme. The condition $\Lambda_\beta\leq \Lambda_\alpha$ ensures that $\rhocx_\alpha$ and $\rhocv_\alpha$ are not colinear and form an angle in $(0,\pi).$

Denote by $\ucx$ the convex edge tangent to the same convex part than $\rhocx_\alpha$, with the same direction than $\rhocv_\alpha$, and $\ucx=\ecx$ if $\rhocv_\alpha=\hcv$ or $\ucx=\hcx$ if $\rhocv_\alpha=\ecv$. Define $\vcx$ to be the convex edge from the initial point of $\rhocx_\alpha$ to the terminal point of $\rhocv_\alpha$, with $\vcx=\hcx$ if $\rhocx_\alpha$ and $\ucx$ are both $\hcx$, or $\vcx=\ecx$ if not. Since the region $\Rr(\Lambda_\alpha,\Lambda_\beta)$ has no interior point, $\vcx$ has multiplicity one. (see Figure~\ref{fig The construction when rhocx_alpha is the first extreme edge}). Up to extending the convex part by Proposition~\ref{lemma modifier courbe}, which does not violate the Nesting condition, we can suppose that $\ucx$ and $\vcx$ are admissible. Define the ECH generators $\gamma$ and $\alpha'$ by $\Lambda_\gamma=\rhocx_\alpha\,\ucx\,\Lambda_\alpha\setminus(\rhocx_\alpha\rhocv_\alpha)$ and $\Lambda_{\alpha'}=\vcx\Lambda_\alpha\setminus(\rhocx_\alpha\rhocv_\alpha)$. We show that $\langle \p \gamma,\alpha\rangle \neq 0$, $\alpha'$ is the only generator satisfying $\langle \p \gamma,\alpha'\rangle\neq0$ and $\langle \p \alpha',\beta\rangle \neq 0$, and we conclude from $\p^2\gamma$ that $\langle \p \alpha,\beta \rangle\neq 0$.

\begin{figure}[h]
\centering

\tikzset{every picture/.style={line width=0.75pt}} 

\begin{tikzpicture}[x=0.70pt,y=0.65pt,yscale=-1,xscale=1]

\draw [color={rgb, 255:red, 208; green, 2; blue, 27 }  ,draw opacity=1 ]   (340.33,229.45) -- (410.51,140.64) ;
\draw [shift={(411.75,139.08)}, rotate = 128.32] [color={rgb, 255:red, 208; green, 2; blue, 27 }  ,draw opacity=1 ][line width=0.75]    (10.93,-3.29) .. controls (6.95,-1.4) and (3.31,-0.3) .. (0,0) .. controls (3.31,0.3) and (6.95,1.4) .. (10.93,3.29)   ;
\draw [color={rgb, 255:red, 74; green, 144; blue, 226 }  ,draw opacity=1 ]   (340.33,229.45) -- (589.36,190.82) ;
\draw [shift={(591.33,190.52)}, rotate = 171.18] [color={rgb, 255:red, 74; green, 144; blue, 226 }  ,draw opacity=1 ][line width=0.75]    (10.93,-3.29) .. controls (6.95,-1.4) and (3.31,-0.3) .. (0,0) .. controls (3.31,0.3) and (6.95,1.4) .. (10.93,3.29)   ;
\draw [color={rgb, 255:red, 208; green, 2; blue, 27 }  ,draw opacity=1 ]   (411.75,139.08) -- (493.24,137.34) ;
\draw [shift={(495.24,137.3)}, rotate = 178.78] [color={rgb, 255:red, 208; green, 2; blue, 27 }  ,draw opacity=1 ][line width=0.75]    (10.93,-3.29) .. controls (6.95,-1.4) and (3.31,-0.3) .. (0,0) .. controls (3.31,0.3) and (6.95,1.4) .. (10.93,3.29)   ;
\draw [color={rgb, 255:red, 208; green, 2; blue, 27 }  ,draw opacity=1 ]   (495.24,137.3) -- (589.58,189.55) ;
\draw [shift={(591.33,190.52)}, rotate = 208.98] [color={rgb, 255:red, 208; green, 2; blue, 27 }  ,draw opacity=1 ][line width=0.75]    (10.93,-3.29) .. controls (6.95,-1.4) and (3.31,-0.3) .. (0,0) .. controls (3.31,0.3) and (6.95,1.4) .. (10.93,3.29)   ;
\draw [color={rgb, 255:red, 0; green, 251; blue, 25 }  ,draw opacity=1 ]   (411.75,131.98) -- (493.24,130.25) ;
\draw [shift={(495.24,130.21)}, rotate = 178.78] [color={rgb, 255:red, 0; green, 251; blue, 25}  ,draw opacity=1 ][line width=0.75]    (10.93,-3.29) .. controls (6.95,-1.4) and (3.31,-0.3) .. (0,0) .. controls (3.31,0.3) and (6.95,1.4) .. (10.93,3.29)   ;
\draw    (340.33,229.45) -- (493.52,138.32) ;
\draw [shift={(495.24,137.3)}, rotate = 149.25] [color={rgb, 255:red, 0; green, 0; blue, 0 }  ][line width=0.75]    (10.93,-3.29) .. controls (6.95,-1.4) and (3.31,-0.3) .. (0,0) .. controls (3.31,0.3) and (6.95,1.4) .. (10.93,3.29)   ;

\draw (434.26,216.43) node [anchor=north west][inner sep=0.75pt]  [font=\normalsize,color={rgb, 255:red, 74; green, 144; blue, 226 }  ,opacity=1 ] [align=left] {$\rhocv_\beta=\Lambda_\beta$};
\draw (425.58,177.66) node [anchor=north west][inner sep=0.75pt]  [font=\normalsize] [align=left] {$\vcx$};
\draw (528.4,140.41) node [anchor=north west][inner sep=0.75pt]  [color={rgb, 255:red, 208; green, 2; blue, 27 }  ,opacity=1 ] [align=left] {$\Lambda_\alpha/(\rhocx_\alpha\rhocv_\alpha)$};
\draw (442.99,113.62) node [anchor=north west][inner sep=0.75pt]  [color={rgb, 255:red, 0; green, 251; blue, 25 }  ,opacity=1 ] [align=left] {$\ucx$};
\draw (386.4,169.41) node [anchor=north west][inner sep=0.75pt]  [color={rgb, 255:red, 208; green, 2; blue, 27 }  ,opacity=1 ] [align=left] {$\rhocx_\alpha$};
\draw (437.75,140.08) node [anchor=north west][inner sep=0.75pt]  [color={rgb, 255:red, 208; green, 2; blue, 27 }  ,opacity=1 ] [align=left] {$\rhocv_\alpha$};

\end{tikzpicture}
\caption{The construction for $\rhocx_\alpha$ and $\rhocv_\beta$ when $\rhocx_\alpha$ is the first extreme edge}
\label{fig The construction when rhocx_alpha is the first extreme edge}
\end{figure}

First, we compute $\langle \p \gamma,\alpha\rangle\neq 0$ via $\Rr(\ucx,\rhocv_\alpha)$, which is a bigon from the base cases by the definition of $u$. Second, we compute $\langle \p \gamma,\alpha'\rangle \neq 0$ via $\Rr(\rhocx_\alpha\ucx,\vcx)$. Since we cannot have $\rhocx_\alpha=\ecx$ and $\rhocv_\alpha=\hcv$ simultaneously (see Proposition~\ref{proposition (a)bcdy}), the edge $\ucx$ always satisfies $\langle \delta (\rhocx_\alpha\ucx),\vcx\rangle \neq 0$, and the region $\Rr(\rhocx_\alpha\ucx,\vcx)$ is a convex triangle from the base cases. Third, we compute $\langle \p \alpha',\beta\rangle \neq 0$ via $\Rr\big(\vcx\Lambda_\alpha\setminus(\rhocx_\alpha\rhocv_\alpha),\rhocx_\beta\big)$. Since this region has less edges than $\Rr(\Lambda_\alpha,\Lambda_\beta)$, we conclude by showing that $\langle \delta\big(\vcx\Lambda_\alpha\setminus(\rhocx_\alpha\rhocv_\alpha)\big),\rhocx_\beta\rangle \neq 0$. The Nesting condition is satisfied by construction, we have \[\Lr\Big(\big(\vcx\Lambda_\alpha\setminus(\rhocx_\alpha\rhocv_\alpha)\big),\rhocx_\beta\Big)=\Lr(\Lambda_\alpha,\Lambda_\beta)=1,\] and $H\big(\vcx\Lambda_\alpha\setminus(\rhocx_\alpha\rhocv_\alpha)\big)\rhocx_\beta\big)=H(\Lambda_\alpha)=H(\Lambda_\beta)+1$ follows from $H(\rhocx_\alpha\rhocv_\alpha)=H(\vcx)$.\\

$\cdot$ \textbf{$\rhocv_\beta$ is the first extreme edge:} then $\rhocx_\alpha$ is the last extreme edge, hence the only edge of $\Lambda_\alpha$. Similarly to the previous case, denote by $\rhocx_\beta$ the second edge of $\Lambda_\alpha$; by $\ucv$ the concave edge tangent to the same concave part than $\rhocv_\beta$, with the same direction than $\rhocx_\beta$, and $\ucv=\ecv$ if $\rhocx_\beta=\hcx$ and $\ucv=\hcv$ if $\rhocx_\beta=\ecx$; and by $\vcv$ the concave edge from the initial point of $\rhocv_\beta$ to the terminal point of $\rhocx_\beta$, with $\vcv=\hcv$ if $\rhocv_\beta$ and $\ucv$ both are $\hcv$, and $\vcv=\ecv$ if not. (see Figure~\ref{fig The construction when rhocv_beta is the first extreme edge}).
\begin{figure}[h]
\centering

\tikzset{every picture/.style={line width=0.75pt}} 

\begin{tikzpicture}[x=0.70pt,y=0.65pt,yscale=-1,xscale=1]

\draw [color={rgb, 255:red, 208; green, 2; blue, 27 }  ,draw opacity=1 ]   (33.13,102.23) -- (296.84,163.49) ;
\draw [shift={(298.79,163.94)}, rotate = 193.08] [color={rgb, 255:red, 208; green, 2; blue, 27 }  ,draw opacity=1 ][line width=0.75]    (10.93,-3.29) .. controls (6.95,-1.4) and (3.31,-0.3) .. (0,0) .. controls (3.31,0.3) and (6.95,1.4) .. (10.93,3.29)   ;
\draw [color={rgb, 255:red, 74; green, 144; blue, 226 }  ,draw opacity=1 ]   (33.13,102.23) -- (103.33,208.49) ;
\draw [shift={(104.44,210.16)}, rotate = 236.55] [color={rgb, 255:red, 74; green, 144; blue, 226 }  ,draw opacity=1 ][line width=0.75]    (10.93,-3.29) .. controls (6.95,-1.4) and (3.31,-0.3) .. (0,0) .. controls (3.31,0.3) and (6.95,1.4) .. (10.93,3.29)   ;
\draw [color={rgb, 255:red, 74; green, 144; blue, 226 }  ,draw opacity=1 ]   (104.44,210.16) -- (199.04,208.65) ;
\draw [shift={(201.04,208.62)}, rotate = 179.09] [color={rgb, 255:red, 74; green, 144; blue, 226 }  ,draw opacity=1 ][line width=0.75]    (10.93,-3.29) .. controls (6.95,-1.4) and (3.31,-0.3) .. (0,0) .. controls (3.31,0.3) and (6.95,1.4) .. (10.93,3.29)   ;
\draw    (33.13,102.23) -- (199.35,207.55) ;
\draw [shift={(201.04,208.62)}, rotate = 212.36] [color={rgb, 255:red, 0; green, 0; blue, 0 }  ][line width=0.75]    (10.93,-3.29) .. controls (6.95,-1.4) and (3.31,-0.3) .. (0,0) .. controls (3.31,0.3) and (6.95,1.4) .. (10.93,3.29)   ;
\draw [color={rgb, 255:red, 74; green, 144; blue, 226 }  ,draw opacity=1 ]   (201.04,208.62) -- (296.97,164.77) ;
\draw [shift={(298.79,163.94)}, rotate = 155.44] [color={rgb, 255:red, 74; green, 144; blue, 226 }  ,draw opacity=1 ][line width=0.75]    (10.93,-3.29) .. controls (6.95,-1.4) and (3.31,-0.3) .. (0,0) .. controls (3.31,0.3) and (6.95,1.4) .. (10.93,3.29)   ;
\draw [color={rgb, 255:red, 0; green, 251; blue, 25 }  ,draw opacity=1 ]   (104.44,216.32) -- (199.04,214.81) ;
\draw [shift={(201.04,214.78)}, rotate = 179.09] [color={rgb, 255:red, 0; green, 251; blue, 25 }  ,draw opacity=1 ][line width=0.75]    (10.93,-3.29) .. controls (6.95,-1.4) and (3.31,-0.3) .. (0,0) .. controls (3.31,0.3) and (6.95,1.4) .. (10.93,3.29)   ;

\draw (142.59,217.95) node [anchor=north west][inner sep=0.75pt]  [color={rgb, 255:red, 80; green, 227; blue, 194 }  ,opacity=1 ] [align=left] {$\ucv$};
\draw (132.18,105.18) node [anchor=north west][inner sep=0.75pt]  [font=\normalsize,color={rgb, 255:red, 208; green, 2; blue, 27 }  ,opacity=1 ] [align=left] {$\rhocx_\alpha=\Lambda_\alpha$};
\draw (126.4,147.29) node [anchor=north west][inner sep=0.75pt]  [font=\normalsize] [align=left] {$\vcv$};
\draw (227.2,193.56) node [anchor=north west][inner sep=0.75pt]  [color={rgb, 255:red, 74; green, 144; blue, 226 }  ,opacity=1 ] [align=left] {$\Lambda_\beta/(\rhocv_\beta\rhocx_\beta)$};
\draw (45.01,148.83) node [anchor=north west][inner sep=0.75pt]  [color={rgb, 255:red, 74; green, 144; blue, 226 }  ,opacity=1 ] [align=left] {$\rhocv_\beta$};
\draw (140.1,186.89) node [anchor=north west][inner sep=0.75pt]  [color={rgb, 255:red, 74; green, 144; blue, 226 }  ,opacity=1 ] [align=left] {$\rhocx_\beta$};

\end{tikzpicture}
\caption{The construction for $\rhocx_\alpha$ and $\rhocv_\beta$ when $\rhocv_\beta$ is the first extreme edge}
\label{fig The construction when rhocv_beta is the first extreme edge}
\end{figure} Define the ECH generators $\gamma$ and $\beta'$ by $\Lambda_\gamma=\rhocv_\beta\,\ucv\,\Lambda_\beta\setminus(\rhocv_\beta\rhocx_\beta)$ and $\Lambda_{\beta'}=\vcv\Lambda_\beta\setminus(\rhocv_\beta\rhocx_\beta)$. Similarly to the previous case, $\langle \p \beta,\gamma\rangle \neq 0$, $\beta$' is the unique generator such that $\langle \p \alpha,\beta'\rangle \neq 0$, $\langle \p \beta',\gamma\rangle\neq0$, and we conclude from $\p^2\tilde{\alpha}$ that $\langle \p \alpha,\beta \rangle\neq 0$.

\section{Equality $\p=\delta$ for $(\p X_\Omega,\lambda_L,J_L)$}
\label{section the proof of p=delta of Xomega} 

Let $X_\Omega$ be a smooth star-shaped toric domain with $\p_+ \Omega$ satisfying the inflected Hypothesis~\ref{inflected Hyp}. For $L>0$ and two ECH generators $\alpha,\beta\in ECC^L(\p X_\Omega,\lambda_L,J_L)$, where $(\lambda_L,J_L)$ is a good $L$-perturbation of $(\lambda,J)$ from Section~\ref{section good perturbation}, denote by $\Lambda_\alpha,\Lambda_\beta\in ECC^L(\Omega)$ the two associated decorated paths from Proposition~\ref{associer decorated paths toECH generators axT2}. The following proposition is our version of \cite[Theorem 4.8]{KeonECH}, adapted to our combinatorial ECH chain complex. Our proof of $(\delta \implies \p)$ is new and based on the ECH homology groups of $(\p X_\Omega,\xi_{st})$.

\begin{proposition}
\label{regionECHS3}
For each $L>0$, there exists a good $L$-perturbation $(\lambda_L,J_L)$ of $(\lambda,J)$ such that every $\alpha,\beta \in ECC^L(\p X_\Omega,\lambda_L,J_L)$ satisfy $$\langle \p\alpha,\beta\rangle=\langle\delta \Lambda_\alpha,\Lambda_\beta \rangle. $$
Moreover, the equality still holds when $\alpha,\beta\in ECC^L(\p X_\Omega,\lambda_{L'},J_{L'})$ for every other good $L$-perturbation $(\lambda_{L'},J_{L'})$ with $L'\geq L$. 
\end{proposition}

Recall that region $\Rr(\Lambda_\alpha,\Lambda_\beta)$ is defined via the two extended paths\begin{align*}
&\widetilde{\Lambda_\alpha} = \ecx_{0,y^+}\,\Lambda_\alpha \, \ecx_{-x+,0} 
&\widetilde{\Lambda_\beta} = \ecx_{0,y^-}\,\Lambda_\beta \, \ecx_{-x^-,0},
\end{align*}
and we have $\langle\delta \Lambda_\alpha,\Lambda_\beta \rangle=\langle\delta \widetilde{\Lambda_\alpha},\widetilde{\Lambda_\beta}\rangle$, computed in $ECC\big(\tilde{a},\Gamma(\Lambda_\alpha,\Lambda_\beta)\big)$.

\subsection{Proof of $\p \Longrightarrow \delta$}
\label{Proof i  ii S3}
Fix $L>0$, we show that $\langle \p \alpha,\beta \rangle \neq 0$ implies $\langle \delta \Lambda_\alpha,\Lambda_\beta\rangle \neq 0$ if $(\lambda_L,J_L)$ is sufficiently close to $(\lambda,J)$ and $\alpha,\beta$ are two generators of $ECC^L(a\times \T^2,\lambda_L, \Gamma,J_L)$.
\paragraph{The Nesting condition $\Lambda_\beta\leq_\Omega \Lambda_\alpha$}
Similarly to $a\times \T^2$, the intersection positivity for curves $C\in \M(\alpha,\beta)$ implies $\Lambda_\beta\leq_\Omega \Lambda_\alpha$. Denote by $\sigma_{\alpha,\beta}$ the slice class associated with $\widetilde{\Lambda_\alpha}$ and $\widetilde{\Lambda_\beta}$, by $s_1,..,s_n\in(0,1)$ the positions (ordered by $s$) of the Reeb orbits in $\alpha$ and $\beta$ that are not $\gamma_1,\gamma_2$, and by $(s_i^-,s_i^+)$ their neighborhoods, where $\lambda$ is perturbed into $\lambda_L$. 

\begin{proposition}
\label{positivity region S3}
If the perturbation $(\lambda_L,J_L)$ is sufficiently close to $(\lambda,J)$ and $\alpha,\beta$ are generators of $ECC^L(\p X_\Omega,\lambda_L,J_L)$, then $\langle \p\alpha,\beta\rangle\neq0$ implies $\Lambda_\beta \leq_a \Lambda_\alpha$.  Moreover the extended paths satisfy $x^-=y^-=0$.
\end{proposition}
\begin{proof}
To define the partial oder $\leq_\Omega$, we consider a nice smooth approximation $\tilde{a}$ of $\p \Omega$ as in Definition~\ref{inflectednice smooth approximation}, parametrized by $[\delta_0,\delta_1]$ with $\delta_0<0$ and $\delta_1>1$. Write $\alpha=\gamma_1^{m_1}\alpha_{\T^2}\gamma_2^{m_2}$,
$\beta=\gamma_1^{n_1}\beta_{\T^2}\gamma_2^{n_2}$ where $\alpha_{\T^2}$ and $\beta_{\T^2}$ are orbit sets with positions in $(0,1)$. If $C\in \M^{J_L}(\alpha,\beta)$, consider the slice \[C(s)=C\cap \big(\R \times \lbrace s \rbrace \times \T^2 \big)\] and $\nu$ a parametrization of one component $C(s)_0$ of it. Since the orbits $\gamma_1$ and $\gamma_2$ have rotation angles $\theta_1$ and $\theta_2$ that impact $\p_{\nu}$ along $C(s)_0$, we have \[-[C(s)]= (\lfloor m_1\theta_1\rfloor ,0)-(\lfloor n_1\theta_1 \rfloor,0)+\sum_{s_i\leq s}[\alpha_i] - \sum_{s_j\leq s} [\beta_j] \]
for $s\in(s_1,s_n)$. Similarly to Lemma~\ref{lemma positivity}, we have $\tilde{a}'(s)\times \sigma(s)>  0$ if $s\in (s_1,s_n)$ and $s$ does not lie in any $(s_i^-,s_i^+)$, and similarly to Proposition~\ref{positivity Rr} we obtain $\tilde{a}'(s)\times \sigma(s)\geq 0$ for all $s\in[s_1,s_n]$. The paths $\Lambda_{\theta_i}^{m_i}$, $\Lambda_{\theta_i}^{n_i}$ are convex paths and $\tilde{a}$ is convex near $s=0,1$, we obtain $\tilde{a}'(s)\times \sigma_{\alpha,\beta}(s)\geq 0$ for all $s\in (s(\rhocx_{0,1}),s(\rhocx_{-1,0}))$, and then for all $s\in[0,1]$ by continuity of $:s\rightarrow \tilde{a}'(s)\times \sigma_{\alpha,\beta}(s)$ and piecewise linearity of $\sigma_{\alpha,\beta}$. We obtain $x^-=y^-=0$ as in Lemma~\ref{lemma x-=y-=0}.

\end{proof}
\paragraph{Combinatorial indices}
Fix a good $L$-perturbation $(\lambda_L,J_L)$ sufficiently close to $(\lambda,J)$ to satisfy Proposition~\ref{positivity region S3}, and fix two generators $\alpha,\beta\in ECC^L(\p X_\Omega,\lambda_L,J_L)$. We compute the ECH index $I(\alpha,\beta)$ and the Fredholm index of any simple irreducible curve in $\M(\alpha,\beta)$ via combinatorial formulae analogous to those in Section~\ref{Proof (i)->(ii) 01 T2}, using the extended paths $\widetilde{\Lambda_\alpha}$ and $\widetilde{\Lambda_\beta}$.

\begin{proposition}
\label{I=Ind(C) S3}
We have $I(\alpha,\beta)=I(\Rr(\widetilde{\Lambda_\alpha},\widetilde{\Lambda_\beta}))$. 
\end{proposition}

\begin{proof}
If $Z\in H_2(a\times \T^2,\alpha,\beta)$, its ECH index is defined by \[I(Z)=c_\tau(Z)+Q_\tau(Z)+CZ_\tau^I(\alpha)-CZ_\tau^I(\beta)\]
with $\tau$ the trivialization given by $\p_s$ and $\eta(s)$.
Write $\Lambda_\alpha=\Lambda_{\theta_1}^{m_1}\Lambda_\alpha^{\T^2}\Lambda_{\theta_2}^{m_2}$ and $\Lambda_\beta=\Lambda_{\theta_1}^{n_1}\Lambda_\beta^{\T^2}\Lambda_{\theta_2}^{n_2}$ where the two paths $\Lambda_\alpha^{\T^2}$ and $\Lambda_\beta^{\T^2}$ consist of edges at positions in $(0,1)$. Consider the two paths \[\Lambda_\alpha'=\ecx_{m_1,0}\Lambda_\alpha^{\T^2}\ecx_{0,-m_2} \;\;\;\;\text{ and }\;\;\;\; \Lambda_\beta'=\ecx_{n_1,0}\Lambda_\beta^{\T^2}\ecx_{0,-n_2}\]
which corresponds to analogous paths with $\theta_1=\theta_2=0$.
We show that
\begin{align*}
c_\tau(Z)&=x(\Lambda_\alpha')-x(\Lambda_\beta') + y(\Lambda_\alpha')-y(\Lambda_\beta')\\
Q_\tau(Z)&=2Area\big(\Rr(\Lambda_\alpha', \Lambda_\beta')\big)\\
CZ_\tau^I(\alpha)&=2\big( \sum_{k=1}^{m_1}\lfloor k\theta_1 \rfloor + \sum_{k=1}^{m_2}\lfloor k\theta_2 \rfloor \big) + m_1+m_2 + \rhocx(\Lambda_\alpha^{\T^2})-\rhocv(\Lambda_\alpha^{\T^2})-H(\Lambda_\alpha) \\
CZ_\tau^I(\beta)&=2\big( \sum_{k=1}^{n_1}\lfloor k\theta_1 \rfloor + \sum_{k=1}^{n_2}\lfloor k\theta_2 \rfloor \big) + n_1+n_2 + \rhocx(\Lambda_\beta^{\T^2})-\rhocv(\Lambda_\beta^{\T^2})-H(\Lambda_\beta).
\end{align*}

$\bullet$ First, we compute $c_\tau(Z)=c_\tau(\alpha)-c_\tau(\beta)$. By linearity, it suffices to show that each edge $\rho$ associated with a Reeb orbit $\gamma$ of homology $(-q,p)$ satisfies $c_\tau(\gamma)=-p+q=x(\rho)+y(\rho)$.
Consider the Hopf fibration \[S^1\hookrightarrow S^3 \overset{\pi}{\rightarrow}S^3.\] Each Reeb orbit is a Hopf fiber and \[c_\tau(\gamma)=-qc_\tau(\gamma_2)+pc_\tau(\gamma_1)\]
The contact structure $\xi=ker(\lambda)$, which is is $S^1$-invariant, can be identified with $TS^2$ via the trivialization $\tau'$ induced by the Hopf fibration, it satisfies \[c_{\tau'}(\gamma_1)=c_1(TS^2)=\chi(S^2)=2.\]
Switching the trivialization corresponds to looking at the behaviour of $\tau_{|\gamma_0}$ through $d\pi$, it corresponds to a one-full rotation moving along $\gamma_1$, hence \[c_{\tau'}(\gamma_1)=c_{\tau}(\gamma_1)+1\] and $c_\tau(\gamma_1)=1$. Similarly, we obtain $c_\tau(\gamma_2)=1$.\\

$\bullet$ We compute $Q_\tau(Z)=Q_\tau(\alpha)-Q_\tau(\beta)$. Write $\alpha=\alpha_1,...,\alpha_n$ the decomposition into orbit sets, ordered by $s$, where $\alpha_1=\gamma_1^{m_1}$, $\alpha_n=\gamma_2^{m_2}$. We have $$Q_\tau(\alpha)=\sum_{i}lk_\tau(\alpha_i)+\sum_{i<j}2\,lk(\alpha_i,\alpha_j)$$
where $lk$ denotes the usual linking number and $lk_\tau(\alpha_i)$ the self linking number of $\alpha_i$ relatively to the trivialization $\tau$, which correspondss to the linking number between the curve and its image after pushing it in the $\tau$-direction. Now, if $\gamma_{p_i,q_i}$ denotes a Reeb orbit of homology $(-q_i,p_i)$ present in $\alpha_i$, then

\[\begin{array}{lllll}
lk_\tau(\gamma_i^{m_i})&=0 \;\;\;&\text{;}\;\;\; &lk_\tau(\gamma_{p_i,q_i})&=-qp \\
lk(\gamma_1^{m_1},\gamma_{p_i,q_i})&=-qm_1 \;\;\;&\text{;}\;\;\; &lk(\gamma_{p_i,q_i},\gamma_2^{m_2})&=pm_2\\
lk(\gamma_1^{m_1},\gamma_2^{m_2})&=m_1m_2 \;\;\;&\text{;}\;\;\;
&lk(\gamma_{p_i,q_i},\gamma_{p_j,q_j})&=-p_iq_j
\end{array}\]
for $i<j$ and $\gamma=e,h$.  It follows from these formulae and $\Lambda_\beta\leq \Lambda_\alpha$ that \[Q_\tau(Z)= 2Area\big(\Rr(\Lambda_\alpha',Pt)\big) - 2Area\big(\Rr(\Lambda_\beta',Pt)\big)=2Area\big(\Rr(\Lambda_\alpha', \Lambda_\beta')\big)\]

$\bullet$ We compute $CZ_\tau^I(\alpha)-CZ_\tau(\beta)$. The computation is similar to Proposition~\ref{I=Ind(C) T2 01} except for \[CZ_\tau^I(\gamma_i^{d})=\sum_{k=1}^{d}(2\lfloor k\theta_i\rfloor +1).\]

$\bullet$ To conclude the proof, we compute $Area\big(\Rr(\widetilde{\Lambda_\alpha},\widetilde{\Lambda_\beta})\big)$ by applying the Pick's formula to the four components of $\Rr(\widetilde{\Lambda_\alpha},\widetilde{\Lambda_\beta}) \setminus \Rr(\Lambda_\alpha', \Lambda_\beta')$. For example, one components is $\Rr_1=\Rr(\Lambda_{\theta_1}^{m_1},\ecx_{m_1,0})$, and \begin{align*}
2Area(\Rr_1)&=2i(\Rr_1)+m_1+\lfloor m_1\theta_1\rfloor+\rhocx(\Lambda_{\theta_1}^{m_1})
\end{align*}
It can be shown by induction on $m_1$ that \[\sum_{k=1}^{m_1-1}\lfloor k\theta_1\rfloor=i(\Rr_1)+\rhocx(\Lambda_{\theta_1}^{m_1})\]
Hence, \[2\sum_{k=1}^{m_1}\lfloor k\theta_1\rfloor =\rhocx(\Lambda_{\theta_1}^{m_1})+2Area(\Rr_1)-m_1+\lfloor m_1\theta_1\rfloor.\]
Adding all the components, we conclude by observing that 
\begin{align*}
c_\tau(Z)&=x^+ -\big(\lfloor m_1\theta_1\rfloor - \lfloor n_1\theta_1\rfloor\big)+y^+ -\big(\lfloor m_2\theta_2\rfloor - \lfloor n_2\theta_2\rfloor\big)\\
x^++y^+&=\rhocx(\ecx_{0,y^+})+\rhocx(\ecx_{-x^+,0})
\end{align*}
\end{proof}
We complete the proof of Proposition~\ref{associer decorated paths toECH generators}.
\begin{corollary}
\label{coro I alpha = I lambda alpha Omega}
If $\alpha\in ECC(\Omega)$, then $I(\alpha)=I(\Lambda_\alpha)$.
\end{corollary}
\begin{proof}
It is similar to Corollary~\ref{coro I alpha = I lambda alpha}.
\end{proof}

If $C\in \M(\alpha,\beta)$, recall that $C$ has an end at an edge if it has an end to the corresponding orbit sets.
\begin{proposition}
If $C\in \M(\alpha,\beta)$ is irreducible and simple, its Fredholm index is given by
\begin{align*} \mathrm{ind(C)}=2g(C)-2 + \sum_{\rho} cz(\rho)
 \end{align*}
where the sum runs over all the edges of $\Rr(\widetilde{\Lambda_\alpha},\widetilde{\Lambda_\beta})$.
\end{proposition}
\begin{proof}
First, we compute the formula in Lemma~\ref{lemma czind et nombre end} when $C$ has positive or negative ends at $\Lambda_{\theta_1}^{m_1}$ or $\Lambda_{\theta_2}^{m_2}$. For example, if $C$ has positive ends at $\Lambda_{\theta_1}^{m_1}$, which correspondss to the Reeb orbit $\gamma_1^{m_1}$, then, by definition, the associated partition $(p_1,...,p_n)$ is determined by the vertical displacements of $\Lambda_{\theta_1}^{m_1}$, and \[ \#\lbrace \text{ends of $C$ at $\Lambda_{\theta_1}^{m_1}$} \rbrace + \sum_\text{$\gamma$ ends of $C$ at $\Lambda_{\theta_1}^{m_1}$} CZ_\tau(\gamma) =2\sum_{k=1}^{m_1}\lfloor k\theta_1 \rfloor + \sum_{\text{edge $\rho$ of $\Lambda_{\theta_1}^{m_1}$}}cz(\rho)\]
Similarly to Proposition~\ref{Ind combi T2 01} and using the formula of $c_\tau([C])$ in Proposition~\ref{I=Ind(C) S3}, we obtain
\[\mathrm{ind(C)}=2g(C)-2 +2(x^++y^+)+ \sum_{\rho} cz(\rho) \]
where the sum runs over the edges of $\Rr(\widetilde{\Lambda_\alpha},\widetilde{\Lambda_\beta})$ that are not $\ecx_{0,y^+}$ and $\ecx_{-x^+,0}$. Finally, we conclude by observing that $2(x^++y^+)=cz(\ecx_{0,y^+})+cz(\ecx_{-x^+,0})$.
\end{proof}

\paragraph{End of the proof.}
Consider one good $L$-perturbation $(\lambda_L,J_L)$ sufficiently close to $(\lambda,J)$ to satisfy Proposition~\ref{positivity region S3}, and two generators $\alpha,\beta$ of $ECC^L(\p X_\Omega,\lambda_L,J_L)$ with $\langle \p \alpha,\beta\rangle\neq 0$.
\begin{itemize}
\item We have $\Lambda_\beta\leq_\Omega\Lambda_\alpha$, and since $I(\alpha,\beta)=1$, up to trivial regions, we can suppose that $C\in\M^{J_L}(\alpha,\beta)$ is irreducible and embedded.
\item If $\Rr(\widetilde{\Lambda_\alpha},\widetilde{\Lambda_\beta})$ is not a local bigon, since the combinatorial indices of $I(\alpha,\beta)$ and ind($C$) are given by $\Rr(\widetilde{\Lambda_\alpha},\widetilde{\Lambda_\beta})$ in the same way as for $a\times \T^2$, it follows from Lemma~\ref{g=0} and Proposition~\ref{indecomposable Rr} that $g(C)=0$ and that $\widetilde{\Lambda_\alpha}$ and $\widetilde{\Lambda_\beta}$ are internally disjoint. By Proposition~\ref{proposition region I=1}, the region $\Rr(\widetilde{\Lambda_\alpha},\widetilde{\Lambda_\beta})$ is either a good region satisfying $\langle \delta\widetilde{\Lambda^+},\widetilde{\Lambda^-}\rangle = \langle \delta\widetilde{\Lambda^+},\widetilde{\Lambda^-}\rangle\neq 0$ or a bad region. 
\item We exclude local bigons and bad regions by showing that we can reduce to the case $a\times \T^2$. Since there is a finite number of paths in $ECC^L(\Omega)$, denote by $[s_1,s_2]$ an interval containing all the positions of edges in $ECC^L(\Omega)$ in $(0,1)$. First, local bigons must be $\B(\ecx,\hcx)$ or $\B(\ecv,\hcv)$, and the presence of an hyperbolic edge implies that they have positions in $[s_1,s_2]$. Second, index-1 bad regions have extreme edges with label `$h$' by Proposition~\ref{proposition region I=1}, hence their edges have positions in $[s_1,s_2]$. In both cases we can consider the restriction $\p_+\Omega_{|[s_1,s_2]}$ which avoids the axes and apply Proposition~\ref{local bigon} and Proposition~\ref{proposition no bad region}. The Nesting condition $\Lambda_\beta\leq_\Omega\Lambda_\alpha$ ensures that the curves remain in $\R\times[s_1,s_2]\times \T^2$.
\end{itemize}

\subsection{Proof of $\delta \Longrightarrow \p$}
Consider a good $L$-perturbation $(\lambda_L,J_L)$ of $(\lambda,J)$ and $\alpha,\beta\in ECC^L(\p X_\Omega,\lambda_L,J_L)$ such that $\langle \delta \Lambda_\alpha,\Lambda_\beta \rangle\neq0$.  Similarly to Proposition~\ref{lemma modifier courbe}, we can modify the domain $\Omega$ as long as the modifications stay far from the axes and respect $\Lambda_\beta\leq_\Omega\Lambda_\alpha$.

\begin{proposition}
\label{lemma modifier courbe xomega} Given a toric domain $X_{\Omega_1}$ and a decorated region $\Rr(\Lambda_\alpha,\Lambda_\beta)$ such that $\Lambda_\alpha,\Lambda_\beta\in ECC(\Omega_1)$ satisfy $\Lambda_\beta\leq_{\Omega_1}\Lambda_\alpha$, we can compute $\langle \p \alpha,\beta\rangle$ by considering any other smooth domain $\Omega_2$ satisfying the inflected Hypothesis~\ref{inflected Hyp} and:
\begin{itemize}
\item $\Lambda_\alpha,\Lambda_\beta\in ECC(\Omega_2)$ and $\Lambda_\beta \leq_{\Omega_2} \Lambda_\alpha$.
\item $\p_+\Omega_1$ and $\p_+\Omega_2$ have the same endpoints and angles with the axes.
\end{itemize}
\end{proposition}
\begin{proof}
By assumption, there is a segment $[s_1,s_2]$ containing all the positions of the edges in $ECC^L(\Omega_1)$ and $ECC^L(\Omega_2)$ where the curves $\p_+\Omega_1$ and $\p_+\Omega_2$ disagree. We use Proposition~\ref{lemma modifier courbe xomega} with the restrictions of $\p_+\Omega_1$ and $\p_+\Omega_2$ on $[s_1,s_2]$, the Nesting conditions ensure that the bifurcation points stay in $[s_1,s_2]$.
\end{proof}
Up to trivial regions, we suppose that $\Lambda_\alpha$ and $\Lambda_\beta$ are internally disjoint. It follows from $\langle \delta \Lambda_\alpha,\Lambda_\beta \rangle \neq 0$ that $x^-=y^-=0$, and it follows from $\Lr(\Lambda_\alpha,\Lambda_\beta)=1$ that $x^+=1$ and $y^+=0$, or $x^+=0$ and $y^+=1$. If $x^+=y^+=0$ and $\gamma_1$ and $\gamma_2$ are not present in $\alpha,\beta$, we can restrict the study on $\p_+\Omega_{|[s_1,s_2]}$ and reduce to the case $a\times \T^2$, we call such a region \textit{a region from $a\times \T^2$}, which satisfies $\langle \p \alpha,\beta\rangle \neq 0$ by Proposition~\ref{regionECH [0,1]xT2}. We have to study regions that either envolve nonzero $x^+$, $y^+$, or the Reeb orbits $\gamma_1$, $\gamma_2$. Similarly to Section~\ref{Proof of delta implies p for T3}, we proceed by induction on the number of edges to reduce the proof to $\Rr(\widetilde{\Lambda_\alpha},\widetilde{\Lambda_\beta})$ being one of the base cases in \ref{basis induction}, we can do this because this reduction occurs far from the axes and only envolves regions from $a\times \T^2$. Indeed, we cannot have both $x^+$ and $y^+$ that are not zero, and $\Lambda_\alpha$ cannot contain two edges present in $\Lambda_{\theta_1}^{m_1}$, $\Lambda_{\theta_2}^{m_2}$ because it would correspond to two edges $\ecx$, in contradiction with Proposition~\ref{proposition (a)bcdy}. Therefore, we suppose that $\Rr(\widetilde{\Lambda_\alpha},\widetilde{\Lambda_\beta})$ is one base case from Section~\ref{basis induction} but specific to toric domains: envolving nonzero $x^+$, $y^+$, or the orbits $\gamma_1$, $\gamma_2$; they are described as follows (here $\rho^k$ denotes an edge with multiplicity $k$). \\

$(i)$ A round trip $\Rr(\hcx, Pt)$ with $x^+=1$ ($y^+=1$ is similar).\\

$(ii)$ A round trip $\Rr(\hcx\ecx,Pt)$  with $\ecx$ corresponding to $\gamma_2$ ($\Rr(\ecx\hcx,Pt)$ with $\ecx=\gamma_1$ is similar). \\

$(iii)$ A convex triangle $\Rr(\hcx,\ecx^k)$ with $x^+=1$ and $\ecx$ with position $s\in(0,1)$. \\

$(iv)$ A convex triangle $\Rr(\hcx,\ecx^k)$ with $x^+=1$ and $\ecx^k$ corresponding to some $\gamma_1^i$ ($y^+=1$ and $\gamma_2^j$ is similar). \\

$(v)$ A convex triangle $\Rr(\ecx^*\hcx^*,\ecx^k)$ with $\ecx^*$ corresponding to $\gamma_1^i$, and $\ecx^k$ with position in $(0,1)$ ($\Rr(\hcx^*\ecx^*,\ecx^k)$ with $\ecx^*$ corresponding to some $\gamma_2^i$ is similar).\\

$(vi)$ A convex triangle $\Rr(\ecx^*\hcx^*,\ecx)$ with $\ecx^*$ corresponding to $\gamma_1^i$, and $\ecx$ corresponding to $\gamma_1^{i+1}$ without multiplicity ($\Rr(\hcx^*\ecx^*,\ecx^k)$ with $\gamma_2$ is similar).\\

$(vii)$ A concave triangle $\Rr(\ecv^k,\hcv)$ with $x^+=1$. \\

$(viii)$ A bigon $\Rr(\ecx,\hcv)$ with $\ecx$ corresponding to $\gamma_1$ ($\ecx=\gamma_2$ is similar). \\

There is no other possible regions. One may think about $\Rr(\ecx^*\hcx^*,\ecx^k)$ in $(vi)$ with $k>2$. However, up to symplectomorphism, we can assume that $\ecx^k=\ecx_{k,k}$ corresponding to some $\gamma_1^j$ with $\frac{k-1}{k}<\theta_1<1$, and $j=k$. The edge $\ecx^*$ has position $0$ and corresponds to some $\gamma_1^i=\ecx_{i,i}$ with $i<j$, and there is no such a triangle, it has to be $k=1$ with $\ecx^*=\gamma_1^i$ and $\ecx=\gamma_1^{i+1}$. \\

The proof is based on the property $\p^2=0$ and on the ECH homology groups \[ ECH_*(\p X_\Omega,\xi_{st})=\left\{\begin{array}{ll} \Z/2\Z &\mbox{si }  * \in 2\Z \\
0 &\mbox{sinon} \end{array}\right. \]
For simplicity, we write ECH generators as decorated paths in the computations and we mention which homology class we are computed. For example, the path $Pt$ corresponds to the contact invariant $[\emptyset]\neq 0$, it gives $[Pt]\neq 0$ in $ECH_0(\p X_\Omega,\xi_{st})$.

\paragraph{Proof of $(i)$ and $(iii)$ for $k=1$.}

Up to symplectomorphism, we prove $(iii)$ for $k=1$ by showing that $\langle \p \hcx_{1,1},\ecx_{1,2}\rangle \neq 0$. The domain $\Omega$ must have a convex part for which $\ecx_{1,2}$ and $\hcx_{1,1}$ are admissible with positions in $(0,1)$. By Proposition~\ref{lemma modifier courbe xomega}, we can extend the convex parts without modifying $\theta_1$ and $\theta_2$, and suppose that $\ecx_{-1,-1}$ is also admissible, all on the same convex part. We compute
\[ \delta (\hcx_{1,1}\ecx_{-1,-1})= Pt + \ecx_{1,2}\ecx_{-1,-1}.\]
Indeed, the Geometry and Label conditions $\Lr$ and $H$ are satisfied, and the Nesting condition is satisfied since the part of the curve is convex. There is no other possible paths by the Nesting condition. We deduce that \[\p (\hcx_{1,1}\ecx_{-1,-1})=\big\langle \p (\hcx_{1,1}\ecx_{-1,-1}),Pt\big\rangle\, Pt + \big\langle \p (\hcx_{1,1}\ecx_{-1,-1}),(\ecx_{1,2}\ecx_{-1,-1})\big\rangle \ecx_{1,2}\ecx_{-1,-1}. \]
The region $\Rr(\hcx_{1,1}\ecx_{-1,-1},Pt)$ is a round trip from $a\times \T^2$, hence \[\langle \p (\hcx_{1,1}\ecx_{-1,-1}),Pt\rangle\neq 0.\] Since the ECH homology class $[Pt]\neq 0$, the generator $Pt$ can't be exact and
\[\big\langle \p (\hcx_{1,1}\ecx_{-1,-1}),(\ecx_{1,2}\ecx_{-1,-1})\big\rangle \neq 0.\] Up to a trivial cylinder for $\ecx_{-1,-1}$, it gives $\langle \p \hcx_{1,1},\ecx_{1,2}\rangle \neq 0$.\\

$\bullet$ We prove $(i)$ by showing that $\langle \p \hcx_{1,0},Pt\rangle \neq 0$. Considering the same $\Omega$, the edge $\hcx_{1,0}$ is admissible with position on the same convex part, up to applying Proposition~\ref{lemma modifier courbe xomega} again to extend the convex part, we assume that $\ecx_{1,2}$ and $\hcx_{0,-1}$ are also admissible; it is also always possible to modify the concave parts of the curve to make the edges $\rhocv_{1,0}$, $\rhocv_{1,2}$ and $\rhocv_{0,-1}$ not admissible since they have positive $y$-directions. We compute 
\[\p \hcx_{1,0}=\big\langle \p \hcx_{1,0},Pt\big\rangle\, Pt + \ecx_{1,1} \]
from $(iii)$ with $k=1$, and
\[\p (\ecx_{1,2}\hcx_{0,-1})= \ecx_{1,1} + \ecx_{1,2}\ecx_{-1,-1}\]
from $a\times \T^2$ and $(iii)$ with $k=1$. We obtain the following equality of ECH homology classes \[[\ecx_{1,2}\ecx_{-1,-1}]=[\ecx_{1,1}]=\big\langle \p \hcx_{1,0},Pt\big\rangle[Pt].\]
In the previous paragraph, we got $[\ecx_{1,2}\ecx_{-1,-1}]=[Pt]$, hence $\big\langle \p \hcx_{1,0},Pt\big\rangle \neq 0$.
\begin{remark}
One may ask why we do not have $\langle \delta (\ecx_{1,2}\hcx_{0,-1}),\ecx_{1,2}\rangle \neq 0$ using a trivial region for $\ecx_{1,2}$ and $\langle \delta \hcx_{0,-1},Pt\rangle \neq 0$. This is because $y^->0$, the paths don't satisfy $\Lambda_\beta\leq \Lambda_\alpha$.
\end{remark}
\paragraph{Proof of $(ii)$ and $(iv)$, for $k=1$.} 
Up to symplectomorphism, we prove $(iv)$ for $k=1$ by showing that $\langle \p \hcx_{0,-1},\ecx_{-1,-1} \rangle\neq 0$. Since $\Lambda_{\gamma_2}=\Lambda_{\theta_2}=\ecx_{-1,-1}$, we have $-1<\theta_2<0$. Up to modifying the curve on $(0,1)$, by Proposition~\ref{lemma modifier courbe xomega}, we suppose that the curve ends with a convex part where $\hcx_{0,-1}$ has its position, and that $\rhocv_{0,-1}$, $\rhocv_{1,1}$, $\rhocv_{-1,-1}$, $\rhocv_{1,2}$ and $\rhocv_{1,0}$ are not admissible as before. Using the combinatorial differential $\delta$, we have
\[\p \hcx_{0,-1}=\langle \p \hcx_{0,-1},Pt\rangle\, Pt + \langle \p \hcx_{0,-1}, \ecx_{-1,-1} \rangle \ecx_{-1,-1}\] with $\langle \p \hcx_{0,-1},Pt\rangle =1$ from $(i)$, therefore $\langle \p \hcx_{0,-1}, \ecx_{-1,-1} \rangle =1$ because $[Pt]\neq 0$.\\

$\bullet$ We prove $(ii)$ by showing that $\big\langle \p (\hcx_{1,1}\ecx_{-1,-1}),Pt\big\rangle \neq 0$. Up to extending the convex part of the curve on $(0,1)$ by Proposition~\ref{lemma modifier courbe xomega}, we can suppose that $\hcx_{1,1}$, $\hcx_{1,0}$, and $\ecx_{1,2}$ have positions on the same convex part than $\hcx_{0,-1}$ by extending it. We compute \begin{align*}
\p (\hcx_{1,1}\ecx_{-1,-1}) &= \big \langle \p (\hcx_{1,1}\ecx_{-1,-1}),Pt \big \rangle \, Pt + \big\langle\p \hcx_{1,1},\ecx_{1,2}\big\rangle \ecx_{1,2}\ecx_{-1,-1}  \\
\p (\ecx_{1,2}\hcx_{0,-1})&=\big\langle \p(\ecx_{1,2}\hcx_{0,-1}),\ecx_{1,1}\big\rangle \ecx_{1,1}+\big\langle \p\hcx_{0,-1},\ecx_{-1,-1}\big\rangle \ecx_{1,2}\ecx_{-1,-1}\\
\p \hcx_{1,0}&=\big\langle \p\hcx_{1,0},Pt\big\rangle Pt + \big\langle \p\hcx_{1,0},\ecx_{1,1}\big\rangle \ecx_{1,1}
\end{align*}
with $\big\langle\p \hcx_{1,1},\ecx_{1,2}\big\rangle=\big\langle \p\hcx_{1,0},\ecx_{1,1}\big\rangle \neq 0$ from $(iv)$ for $k=1$, $\big\langle \p(\ecx_{1,2}\hcx_{0,-1}),\ecx_{1,1}\big\rangle \neq 0$ from $a\times \T^2$, $\big\langle \p\hcx_{0,-1},\ecx_{-1,-1}\big\rangle \neq 0$ fom $(iv)$ for $k=1$, $\big\langle \p\hcx_{1,0},Pt\big\rangle\neq 0$ from $(i)$, 
We obtain for the ECH homology classes $$[Pt]=[\ecx_{1,1}]=[\ecx_{1,2}\ecx_{-1,-1}]=\langle \p(\hcx_{1,1}\ecx_{-1,-1}),Pt \big \rangle \, [Pt].$$ 
We conclude that $\langle \p(\hcx_{1,1}\ecx_{-1,-1}),Pt \big \rangle\neq 0$.

\paragraph{Proof of $(iii)$ and $(iv)$, for $k\geq 2$.} Up to symplectomorphism, we prove $(iii)$ by showing that $c_k=\langle \p \hcx_{k,-1}, \ecx_{k,0} \rangle\neq 0$ for all $k\geq 2$. We proceed by induction, we already proved that $c_1\neq 0$. Suppose that $c_{k-1}\neq 0$, by assumption, the edge $\ecx_{k,0}$ has position in $(0,1)$, and using Proposition~\ref{lemma modifier courbe xomega}, we can extend the convex part where $\ecx_{k,0}$ lays, and suppose that $\hcx_{k,-1}$ and $\hcx_{1,-1}$ are admissible. We also modify the concave parts such that the concave edges $\rhocv_{k,0}$ and $\rhocv_{0,-1}$ are not admissible, but we cannot exclude the concave edges with negative $y$-directions, such as $\rhocv_{1,-1}$ and $\rhocv_{k-1,-1}$. We compute $$\p (\hcx_{k,-1}\hcx_{1,-1})=c_k \, \ecx_{k,0}\hcx_{1,-1}+\hcx_{k-1,-1}\ecx_{2,-1}+\ecx_{k-1,-1}\hcx_{2,-1}+\hcx_{k,-1}\ecx_{0,-1}+\rhocv, $$
the other coefficients correspond to regions from $a\times \T^2$ or $k=1$. Here $\rhocv$ denotes possible paths envolving concave edges. We also compute
\begin{align*}
\p(\ecx_{k,0}\hcx_{1,-1})&=\ecx_{k-1,0}\ecx_{2,-1} + \ecx_{k,0}\ecx_{0,-1} + \rhocv_1 \\
\p(\hcx_{k-1,-1}\ecx_{2,-1})&=c_{k-1}\,(\ecx_{k-1,0}\ecx_{2,-1}) + \ecx_{k-2,-1}\ecx_{3,-1} + \rhocv_2\\
\p(\ecx_{k-1,-1}\hcx_{2,-1})&=\ecx_{k-1,-1}\ecx_{1,-1} + \ecx_{k-2,-1}\ecx_{3,-1} +\rhocv_3\\
\p(\hcx_{k,-1}\ecx_{0,-1})&=c_k\, (\ecx_{k,0}\ecx_{0,-1}) + \ecx_{k-1,-1}\ecx_{1,-1} + \rhocv_4
\end{align*}
using regions from $a\times \T^2$, the edges $\rhocv_i$ denote possible paths envolving concave edges. We conclude that $c_k\neq 0$ from
 \begin{align*}
0=\p^2 (\hcx_{k,-1}\hcx_{1,-1})= (c_k+c_{k-1}) \ecx_{k-1,0}\ecx_{2,-1}.
\end{align*}
with $c_{k-1}\neq 0$ by induction hypothesis. The paths envolving concave edges concel each other out.

To prove $(iv)$, up to symplectomorphism, we show that $\langle \p \hcx_{k,-1}, \ecx_{k,0} \rangle\neq 0$ where $\ecx_{k,0}$ corresponds to $\gamma_1^k$. By assumption, we have $1/k>\theta_1>0$ to satisfy $\Lambda_{\theta_1}^{k}=\ecx_{k,0}$. The proof is exactly the same than $(iii)$.

\paragraph{Proof of $(v)$ for $k\geq 2$.}
Up to symplectomorphism, we show that $\big\langle \p (\ecx_{1,1}\hcx_{k-1,-1}),\ecx_{k,0}\big\rangle \neq 0$. Here, $\Lambda_{\gamma_1}=\ecx^*=\ecx_{1,1}$ with $-1<\theta_1<0$, and $\ecx^k=\ecx_{k,0}$ has position in $(0,1)$. By Proposition~\ref{lemma modifier courbe xomega}, we can suppose that $\hcx^*=\hcx_{k-1,-1}$ and all the considered edges are admissible with positions on the same convex part. As before, we may have concave edges appearing. We compute \[\p(\hcx_{1,0}\hcx_{k-1,-1})=\ecx_{1,1}\hcx_{k-1,-1} +\hcx_{k,-1}+ \hcx_{1,0}\ecx_{k-2,-1} +\rhocv \]
Indeed, the first term follows from $(iv)$, the others from $a\times \T^2$. We also compute 
\begin{align*}
\p(\ecx_{1,1}\hcx_{k-1,-1})&=\big\langle \p (\ecx_{1,1}\hcx_{k-1,-1}),\ecx_{k,0}\big\rangle\, \ecx_{k,0} + \ecx_{1,1}\ecx_{k-2,-1} +\rhocv_1\\
\p(\hcx_{k,-1})&=\ecx_{k,0}+\ecx_{k-1,-1} +\rhocv_2 \\
\p(\hcx_{1,0}\ecx_{k-2,-1})&=\ecx_{k-1,-1}+\ecx_{1,1}\ecx_{k-2,-1} +\rhocv_3
\end{align*}
using regions from $a\times \T^2$, and $(iii)$ for $\ecx_{k,0}$ and $\ecx_{k-1,-1}$. We obtain $\big\langle \p (\ecx_{1,1}\hcx_{k-1,-1}),\ecx_{k,0}\big\rangle\neq 0$ from \[0=\p^2(\hcx_{1,0}\hcx_{k-1,-1})=(\big\langle \p (\ecx_{1,1}\hcx_{k-1,-1}),\ecx_{k,0}\big\rangle+1)\ecx_{k,0}.\]
\paragraph{Proof of $(vi)$.}
Up to symplectomorphism, we show that $\big\langle \p(\ecx_{1,1}\hcx_{1,0}),\ecx_{2,1} \big\rangle \neq 0$. Here, we have $\Lambda_{\gamma_1}=\Lambda_{\theta_1}=\ecx_{1,1}$ and $\Lambda_{\gamma_1^2}=\Lambda_{\theta_1}^2=\ecx_{2,1}$ with $-1/2<\theta_1<0$. By Proposition~\ref{lemma modifier courbe xomega}, we suppose that the curve starts with a convex part, that $\hcx_{1,0}$ has a position on it, and that the computations do not envolve concave edges since the egdes have nonnegative $y$-directions. It follows from $(i)$ and $(iv)$ that \begin{align*}
\p(\ecx_{1,1}\hcx_{1,0})&=\ecx_{1,1}+ \big\langle \p(\ecx_{1,1}\hcx_{1,0}),\ecx_{2,1} \big\rangle \ecx_{2,1}\\
\p \hcx_{1,0}&=\ecx_{1,1} + Pt.
\end{align*}
It gives $\big\langle \p(\ecx_{1,1}\hcx_{1,0}),\ecx_{2,1} \big\rangle \neq 0$ because $[Pt]\neq 0$.

\paragraph{Proof of $(vii)$.}
Up to symplectomorphism, we prove $(vii)$ by showing that $\langle \p\ecv_{2,-1},\hcv_{1,-1}\rangle\neq 0$. By Proposition~\ref{lemma modifier courbe xomega}, we suppose that the edges belong to the same concave part. We also modify the curve such that the concave part is preceded by a convex part, and we modify the convex and concave part to make them with tangency directions in $[\rightarrow,\downarrow)$ and $(\downarrow,\rightarrow)$ respectively. We compute $$\p(\hcx_{2,-1})=\ecx_{2,0}+\ecv_{2,-1}+\ecx_{1,-1}$$ 
from $(iv)$, using the bigon $\B(\hcx_{2,-1},\ecv_{2,-1})$ from $a\times \T^2$, and from $(iii)$ respectively. By the Nesting condition, there is no other possible concave edges envolved, they must lie in the same concave part. 
\begin{align*}
\p \ecx_{2,0}&=0 \\
\p\ecv_{2,-1}&=\langle \p\ecv_{2,-1},\hcv_{1,-1}\rangle \hcv_{2,-1} \\
\p \ecx_{1,-1}&=\hcv_{1,-1}
\end{align*}
where the third term corresponds to bigon from $a\times \T^2$. $\p^2(\hcx_{2,-1})=0$ gives $\langle \p\ecv_{2,-1},\hcv_{1,-1}\rangle=1$.
\paragraph{Proof of $(viii)$.}
Up to symplectomorphism, we prove $(viii)$ by showing that $\langle \p \ecx_{1,-1},\hcv_{1,-1}\rangle\neq 0$, with $\ecx_{1,-1}=\Lambda_{\theta_1}=\Lambda_{\gamma_1}$. Here $1<\theta_1<2$, by Proposition~\ref{lemma modifier courbe xomega} we can suppose that the curve starts with a convex parts followed by a concave part, such as in the present paragraph, with convex and concave directions in $[\searrow,\downarrow)$ and $(\downarrow,\rightarrow)$ respectively. All the considered edges are admissible. We compute 
\begin{align*}
\p(\hcx_{1,-2})&=\ecx_{1,-1}+ \ecv_{1,-2}\\
\p \ecx_{1,-1}&=\langle \p \ecx_{1,-1},\hcv_{1,-1}\rangle \hcv_{1,-1} \\
\p \ecv_{1,-2}&=\hcv_{1,-1}
\end{align*}
from $(iv)$ and $a\times \T^2$ for the first equality, and $(vii)$ for the last one. We conclude by $\p^2(\hcx_{1,2})=0$.

\section{Proof of the main results}
\label{section proof of the main results}
\paragraph{The standard ECH}
Let $(Y_a,\lambda)$ be the standard contact manifold as in Definition~\ref{definition Ya}, associated with a star-shaped smooth simple $a$ satisfying the inflected Hypothesis~\ref{inflected Hyp}.

\begin{lemma}
If $(\lambda_L,J_L)_{L>0}$ is a sequence of good $L$-perturbations of $(\lambda,J)$ where each $(\lambda_L,J_L)$ satisfies Proposition~\ref{regionECH [0,1]xT2} when $Y_a=a\times \T^2$, or Proposition~\ref{regionECHS3} when $Y_a=\p X_\Omega$, then for all $\Gamma\in H_1(Y_a)$ the standard ECH \[\big(ECC^L_*(Y_a,\lambda,\Gamma,J),\p\big)=\lim_{\rightarrow \, L} \big(ECC_*^L(Y_a,\lambda_L,\Gamma,J_L) ,\p\big)\]
is well defined and admits a filtration induced by the following actions \[\A(\alpha)=\lim_{L\rightarrow +\infty} \A_L(\alpha), \;\;\;\;\;\;\text{ with }\;\;\;\;\;\; \A_{L}(\alpha)=\int_\alpha \lambda_{L}.\]
\end{lemma}
\begin{proof}

The direct limit of $\Z^2$-modules $\big(ECC^L(Y_a,\lambda_L,\Gamma,J_L)\big)_{L>0}$ follows from Proposition~\ref{inclusion L dans L'}. Now, consider the following commutative diagram
\begin{figure}[H]
\centering
\begin{tikzcd}
ECC^L(\p X_\Omega,\lambda_{L},\Gamma,J_{L}) \arrow[r, "\p"] \arrow[d, "L\leq L'"]
& ECC^L(\p X_\Omega,\lambda_{L},\Gamma,J_{L}) \arrow[d, "L\leq L'"] \\
ECC^{L'}(\p X_\Omega,\lambda_{{L'}},\Gamma,J_{{L'}}) \arrow[r, "\p"]
& ECC^{L'}(\p X_\Omega,\lambda_{{L'}},\Gamma,J_{{L'}})
\end{tikzcd}
\end{figure}
which comes from \ref{regionECHS3} when $Y_a=\p X_\Omega$ or \ref{regionECH [0,1]xT2} when $Y_a=a\times \T^2$, the vertical arrows correspond to the inclusion in Proposition~\ref{inclusion L dans L'}, and the horizontal arrows correspond to the usual ECH differential for a fixed perturbation. If $\alpha \in ECC(Y_a,\lambda,\Gamma,J)$, then $\alpha\in ECC^L(Y_a,\lambda_L,\Gamma,J_L)$ for $L$ sufficiently large and $\A(\alpha)$ is well defined. If moreover $\beta\in ECC^L(Y_a,\lambda_L,\Gamma,J_L)$ and $\langle \p \alpha,\beta \rangle \neq 0$, then $\alpha$ and $\beta$ belong to the same complex for $L$ sufficiently large and $\A_L(\alpha)\leq \A_L(\beta)$, and we conclude by taking the limit.
\end{proof}

We suppose that $Y_a=\p X_\Omega$ and prove Theorem~\ref{theorem isomorphism chain complex toric domain} (the proof of Theorem~\ref{theorem a x T2} is similar). First, the following inclusion of complexes from Proposition~\ref{inclusion L dans L'} $$ECC^L_*(\p X_\Omega,\lambda_L) \overset{\iota}{\hookrightarrow} ECC^{L'}_*(\p X_\Omega,\lambda_{L'}),$$ for $L'>L$, satisfies $\Lambda_{\iota(\alpha)}=\Lambda_{\alpha}\in ECC^L(\Omega)$. If $\alpha\in ECC(\p X_\Omega,\lambda)$, then $\alpha\in ECC^L(\p X_\Omega,\lambda_L)$ for $L$ sufficiently large, and the decorated path $\Lambda_\alpha$ from Proposition~\ref{associer decorated paths toECH generators} is preserved under the limits. We deduce the isomorphism of $\Z^2$-modules between $ECC(\p X_\Omega,\lambda)$ and $ECC(\Omega)$. By Proposition~\ref{associer decorated paths toECH generators}, the actions satisfy $$|\A_L(\alpha)-\A_\Omega(\Lambda_\alpha)|\leq \frac{1}{L},$$ hence, $$\A(\alpha)=\lim_L\A_L(\alpha)=\A_a(\Lambda_\alpha).$$
About the differential, if $\alpha,\beta\in ECC(\p X_\Omega,\lambda,J)$,  then $\alpha,\beta\in ECC^L(\p X_\Omega,\lambda_L,J_L)$ for $L$ sufficiently large and we obtain $\langle \p \alpha,\beta\rangle=\langle \delta \Lambda_\alpha,\Lambda_\beta \rangle$ by Proposition~\ref{regionECHS3}.

The proof of the ECH version of the inclusion into $\T^3$ Theorem~\ref{theorem inclusion T3 ECC} is a direct consequence of Proposition~\ref{proposition inclusion T3 combi} and Theorems~\ref{theorem isomorphism chain complex toric domain},~\ref{theorem a x T2}.
\paragraph{The ECH capacities.}
We prove Corollary~\ref{corollary ECH capacities toric domain} for a piecewise smooth star-shaped toric domains $X_\Omega$. Suppose first that $X_\Omega$ is smooth, hence $(\p X_\Omega,\lambda)$ is a contact manifold. By definition, \[c_k(X_\Omega)=c_k(\p X_\Omega,\lambda)=\lim_{L\rightarrow +\infty} c_k(\p X_\Omega,\lambda_L)\]
where $(\lambda_L,J_L)$ are good $L$-perturbations of $(\lambda,J)$. By Proposition~\ref{formula ECH capacities toric}, for all $k\geq 0$, \[c_k(\p X,\lambda_L)=\underset{[\alpha_{L,1}+...+\alpha_{L,r}]\neq 0}{\min}\;\;\;\underset{i\in[1,r]}{\max} \A_L(\alpha_{L,i}) \]
where $\alpha_{L,1}+...+\alpha_{L,r}\in ECC_{2k}^L(\p X,\lambda_L,J_L)$ are minimal non-exact cycles. If $L$ goes to infinity, each $\alpha_{L,i}$ converges to a unique $\alpha_i\in ECC(\p X_\Omega,\lambda)$ and \[\A_L(\alpha_{L,i})\underset{L\rightarrow +\infty}{\rightarrow} \A(\alpha_i).\] Therefore, for all $k\geq 0$,
\[c_k(X_\Omega)=\underset{[\alpha_{1}+...+\alpha_{r}]\neq 0}{\min}\;\;\;\underset{i\in[1,r]}{\max}\big\lbrace\A(\alpha_{i}), \, i\in\left[1,r\right] \big \rbrace \]
where $\alpha_{1}+...+\alpha_{r}\in ECC_{2k}^L(\p X_\Omega,\lambda,J)$ are minimal non-exact cycles of the standard ECH. If $\p_+\Omega$ satisfies the inflected Hypothesis~\ref{inflected Hyp}, we conclude by Isomorphism~\ref{theorem isomorphism chain complex toric domain} that preserves the actions.

If $X_\Omega$ is not smooth or $\p_+\Omega$ does not satisfy the inflected Hypothesis~\ref{inflected Hyp}, we consider smooth star-shaped regions $\Omega_n$ where $(\p_+ \Omega_n)_n$ is a sequence of nice smooth approximations converging to $\p_+ \Omega$ for the $C^0$-topology. Therefore, each $X_{\Omega_n}$ satisfies \[c_k(X_{\Omega_n})=\underset{[\Lambda_1+...+\Lambda_r]\neq 0}{\min}\;\;\;\underset{i\in[1,r]}{\max}\;\; \big\lbrace\A_{\Omega_n}(\Lambda_i)\big \rbrace \]
with $\Lambda_1+...+\Lambda_r\in(ECC_{2k}(\Omega_n),\delta)$.
We have $\underset{n\rightarrow +\infty}{\lim}c_k(X_{\Omega_n})=c_k(X_\Omega)$ by continuity of the ECH capacities (Proposition~\ref{continuity c_k}). For the right-hand side, we conclude by the continuity of the action of admissible paths (Proposition~\ref{proposition continuity action}).

\section{Appendix. Cascades and degenerate regions}
\label{appendix}
Let $(a\times \T^2,\lambda)$ be the contact manifold associated with a curve $a$ avoiding the axes, and $J$ the standard almost complex structure. In \cite{yuanMorseBott} the author defined ECH for Morse-Bott contact forms whose Reeb orbits appear in $S^1$-families (as in the present context) and studied the behaviour of the $J_L$-curves when $(\lambda_L,J_L)$ converges into $(\lambda,J)$. We present in this appendix a combinatorial description of it, which is crucial for the proof of Proposition~\ref{proposition no bad region} and Lemma~\ref{lemma modifier courbe}.

\begin{definition}
\label{definition angle d'une S1 family}
Every $S^1$-family $S_{p,q}$ can be parametrized in the following way 
\[ \begin{array}{cccc}
\Theta : &S_{p,q} &\rightarrow &\R/\Z \\
&\gamma_{{\small (\theta_1,\theta_2)}} & \rightarrow &\displaystyle{p\theta_1+q\theta_2 + \frac{pq}{2}}
\end{array}\] 
where $(\theta_1,\theta_2)$ denotes the $\T^2$-coordinates on the torus where $S_{p,q}$ lies, and $\gamma_{{\small (\theta_1,\theta_2)}}$ denotes the corresponding Reeb orbits in $S_{p,q}$.
\end{definition}

The function $\Theta$ is well defined since every Reeb orbit can be written as $$\gamma_{(\theta_1,\theta_2)}(t)=(\theta_1-qt,\theta_2 + pt)$$ for $t\in[0,2\pi]$, and $:t\rightarrow \Theta(\gamma(t))$ is a constant function.\\

We present a degenerate version of combinatorial ECH.
\begin{definition}
A \textit{degenerate decorated paths} $\Lambda$ is a decorated path where for which edge, the label `$e$' or `$h$' is replaced by an \textit{angle} $\theta(\rho)\in \R/\Z$.
\end{definition}
We can consider decorated paths $\Lambda$ admissible for the curve $a$ as in Definition~\ref{definition polygonal path admissible}. Here, the angle of an edge corresponds to an angle on the $S^1$-family of Reeb orbits at the same position. Since they do not envolve the labels of paths, we can define the homology class $[\Lambda]\in \Z^2$, the Nesting condition $\Lambda^-\leq_a\Lambda^+$, and (indecomposable) \textit{degenerate decorated region} $\Rr(\Lambda^+,\Lambda^-)$ bounded by two paths with the same homology. 

\begin{definition}
\label{definition partition}
If $\Rr(\Lambda^+,\Lambda^-)$ is a degenerate decorated region with $\Lambda^-\leq_a \Lambda^+$, define a \textit{partition} of $\Rr(\Lambda^+,\Lambda^-)$ to be the data of degenerate decorated regions $\Rr_1,...,\Rr_n$ such that:
\begin{itemize}
\item $\Rr_i=\Rr(\Lambda_i^+,\Lambda_i^-)$ with $[\Lambda_i^+]=[\Lambda_i^-]$ and $\Lambda_i^-\leq_a\Lambda_i^+$.
\item $\Lambda_1^+=\Lambda^+$ and $\Lambda_n^-=\Lambda^-$.
\item $\Rr(\Lambda_i^-\Lambda_{i+1}^+)$ is a concatenation of local bigons for all $i\in[1,n-1]$. 
\end{itemize}
Decomposing each $\Rr_i=\Rr_i^1...\Rr_i^{n_i}$ into indecomposable regions, the partition of $\Rr(\Lambda^+,\Lambda^-)$ is denoted by $\big(\Rr_i^j\big)$ and has $n$ \textit{levels}.
\end{definition}

\begin{figure}[H]
\centering

\tikzset{every picture/.style={line width=0.75pt}} 

\begin{tikzpicture}[x=0.65pt,y=0.55pt,yscale=-1,xscale=1]

\draw [color={rgb, 255:red, 208; green, 2; blue, 27 }  ,draw opacity=1 ]   (234,181.61) -- (234.26,86.67) ;
\draw [shift={(234.26,84.67)}, rotate = 90.15] [color={rgb, 255:red, 208; green, 2; blue, 27 }  ,draw opacity=1 ][line width=0.75]    (10.93,-3.29) .. controls (6.95,-1.4) and (3.31,-0.3) .. (0,0) .. controls (3.31,0.3) and (6.95,1.4) .. (10.93,3.29)   ;
\draw [color={rgb, 255:red, 208; green, 2; blue, 27 }  ,draw opacity=1 ]   (234.26,84.67) -- (326.17,84.67) ;
\draw [shift={(328.17,84.67)}, rotate = 180] [color={rgb, 255:red, 208; green, 2; blue, 27 }  ,draw opacity=1 ][line width=0.75]    (10.93,-3.29) .. controls (6.95,-1.4) and (3.31,-0.3) .. (0,0) .. controls (3.31,0.3) and (6.95,1.4) .. (10.93,3.29)   ;
\draw [color={rgb, 255:red, 208; green, 2; blue, 27 }  ,draw opacity=1 ]   (328.17,84.67) -- (328.17,180.67) ;
\draw [shift={(328.17,182.67)}, rotate = 270] [color={rgb, 255:red, 208; green, 2; blue, 27 }  ,draw opacity=1 ][line width=0.75]    (10.93,-3.29) .. controls (6.95,-1.4) and (3.31,-0.3) .. (0,0) .. controls (3.31,0.3) and (6.95,1.4) .. (10.93,3.29)   ;
\draw [color={rgb, 255:red, 74; green, 144; blue, 226 }  ,draw opacity=1 ]   (234,181.61) -- (325.91,181.61) ;
\draw [shift={(327.91,181.61)}, rotate = 180] [color={rgb, 255:red, 74; green, 144; blue, 226 }  ,draw opacity=1 ][line width=0.75]    (10.93,-3.29) .. controls (6.95,-1.4) and (3.31,-0.3) .. (0,0) .. controls (3.31,0.3) and (6.95,1.4) .. (10.93,3.29)   ;
\draw [color={rgb, 255:red, 0; green, 0; blue, 0 }  ,draw opacity=1 ]   (234,181.61) -- (326.77,86.1) ;
\draw [shift={(328.17,84.67)}, rotate = 134.17] [color={rgb, 255:red, 0; green, 0; blue, 0 }  ,draw opacity=1 ][line width=0.75]    (10.93,-3.29) .. controls (6.95,-1.4) and (3.31,-0.3) .. (0,0) .. controls (3.31,0.3) and (6.95,1.4) .. (10.93,3.29)   ;
\draw    (432.75,179) .. controls (391.54,38.98) and (586.74,37.5) .. (551.05,179) ;
\draw [shift={(551.05,179)}, rotate = 284.16] [color={rgb, 255:red, 0; green, 0; blue, 0 }  ][line width=0.75]    (10.93,-3.29) .. controls (6.95,-1.4) and (3.31,-0.3) .. (0,0) .. controls (3.31,0.3) and (6.95,1.4) .. (10.93,3.29)   ;
\draw [color={rgb, 255:red, 208; green, 2; blue, 27 }  ,draw opacity=1 ]   (425.83,178.31) -- (426.02,105.87) ;
\draw [shift={(426.03,103.87)}, rotate = 90.15] [color={rgb, 255:red, 208; green, 2; blue, 27 }  ,draw opacity=1 ][line width=0.75]    (10.93,-3.29) .. controls (6.95,-1.4) and (3.31,-0.3) .. (0,0) .. controls (3.31,0.3) and (6.95,1.4) .. (10.93,3.29)   ;
\draw [color={rgb, 255:red, 208; green, 2; blue, 27 }  ,draw opacity=1 ]   (463.7,72.64) -- (518.48,72.77) ;
\draw [shift={(520.48,72.77)}, rotate = 180.14] [color={rgb, 255:red, 208; green, 2; blue, 27 }  ,draw opacity=1 ][line width=0.75]    (10.93,-3.29) .. controls (6.95,-1.4) and (3.31,-0.3) .. (0,0) .. controls (3.31,0.3) and (6.95,1.4) .. (10.93,3.29)   ;
\draw [color={rgb, 255:red, 208; green, 2; blue, 27 }  ,draw opacity=1 ]   (556.17,110.32) -- (555.97,182.77) ;
\draw [shift={(555.97,184.77)}, rotate = 270.15] [color={rgb, 255:red, 208; green, 2; blue, 27 }  ,draw opacity=1 ][line width=0.75]    (10.93,-3.29) .. controls (6.95,-1.4) and (3.31,-0.3) .. (0,0) .. controls (3.31,0.3) and (6.95,1.4) .. (10.93,3.29)   ;
\draw [color={rgb, 255:red, 0; green, 0; blue, 0 }  ,draw opacity=1 ]   (415,125.3) -- (462.4,70.18) ;
\draw [shift={(463.7,68.67)}, rotate = 130.69] [color={rgb, 255:red, 0; green, 0; blue, 0 }  ,draw opacity=1 ][line width=0.75]    (10.93,-3.29) .. controls (6.95,-1.4) and (3.31,-0.3) .. (0,0) .. controls (3.31,0.3) and (6.95,1.4) .. (10.93,3.29)   ;
\draw [color={rgb, 255:red, 0; green, 0; blue, 0 }  ,draw opacity=1 ]   (325.17,85.67) -- (325.17,181.67) ;
\draw [shift={(325.17,183.67)}, rotate = 270] [color={rgb, 255:red, 0; green, 0; blue, 0 }  ,draw opacity=1 ][line width=0.75]    (10.93,-3.29) .. controls (6.95,-1.4) and (3.31,-0.3) .. (0,0) .. controls (3.31,0.3) and (6.95,1.4) .. (10.93,3.29)   ;

\draw (271,62) node [anchor=north west][inner sep=0.75pt]  [font=\normalsize,color={rgb, 255:red, 208; green, 2; blue, 27 }  ,opacity=1 ] [align=left] {$\Lambda_+$};
\draw (271,189) node [anchor=north west][inner sep=0.75pt]  [font=\normalsize,color={rgb, 255:red, 74; green, 144; blue, 226 }  ,opacity=1 ] [align=left] {$\Lambda_-$};
\draw (250,102) node [anchor=north west][inner sep=0.75pt]  [font=\normalsize,color={rgb, 255:red, 0; green, 0; blue, 0 }  ,opacity=1 ] [align=left] {$\Rr_1$};
\draw (286,143) node [anchor=north west][inner sep=0.75pt]  [font=\normalsize,color={rgb, 255:red, 0; green, 0; blue, 0 }  ,opacity=1 ] [align=left] {$\Rr_2$};

\end{tikzpicture}

\caption{A example of partition with two levels of a degenerate region with convex edges.}
\label{fig partition with two levels}
\end{figure}
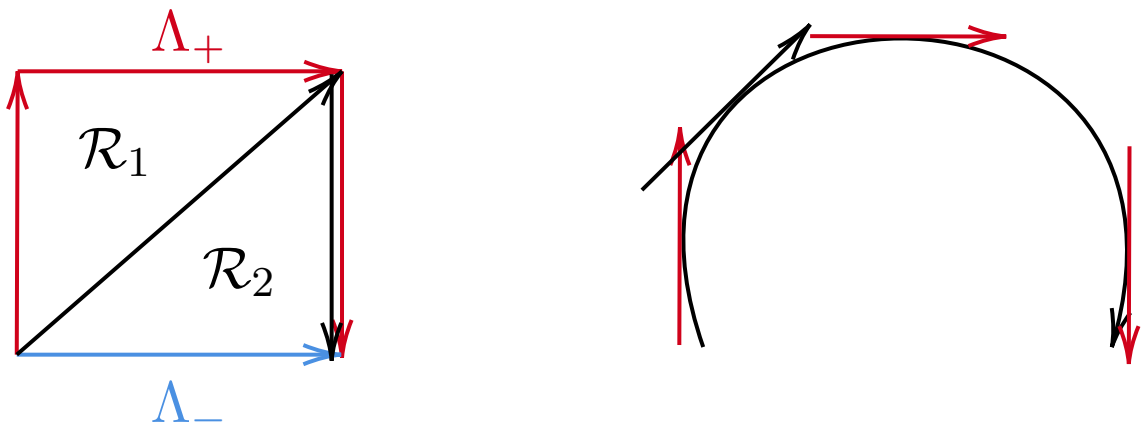

We consider \textit{degenerate orbit sets} $\alpha=\lbrace (\alpha_i,m_i)\rbrace$ for $(a\times \T^2,\lambda)$ where $\alpha_i$ is a simple degenerate Reeb orbit and $m_i\in \N$ its multiplicity.
\begin{proposition}
Each degenerate orbit set $\alpha$ can be associated with an admissible degenerate decorated path $\Lambda_\alpha$.
\end{proposition}
\begin{proof}
The proof is similar to Proposition~\ref{associer decorated paths toECH generators axT2}. Each Reeb orbit $\gamma$ is associated with an edge $\rho$, and we define the angle by $\theta(\rho)=\Theta(\gamma)$ from Definition~\ref{definition angle d'une S1 family}.
\end{proof}

\begin{proposition}
\label{partition bounded condition}
If $(\Rr_i^j)$ is a partition of an indecomposable degenerate decorated region $\Rr(\Lambda^+,\Lambda^-)$ satisfying $\Lambda^-\leq \Lambda^+$ and having no interior point, and if $m$ denotes the number of indecomposable regions $\Rr_i^j$ that are not local bigons, then \[m\leq \rhocx(\Lambda^+)+\rhocv(\Lambda^-)-1 \]
with equality when the regions $\Rr_i^j$ counted in $m$ do not contain trivial bigons, i.e. they have exactly two extreme edges.
\end{proposition}
\begin{proof}
Denote by $l_1$ the total number of extreme edges of all the $\Rr_i^j$ that are convex edges of $\Lambda^+$ or concave edges of $\Lambda^-$, and by $l_2$ the other ones. Since the regions $\Rr_i^j$ are not local bigons they have at least two extreme edges, and $l_1+l_2\geq 2m$. An edge counted in $l_2$ belongs to a local bigon, and the two edges in this bigon cannot be extreme for two different $R_i^j$. Indeed, if it were the case, one edge would be an extreme edge belonging to some $\Lambda_i^{-,j}$ and the other one belonging to some $\Lambda_{i+1}^{+,j'}$. It would follow from Proposition~\ref{caracterization of extreme edges} that these two edges would have different convexity types, which is a contradiction. Since $\Rr(\Lambda^+,\Lambda^-)$ is indecomposable and has no interior point, we obtain $l_2\leq m-1$, and $l_1\leq \rhocx(\Lambda^+)+\rhocv(\Lambda^-)$ by definition. We conclude from the following inequality \[2m\leq l_1+l_2\leq \rhocx(\Lambda^+)+\rhocv(\Lambda^-) + m-1.\]
\end{proof}

If $(\lambda_L,J_L)$ converges to $(\lambda,J)$, then $J_L$-curves degenerate into \textit{broken curves} $\mathcal{C}\in \M^J(\alpha,\beta)$, which are finite sequences of $J$-curves $(C^0,...,C^k)$ such that there are orbit sets $\alpha=\gamma^1,...,\gamma^{k+1}=\beta$ with $C^i\in \M^J(\gamma^i,\gamma^{i+1})$, moreover, the negative ends of $C^i$ and the positive ends of $C^{i+1}$ must respect certain gluing conditions. The Morse-Bott ECH defined in \cite{yuanMorseBott} relie on a specific class of broken curves, called `` tree-like cascades'' and described as follows.

\begin{definition}
If $\alpha=\lbrace(\alpha_i,m_i)\rbrace$ and $\beta=\lbrace(\beta_j,n_j)\rbrace$ are two degenerate orbits sets, a \textit{tree-like cascade} $\mathcal{C}(\alpha,\beta)$ consists of the following data:
\begin{itemize}
\item $(i)$ A collection of vertices $\lbrace v_1,...,v_n \rbrace$ each equiped with inward and outward-pointing vectors.
\item $(ii)$ A bijection between inward-pointing vectors at $v_1$ and pairs $(\alpha_i,m_i)$, and between outward-pointing vectors at $v_n$ and pairs $(\beta_i,m_i)$. Both bijections encode the multiplicity of the Reeb orbits. 
\item $(iii)$ For $i\in[1,n-1]$, a bijection between outward-pointing vectors at $v_i$ and inward-pointing vectors at $v_{i+1}$, each correspondence represents a descendant gradient flow line between two Reeb orbits of the same $S^1$-family, which preserves the multiplicity.
\end{itemize}

\end{definition}
The vertices $v_i$ represent curves $C^i\in\M^J(\gamma_i^+,\gamma_i^-)$ joining degenerate Reeb orbits, condition $(iii)$ ensures that these curves are glued via a descendant gradient flow line from $\gamma_i^-$ to $\gamma_{i+1}^+$ on the same $S^1$-family.

\begin{proposition}
\label{proposition associate region degenerate cascade}
If $\alpha,\beta$ are two degenerate orbit sets satisfying $[\alpha]=[\beta]$, then the existence of a tree-like cascade $\mathcal{C}(\alpha,\beta)$ ensures $\Lambda_\beta \leq_a \Lambda_\alpha$ and defines a unique partition of the degenerate decorated region $\Rr(\Lambda_\alpha,\Lambda_\beta)$.
\end{proposition}

\begin{proof}
Each vertice $v_i$ in $\mathcal{C}(\alpha,\beta)$ defines a degenerate subregion $\Rr_i=\Rr(\Lambda_{\gamma_i^+},\Lambda_{\gamma_i^-})$ satisfying $\Lambda_{\gamma_i^-}\leq \Lambda_{\gamma_i^+}$ from the posivitity intersection as in Section~\ref{positivity Rr}. Condition $(iii)$ ensures that $\Rr(\Lambda_{\gamma_i^-},\Lambda_{\gamma_{i+1}^+})$ is a concatenation of local bigons. 
\end{proof}
As in the nondegenerate situation, $\Rr(\Lambda_\alpha,\Lambda_\beta)$ inherits combinatorial restrictions from the associated cascade $C\in \M(\alpha,\beta)$.

\begin{proposition}
\label{zero area constraint}
If $(\Rr_i^j)$ is a partition with $n$ levels of a degenerate decorated region $\Rr(\Lambda_\alpha,\Lambda_\beta)$ associated with a tree-like cascade $\mathcal{C}(\alpha,\beta)$, it satisfies the following properties.
\begin{itemize}
\item $(i)$ Writting $\Lambda_i^\pm=\rho_1^{\pm,i}...\rho_{n_i}^{\pm,i}$, all the local bigons $\B(\rho_j^{-,i},\rho_j^{+,i+1})$ satisfy $\theta(\rho_j^{-,i})\geq \theta(\rho_j^{+,i+1})$ (modulo $\Z$), with equality when the bigon is trivial.

\item $(ii)$ (\textit{Zero area constraint.}) Each $\Rr_i^j=\Rr(\rho_1^{+}...\rho_n^{+},\rho_1^{-}...\rho_m^{-})$ satisfies
 \[\sum_{k=1}^{n} \theta(\rho_k^{+}) = \sum_{k=1}^{m} \theta(\rho_k^{-})\]
\end{itemize}
\end{proposition}

\begin{proof}
First, $(i)$ follows from the correspondence between non-trivial local bigons $\B(\rho_j^{-,i},\rho_j^{+,i+1})$ and descendant gradient flow lines from Reeb orbits $\gamma_j^{-,i}$ to Reeb orbits $\gamma_j^{+,i+1}$ on the same $S^1$-families. Second, $(ii)$ follows as Lemma 1.2 in \cite{PFHdehn}. By definition of the standard almost complex structure $J$, the $2$-form $dtds-d\theta_1d\theta_2$ anihilates any pair $(v,J(v))$ in the tangent space  $T_p(\R\times a\times \T^2$) with basis $(\p_t,R(s),\p_s,\eta(s))$. It gives the following identity for any curve $C^i\in\M(\gamma_i^+,\gamma_i^-)$, which correspondss to the region $\Rr(\Lambda_i^+,\Lambda_i^-)$, $$ \int_{C^i} dtds = \int_{C^i}d\theta_1d\theta_2$$ We observe that $\int_{C^i}dtds=\int_{\p C^i}sdx$ by Stokes theorem, and that this integral is $0$ since the $1$-form $tds$ vanishes along any Reeb orbit. We conclude by observing that the quantity $\int_{C^i}d\theta_1d\theta_2$ corresponds to the area of the projection of $C^i$ on the different torus where belong the ends of $C^i$. Therefore this area is zero, and by definition of the map $\Theta$ (Definition~\ref{definition angle d'une S1 family}) it is equal (modulo $\Z$) to $$\sum_{j=1}^{n} \theta_i^{+}-\sum_{j=1}^{m} \theta_i^{-} $$
\end{proof}

Consider a sequence of $L$-perturbations $(\lambda_L,J_L)$ converging to $(\lambda,J)$, and a sequence of curves $C_L\in \M^{J_L}(\alpha_L,\beta_L)$ with $\alpha_L,\beta_L\in ECC^{L}(a\times \T^2,\lambda_{L'},\Gamma,J_L)$ for a fixed $\Gamma\in \Z^2$.

\begin{proposition}[Proposition 8.1\cite{yuanMorseBott}]
\label{proposition converge cascade}
If all the curves $C_L$ have ECH index $I(C_L)=1$ and genus $g(C_L)=0$, they degenerate into a ``good ECH index one tree like cascades'' $\mathcal{C}\in \M^J(\alpha,\beta)$.
\end{proposition}
\paragraph{Proof of Proposition~\ref{proposition no bad region}: Excluding bad regions.}
\label{proposition annexe convergence bad regions}
We prove that for a fixed $L>0$, if the perturbation $(\lambda_L,J_L)$ is sufficiently close to $(\lambda,J)$, then for all $\alpha,\beta\in ECC^{L}(a\times \T^2,\lambda_{L},\Gamma)$ satisfying $\langle \p \alpha_L,\beta_L\rangle \neq 0$, the region $\Rr(\Lambda_{\alpha_L},\Lambda_{\beta_L})$ can't be a bad region. By contradiction, suppose that there is a sequence of perturbations $(\lambda_n,J_n)$ converging to $(\lambda,J)$, and that there are generators $\alpha_n,\beta_n\in ECC^L(a\times \T^2,\lambda_n,\Gamma,J_n)$ with $\langle \p \alpha_n,\beta_n \rangle \neq 0$ corresponding to bad regions $\Rr(\Lambda_{\alpha_n},\Lambda_{\beta_n})$. Since there is a finite number of $S^1$-families of action less then $L$, we can suppose that the orbit sets $\alpha_n$ and $\beta_n$ contain Reeb orbits from the same $S^1$-families. It follows from $\langle \p \alpha_n,\beta_n \rangle \neq 0$ that there is a sequence of curves $C_n\in\M^{J_n}(\alpha_n,\beta_n)$ with ends at Reeb orbits from the same $S^1$-families, and from the topological complexity in Section~\ref{Topological complexity of curves}, we can consider a subsequence of curves whose ends have the same multiplicities. Therefore, we can suppose that all the regions $\Rr(\Lambda_{\alpha_n},\Lambda_{\beta_n})$ corresponds to the same bad region, which is an index-1 indecomposable regions satisfying $\Lambda_{\beta_n}\leq_a \Lambda_{\alpha_n}$. By Proposition~\ref{proposition converge cascade}, the curves $C_n$ converge to a good ECH index one tree-like cascade $\mathcal{C}\in \M(\alpha,\beta)$, where $\alpha,\beta$ are two (degenerate) orbit sets for $(a\times \T^2,\lambda)$ with Reeb orbits in the $S^1$-families where $\alpha_n$ and $\beta_n$ come from. The degenerate region $\Rr(\Lambda_\alpha,\Lambda_\beta)$ associated with the cascade $\mathcal{C}$ inherits the following properties: up to trivial regions, it is indecomposable, has no interior point, and satisfies $\Lambda_\beta\leq_a \Lambda_\alpha$. Moreover, since the labels of the edges of $\Rr(\Lambda_{\alpha_n},\Lambda_{\beta_n})$ satisfy Proposition~\ref{proposition region I=1}, the degenerate region $\Rr(\Lambda_\alpha,\Lambda_\beta)$ satisfies the following:
\begin{itemize}
\item It has two extreme edges (without multiplicity) that are either convex edges of $\Lambda_\alpha$ or concave edges of $\Lambda_\beta$, exactly one non-extreme edge that is either a convex edge of $\Lambda_\alpha$ or a concave edge of $\Lambda_\beta$, and all the possible other non-extreme edges are concave edges of $\Lambda_\alpha$ or convex edges of $\Lambda_\beta$.
\item Every edge of $\Lambda_\alpha$ has minimal angle, and every edge of $\Lambda_\beta$ has maximal angle, in its corresponding $S^1$-family.
\end{itemize}
Indeed, by the definition of bad regions and \cite{yuanMorseBott}, an orbit $\ecx$ or $\hcv$ converges to the maximal angle of its $S^1$-family, and an edge $\ecv$ or $\hcx$ to the minimal angle (see also Proposition~\ref{local bigon}). Writting $\Lambda_\alpha=\rho_1^{+}...\rho_n^{+}$ and $\Lambda_\beta=\rho_1^{-}...\rho_m^{-}$, since the angles $\theta(\rho_i^\pm)\in \R/\Z$ can belong to different circles, we can fix them circle by circle, and we do it as follows. Fix $\zeta$ an irrational number in $(2/3,1)$.
\begin{itemize}[label=$\cdot$]
\item $\theta(\rho_i^+)=\theta(\rho_i^-)=0$ if $\rho_i^+$ is a concave edge and $\rho_i^-$ is a convex edge.
\item $\theta(\rho_i^+)=-\zeta$ if $\rho_i^+$ is a convex edge and $\theta(\rho_i^-)=\zeta$ if $\rho_i^-$ is a concave edge.
\end{itemize}

Since $\Rr(\Lambda_\alpha,\Lambda_\beta)$ is indecomposable, has no interior point and does not contain any local bigons, by Proposition~\ref{partition bounded condition}, then the previous description of the convexity types of edges in $\Rr(\Lambda_\alpha,\Lambda_\beta)$ ensures that the partition of the degenerate region has exactly one or two subregions.
\begin{itemize}
\item If there is only one subregion, a fortiori $\Rr(\Lambda_\alpha,\Lambda_\beta)$, it follows from the zero area constraint that
 \[0\geq \sum_{k=1}^{n} \theta(\rho_k^{+}) = \sum_{k=1}^{m} \theta(\rho_k^{-})\geq 0,\]
and $\theta(\rho_k^{\pm})=0$ for all $k$, which contradicts the presence of extreme edges.
 \item If there are two  subregions $\Rr_1$ and $\Rr_2$, they are separated by a local bigon $\B(\rho_0,\rho_0')$, and one of the two edges $\rho_0$ or $\rho_0'$ must be extreme for $\Rr_1$ or $\Rr_2$ respectively; suppose for example that $\rho_0'$ is extreme for $\Rr_2$, the other case is similar. We deduce that the two extreme edges of $\Rr_1$ must be convex edges of $\Lambda_\alpha$, the other extreme edge of $\Rr_2$ is either a convex edge of $\Lambda_\alpha$ (such as in Figure~\ref{fig partition with two levels}) or a concave edge of $\Lambda_\beta$, and all the other edges of $\Rr_1$ and $\Rr_2$ are either concave edges of $\Lambda_\alpha$ or convex edges of $\Lambda_\beta$. It follows from the zero area constraint applied to both regions $\Rr_1$ and $\Rr_2$ that
 \begin{align*}
-2\zeta=\theta(\rho_0) \;\;\;\;\;\;\;\;\text{ and }\;\;\;\;\;\;\;\;
\theta(\rho_0')=\zeta,
\end{align*}
which contradicts condition $(i)$ in proposition~\ref{zero area constraint}: $-2\zeta=\theta(\rho_0) \geq \theta(\rho_0')=\zeta$.
\end{itemize}
We conclude that the degenerate region $\Rr(\Lambda_\alpha,\Lambda_\beta)$ cannot exist.

\printbibliography[title={References}]

@article{PFHdehn,
 author = {Hutchings, Michael and Sullivan, Michael},
 title = {The periodic {Floer} homology of a {Dehn} twist},
 fjournal = {Algebraic \& Geometric Topology},
 journal = {Algebr. Geom. Topol.},
 issn = {1472-2747},
 volume = {5},
 pages = {301--354},
 year = {2005},
 language = {English},
 doi = {10.2140/agt.2005.5.301},
 url = {https://eudml.org/doc/126089},
 zbMATH = {2221844},
 Zbl = {1089.57021}
}

@ARTICLE{pseudocurvesymplectization,
       author = {{Hofer}, H.},
        title = "{Pseudoholomorphic curves in symplectizations with applications to the Weinstein conjecture in dimension three.}",
      journal = {Inventiones Mathematicae},
         year = 1993,
        month = dec,
       volume = {114},
        pages = {515},
          doi = {10.1007/BF01232679},
       adsurl = {https://scixplorer.org/abs/1993InMat.114..515H}
}

@misc{KeonECHthesis,
 author = {Choi, Keon},
 title = {The embedded contact homology of toric contact manifolds},
 year = {2013},
 howpublished = {UC Berkeley},
 url = {https://escholarship.org/uc/item/84n5v0kp},
}

@misc{KeonECH,
 author = {Choi, Keon},
 title = {Combinatorial embedded contact homology for toric contact manifolds},
 year = {2016},
 howpublished = {Preprint, {arXiv}:1608.07988 [math.{SG}] (2016)},
 url = {https://arxiv.org/abs/1608.07988},
 arXiv = {arXiv:1608.07988}
}

@misc{yuanMorseBott,
 author = {Yao, Yuan},
 title = {Computing {Embedded} {Contact} {Homology} in {Morse}-{Bott} {Settings}},
 year = {2022},
 howpublished = {Preprint, {arXiv}:2211.13876 [math.{SG}] (2022)},
 url = {https://arxiv.org/abs/2211.13876},
 arXiv = {arXiv:2211.13876}
}

@misc{echlecture,
      title={Lecture notes on embedded contact homology}, 
      author={M. Hutchings},
      year={2014},
      eprint={1303.5789},
      archivePrefix={arXiv},
      primaryClass={math.SG}
}

@article{ECHofT3,
	doi = {10.2140/gt.2006.10.169},
  
	url = {https://doi.org/10.2140%2Fgt.2006.10.169},
  
	year = 2006,
	month = {mar},
  
	publisher = {Mathematical Sciences Publishers},
  
	volume = {10},
  
	number = {1},
  
	pages = {169--266},
  
	author = {M. Hutchings and M. G Sullivan},
  
	title = {Rounding corners of polygons and the embedded contact homology of $T^3$},
  
	journal = {Geometry $\&$ Topology}
}

@article{Morse-BottBourgeois,
title = {A Morse-Bott approach to contact homology},
journal = {Dissertation
submitted to the department of mathematics
and the committee on graduate studies
of stanford university},
year = {2002},
url = {https://www.imo.universite-paris-saclay.fr/~frederic.bourgeois/papers/thesis.pdf},
author = {F. Bourgeois}
}

@misc{cristofarogardinersymplembedd,
      title={Symplectic embeddings from concave toric domains into convex ones}, 
      author={D. Cristofaro-Gardiner},
      year={2019},
      eprint={1409.4378},
      archivePrefix={arXiv},
      primaryClass={math.SG}
}

@misc{echindex,
      title={An index inequality for embedded pseudoholomorphic curves in symplectizations}, 
      author={M. Hutchings},
      eprint={math/0112165},
      archivePrefix={arXiv},
      primaryClass={math.SG},
      DOI={https://arxiv.org/abs/math/0112165v1},
      year={2001}
}

@article{BeyondECHCapacity,
   title={Beyond ECH capacities},
   volume={20},
   ISSN={1465-3060},
   url={http://dx.doi.org/10.2140/gt.2016.20.1085},
   DOI={10.2140/gt.2016.20.1085},
   number={2},
   journal={Geometry $\&$ Topology},
   publisher={Mathematical Sciences Publishers},
   author={M. Hutchings},
   year={2016},
   month=apr, pages={1085–1126} }

@article{ConcaveToricdomain,
   title={Symplectic embeddings into four-dimensional concave toric domains},
   volume={7},
   journal={Journal of Topology},
   publisher={Wiley},
   author={K. Choi and M. Hutchings and D. Cristofaro-Gardiner and D. Frenkel and V. Ramos},
   year={2014},
   month=may, pages={1054–1076} }

@misc{ECHKlein,
      title={Embedded contact homology of the unit cotangent bundle of the Klein bottle}, 
      author={Marcelo Miranda and Vinicius G. B. Ramos},
      year={2025},
      eprint={2508.06400},
      archivePrefix={arXiv},
      primaryClass={math.SG},
      url={https://arxiv.org/abs/2508.06400}, 
}

@misc{trejosconcavesingular,
      title={ECH capacities of concave singular toric domains}, 
      author={Jonathan Trejos},
      year={2025},
      eprint={2509.23429},
      archivePrefix={arXiv},
      primaryClass={math.SG},
      url={https://arxiv.org/abs/2509.23429}, 
}

@misc{echquantitative,
      title={Quantitative embedded contact homology}, 
      author={M. Hutchings},
      year={2010},
      eprint={1005.2260},
      archivePrefix={arXiv},
      primaryClass={math.SG}
}

@article{TaubesBeasts,
	DOI={10.2140/GT.2002.6.657},
  
	year=2002,
  
	volume = {6(2)},
  
	number = {657–814},
  
	author = {Taubes, C. H},
  
	title = {A compendium of pseudoholomorphic beasts in $\mathbb{R}{\times}(S^1{\times}S^2)$},
  
	journal = {Geometry $\&$ Topology}
}

@misc{czindexgutt,
      title={The Conley-Zehnder index for a path of symplectic matrices}, 
      author={J. Gutt},
      year={2012},
      eprint={1201.3728},
      archivePrefix={arXiv},
      primaryClass={math.DG}
}

\end{document}